\documentclass[11pt]{article}
\usepackage[utf8]{inputenc}
\usepackage[T1]{fontenc}
\usepackage{geometry}
\usepackage{setspace}
\usepackage{amsmath, amssymb, amsfonts, bm, mathtools, mathrsfs}
\usepackage{amsthm}
\usepackage[dvipsnames]{xcolor}
\definecolor{darkblue}{rgb}{0,0,.5}
\usepackage[numbers]{natbib}

\usepackage{url}            
\usepackage{xurl}
\usepackage{booktabs}       
\usepackage{nicefrac}       
\usepackage{microtype}      

\usepackage[colorlinks=true,allcolors=darkblue]{hyperref}

\makeatletter
\newcommand*{\rom}[1]{\expandafter\@slowromancap\romannumeral #1@}
\makeatother

\newcommand{\ind}{\mathbf{1}}
\newcommand{\var}{\mathsf{Var}}
\newcommand{\E}{\mathbb{E}}

\newcommand{\sgn}{\mathsf{sign}}
\newcommand{\rd}{\mathrm{d}}

\DeclareMathOperator*{\argmin}{argmin}

\def\gU{{\mathcal{U}}}

\def\gW{{\mathcal{W}}}

\newcommand{\tr}{\operatorname{tr}}

\usepackage{enumitem}
\setlist{itemsep=2pt,topsep=4pt}
\newtheorem{theorem}{Theorem}[section]
\newtheorem{lemma}{Lemma}[section]

\newtheorem{corollary}[theorem]{Corollary}

\theoremstyle{remark}
\newtheorem{remark}{Remark}[section]
\newcommand{\F}{\mathcal F}
\newcommand{\R}{\mathbb R}
\newcommand{\PP}{\mathbb P}
\newcommand{\Z}{\mathbb Z}
\newcommand{\eps}{\varepsilon}
\newcommand{\B}{\mathcal B}
\newcommand{\A}{\mathcal A}
\newcommand{\V}{\mathcal V}
\newcommand{\dd}{\rd}
\newcommand{\Lip}{\operatorname{Lip}}
\newcommand{\osc}{\operatorname{osc}}
\newcommand{\dist}{\operatorname{dist}}
\newcommand{\supn}[1]{\lVert#1\rVert_\infty}
\newcommand{\ip}[2]{\langle #1,#2\rangle}
\newcommand{\op}{\mathrm{op}}
\newcommand{\dev}{\operatorname{dev}}
\ifdefined\pdfmapline\pdfmapline{=esint10 esint10 <esint10.pfb}\fi
\DeclareSymbolFont{meanintegrals}{U}{esint}{m}{n}
\DeclareMathSymbol{\meanintop}{\mathop}{meanintegrals}{'037}
\newcommand{\fint}{\meanintop\nolimits}

\newcommand{\Dom}{\mathcal D}
\newcommand{\WP}{\mathcal W^{\mathrm P}}
\newcommand{\UL}{U_L}
\newcommand{\VL}{V_L}
\newcommand{\cVL}{\mathcal V_L}
\newcommand{\ZL}{Z_{\Dom}}
\newcommand{\diver}{\operatorname{div}}
\newcommand{\gnoise}{g_{\rm noise}}
\newcommand{\pot}{\mathcal N}
\newcommand{\bd}{\mathfrak b_{\kappa,N_0}(K)}
\newcommand{\Vloc}{V^{\rm loc}}
\newcommand{\Ploc}{P^{\rm loc}}

\usepackage{lmodern}
\numberwithin{equation}{section}
\hypersetup{pdftitle={On the Risk of Convex Least Squares at a Strongly Convex Function},bookmarksdepth=2,linktoc=all}
\title{On the Risk of Convex Least Squares at a Strongly Convex Function}
\author{Zijie Cheng\thanks{School of Mathematical Sciences, Peking University; email:
\texttt{xmwsbsj@stu.pku.edu.cn}.}
\and Zhihua Zhang\thanks{School of Mathematical Sciences, Peking University;
email: \texttt{zhzhang@math.pku.edu.cn}.}}

\begin{document}
\maketitle
\begin{abstract}
We study the risk of the least squares estimator over all convex
functions on the unit cube taking values in $[-1,1]$, under uniform
random design and Gaussian noise. In dimension $d\ge5$, the worst-case
risk of this estimator is of order $n^{-2/d}$. At every fixed strongly
convex function with a Lipschitz gradient, the expected integrated
squared error is $o(n^{-2/d})$ and is bounded below by a constant
multiple of $n^{-5/(2d)}$. The lower bound follows from the error
near a single face. If the Hessian is $\beta$-H\"older continuous,
the risk is $O(n^{-(2+\min\{\beta,1/2\})/d})$. For $\beta\ge1/2$
this gives the exact order at every such function. For each
$0<\beta<1/2$ we construct a fixed function attaining the upper
bound on an interior cube. The functions we construct agree near
the boundary with the same quadratic, at which the risk exceeds
the minimax rate exactly when $d\ge7$. More generally, we bound the
risk in terms of the modulus of continuity of the Hessian.
Continuity alone permits arbitrarily slow improvement over
$n^{-2/d}$ along a subsequence. For each $\zeta>0$ one fixed
twice continuously differentiable strongly convex function has risk
at least $c_{d,\zeta} n^{-2/d}/(\log n)^{1+\zeta}$ for all sufficiently
large $n$. The same bounds hold for the expected empirical squared error.
\end{abstract}

\tableofcontents

\section{Introduction}\label{sec:intro}

In shape-constrained regression, a natural way to estimate the
regression function is to minimize the least squares loss subject
to the shape constraint. The performance of the least squares
estimator (LSE) can vary considerably with the regression function.
In multivariate convex regression the LSE can converge
faster than the minimax rate at a fixed piecewise affine function
\citep{han}, although its worst-case risk is polynomially larger
than the minimax risk \citep{kur,wang}.

Consider regression over the class of convex functions on the unit
cube taking values in $[-1,1]$, with uniform random design and
Gaussian noise. In dimension $d\ge5$, the minimax risk under
integrated squared loss is of order $n^{-4/(d+4)}$, whereas the
worst-case risk of the LSE is of order $n^{-2/d}$. In the lower
bounds of \citet{kur} and \citet{wang}, the regression functions
are piecewise affine approximations to a quadratic. The number of
affine pieces increases with the sample size $n$. If we fix any one
of these approximations and let $n$ increase, the adaptation result
of \citet{han} implies that the risk is $o(n^{-4/(d+4)})$.

Can the risk of the LSE exceed the minimax rate at a fixed convex
function? In particular, what happens at the quadratic function
approximated in these constructions? As observed by
\citet[Section~4.2]{kur}, their proof compares the Gaussian averages
over two balls about a piecewise affine function. An upper bound
on the average over the smaller ball is essential to this comparison.
When the center is quadratic, even a ball of radius $n^{-2/d}$
can have a Gaussian average of the same order as that of the entire
class. Bounds of this order on the two averages do not determine
how much the average increases as the radius increases.

\subsection{Our Contributions}

We study the risk at a fixed strongly convex function. Throughout
the paper we fit over the entire class of bounded convex functions
specified above. Smoothness and strong convexity are assumptions
on the true regression function alone.

At each fixed strongly convex function with a Lipschitz gradient,
the risk is $o(n^{-2/d})$
(Theorem~\ref{thm:main}). If $f$ has a continuous Hessian, only
its variation over distances up to $h=n^{-1/(2d)}$ is needed to
quantify this improvement. We prove an upper bound of order
$h^5+h^4\omega_f(h)^2$, where $\omega_f$ is the modulus of
continuity of the Hessian (Theorem~\ref{thm:quant}).
A strip of width proportional to $h$ along a single face gives
a uniform lower bound of order $h^5$ (Theorem~\ref{thm:local}).
If a fit were too accurate on this strip, we could decrease its
empirical loss by taking its maximum with selected tangent planes
of a quadratic with large curvature in the normal direction.

Thus at every such function with a $1/2$-H\"older continuous
Hessian the risk is of order $n^{-5/(2d)}$. In particular, at the
quadratic the risk is smaller than the minimax rate for $d=5,6$
and larger for $d\ge7$.
To prove the upper bound, we compare the maxima of the empirical
criterion with two different coefficients of the squared error.
At a fixed strongly convex function the leading terms of their
expectations coincide. To bound the difference at a smooth
function, we first study a quadratic on a large periodic box.
Translating the observations and averaging the resulting fits
gives a small second moment with little loss in the Gaussian
average. To quantify this loss, we represent the noise as the
negative double divergence of a positive semidefinite matrix
measure. The convexity constraint then gives an upper bound
on the Gaussian average. Testing the measure against local fits
also bounds its fluctuations. In dimension five, a direct bound
on the product of the fitted gradient and the measure incurs
the same loss at each spatial scale. The double divergence
equation identifies a term common to the local comparisons.
Its contribution cancels upon averaging. We control the remainder
by moving the observations along volume-preserving flows.
We use the same flows to control the fluctuations of the measure
for the finite sample. For a varying Hessian we also use the
optimality conditions on the cube to test the change in curvature
under local averaging. The linear term in the resulting expansion
can be integrated by parts. The remaining quadratic error accounts
for the square of the modulus in the bound.

Can variation of the Hessian increase the risk even when the
regression function agrees with $q(x)=|x|^2/(8d)$ near every face?
For each $0<\beta<1/2$ we construct a fixed strongly convex
function with a $\beta$-H\"older continuous Hessian that equals
$q$ outside $[1/4,3/4]^d$. Its risk on this interior cube is of
order $n^{-(2+\beta)/d}$, attaining the upper bound for the entire
domain (Theorem~\ref{thm:interior}). We add smooth perturbations
at successive scales. At each scale we choose the sign to decrease
the integral of the $d$th root of the Hessian determinant.
The quantitative comparison used in the upper bound tracks this
decrease in the expected maximum of the empirical criterion.
A projection inequality then gives a lower bound on the squared
bias in the interior.

For a continuous Hessian the improvement over $n^{-2/d}$ can be
arbitrarily slow along a subsequence. For each $\zeta>0$ we also
give one fixed function with interior risk at least
$c_{d,\zeta}n^{-2/d}/(\log n)^{1+\zeta}$ for every sufficiently
large $n$ (Corollary~\ref{cor:slow}).

\subsection{Related Work}\label{intro:related}

\noindent\textbf{Risk Bounds for Convex Regression.}
In univariate convex regression with regularly spaced design
points, \citet{gsunivariate} established a risk bound of order
$n^{-4/5}$ up to a logarithmic factor for the LSE and showed that
it adapts to piecewise affine functions. For arbitrary distinct
design points, \citet{bellec} obtained a sharp oracle inequality
that yields a risk bound of order $(k/n)\log(en/k)$ for convex
functions with $k$ affine pieces.

For multivariate convex regression, \citet{seijo} and \citet{lim}
established almost sure uniform convergence of least squares fits
on compact subsets of the interior of the design domain.
Global risk bounds depend on the geometry of the domain through
the metric entropy of the function class. For uniformly bounded
convex functions, \citet{gs} showed that the $L_2$ metric entropy
at scale $\epsilon$ is of order $\epsilon^{-d/2}$ on a cube.
\citet{gao} extended this result to polytopes and studied general
convex domains. On polytopes, the same order holds for bracketing
entropy \citep{gao,doss}.

Under uniform random design, \citet{han} showed that for $d\ge5$
the minimax risk for bounded convex regression is of order
$n^{-4/(d+4)}$ on a polytope and $n^{-2/(d+1)}$ on a Euclidean
ball. On the ball, the bounded convex LSE attains the minimax
rate \citep{kdr}. On a polytope, \citet[Theorem~3.6]{han} obtained
a worst-case risk upper bound of order $n^{-2/d}$ for the LSE.
At each fixed piecewise affine function $f$, their bound improves
to $C(f)n^{-4/d}(\log n)^{d+4}$. For fixed $d\ge5$, \citet{put}
proposed a polynomial-time estimator that attains the minimax
rate up to logarithmic factors on polytopes.

\noindent\textbf{Least Squares under Convex Constraints.}
In the Gaussian sequence model, \citet{chat} showed that the
Euclidean norm of the estimation error concentrates around the
radius maximizing a penalized local Gaussian average.
\citet{krg} developed a method for proving suboptimality of the
LSE by comparing local Gaussian averages around two nearby functions.
They applied this method to the estimation of convex bodies from
noisy support function measurements. \citet{prasadan} characterized
minimax optimality of the LSE over bounded closed convex sets in
terms of how the local Gaussian width varies with the center of
the ball. Under fixed design and Gaussian noise,
\citet{kpr} bounded the variance of the LSE by a constant
multiple of the minimax risk.

Under random design, \citet[Theorem~3.1]{kr} established a lower
bound on the risk at each function in a uniformly bounded convex
class. Their bound is proportional to the minimum of a squared
local radius and the square of the global Gaussian average.
For bounded convex regression on the cube with $d\ge5$, the global
Gaussian average is of order $n^{-2/d}$ by \citet[Lemma~4.6]{kur}
and \citet[Equation~(3.7)]{wang}. Its square is smaller than the
minimax risk, so this bound alone cannot establish suboptimality
at a fixed function.

\noindent\textbf{Suboptimality of Convex Least Squares.}
Under uniform random design, \citet[Theorem~3.1]{kur} established
a lower bound of order $n^{-2/d}(\log n)^{-4(d+1)/d}$ on the
worst-case risk for $d\ge5$. Their result covers bounded convex
regression on polytopes and Lipschitz convex regression on convex
bodies. On the cube, they approximate a quadratic by a convex
function with $O(\sqrt n)$ affine pieces and uniform error
$O(n^{-1/d})$. Small perturbations of the quadratic then give a
lower bound on the Gaussian average over an empirical $L_2$ ball
of radius proportional to $n^{-1/d}$ around the approximation.
To bound the average from above on a smaller ball, they use
a partition of the cube into simplices on each of which the
approximation is affine.
As \citet[Section~4.2]{kur} observed, this upper bound fails at
the quadratic itself. For the bounded convex LSE on the cube,
we show that the risk at a fixed strongly convex quadratic is
smaller than the minimax rate for $d=5,6$ and larger for $d\ge7$
(Corollary~\ref{cor:holder} and Theorem~\ref{thm:local}).

For convex least squares without a range constraint,
\citet{ghosal} and \citet{liao} showed that the fitted function
can be inconsistent at an endpoint of an interval and at a vertex
of a cube, respectively. For the bounded convex LSE,
\citet[Section~5.5]{kur} asked whether suboptimality persists when
the fit uses all observations but the loss is evaluated only in
the interior.

\citet[Theorem~1]{wang} answered this question for bounded convex
regression on polytopes when the design density is bounded above
and away from zero. On any fixed convex body contained in the
interior, the minimax risk remains of order $n^{-4/(d+4)}$, while the
worst-case risk of the LSE is of order $\sqrt{(\log n)/n}$ for
$d=4$ and $n^{-2/d}$ for $d\ge5$. In fact, the integrated squared
bias alone attains these orders at piecewise affine regression
functions that vary with $n$. To prove the bias lower bound,
\citet{wang} compared the expected reductions in empirical loss at
two functions that agree outside an interior cube. The first is
the maximum of tangent planes to a quadratic at grid points.
Adding all tangent planes on a smaller cube gives the second
function, which agrees with the quadratic there.

\citet{wang} also studied the risk at fixed functions in Lipschitz
regression without the convexity constraint. At $f(x)=Lx_1$,
the risk of the LSE over all $L$-Lipschitz functions is smaller
than the minimax rate for $d\le4$, of the same order for $d=5$
and larger for $d\ge6$ \citep[Theorem~3]{wang}. For $d\ge3$,
\citet[Proposition~1]{wang} constructed a fixed function with risk
within logarithmic factors of the worst-case rate $n^{-1/d}$. The construction places
triangular waves of different periods on disjoint slabs, building
on the waves used by \citet{peng} for a sup-norm lower bound.

In Theorem~\ref{thm:interior} we compare the expected reductions
in empirical loss at a fixed strongly convex function and at a
finite truncation of its series of perturbations. Both functions
are strongly convex and agree outside the same interior cube.
Perturbations at many scales may overlap. We control the
oscillation of their cumulative Hessian by stopping the
construction on selected subcubes, while retaining a fixed
fraction of the volume at each scale.

\noindent\textbf{Duality for Hessian Constraints.}
For probability measures $\mu$ and $\nu$ with the same mean and
finite second moments, \citet{bolbotowski} studied the supremum of
$\int u\,d(\nu-\mu)$ over functions $u$ with a $1$-Lipschitz
gradient. The dual variable is a symmetric matrix-valued measure
with double divergence $\nu-\mu$. In weak optimal transport,
\citet{bulanyi} obtained a related formulation with positive
semidefinite matrix-valued measures and a one-sided Hessian
constraint. In our setting, convexity of the fit gives a lower
bound on the Hessian of the residual. In Section~\ref{sec:dualexist},
we construct a stationary positive semidefinite
matrix-valued measure whose negative double divergence represents
the Gaussian noise at the points of a Poisson process. Controlling
the fluctuations of this measure allows us to bound the difference
between the two expected maxima in the proof of
Theorem~\ref{thm:quant}.

The remainder of this paper is organized as follows.
In Section~\ref{sec:pre}, we introduce the model and notation.
Section~\ref{sec:results} presents our main results.
We prove these results in Section~\ref{sec:outline} and conclude
the paper in Section~\ref{sec:conclusion}. The proofs of the
supporting lemmas are given in the appendices.

\section{Preliminaries}\label{sec:pre}

Let $P$ be the uniform distribution on $\Omega=[0,1]^d$, where
$d\ge5$ is fixed. We use the completed Lebesgue measure on $\Omega$. We observe $n$ independent pairs $(X_i,Y_i)$
satisfying
\[
 Y_i=f(X_i)+\xi_i,\qquad X_i\sim P,\quad \xi_i\sim N(0,1),
\]
where the errors are independent of the design. We write $\E_\xi$
for expectation conditional on $X_1,\ldots,X_n$. Let $\F$ be the
class of convex functions from $\Omega$ to $[-1,1]$. For $f\in\F$,
we estimate $f$ by
\[
 \widehat f_n\in\argmin_{g\in\F}
       \sum_{i=1}^n\{Y_i-g(X_i)\}^2 .
\]
The minimizer need not be unique. All minimizers agree at the
design points by strict convexity of the squared loss in the
fitted values. Our results hold for any jointly measurable choice
of $\widehat f_n$. We give one such choice in Appendix~\ref{sec:measurable}.

Let $P_n$ be the empirical distribution of the design points. We
consider both the population and empirical risks
\[
 R_n(f;\nu)=\E_f\|\widehat f_n-f\|_\nu^2,\qquad
 \|g\|_\nu^2=\int_\Omega g^2\,\dd\nu,\qquad \nu\in\{P,P_n\}.
\]
For a measurable set $E\subseteq\Omega$, write
\[
 R_{n,E}(f;\nu)=\E_f\int_E(\widehat f_n-f)^2\,\dd\nu .
\]
In both cases the expectation is over the design and the errors.
In particular, the empirical risk uses the same design points for
fitting and evaluation. For a measure $\nu$ we also write
$\nu g=\int g\,\dd\nu$.
We write $\|\cdot\|_2=\|\cdot\|_P$, $\|\cdot\|_n=\|\cdot\|_{P_n}$
and $R_n(f)=R_n(f;P)$. For comparison, the minimax risk over $\F$
\citep{han} and the worst-case risk of the LSE \citep{kur,wang}
satisfy
\begin{equation}\label{eq:benchmarks}
 \inf_{\widetilde f_n}\sup_{f\in\F}\E_f\|\widetilde f_n-f\|_2^2
 \asymp n^{-4/(d+4)},\qquad
 \sup_{f\in\F}R_n(f)\asymp n^{-2/d},
\end{equation}
where the infimum is over all estimators based on the $n$ pairs.
Throughout the paper, the minimax rate refers to the first rate
in~\eqref{eq:benchmarks}.

For $0<\mu\le M_0$, let $\F_{\mu,M_0}$ consist of all $f\in\F\cap C^1(\Omega)$ with an
$M_0$-Lipschitz gradient such that $f(x)-\mu|x|^2/2$ is convex.
For $f\in\F\cap C^2(\Omega)$, these conditions are equivalent to
$\mu I\preceq D^2 f(x)\preceq M_0 I$ for all $x\in\Omega$.
We assume that $\F_{\mu,M_0}$ is nonempty. We use $C^{k,\beta}$ for
functions with $\beta$-H\"older continuous derivatives of order $k$.
Membership in $C^k$ on a closed region means that the function and
its derivatives through order $k$ extend continuously from the
interior, with the prescribed function values on the boundary.
A Lipschitz gradient on a closed region includes this convention for
$k=1$. For a symmetric matrix $A$ write $q_A(x)=x^\top A x/2$.
We use $H=D^2f$ for the Hessian of the regression function, defined
almost everywhere when $f\in\F_{\mu,M_0}$. For $f\in C^2(\Omega)$ let
\[
 \omega_f(t)=\sup_{\substack{x,y\in\Omega\\|x-y|\le t}}
 \|D^2f(x)-D^2f(y)\|_{\op},\qquad 0\le t\le1 .
\]
Throughout we put $h=n^{-1/(2d)}$, so that $h^4=n^{-2/d}$.

We use $|\cdot|$ for the Euclidean norm of a vector or the Lebesgue
measure of a set and $\|\cdot\|_{\op}$ for the operator norm of a
matrix. Unless otherwise specified, $c,C$ denote positive constants
that depend only on $d,\mu,M_0$ and may vary from line to line.
We write $a\lesssim b$ if $a\le Cb$ and $a\asymp b$ if both
$a\lesssim b$ and $b\lesssim a$. When the assertion is pointwise
in $f$, the threshold on $n$ and the rate implicit in a little-$o$
term may depend on $f$.

\section{Main Results}\label{sec:results}

The functions used to establish the worst-case lower bound for convex
least squares vary with $n$. How large can the risk be if the
regression function is fixed?
\subsection{Upper Bounds}\label{sec:bounds}
We first show that fixing a strongly convex function with a Lipschitz
gradient always gives some improvement over the worst-case rate. The
bounds below hold for both $\nu=P$ and $\nu=P_n$.

\begin{theorem}\label{thm:main}
For every fixed $f\in\F_{\mu,M_0}$,
\begin{equation}\label{eq:point}
                  R_n(f;\nu)=o(n^{-2/d}).
\end{equation}
\end{theorem}

The rate implicit in \eqref{eq:point} may depend on $f$. For a
continuous Hessian we can quantify the improvement by its modulus of
continuity at a single scale.

\begin{theorem}\label{thm:quant}
There exist $C,n_0$ depending only on $d,\mu,M_0$ such that for all
$f\in\F_{\mu,M_0}\cap C^2(\Omega)$ and $n\ge n_0$,
\begin{equation}\label{eq:quant}
             R_n(f;\nu)\le C h^4\{h+\omega_f(h)^2\}.
\end{equation}
\end{theorem}

We have the following corollary for strongly convex functions with a H\"older-continuous Hessian.
\begin{corollary}\label{cor:holder}
Under the assumptions of Theorem~\ref{thm:quant}, if $\omega_f(t)\le
Kt^\beta$ for $0<t\le1$, $0<\beta\le1$, then for a constant
$C_K$ that may also depend on $K$,
\begin{equation}\label{eq:holder}
 R_n(f;\nu)\le C_K n^{-\frac{2+\min\{1/2,\beta\}}{d}}.
\end{equation}
\end{corollary}

\subsection{Lower Bounds}\label{sec:lowerbounds}
When the Hessian is constant, \eqref{eq:quant} leaves only $h^5$. Can
this term be reduced? We show that even one strip along a face forces
an error of this order. The argument applies to the entire class in
Theorem~\ref{thm:main}, including functions without a continuous
Hessian.

\begin{theorem}\label{thm:local}
Let $\gU=\overline B((1/2,\ldots,1/2),1/4)\subset\R^{d-1}$. There exist
positive $c_1,c_2,\kappa,n_0$ depending only on $d,\mu,M_0$ such that
for every $f\in\F_{\mu,M_0}$ and $n\ge n_0$, with probability at least
$1-\exp\{-c_1 n^{(d-4)/(2d)}\}$ every least squares fit satisfies
\begin{equation}\label{eq:strip}
 \min_{\nu\in\{P,P_n\}}\int_{[0,4\kappa h]\times\gU}(\widehat f_n-f)^2\dd\nu\ge c_2 h^5 .
\end{equation}
\end{theorem}

Taking expectations gives
\begin{equation}\label{eq:main}
 \inf_{f\in\F_{\mu,M_0}} R_n(f;\nu)\ge c h^5 .
\end{equation}
Together with Corollary~\ref{cor:holder} this proves
\[
 R_n(f;\nu)\asymp n^{-5/(2d)}
 \qquad\text{for every $f$ in that corollary with $\beta\ge1/2$.}
\]
In particular this is the risk at $q(x)=a_0|x|^2$, where $a_0=1/(8d)$.
For each such function the expected loss on the strip
in~\eqref{eq:strip} has the same order as the risk on the whole cube.

For $\beta<1/2$ the upper bound is larger. Can a fixed regression
function attain this rate on an interior cube while agreeing with $q$
near every face? Put $A_0=[1/4,3/4]^d$. For $\rho$ on $[0,1]$ write
$\Delta_\rho(t)=\rho(t)-\rho(t/2)$. The next theorem uses one function
at all sample sizes.

\begin{theorem}\label{thm:interior}
Let $\omega\colon[0,1]\to[0,1]$ be continuous and nondecreasing with
$\omega(0)=0$, $\omega(1)=1$ and $\rho=\omega^2$ concave. For each
$K>0$ there exist $c,n_0>0$ depending only on $d,K$ and a fixed
$f\in\F_{a_0,3a_0}\cap C^2(\Omega)$ such that $f=q$ off $A_0$,
$\omega_f(t)\le K\omega(t)$ for $0\le t\le1$, and for every $n\ge n_0$,
\begin{equation}\label{eq:interior}
 R_{n,A_0}(f;\nu)\ge c h^4\{h+\Delta_\rho(h)\}.
\end{equation}
\end{theorem}

The proof gives the same lower bound for the integrated squared bias
$\int_{A_0}(\E_f\widehat f_n-f)^2\dd P$. For $\omega(t)=t^\beta$,
$0<\beta\le1/2$, the increment is $(1-2^{-2\beta})h^{2\beta}$.
Consequently for each such $\beta$ a single $f_\beta$ satisfies
\begin{equation}\label{eq:realized}
       R_{n,A_0}(f_\beta;\nu)\asymp R_n(f_\beta;\nu)\asymp n^{-(2+\beta)/d}.
\end{equation}
For $0<\beta<1/2$, $q$ satisfies the same smoothness bound and has
smaller risk. For general $\omega$ the increment in \eqref{eq:interior}
can be smaller than $\rho(h)$ by a factor tending to zero.

For population loss we compare~\eqref{eq:realized} with $n^{-4/(d+4)}$, the
minimax rate over the full class $\F$ in~\eqref{eq:benchmarks}. For
$0<\beta\le1/2$ the comparison follows from
\[
 \frac{2+\beta}{d}-\frac4{d+4}=\frac{\beta-\beta_c(d)}{d},
 \qquad \beta_c(d)=\frac{2(d-4)}{d+4}.
\]
\begin{center}
\renewcommand{\arraystretch}{1.32}
\begin{tabular}{@{}ccll@{}}
\toprule
$d$ & $\beta_c(d)$ & Risk at $q$ & $R_n(f_\beta)/n^{-4/(d+4)}\to\infty$\\
\midrule
$5$ & $2/9$ & $n^{-1/2}$ & $0<\beta<2/9$\\
$6$ & $2/5$ & $n^{-5/12}$ & $0<\beta<2/5$\\
$\ge7$ & $>1/2$ & $n^{-5/(2d)}$ & all $0<\beta\le1/2$\\
\bottomrule
\end{tabular}
\end{center}
All rates in the table are up to constant factors. In dimensions five
and six the upper bound in Corollary~\ref{cor:holder} is smaller than
the benchmark for $\beta>\beta_c(d)$, and the example at equality
attains the benchmark. For $d\ge7$, even the infimum in~\eqref{eq:main}
exceeds the minimax rate by a polynomial factor.

Any positive H\"older exponent gives a polynomial improvement in
Theorem~\ref{thm:main}. What improvement does continuity alone
guarantee? The following corollary of Theorem~\ref{thm:interior} answers the question. 

\begin{corollary}\label{cor:slow}
In each assertion we take a fixed $f_\star\in\F_{a_0,3a_0}\cap
C^2(\Omega)$ equal to $q$ off $A_0$.

\begin{enumerate}[label=(\roman*),leftmargin=*,topsep=2pt,itemsep=0pt]
\item For every $\zeta>0$ one can choose $f_\star$ such that for all sufficiently large $n$,
\begin{equation}\label{eq:slow}
      R_{n,A_0}(f_\star;\nu)\ge c_{d,\zeta}\frac{n^{-2/d}}{(\log n)^{1+\zeta}} .
\end{equation}
\item For every positive sequence $\epsilon_n\to0$ one can choose $f_\star$ such that
\begin{equation}\label{eq:subsequence}
      \limsup_{n\to\infty}
      \frac{R_{n,A_0}(f_\star;\nu)}{\epsilon_n n^{-2/d}}=\infty .
\end{equation}

\end{enumerate}
\end{corollary}

Together with Theorem~\ref{thm:main}, \eqref{eq:slow} gives a fixed
function with risk $n^{-2/d+o(1)}$ along the entire sequence of sample
sizes. By~\eqref{eq:subsequence}, no prescribed sequence tending to
zero bounds the ratio of the risk to $n^{-2/d}$ for every fixed
function, even up to a function-dependent constant.

\section{Proof Outlines}\label{sec:outline}

We prove the results of Section~\ref{sec:results} below. The proofs of
the supporting lemmas are given in Appendix~\ref{app:support}.
For a measurable $E\subseteq\Omega$, write
\[
 Z_E(v)=\frac1n\sum_{i:X_i\in E}\xi_i v(X_i),\qquad
 Z(v)=Z_\Omega(v),\qquad J(v)=Z(v)-\frac12\|v\|_n^2.
\]
Subtracting the loss at $f$ from the loss at $g$ and dividing by
$-2n$, we obtain
\begin{equation}\label{eq:objective}
 V=V_n(f):=\max_{g\in\F}J(g-f)
   = Z(\widehat e)-\frac12\|\widehat e\|_n^2,\qquad
 \widehat e=\widehat f_n-f .
\end{equation}
When we vary the regression function we write
$\bar V_n(f)=\E V_n(f)$.

\subsection{Pointwise Improvement over the Worst-Case Rate}\label{sec:width}

Recall $h=n^{-1/(2d)}$ and write
$b=h^4=n^{-2/d}$. Reducing the coefficient of the squared error
in~\eqref{eq:objective} gives
\[
 Z(\widehat e)-\frac14\|\widehat e\|_n^2
 = V+\frac14\|\widehat e\|_n^2 .
\]
An upper bound on the left side therefore gives a bound on the
empirical risk once we subtract $\E V$ from its expectation.
To compare the two maxima locally, we need control of both the
size and the slope of the residual. For a sufficiently large constant $A_{\rm v}$, let
\[
 \V=\{v:\ f+v\text{ is convex},\ \supn v\le A_{\rm v}h^2,\ \Lip(v)\le A_{\rm v}h\},
 \qquad U=\max_{v\in\V}\{Z(v)-\tfrac14\|v\|_n^2\}.
\]
Here $v$ is defined on $\Omega$, and $f+v$ may take values outside
$[-1,1]$. The maximum exists by compactness of $\V$ in the uniform
norm.

The fitted error $\widehat e$ need not belong to $\V$. To approximate
it, we retain supporting planes of $\widehat f_n$ at interior points
$x$ where both $|\widehat e(x)|\lesssim h^2$ and
$|p-\nabla f(x)|\lesssim h$ for the slope $p$ of the plane.
Strong convexity gives
\[
 \widehat f_n(x)+p^\top(y-x)-f(y)
 \le C h^2+Ch|y-x|-\tfrac\mu2|y-x|^2.
\]
Thus, if we also include $f-Ch^2$ in the maximum of the retained
planes, each plane can affect the maximum only within distance
$O(h)$ of its point of contact. This gives both bounds defining
$\V$. The contribution of the boundary cubes to the comparison is
bounded by a term of order $bh$ plus a fraction of the empirical
squared error. In the interior we only need to discard planes on
cubes where the error is large.
The following lemma makes this argument precise and also relates
the two risks.

\begin{lemma}\label{prop:clip}
For $f\in\F_{\mu,M_0}$, there exists $A_{\rm v}=A_{\rm v}(d,\mu,M_0)$ such that
$\E U\le Cb$ and
\begin{align}
 \E V+c\E\|\widehat e\|_n^2&\leq \E U+Ch^5,\label{eq:transfer}\\
 \E\|\widehat e\|_2^2&\leq C\E\|\widehat e\|_n^2+C n^{-4/(d+3)} .
 \label{eq:pop}
\end{align}
\end{lemma}

Since $n^{-4/(d+3)}\le h^5$ for $d\ge5$, it suffices to bound
$\E U-\E V$. For a fixed $f\in\F_{\mu,M_0}$, the Hessian exists
almost everywhere by Rademacher's theorem applied to $\nabla f$.
A second-order expansion on a set of arbitrarily large measure
will suffice to identify the common leading term of the two maxima.

For a continuous convex function $p$ let
\[
 \gW_n(p,r)=b^{-1}\E\sup_{\substack{g\ \mathrm{continuous,\ convex}\\
                                      \supn{g-p}\le r}} Z(g-p).
\]
Here we impose no range constraint on $g$ beyond $\supn{g-p}\le r$. Dropping the penalty in
$U$ yields $b^{-1}\E U\le\gW_n(f,r)$ for every fixed $r>0$ and all
sufficiently large $n$. We first explain how the curvature of $f$
enters this bound.

Consider $p=q_A$ with $A$ positive definite. Under the
change of variables $y=A^{1/2}x$, the quadratic becomes $|y|^2/2$
on a domain of volume $v=\sqrt{\det A}$. In a cube of side $\ell$
in this domain, the expected number of design points is
$n\ell^d/v$. Rescaling the cube to unit size multiplies the quadratic
part by $\ell^2$, and the affine part can be subtracted from every
candidate. Since $b^{-1}/n=n^{-\vartheta}$ with $\vartheta=1-2/d$, the
normalization for this cube is
\[
 n^{-\vartheta}\ell^2(n\ell^d/v)^\vartheta=\ell^d v^{-\vartheta}.
\]
Summing over cubes gives the factor
$v^{1-\vartheta}=(\det A)^{1/d}$. For a general $f$ the quadratic term
in the expansion at $x$ is $q_{H(x)}$ with $H(x)=D^2 f(x)$. This suggests the
integral
\begin{equation}\label{eq:Df}
 D_f=\int_\Omega\{\det H(x)\}^{1/d}\,\dd x .
\end{equation}

To upper bound $\gW_n(f,r)$ we can optimize separately on each cube.
For a lower bound on $V$ we must combine the local fits into a
single convex function. We retain
supporting planes at points away from the edges of each cube.
Strong convexity ensures that the retained planes do not affect the
fits in neighboring cubes. To make the penalty negligible, we take
the side length $\ell$ such that $n\ell^d$ approaches a large fixed
constant. The resulting approximation has uniform error $O(\ell^2)$
and hence squared error $O(\ell^4)=o(b)$. The next lemma shows
that we obtain the same constant in these two comparisons.

\begin{lemma}\label{prop:lead}
There is a constant $\gamma=\gamma(d)\in(0,\infty)$ such that for
every fixed strongly convex $C^{1,1}$ function $f$ on $\Omega$,
\begin{equation}\label{eq:leadup}
 \lim_{r\downarrow0}\limsup_{n\to\infty}\gW_n(f,r)\le\gamma D_f .
\end{equation}
For the quadratic $q(x)=a_0|x|^2$ and any fixed $r>0$,
$\liminf_{n\to\infty}\gW_n(q,r)\ge2\gamma a_0$.
Moreover, for every fixed $f\in\F_{\mu,M_0}$,
\begin{equation}\label{eq:leadlow}
 \liminf_{n\to\infty}b^{-1}\E V\ge\gamma D_f .
\end{equation}
\end{lemma}

For fixed $r>0$, take the upper limit in $b^{-1}\E U\le\gW_n(f,r)$
and then let $r\downarrow0$. Since $h^5=o(b)$, by
\eqref{eq:transfer} and Lemma~\ref{prop:lead},
\[
 0\le\limsup_{n\to\infty}\frac{c\E\|\widehat e\|_n^2}b
 \le\limsup_{n\to\infty}\frac{\E U}b
       -\liminf_{n\to\infty}\frac{\E V}b
 \le \gamma D_f-\gamma D_f=0 .
\]
This proves~\eqref{eq:point} for the empirical risk. The population
risk satisfies the same bound by~\eqref{eq:pop}.

\subsection{A Quantitative Comparison of the Two Maxima}\label{sec:dualexist}

By~\eqref{eq:transfer}, to prove Theorem~\ref{thm:quant} it suffices
to bound $\E U-\E V$ by a constant times $h^4\{h+\omega_f(h)^2\}$.
For the lower bound in Theorem~\ref{thm:interior} we will compare
$\E V$ at different regression functions. We therefore keep track
of the common leading term $\gamma D_f$ and prove
\begin{equation}\label{eq:value-risk}
 \left|h^{-4}\bar V_n(f)-\gamma D_{f}\right|
       +h^{-4}R_n(f;\nu)\le C\{h+\omega_f(h)^2\}
\end{equation}
uniformly over $\F_{\mu,M_0}\cap C^2(\Omega)$. This uniformity
allows us to apply the estimate to smooth approximations whose
degree of smoothness varies with $n$.

Write $L=h^{-1}$ and dilate space by $L^2=n^{1/d}$. On the cube
$\Dom=[0,L^2]^d$ put
\[
 g(x)=L^4 f(x/L^2),\qquad B(x)=D^2g(x)=H(x/L^2),\qquad
 \lambda=L^{-4}.
\]
Then $\mu I\preceq B\preceq M_0 I$. Write $e=\omega_f(h)$.
The oscillation of $B$ over distances at most $L$ is at most $e$.
By subdividing line segments, the oscillation over distances
at most $C_0L$ is at most $\lceil C_0\rceil e$ for any $C_0>0$.

Take a Poisson sample of intensity one with independent standard
normal marks $\xi_i$ and write $\Xi=\sum_i\xi_i\delta_{X_i}$,
now with $X_i$ in the dilated coordinates. For any bounded region
$\Dom$, including a torus, write
\[
 \ZL(v)=\frac{1}{|\Dom|}\int_\Dom v\,\dd\Xi,\qquad
 P_*v^2=\frac{1}{|\Dom|}\sum_{X_i\in\Dom}v(X_i)^2,\qquad
 \|v\|_{2,\Dom}^2=\fint_\Dom v^2.
\]
Here $\fint$ denotes integration divided by volume. On the cube the
counterparts of $U$ and $V$, divided by $b$, are
\begin{align*}
 \UL&=\sup_{v\in\cVL}\{\ZL(v)-\lambda P_*v^2/4\},\\
 \VL&=\sup_{g+v\ \mathrm{convex},\ |g+v|\le L^4}
                  \{\ZL(v)-\lambda P_*v^2/2\},\\
 \cVL&=\{v:g+v\ \mathrm{convex},\
       \supn v\le A_{\rm v}L^2,\ \Lip(v)\le A_{\rm v}L\},
\end{align*}
where $A_{\rm v}$ is the constant of Lemma~\ref{prop:clip}.
Couple the samples before and after Poissonization by an infinite
sequence. Each unmatched summand is bounded by
$CL^4(1+|\xi_i|)$ before division by volume. The expected number
of such summands is at most $\sqrt n=L^d$. Thus each expected
maximum changes by at most $CL^{4-d}\le C/L$. In these units
the remainder in~\eqref{eq:pop} is
$CL^4 n^{-4/(d+3)}=CL^{4-8d/(d+3)}\le C/L$ since $d\ge5$.
Hence~\eqref{eq:transfer} and~\eqref{eq:pop} give
\begin{equation}\label{eq:scaled-transfer}
 cL^4 R_n(f;\nu)\le\E\UL-\E\VL+C/L,\qquad
 \E\VL\le\E\UL+C/L,\qquad \E\UL\le C .
\end{equation}

By~\eqref{eq:Df} the common term in these coordinates is
\[
 \bar F=\fint_\Dom F(B(x))\,\dd x=\gamma D_f,\qquad
 F(A)=\gamma(\det A)^{1/d}\quad(A\succeq0).
\]
To estimate the error in replacing either maximum by $\bar F$,
we first consider the case of constant Hessian $I$ without
a boundary. On a torus $\Dom$ of side $N$ let $\mathcal P_m$
consist of continuous periodic functions $v$ with $|v|\le m^2$
such that $q_I+v$ is convex on the lift to $\R^d$. Here and below
$N,m$ are dyadic integers. The class is compact in the uniform
norm. Indeed, for a supporting slope $p$ at $x$, the support
inequality at $x+me$ gives $(p-x)\cdot e\le5m/2$ for every unit
vector $e$, so $\Lip(v)\le5m/2$. Put
\begin{equation}\label{eq:periodic}
 W_{m,N}=\E\max_{v\in\mathcal P_m}\ZL(v),\qquad
 W_m=\lim_{N\to\infty}W_{m,N},\qquad
 \gamma=\sup_m W_m .
\end{equation}
We use this definition of $\gamma$ in the proof of
Lemma~\ref{prop:lead}. Appendix~\ref{app:averages} proves existence
of the limits and $0<\gamma<\infty$ independently of the estimates
below.

To bound $\E \VL$ from below we will use periodic functions as
local competitors. There are two requirements. The expected
marked sum per unit volume should be close to $\gamma$, and the
expected quadratic penalty should be small. By~\eqref{eq:periodic} a maximizer with
$m$ large meets the first requirement on sufficiently large tori.
When $m$ is of order $L$, the height bound gives only
$\lambda\fint_\Dom v^2\le C$. We need to bound
this quantity by $C/L$ even in the case of a quadratic.

We can reduce the second moment by averaging over translations.
Consider a deterministic subset of $\mathcal P_{2m}$ with a
representative $v_0$ such that $\supn{v-v_0}\le m^2$ and
$\|v-v_0\|_{2,\Dom}\le r_m$ in the subset. Subtracting $v_0$
from a fit can violate convexity. Instead, for each $z$ translate
the observations by $z$, maximize the marked sum again in the same
subset and denote a near maximizer by $v^{(z)}$. The function
\[
 w(x)=\fint_\Dom\{v^{(z)}(x+z)-v_0(x+z)\}\,\dd z
\]
belongs to $\mathcal P_m$. Indeed, the term subtracted is constant
after averaging, and $q_I(x+z)-q_I(x)$ is affine in $x$.
Moreover, $\fint_\Dom w^2\le r_m^2$ by Jensen's inequality.
Translation invariance preserves the expected maximum on the
subset up to the optimization error. We will partition the class
so that each subset has a small diameter and one of them has
expected maximum close to that on the full class.

The diameter estimate improves if the smoothed Hessian of the
residual is small. To see how to bound this Hessian, consider the
constraint $B+D^2v\succeq0$ for constant $B\succ0$. If one can
write the marked sum as the negative of the integral of $D^2v$
against a positive semidefinite matrix measure, the constraint
immediately gives an upper bound. We seek a measure for which
this bound has expectation $F(B)$ per unit volume. For matrices
write $A:C=\tr(A^\top C)$. Since
\[
 DF(B)=F(B)B^{-1}/d,\qquad DF(B):B=F(B),
\]
the density $DF(B)$ gives the desired mean. It also gives the tangent
bound $F(A)\le DF(B):A$ for $A\succeq0$ by the arithmetic--geometric
mean inequality. Write $\tau_y$ for translation of a configuration
by $-y$ and put $(\tau_y T)(E)=T(E+y)$ for measures.

\begin{lemma}\label{lem:dualexist}
For each $B\succ0$ there is a random symmetric positive semidefinite
matrix-valued Radon measure $T_B$ on $\mathbb R^d$, measurable in the
marked configuration, such that
\begin{equation}\label{eq:dualexist}
 T_B(\tau_y\omega)=\tau_y T_B(\omega),\qquad
 \E T_B=DF(B)\,\dd x,\qquad
 \operatorname{div}\operatorname{div}T_B=-\Xi .
\end{equation}
The first equality holds for all $y$ on an invariant event of
probability one. The last equality means that almost surely
\begin{equation}\label{eq:dualtest}
 \int D^2\psi:\dd T_B=-\int\psi\,\dd\Xi
 \qquad\text{for every }\psi\in C_c^2(\mathbb R^d).
\end{equation}
\end{lemma}

To see how this measure enters the proof, take a smooth residual
$v$ with $g+v$ convex and a nonnegative smooth weight $w$ of compact
support in the interior. Testing~\eqref{eq:dualtest} with $wv$
gives
\begin{align*}
 \int wv\,\dd\Xi
 &=-\int w D^2v:\dd T_A-
       \int(2\nabla w\otimes\nabla v+vD^2w):\dd T_A\\
 &\le\int w B:\dd T_A-
       \int(2\nabla w\otimes\nabla v+vD^2w):\dd T_A .
\end{align*}
For deterministic $w$ the expectation of the first term is known.
In the second term, $\nabla v$ and $T_A$ may depend on the same
observations. After subtracting the mean measure $DF(A)\,\dd x$,
we must control both factors in this product. We use smooth
approximations to $v$ when applying the identity.

Write $\Psi(A)=|A|^2/(1+|A|)$, where $|A|$ is the Frobenius norm.
We use the same notation for vectors and scalars.
The function $\Psi$ is convex and satisfies
$\Psi(A+B)\le 2\Psi(A)+2\Psi(B)$. It is comparable to $|A|^2$ for
$|A|\le1$. Linear growth at infinity allows a bound using only
the mass of a positive measure. Fix an even smooth probability density $\psi$
on the unit ball, proportional in the interior to
$\exp\{-1/(1-|x|^2)\}$ and zero outside.
Let $K_s$ be the density of $\sum_{j\ge1}s2^{-j}Y_j$ for independent
$Y_j$ of density $\psi$, and let $S_s$ denote convolution with $K_s$.
Thus $K_{2s}=\psi_s*K_s$, where $\psi_s(x)=s^{-d}\psi(x/s)$.
Use dyadic scales $s\ge1$ unless otherwise specified.

Write $\Dom_z$ for the points of $\Dom$ at distance greater than
$z$ from the boundary, using the whole domain for a torus. We
measure the two fluctuations at scale $t$ by
\[
 P_t(v)=\frac1{|\Dom|}\int_{\Dom_{5t}}\Psi(D^2 S_t v),\qquad
 D_t^*=\E\Psi(S_t T_I(0)-DF(I)).
\]
Fix a measurable maximizer $v_{m,N}$ in~\eqref{eq:periodic}.
Such a choice exists by the measurable maximum theorem.
For dyadic $t\le m$ put
\begin{align}
 p_{t,m}
 &=\inf\{b_0:\PP(P_t(v_{m,N})>b_0)\to0\text{ as }N\to\infty\},
 \nonumber\\
 a_t&=\max\{D_t^*,\ \sup_{m\ge t}p_{t,m}\}.
 \label{eq:at}
\end{align}
The limit in this definition is taken for each fixed $m$.
On the torus $I+D^2 S_t v\succeq0$ has spatial mean $I$.
Since $\Psi(H)\le|H|$, the trace bound gives $P_t(v)\le C$
for every $v\in\mathcal P_m$. The mean in~\eqref{eq:dualexist}
gives the same bound for $D_t^*$. Also $a_{2t}\le a_t$ by
$S_{2t}=\psi_t*S_t$, Jensen's inequality and stationarity.

Suppose for the moment that we have upper bounds
\begin{equation}\label{eq:envelope}
 a_t\le D_t^2,\qquad D_t\ge t^{-1/2},\qquad
 D_t\ \text{nonincreasing},\qquad tD_t^2\ \text{nondecreasing}.
\end{equation}
The next lemma quantifies the loss in the marked sum when we
average the translated fits. The bounds on the spatial second
moment and the smoothed Hessians hold for the same fit.

\begin{lemma}\label{lem:translation}
Let $(D_s)$ satisfy~\eqref{eq:envelope}. For every fixed dyadic
$k\ge1$, on tori of side $N$ tending to infinity there are random
functions $w_k\in\mathcal P_k$ jointly stationary with the data
such that
\begin{equation}\label{eq:periodicfit}
 \begin{gathered}
 \E\ZL(w_k)\ge\gamma-Ck^{2-d/2}D_k-o_N(1),\\
 \fint_\Dom w_k^2\le C k^4 D_k^2,\qquad
 P_s(w_k)\le 2(a_s+1/s)\quad(1\le s\le k).
 \end{gathered}
\end{equation}
Both inequalities in the second line hold almost surely. The
constant $C$ depends only on $d$.
\end{lemma}

Let $R_*$ be the largest dyadic integer not exceeding $L$. Taking
$k=R_*$ in~\eqref{eq:periodicfit}, we can bound the loss in the
marked sum and the spatial penalty, up to a vanishing error, by
\[
 C\{R_*^{2-d/2}D_{R_*}+L^{-4}R_*^4D_{R_*}^2\}.
\]
Since $2-d/2\le-1/2$, both terms are $O(L^{-1})$ if we can
take $D_s^2=C/s$ in~\eqref{eq:envelope}. We thus need to show
that $a_s\le C/s$.

To bound the fluctuations up to a dyadic scale $M$, put
\begin{equation}\label{eq:AM}
 A_M=\max_{1\le t\le M}t a_t .
\end{equation}
This number is finite since $a_t\le C$. For any $K\ge\max(1,A_M)$,
\begin{equation}\label{eq:truncD}
 D_t^2=K/(t\wedge M)
\end{equation}
satisfies~\eqref{eq:envelope}, since $a_t\le a_M$ for $t>M$.
Thus we can use the translation average without any estimate of
$A_M$ uniform in $M$. We will bound each of the two terms defining
$a_u$ by $(C_\delta+\delta A_M)/u$ for $u\le M$.

We use the two sides of~\eqref{eq:dualtest} in turn. Choosing the
matrix $A$ in the upper bound for the marked sum gives a loss
proportional to $P_u$ when the smoothed Hessian is large.
Conversely, testing $T_I$ against local fits for several nearby
matrices gives a lower bound on $I:S_uT_I$ with leading terms
$\gamma+c\Psi(S_uT_I-DF(I))$. Taking expectations cancels
$\gamma$ since $I:DF(I)=\gamma$.

Consider the term with one derivative on the weight
$w_x(y)=K_u(x-y)$ in the product rule above. At scale $s$, the
change in the gradient of the residual is controlled by $s$ times
a smoothed Hessian. Pairing it with the fluctuation of the measure
costs a term of order $(s/u)D_s^2$. If $D_s^2=K/s$, this gives
\[
 \sum_{s\le S}\frac{s}{u}D_s^2
 =\frac K u(1+\log_2 S),
\]
where all sums over scales are dyadic. Thus even for $S$ a small
fixed fraction of $u$, this estimate does not give $a_u\le (C_\delta+\delta K)/u$.

To identify which part of the product we need to estimate,
integrate by parts once. For a smooth residual $r$,
\begin{align*}
 \int w_x r\,\dd\Xi
 &=-\int w_x D^2r:\dd T_A+\int rD^2w_x:\dd T_A\\
 &\quad+2\langle\diver T_A,r\nabla w_x\rangle .
\end{align*}
The last term is the only one with a single derivative on $w_x$.
By~\eqref{eq:dualexist}, for every smooth compactly supported
$\phi$,
\[
 \langle\diver T_A,\nabla\phi\rangle=\int\phi\,\dd\Xi .
\]
In particular this action is the same for every $A$. We subtract
the smooth vector field $G=-\nabla\Delta^{-1}S_1\Xi$, for which
$\diver G=-S_1\Xi$. The convolution defining $G$ exists in mean
square since the smoothed kernel is bounded and decays as
$|y|^{1-d}$ at infinity.

In the upper comparison we fix a single residual on the torus
before integrating over $x$. For a common periodic truncation
$G_N$ of $G$, the contribution we have subtracted is zero since
\[
 \int_\Dom r(y)G_N(y)\cdot
     \left(\int_\Dom\nabla_y w_x(y)\,\dd x\right)\dd y=0 .
\]
In the other comparison we use a stationary fit. Joint stationarity
makes the expectation of the product of this fit with the truncated
field constant in $y$, so its integral against $\nabla w_x$ again
vanishes. The truncation errors tend to zero as the torus grows.

It remains to control the action of $\diver T_A$ on divergence-free
fields. To see how optimality enters, take $A=I$ and let $\Phi_t$
be the flow of a smooth compactly supported vector field $b$ with
$\diver b=0$. Since $\Phi_t$ preserves volume, moving the observations
by $\Phi_t$ preserves their law for each fixed $b$ and $t$.
For a smoothed fit $v$ to the moved observations with $I+D^2v\succeq0$,
the chain rule gives
\begin{align*}
 -D^2(v\circ\Phi_t)
 &\preceq D\Phi_t^\top D\Phi_t
    -\sum_{\ell=1}^d(\partial_\ell v)\circ\Phi_t\,D^2(\Phi_t)_\ell,\\
 D\Phi_t^\top D\Phi_t&=I+t(Db+Db^\top)+O(t^2).
\end{align*}
Thus the first term in the upper bound, integrated against $T_I$,
contributes $2t\int Db:\dd T_I=-2t\langle\diver T_I,b\rangle$
to first order. Whenever the integral is nonzero, choosing the
sign of $t$ according to the integral makes this contribution
negative. The transformed sample need no longer have the original
law after this choice.

We use the same variation for the measure associated with the
finite optimum $\VL$. Its double divergence also contains terms
from the penalty and the range constraint. We keep their cost
in the comparison of the two values. For both measures we take
a weight constant on the ball of radius $M/2$ and move the
observations in many disjoint balls of a smaller radius $j$.
The first variation tests the divergence at radius $j$, whereas
derivatives of the weight cost powers of $1/M$.

There are two costs in choosing the flows. A fit at scale $k$
loses up to $C\sqrt K/k$ in the marked sum. We want $k$ larger
than $j$ to make this loss small compared with $K/j$. On the
other hand, the second moment of the fit enters the bound on the
change in the expected maximum when we select the flows. To keep
this moment below $Ck^3$ independently of $K$, we use the class
at scale $k\le M$ but compare its maximum with a fit at the
largest dyadic scale $k'\le kK^{-1/3}$. Indeed, in~\eqref{eq:periodicfit},
\[
 K(k')^3\le Ck^3,\qquad
 (k')^{2-d/2}D_{k'}\le\sqrt K/k'\le CK^{5/6}/k .
\]
When $kK^{-1/3}<1$, the zero function already has loss at most
$CK^{5/6}/k$. For a small $\theta>0$ we can thus take
$k\asymp j\min(j,M/j)^\theta$ when $j$ is a small fraction
of $M$. The loss is at most $CK/\{j\min(j,M/j)^\theta\}$.

The improvement for the divergence tests enters the product
estimate at scale $s\le u$ as a factor $\min(s,u/s)^{-a}$ for
some $a>0$. In particular,
if $S=\kappa u$ and $N_0\ge2$, the scales above $N_0$ cost at most
\[
 C\sum_{N_0<s\le S}\frac{s}{u}\min(s,u/s)^{-a}\frac K s
 \le C'(N_0^{-a}+\kappa^a)\frac K u .
\]
The two geometric sums meet at $\sqrt u$. At bounded scales we
use the mass bound instead. The loss in the marked sum in
\eqref{eq:periodicfit} at scale $S$ is at most $C\sqrt K/(\kappa u)$
in the limit. For fixed $\kappa$ this is sublinear in $K$.
Appendices~\ref{app:flow} and~\ref{app:finite-flow} give the
product and variation estimates.

On the cube we use the comparisons up to $M\le L$ with $Me^2\le1$.
The Hessian differs from its value at the center of each
neighborhood by at most $Ce$. A direct bound on this difference
would leave an error of order $e$.

For the upper bound on $\E\UL$ we test the stationary measure
against a localized fit. If $B_x=S_uB(x)$, expansion at $B_x$
gives
\[
 F(B_x)-S_u[F(B)](x)=O(e^2)
\]
since the average of $B-B_x$ is zero. The linear term involving
the fit is $DF(B_x):D^2S_uv$. Replacing $DF(B_x)$ by an average
of $DF(B)$ at radius comparable to $L$ costs a product of $O(e)$
and the fluctuation of the smoothed Hessian of $v$. The loss
proportional to $P_u(v)$ in the upper comparison absorbs this
product up to $O(e^2)$. Integrating by parts twice then allows
us to use the quadratic penalty to bound the integral of the
linear term.

For the lower bound on $\E\VL$ the optimality conditions give a
positive matrix measure $T$ on the cube. Testing it against local
fits gives a lower bound involving the pairing of $S_uB$ with $T$,
whereas the optimal value contains the pairing of $B$ with $T$.
The measure can be singular. To compare the pairings, we use
$B=D^2g$. If $c_K$ is half the second moment of one coordinate
under $K_1$, the function
\[
 p=S_ug-g-c_Ku^2 S_u\Delta g
\]
vanishes when $g$ is quadratic. Thus $|p|\le Cu^2 e$ in the
interior. The identity
\[
 B-S_uB=-D^2p-c_Ku^2\Delta S_uB
\]
allows us to test the optimality conditions with $p$ and to move
part of the smoothing in the second term onto $T$. This leaves a
product of the oscillation of $B$ and the fluctuation of the
smoothed measure. Extending $T$ by zero off the cube, put
\[
 Q_u=\fint_\Dom\E\Psi(S_uT-DF(B)).
\]
For $T_I$ we used the exact mean $DF(I)$ to cancel the leading
term. For $T$ the comparison with $\bar F$ still has to be made.
By~\eqref{eq:scaled-transfer} we have $\E\VL\le\E\UL+C/L$.
We therefore prove the upper comparison first. In the lower
comparison we include both $\max_{u\le M}uQ_u$ and
$M|\E\VL-\bar F|$ in the bound $K$ and absorb their contributions
using the small coefficient of $K$.

The following two lemmas give the comparisons. The bounds on
$p_{u,m}$ and $D_u^*$ hold for every dyadic $M\ge1$, with constants
depending only on $d$ and $\delta$. The assertions on the cube
use the assumptions of Theorem~\ref{thm:quant}.

\begin{lemma}\label{lem:periodic}
For each $\delta>0$,
\begin{equation}\label{eq:uppercomparisons}
 \max_{u\le M} u\sup_{m\ge u}p_{u,m}\le C_\delta+\delta A_M .
\end{equation}
If $M\le L$ and $Me^2\le1$, then
$\E\UL\le\bar F+(C_\delta+\delta A_M)/M$.
\end{lemma}

\begin{lemma}\label{lem:sharptransfer}
For each $\delta>0$,
\begin{equation}\label{eq:lowercomparisons}
 \max_{u\le M} uD_u^*\le C_\delta+\delta A_M .
\end{equation}
If $M\le L$ and $Me^2\le1$, then
$\E\VL\ge\bar F-(C_\delta+\delta A_M)/M$.
\end{lemma}

By~\eqref{eq:at} and~\eqref{eq:AM}, taking the maximum in~\eqref{eq:uppercomparisons}
and~\eqref{eq:lowercomparisons} with $\delta=1/2$ gives
$A_M\le C+A_M/2$. Since $M$ is arbitrary,
\begin{equation}\label{eq:endpoint}
 a_s\le C/s,\qquad s\ge1 .
\end{equation}
In particular, with $D_s^2=C/s$, Lemma~\ref{lem:translation}
gives, for each dyadic $u\ge1$ and $N$ sufficiently large,
\begin{equation}\label{eq:twoscales}
 \E\ZL(w_u)\ge\gamma-C/u,\qquad
 \fint_\Dom w_u^2\le C u^3,\qquad
 P_s(w_u)\le C/s\quad(1\le s\le u).
\end{equation}
For the cube take $M$ to be the largest dyadic integer at most
$(h+e^2)^{-1}$ when $h+e^2\le1$. Then $M\le L$, $Me^2\le1$
and $1/M<2(h+e^2)$. The cube bounds in the two lemmas give
\begin{equation}\label{eq:sharptransfer}
 \E\UL\le\bar F+C(h+e^2),\qquad \E\VL\ge\bar F-C(h+e^2).
\end{equation}
For $h+e^2>1$ this follows from~\eqref{eq:scaled-transfer},
$\VL\ge0$ and boundedness of $F(B)$.

By~\eqref{eq:scaled-transfer} and~\eqref{eq:sharptransfer},
$\E\VL\le\E\UL+Ch\le\bar F+C'(h+e^2)$.
Since $|h^{-4}\bar V_n(f)-\E\VL|\le Ch$ and
$\bar F=\gamma D_{f}$, this proves the bound on the first term
of~\eqref{eq:value-risk}. For the second term,
\[
 c h^{-4}R_n(f;\nu)\le\E\UL-\E\VL+Ch\le C'(h+e^2).
\]
This proves Theorem~\ref{thm:quant}. Under the assumptions of
Corollary~\ref{cor:holder}, the right side of~\eqref{eq:quant}
is bounded by $C(1+K^2)h^{4+\min(1,2\beta)}$, proving~\eqref{eq:holder}.

\subsection{A Lower Bound near One Face}\label{sec:face}

We prove Theorem~\ref{thm:local} using only local conditions on $f$.
Write $x=(t,y)$, let $\gU=\overline B(y_*,R)\subset(0,1)^{d-1}$
and put $\varphi(y)=f(0,y)$. Suppose $f\in\F$ has an
$M_0$-Lipschitz gradient on $[0,\tau]\times\gU$ for some
$0<\tau\le1$ and, for some $\Delta>0$,
\begin{equation}\label{eq:facegap}
 \varphi(y)-\varphi(y_*)-\ip{\nabla\varphi(y_*)}{y-y_*}
 \ge\Delta,\qquad |y-y_*|=R .
\end{equation}
For the choice of $\gU$ in Theorem~\ref{thm:local}, we can take
$\tau=1$ and $\Delta=\mu R^2/2$ by strong convexity. More generally,
strict convexity of $\varphi$ gives~\eqref{eq:facegap} by compactness
of $\partial\gU$. This allows zero curvature in the normal direction.

Consider a box $B_{h_0}$
of depth $4h_0$ along the face $t=0$. Suppose $g\in\F$ satisfies
\begin{equation}\label{eq:boxsmall}
 \min_{\nu\in\{P,P_n\}}\int_{B_{h_0}}(g-f)^2\,\dd\nu\le h_0^{d+4}.
\end{equation}
By~\eqref{eq:objective}, to rule out $g$ as a least squares fit it
suffices to find $g^*\in\F$ such that
\begin{equation}\label{eq:improve}
 Z(g^*-g)>\frac12\big(\|g^*-f\|_n^2-\|g-f\|_n^2\big).
\end{equation}
We take the maximum of $g$ and a collection of affine functions.
To change $g$ only in the box, these functions must fall below $g$
on the sides and the top. There is no such restriction on the face
$t=0$. We use this freedom to choose planes with large negative
slopes in the normal direction.

Let $x_0=(0,y_0)$ be the center of the bottom face of the box
and $\ell$ the affine tangent of $f$ at $x_0$. For $x=x_0+h_0z$,
write $z=(u,y)$ and
\[
 \tilde f(z)=\frac{f(x)-\ell(x)}{h_0^2},\qquad
 v(z)=\frac{g(x)-\ell(x)}{h_0^2},\qquad
 z_i=\frac{X_i-x_0}{h_0},\qquad m=nh_0^d .
\]
If $B_{h_0}=x_0+h_0 B$, condition~\eqref{eq:boxsmall} becomes
\begin{equation}\label{eq:scaled}
 \min\left\{\int_B(v-\tilde f)^2\,\dd z,\
        \frac1m\sum_{z_i\in B}(v-\tilde f)^2(z_i)\right\}\le1.
\end{equation}
For $E\subseteq B$, set $N_E=\#\{i:z_i\in E\}$ and
$S_E(w)=\sum_{i:z_i\in E}\xi_i w(z_i)$. Thus $\E N_E=m|E|$.
We use $\vartheta=1-2/d$ and $\iota=2\vartheta-1>0$.

Consider the tangents $T_w$ of the quadratic
$Q(u,y)=\Lambda^2(1-u)^2+a|y|^2$ at points $w$ in an inner box $A$.
We choose $a$ small and $\Lambda$ large. The normal term $\Lambda^2(1-u)^2$ is large on $A$,
whereas its tangent at $w_1$ takes the value $-\Lambda^2(1-w_1)^2$
at $u=1$. To control the tangents on the sides, we
need $\tilde f(0,y)$ to grow faster than $a|y|^2$. The following lemma
shows that~\eqref{eq:facegap} supplies enough centers with this
property and permits a local modification even if we raise the
tangents by up to one.

\begin{lemma}\label{lem:box}
Under the local conditions above, there exist
$a>0$, $K\ge2$ and $0<\varepsilon_0<1$ with the following properties.
Let
\[
\begin{gathered}
 B=[0,4]\times[-2K\Lambda,2K\Lambda]^{d-1},\qquad D=[0,1]\times[-K\Lambda,K\Lambda]^{d-1},\\
 A=[1/4,1/2]\times[-\varepsilon_0 \Lambda,\varepsilon_0 \Lambda]^{d-1},
 \qquad p=\sup_{w\in A}T_w .
\end{gathered}
\]
Fix $\Lambda$ sufficiently large and $\kappa>0$, and let
$h_0=\kappa n^{-1/(2d)}$. For all sufficiently large $n$ there are
$\asymp(\Lambda h_0)^{1-d}$ disjoint boxes $B_{h_0}$ in $[0,4h_0]\times \gU$.
In each box, except on a design event of probability at most
$C \Lambda^{d-1}\log(2m)\exp(-cm^\iota)$, we have
$N_D\le C\Lambda^{d-1}m$ and, for every $g$ satisfying~\eqref{eq:boxsmall},
\begin{equation}\label{eq:geometry}
 p>v\ \text{on } A,\qquad p+1\le v\ \text{outside }D,\qquad
 p-\tilde f\le \Lambda^2+C\ \text{on }D .
\end{equation}
The second inequality is on the rescaled domain. Moreover,
$f(x_0+h_0z)\le1-c$ for $z\in D$.
\end{lemma}

In the proof of Theorem~\ref{thm:local}, $c,C$ depend only on
$d,M_0,\Delta,R,\tau$. Subscripts indicate additional dependence,
and the threshold on $n$ may depend on both $\Lambda$ and $\kappa$.
We first take the maximum of $v$ and $p$. This changes the Gaussian
sum by $S_D((p-v)_+)$, which can be negative since $v$ may depend
on the errors. Although $p-v$ may be of order $\Lambda^2$, for any fixed
affine function $\ell_I$ on a rectangle $I$,
\[
 \big|(p-v)_+-(p-\ell_I)_+\big|\le |v-\ell_I|.
\]
The term subtracted is common to all $v$ and has a centered Gaussian
sum. Applying this observation locally gives the following bound,
in which the constant multiplying the volume factor $\Lambda^{d-1}$
is independent of $\Lambda$.

\begin{lemma}\label{lem:cost}
Fix a box as in Lemma~\ref{lem:box}. With probability at least
$1-C_\Lambda\log(2m)\exp(-c_\Lambda m^\iota)$, we have
\begin{equation}\label{eq:cost}
 S_D((p-v)_+)\ge -C \Lambda^{d-1}m^\vartheta
\end{equation}
simultaneously for all $g\in\F$ satisfying~\eqref{eq:boxsmall}.
\end{lemma}

To compensate for this loss we raise selected tangents by $r$.
Since $p=Q$ on $A$, the increase there due to raising $T_w$ is
\[
 b_w(z)=(r-Q_w(z))_+,\qquad
 Q_w(z)=Q(z)-T_w(z)=\Lambda^2(u-w_1)^2+a|y-w'|^2,\quad w=(w_1,w').
\]
The ellipsoid $\{Q_w\le r\}$ has volume proportional to $r^{d/2}/\Lambda$.
Taking $r=(\Lambda/m)^{2/d}$ makes its expected count constant. We can
then raise a tangent when its ellipsoid contains a single observation
near the center with a positive error. The next lemma ensures that
these changes add up and do not affect $p$ outside $A$.

\begin{lemma}\label{lem:gain}
For each box in Lemma~\ref{lem:box}, let $r=(\Lambda/m)^{2/d}$.
Except on an event of probability at most $C\exp(-c \Lambda^{d-1}m)$,
there is a finite $S\subset A$ such that the ellipsoids
$\{Q_w\le r\}$, $w\in S$, are pairwise disjoint and contained in $A$,
\begin{equation}\label{eq:raise}
 p_S:=\max\{p,\max_{w\in S}(T_w+r)\}=p+\sum_{w\in S}b_w
\end{equation}
on the entire rescaled domain, and
\begin{equation}\label{eq:gain}
 \sum_{w\in S} S_D(b_w)\ge c \Lambda^{d-1}m r
       =c\Lambda^{d-1+2/d}m^\vartheta .
\end{equation}
\end{lemma}

On the event where all three lemmas apply, take $p_S$ from
\eqref{eq:raise} and define
\begin{equation}\label{eq:modified}
 g^*(x)=\max\{g(x),\ell(x)+h_0^2p_S((x-x_0)/h_0)\}.
\end{equation}
This function is convex. Since $p_S\le p+r\le p+1$ for large $n$,
it agrees with $g$ outside $x_0+h_0D$ by~\eqref{eq:geometry}.
Inside $x_0+h_0D$ the new planes are bounded above by
$f+h_0^2(\Lambda^2+C+1)\le1$ for large $n$, since $f\le1-c$ there.
Thus $g^*\in\F$.
As $p>v$ on $A$ and the $b_w$ vanish off $A$,
\begin{equation}\label{eq:split}
 \max(v,p_S)-v=(p-v)_++\sum_{w\in S}b_w .
\end{equation}
Applying Lemmas~\ref{lem:cost} and~\ref{lem:gain} to the two terms
in~\eqref{eq:split} gives
\begin{align}
 Z(g^*-g)
 &=\frac{h_0^2}{n}\left\{S_D((p-v)_+)+\sum_{w\in S}S_D(b_w)\right\}\nonumber\\
 &\geq\frac{h_0^2}{n}\Lambda^{d-1}m^\vartheta(c\Lambda^{2/d}-C)
 =\Lambda^{d-1}h_0^d n^{-2/d}(c\Lambda^{2/d}-C).\label{eq:physical}
\end{align}
Where $g<g^*\le f$, the squared error decreases. At any other point
where $g$ changes, $0<g^*-f\le h_0^2(\Lambda^2+C+1)$. It follows that
\[
 \|g^*-f\|_n^2-\|g-f\|_n^2
 \le \frac{N_D}{n}h_0^4(\Lambda^2+C+1)^2
 \le C \Lambda^{d-1}h_0^{d+4}(1+\Lambda^2)^2 .
\]
In view of~\eqref{eq:physical}, the desired inequality~\eqref{eq:improve}
holds if
\[
 c\Lambda^{2/d}-C>C'\kappa^4(1+\Lambda^2)^2,
\]
since $h_0^4=\kappa^4 n^{-2/d}$. First fix $\Lambda$ to make the left side
positive, then take $\kappa$ sufficiently small.

There are $O((\Lambda h_0)^{1-d})$ boxes and $m=\kappa^d\sqrt n$. A union
bound over the three events in each box and then over boxes uses
$m^\iota=\kappa^{d-4}n^{(d-4)/(2d)}$, which dominates the logarithm
of the number of boxes. Thus the probability of any failure is at most
$\exp(-c_1 n^{(d-4)/(2d)})$ for large $n$. On the complementary
event every least squares fit violates~\eqref{eq:boxsmall} in every
box. For either measure its loss on the strip is therefore at least
$c(\Lambda h_0)^{1-d}h_0^{d+4}=c\Lambda^{1-d}h_0^5$. This proves
Theorem~\ref{thm:local}.

\subsection{A Lower Bound on an Interior Cube}\label{sec:negative}

We prove Theorem~\ref{thm:interior}. To obtain a lower bound on
$A_0$, we compare the expected maxima $\bar V_n$ at two
regression functions that agree outside $A_0$. The increase in
the expected maximum can be bounded in terms of the estimation
error at the function before the change.

Use the same design and errors for all regression functions. For
$g\in\F$ write $g(X)=(g(X_1),\ldots,g(X_n))^\top$ and let
$\widehat g_n$ be a least squares fit to $g(X)+\xi$. By completing
the square,
\[
 V_n(g)=\frac{|\xi|^2-|r|^2}{2n},\qquad
 r=g(X)+\xi-\widehat g_n(X).
\]
The feasible vectors form a convex set, so
$\langle r,z-\widehat g_n(X)\rangle\le0$ for every feasible $z$.
For $v\in\F$ and $w=v-g$ it follows that
\[
 |v(X)+\xi-z|^2
 =|r+w(X)+\widehat g_n(X)-z|^2
 \ge |r|^2+2\langle r,w(X)\rangle .
\]
Take $z=\widehat v_n(X)$. Then
$V_n(v)-V_n(g)\le P_n[(\widehat g_n-g)w]-Z(w)$.
For deterministic $g,v$ we have $\E Z(w)=0$ and hence
\begin{equation}\label{eq:layer-projection}
 \bar V_n(v)-\bar V_n(g)
 \le \E_g P_n[(\widehat g_n-g)(v-g)].
\end{equation}
With $g=f$ and $v=f$ off $A_0$, the right side is at most
$R_{n,A_0}(f;P_n)^{1/2}\|v-f\|_2$ by Cauchy--Schwarz.

Starting from $g_0=q$, we will perturb $g_{j-1}$ on $A_0$ to
obtain $g_j$ with a smaller curvature integral $D_{g_j}$. Let $f$ be the
limit. To compare $\bar V_n(f)$ with $\bar V_n(g_k)$
at an earlier level $k$, consider first the approximation
in~\eqref{eq:value-risk}.
For $f$ satisfying $\omega_f\le K\omega$, the resulting bound on
$|h^{-4}\bar V_n(f)-\gamma D_{f}|$ is $C\{h+K^2\rho(h)\}$.
This can be too large to detect a decrease of order
$h+\rho(h)-\rho(h/2)$ since $\rho(h)-\rho(h/2)$ can be
$o(\rho(h))$.

We can stop the approximation at a smooth $g_j$ with $j>k$.
Indeed, taking $g=g_j$ and $v=f$ in~\eqref{eq:layer-projection}
gives
\begin{equation}\label{eq:layer-tail}
 \bar V_n(f)-\bar V_n(g_j)
 \le R_n(g_j;P_n)^{1/2}\|f-g_j\|_2 .
\end{equation}
For $g\in\F_{a_0,3a_0}$ with Lipschitz Hessian, \eqref{eq:value-risk} gives
\begin{equation}\label{eq:layer-approx}
 |h^{-4}\bar V_n(g)-\gamma D_{g}|+h^{-4}R_n(g;P_n)
 \le C\{h+h^2\Lip(D^2g)^2\}.
\end{equation}
The same $C$ and threshold on $n$ apply to all such $g$. We
can therefore choose $j$ and $k$ according to $n$.

Take $s_j=2^{-j}$ and choose $j$ so that $s_j\le h<2s_j$.
A rescaled smooth bump of width $s_j$ and height $s_j^2 b_j$ has
Hessian of order $b_j$. At the Hessian of $q$, the second
derivative of $F(B)=\gamma(\det B)^{1/d}$ is strictly negative in
every nonscalar symmetric direction. We repeat a bump with
nonscalar Hessian on a fixed fraction of $A_0$ and choose its sign
to make the first variation of the integral in~\eqref{eq:Df} nonpositive. For
Hessians close to that of $q$ this gives a decrease of at least
$c b_j^2$. But the Hessian Lipschitz constant of the perturbation
is of order $b_j/s_j$, so the term $h^2\Lip(D^2g)^2$
in~\eqref{eq:layer-approx} can itself be of order $b_j^2$.
We will accumulate the decrease over $N$ consecutive levels,
while keeping the errors at the two endpoints bounded by
$C b_j^2$ independently of $N$.

Let $d_j=\rho(s_j)-\rho(s_{j+1})$, $j\ge1$. A large $d_j$
need not be preceded by large increments. To distribute it over
the preceding levels, for an integer $N\ge2$ set
\begin{equation}\label{eq:layer-weights}
 r_N=1-1/N,\qquad
 b_j^2=s_j+\frac1N\sum_{i\ge j}r_N^{i-j}d_i .
\end{equation}
We include $s_j$ to cover the term $h$ in~\eqref{eq:layer-approx}.
The chord slope $2\{\rho(t)-\rho(t/2)\}/t$ is nonincreasing in
$t$ by concavity. Thus $d_{j+1}\ge d_j/2$, and
\begin{equation}\label{eq:layer-target}
 h+\rho(h)-\rho(h/2)\le 2s_j+2d_j\le 2N b_j^2 .
\end{equation}
Shifting the sum in~\eqref{eq:layer-weights} gives
$b_{j+1}^2\ge b_j^2/2$. Also $b_j^2\ge r_N b_{j+1}^2$.
Consequently, for $j\ge N$,
\begin{equation}\label{eq:layer-sum}
 \sum_{i=j-N+1}^j b_i^2
 \ge b_j^2 \sum_{m=0}^{N-1}r_N^m
 \ge (1-e^{-1})N b_j^2 .
\end{equation}

It remains to control the Hessian of the sum of the perturbations.
Since $\rho(t)\ge t$ and the weights assigned to each $d_i$ sum
to at most one,
\begin{equation}\label{eq:layer-budget}
 \sum_{i\ge j} b_i^2\le 2s_j+\rho(s_j)\le3\omega(s_j)^2 .
\end{equation}
This controls a sum of squares, whereas the modulus requires a
uniform bound on the sum of the Hessians. Within each range
$2^{-m-1}<\omega(s_i)\le2^{-m}$ we omit the next bump on cubes
where the sum in that range is too large. Each bump Hessian
integrates to zero on its cube. Subtracting a constant from
each coarser Hessian on that cube gives a geometric decay in
the cross terms. This bounds the squared $L^2$ norm of the sum by
$C2^{-2m}$ and allows us to retain at least half of $A_0$ at
each level.

\begin{lemma}\label{lem:layers}
For $\omega,K$ as in Theorem~\ref{thm:interior} and each integer
$N\ge2$, there exist smooth functions $g_0=q,g_1,\ldots$ in
$\F_{a_0,3a_0}$ converging in $C^2(\Omega)$ to a function
$f\in\F_{a_0,3a_0}$. They all agree with $q$ off $A_0$, and
$\omega_f(t)\le K\omega(t)$ for
$0\le t\le1$. For every $j\ge1$,
\begin{align}
 \gamma D_{g_{j-1}}-\gamma D_{g_j}&\ge c b_j^2,
 \label{eq:layer-drop}\\
 \max_{0\le k\le j}\Lip(D^2g_k)&\le C b_j/s_j,\qquad
 \|f-g_{j-1}\|_\infty\le C s_j^2 b_j .
 \label{eq:layer-deriv}
\end{align}
The constants depend only on $d,K$.
\end{lemma}

For $h\le 2^{-N}$ take $j\ge N$ with $s_j\le h<2s_j$.
Since $h\le2b_j^2$,
\eqref{eq:layer-approx} and~\eqref{eq:layer-deriv} give for
$k=j-N,j$,
\[
 |h^{-4}\bar V_n(g_k)-\gamma D_{g_k}|+
 h^{-4}R_n(g_k;P_n)\le C b_j^2 .
\]
By~\eqref{eq:layer-deriv} at $j+1$ and $b_{j+1}\le\sqrt2 b_j$,
$\|f-g_j\|_\infty\le C h^2 b_j$. Hence~\eqref{eq:layer-tail}
gives $\bar V_n(f)-\bar V_n(g_j)\le C h^4 b_j^2$.
Combining these estimates with~\eqref{eq:layer-drop}
and~\eqref{eq:layer-sum}, we obtain
\begin{align*}
 &h^{-4}\{\bar V_n(g_{j-N})-\bar V_n(f)\}\\
 \geq& \gamma D_{g_{j-N}}-\gamma D_{g_j}-C b_j^2\\
 \geq& \{c(1-e^{-1})N-C\} b_j^2 .
\end{align*}
Fix $N$ depending only on $d,K$ so that the last coefficient
is at least one. This fixes the entire sequence and its limit $f$
independently of $n$. For $w=g_{j-N}-f$, \eqref{eq:layer-deriv}
at $j-N+1$ and $b_{j-N+1}\le 2^{(N-1)/2}b_j$ give
$\|w\|_\infty\le C_N h^2 b_j$. Applying~\eqref{eq:layer-projection}
at $f$ and using Cauchy--Schwarz on $A_0$ now gives
\begin{equation}\label{eq:layer-test}
 h^4 b_j^2\le \E_f P_n[(\widehat f_n-f)w]
 \le C_N h^2 b_j R_{n,A_0}(f;P_n)^{1/2}.
\end{equation}

For the population risk we need to replace $P_n$ in the middle
term by $P$. The function $w$ is deterministic and supported
on $A_0$, where the restrictions of all fits are uniformly
Lipschitz.

\begin{lemma}\label{lem:interior-transfer}
For $f\in\F$ and any bounded measurable $w$ supported on $A_0$,
\[
 \E\sup_{v\in\F}|(P_n-P)[(v-f)w]|\le C_d h^4\|w\|_\infty .
\]
\end{lemma}

By Lemma~\ref{lem:interior-transfer}, the replacement costs
at most $C_N h^6 b_j$. Relative to $h^4 b_j^2$ this is at most
$C_N h^{3/2}$ since $b_j^2\ge s_j>h/2$. Thus for all sufficiently
large $n$,
\[
 \frac12 h^4 b_j^2
 \le P[(\E_f\widehat f_n-f)w]
 \le C_N h^2 b_j
       \left(\int_{A_0}(\E_f\widehat f_n-f)^2\,\dd P\right)^{1/2}.
\]
Together with~\eqref{eq:layer-test} this bounds both the
integrated squared bias on $A_0$ and $R_{n,A_0}(f;P_n)$ below
by $c_N h^4 b_j^2$. Jensen's inequality and~\eqref{eq:layer-target}
prove Theorem~\ref{thm:interior}.

For Corollary~\ref{cor:slow}(i), set $p=1+\zeta$ and take
\[
 \rho(t)=\left(\frac{p}{p+\log(1/t)}\right)^\zeta
 \quad (0<t\le1),\qquad \rho(0)=0 .
\]
With $u=p+\log(1/t)$ we have $\rho'(t)=\zeta p^\zeta t^{-1}u^{-p}$
and $\rho''(t)=\zeta p^\zeta t^{-2}u^{-p-1}(p-u)\le0$.
Thus $\rho$ is increasing and concave with $\rho(1)=1$. Since
\[
 \rho(h)-\rho(h/2)=
 \int_{p+\log(1/h)}^{p+\log(2/h)}\zeta p^\zeta v^{-p}\,\dd v
 \asymp_{d,\zeta}(\log n)^{-1-\zeta},
\]
Theorem~\ref{thm:interior} with $\omega=\sqrt\rho$ and $K=1$
gives the assertion.

For part~(ii), take $n_k\uparrow\infty$ with
$\epsilon_{n_k}\le4^{-k}$, put $t_k=n_k^{-1/(2d)}$ and set
\[
 \rho(t)=\sum_{k\ge1}2^{-k}\min\{t/t_k,1\}.
\]
The series converges uniformly. Its sum is continuous,
nondecreasing and concave with $\rho(0)=0$ and $\rho(1)=1$.
The $k$th term alone gives $\rho(t_k)-\rho(t_k/2)\ge2^{-k-1}$.
Apply Theorem~\ref{thm:interior} once with $\omega=\sqrt\rho$
and $K=1$. At the resulting fixed $f$, for both measures and
all sufficiently large $k$,
\[
 \frac{R_{n_k,A_0}(f;\nu)}
 {\epsilon_{n_k}n_k^{-2/d}}
 \ge \frac{c\,2^{-k-1}}{\epsilon_{n_k}}\ge c\,2^{k-1}.
\]
This proves Corollary~\ref{cor:slow}.

\section{Conclusions}\label{sec:conclusion}

At a fixed strongly convex quadratic, convex least squares has risk
of order $n^{-5/(2d)}$ for $d\ge5$. It therefore converges faster than
the minimax rate over all bounded convex functions in dimensions five
and six and more slowly in higher dimensions. The same conclusion
holds for a $1/2$-H\"older continuous Hessian with a positive lower
bound on its eigenvalues. In all these dimensions the expected squared
error near one face already has the order of the risk on the whole cube.

Changing the function only in the interior can increase the risk
to order $n^{-(2+\beta)/d}$ for any $0<\beta<1/2$, while preserving
$\beta$-H\"older continuity of the Hessian. This is the largest
order permitted by the upper bound at that exponent. The threshold
$1/2$ is independent of dimension. In contrast, the exponent
$\beta_c(d)$ at which $n^{-(2+\beta)/d}$ equals the minimax rate
depends on $d$.

For the moduli in Theorem~\ref{thm:interior}, the upper bound
under $\omega_f\le K\omega$ and the lower bound at a single fixed
function agree in order whenever
$h+\rho(h)\lesssim h+\Delta_\rho(h)$, where $\rho=\omega^2$.
For more slowly varying moduli the two bounds can differ.
Determining the sharp bound attainable by one fixed function
at all sufficiently large sample sizes remains open in this case.

\section*{AI Methodology}
OpenAI's GPT-6.3 Astra was extensively used in the theoretical investigation underlying this work. With the research objective specified by the human author, ChatGPT developed the mathematical approach and proofs. ChatGPT also provided assistance with language editing and structural reorganization.
The authors take responsibility for the manuscript.

\bibliography{ref}
\bibliographystyle{abbrvnat}

\clearpage
\appendix
\section{Proofs of the Supporting Lemmas}\label{app:support}
\subsection[Proof of Lemma~\ref*{prop:clip}]%
  {Proof of Lemma~\ref{prop:clip}}\label{sec:clip}

\begin{proof}
We use the grid estimates in Appendix~\ref{app:local}. Applying~\eqref{eq:weighted} with $a=1$ gives
$\E U\le\E\sup_{v\in\V}|Z(v)|\le Cb$.
Equation~\eqref{eq:pop} follows from \eqref{eq:popall} with
$g=\widehat f_n$. We prove \eqref{eq:transfer} by modifying the
supporting planes of $g$. The modified residual $v$ will lie in
$\V$ and agree with $e=g-f$ on every interior cube with
$D_B(e)\le1$.

Use the grid of Lemma~\ref{lem:grid} with
$r=1/\lfloor1/(Kh)\rfloor$, where $K$ will be large and fixed.
On the event of Lemma~\ref{lem:grid}, writing $e=g-f$ and $D_B=D_B(e)$, we have
\[
 r^d\sum_B D_B^2\le C r^{-4}\|e\|_n^2.
\]
For every cube $B$ at distance at least $r$ from the boundary,
Lemma~\ref{lem:local} with $\nu=P_n$ gives
$|e(x)|\le C(1+D_B)r^2$ and
$|p-\nabla f(x)|\le C(1+D_B)r$ for $x\in B$, $p\in\partial g(x)$.
Fix $F_0$ so that $|e|\le F_0 r^2$ there if $D_B\le1$.

Retain supporting planes to $g$ from these interior cubes with
$D_B\le L_0$, where $L_0\ge1$ will be chosen before $K$. Put
\[
 v(z)=\max\{-F_0 r^2,\ \sup_{(x,p)\ {\rm retained}}
                [g(x)+p^\top(z-x)-f(z)]\}.
\]
Use the floor alone if no planes are retained. For a retained plane,
strong convexity of $f$ yields
\begin{align*}
 &g(x)+p^\top(z-x)-f(z)\\
 =&\; e(x)+(p-\nabla f(x))^\top(z-x)
   -\{f(z)-f(x)-\nabla f(x)^\top(z-x)\}\\
 \leq&\; C_{L_0} r^2+C_{L_0}r|z-x|-\mu|z-x|^2/2 .
\end{align*}
If the left side exceeds $-F_0 r^2$, then
$\mu(|z-x|/r)^2/2\le C_{L_0}(1+|z-x|/r)+F_0$. Thus $|z-x|\le C_{L_0}'r$.
On that set $|p-\nabla f(z)|\le C_{L_0}r+M_0|z-x|\le C_{L_0}^{\prime\prime}r$. Each term clipped below at the floor
is therefore $C_{L_0}r$-Lipschitz by restriction to line segments.
It follows that $v\in\V$ for $A_{\rm v}$ chosen large after $L_0,K$.
Also $-F_0 r^2\le v\le\max\{e,-F_0 r^2\}$, with equality to this maximum
on retained cubes.

For $D_B\le1$ on an interior cube, $e\ge-F_0 r^2$, so $v=e$ there.
On all retained cubes $v^2\le e^2$. On the other cubes, if $e$ is
positive then $v\in[-F_0 r^2,e]$, and if $e$ is negative then
$v\in[-F_0 r^2,0]$. Thus the squared error can increase by at most
$F_0^2r^4$. There are at most $Cr^{1-d}$ boundary cubes, and
$r^d\#\{B:D_B>L_0\}\le Cr^{-4}L_0^{-2}\|e\|_n^2$. The count bound in
\eqref{eq:noise} gives
\[
 \|v\|_n^2-\|e\|_n^2\le C F_0^2(r^5+L_0^{-2}\|e\|_n^2).
\]
Changes are confined to boundary cubes and cubes with $D_B>1$.
For $v$, the corresponding $D_B(v)$ is bounded by $C_{L_0}$ by the count
bound. The noise bound \eqref{eq:noise} applies to $v$ because $f+v$
is convex.
Let $\mathcal I$ consist of all boundary cubes and all interior
cubes with $D_B>1$. Using $1+D_B\le 2+D_B^2$ on the boundary and
$1+D_B\le 2D_B^2$ on the remaining cubes in $\mathcal I$ gives
\[
 \sum_{B\in\mathcal I}r^d(1+D_B+D_B(v))
 \le C_{L_0}\left(r+\sum_B r^dD_B^2\right)
 \le C'_{L_0}(r+r^{-4}\|e\|_n^2).
\]
On $E_r$, $|e-v|\le 2+C_{L_0} r^2\le3$ for large $n$. Adding the
bounds on $B\setminus E_r$ from~\eqref{eq:noise} gives
\[
 |Z(e-v)|\le C_{L_0} b\big(r+r^{-4}\|e\|_n^2\big)
             +\frac Cn\sum_{X_i\in E_r}|\xi_i|.
\]
Here the constants multiplying $r^{-4}\|e\|_n^2$ are independent of
$K$. In the grid proof the identity $r^2(nr^d)^\vartheta/n=br^d$
is exact. The expected last term is
$C|E_r|\E|\xi_1|=o(h^5)$, since $E_r$ is deterministic.

The coefficients of $\|e\|_n^2$ in these two bounds are
$CF_0^2/L_0^2$ and $C_{L_0} b/r^4\le C_{L_0}/K^4$. Choose $L_0$ and then $K$ so that
their sum is at most $1/8$. For $e=\widehat e$ the definition of $U$
now yields
\begin{align*}
 U &\geq Z(v)-\tfrac14\|v\|_n^2\\
   &=V+\tfrac14\|\widehat e\|_n^2-Z(\widehat e-v)
      -\tfrac14(\|v\|_n^2-\|\widehat e\|_n^2)\\
   &\geq V+\tfrac18\|\widehat e\|_n^2-C h^5
             -\frac{C}{n}\sum_{X_i\in E_r}|\xi_i|.
\end{align*}
Since the comparison uses $U$ directly, it holds pointwise without
choosing a measurable set of retained planes. On the exceptional
event use $U\ge0$, $|\widehat e|\le2$ and
$V\le 2n^{-1}\sum_i|\xi_i|$. Its contribution is $O(n^{-2})$
by Cauchy--Schwarz. Taking expectations proves \eqref{eq:transfer}.
\end{proof}

\subsection[Proof of Lemma~\ref*{prop:lead}]%
  {Proof of Lemma~\ref{prop:lead}}\label{sec:leadproof}

\begin{proof}
We use the Poisson averages $\WP_m$ from~\eqref{eq:widthdef} in
Appendix~\ref{app:averages}. For quadratic functions,
Lemma~\ref{lem:det} gives~\eqref{eq:det} and~\eqref{eq:reverse}
uniformly on compact sets of positive definite matrices. Both
estimates use the constant $\gamma$ from~\eqref{eq:periodic}.

We first describe a deterministic partition. Given $\eta>0$,
on a compact subset $E$ of the open cube of volume at least $1-\eta$
we may arrange that $H$ is continuous and the remainder in the
quadratic Taylor expansion of $f$ is $o(|z|^2)$ uniformly over $E$. Indeed $\nabla f$ is differentiable
almost everywhere by Rademacher's theorem, and integrating its
first-order expansion gives the expansion for $f$. Use Lusin's and
Egorov's theorems, the latter on the suprema of the normalized
remainders over $0<|z|\le 1/j$. Rational increments suffice by continuity in the increment.
In particular, with $H(x)=D^2 f(x)$, there is a function
$\omega_E(t)\downarrow0$ as $t\downarrow0$ such that
\[
 \sup_{x\in E,\ |z|\le\sqrt d\,t}
 |f(x+z)-f(x)-\ip{\nabla f(x)}z-q_{H(x)}(z)|
 \le t^2\omega_E(t)
\]
for sufficiently small $t$. On $E$, $H$ takes values in a compact
set $\mathcal P$ of positive definite matrices. Throughout this proof
we may use the particular strong convexity and smoothness constants
of $f$ even for functions outside the range constraint.
Partition into cubes of side $t$ with $t^{-1}$ an integer.
In any cube $C$ meeting $E$, choose $x_C\in C\cap E$.
Subtract the tangent of $f$ there and divide by $t^2$. In unit
coordinates on $C$, $f$ is now within $o(1)$ of
$q_{H(x_C)}$ up to an affine function, uniformly as $t\downarrow0$.
Moreover
\begin{equation}\label{eq:riemann}
 \left|\sum_{C\cap E\ne\varnothing}|C|(\det H(x_C))^{1/d}-D_f\right|
 \le C\eta+o(1)
\end{equation}
as $t\downarrow0$. Indeed, on each $C\cap E$ the oscillation of
$(\det H)^{1/d}$ tends uniformly to zero. Replacing $|C\cap E|$
by $|C|$ costs at most $C|\Omega\setminus E|$, as does omitting
the integral over that complement.

By the coupling following~\eqref{eq:widthdef}, to prove~\eqref{eq:leadup}
it suffices to bound $\WP_m(f,r)$ as $m\to\infty$ and then $r\downarrow0$.
Allow independent choices on the cubes.
With $m'=mt^d$, a cube contributes its rescaled width times
$m^{-\vartheta}t^2(m')^\vartheta=t^d$. The shift by the fixed Taylor
polynomial contributes zero in expectation. For $C$ meeting $E$ write $H_C=H(x_C)$.
The local quadratic approximation in rescaled coordinates has the
form $q_{H_C}$ plus an affine function, since $x_C$ need not be
the corner of $C$. On every other cube subtract the tangent to $f$
at the center and use~\eqref{eq:stripwidth} on the whole rescaled
cube. For $0<r\le t^2$ the resulting functions are bounded uniformly
there. We obtain
\begin{equation}\label{eq:localwidth}
 \WP_m(f,r)\le
 \sum_{C\cap E\ne\varnothing}|C|\,
 \WP_{mt^d}\big(H_C,r/t^2+\omega_E(t)\big)+C\eta .
\end{equation}
Fix $\epsilon>0$. By~\eqref{eq:det} choose $u>0$ and $m_1$ so that
\[
 \WP_{m'}(A,u)\le\gamma(\det A)^{1/d}+\epsilon
 \quad(A\in\mathcal P,\ m'\ge m_1).
\]
Choose $t$ small enough for $\omega_E(t)\le u/2$ and for the
$o(1)$ in~\eqref{eq:riemann} to be at most $\epsilon$ in absolute
value. For $r\le t^2\min(1,u/2)$ and $m\ge m_1/t^d$ the right
side of~\eqref{eq:localwidth} is at most
$\gamma D_f+C\eta+(1+\gamma)\epsilon$. Take $m\to\infty$ in
the upper limit, then $r\downarrow0$, and finally let $\eta,\epsilon$
decrease to zero. By~\eqref{eq:coupling} this proves~\eqref{eq:leadup}.

For $q$ and fixed $r>0$, the lower bound on $\gW_n(q,r)$ follows
from~\eqref{eq:reverse} at $A=2a_0I$ and the same coupling.

To lower bound $V$ in \eqref{eq:leadlow}, we need one convex function
on the entire cube taking values in $[-1,1]$. We use the construction
for the upper bound in~\eqref{eq:det} with $f$ in place of the quadratic floor.
First fix a small $\rho>0$ and a large $m_0$.
Let $t=1/\lfloor(n/m_0)^{1/d}\rfloor$, so $m'=nt^d\to m_0$.
On each cube meeting $E$ allow a separate choice of convex function in
the rescaled tube of radius $\rho$ about its Taylor quadratic. Restore
the affine part and physical units. For all large $n$, the resulting
functions $g_C$ satisfy $|g_C-f|\le2\rho t^2$ on $C$.
For $x$ at distance at least $H_0\sqrt\rho\,t$ from the boundary
of $C$, any supporting slope $p$ of $g_C$ satisfies, for every unit vector $u$,
\[
 \sqrt\rho\,t\ip{p-\nabla f(x)}u
 \le f(x+\sqrt\rho\,t u)-f(x)-\sqrt\rho\,t\ip{\nabla f(x)}u
        +4\rho t^2\le(M_0/2+4)\rho t^2.
\]
Thus $|p-\nabla f(x)|\le C\sqrt\rho\,t$.
At $y$, the supporting plane minus $f(y)$ is at most
\[
 2\rho t^2+C\sqrt\rho\,t|y-x|-\mu |y-x|^2/2.
\]
Taking $H_0$ sufficiently large ensures this is at most $-3\rho t^2$
outside $C$. Take the supremum of the retained planes with the floor
$f-3\rho t^2$, then take the maximum with $-1$. The resulting function is convex and continuous on the closed cube
since all retained slopes are bounded by
$\sup_\Omega|\nabla f|+C\sqrt\rho\,t$. It is within $3\rho t^2$
of $f$ and bounded above by one.
For the last assertion, cubes meeting $E$ are a fixed positive
distance from $\partial\Omega$ eventually. In fact,
for $r_*=\dist(E,\partial\Omega)/2$ we have
$x\pm r_*e_1\in\Omega$ throughout these cubes, and
\[
 f(x)\le\{f(x+r_*e_1)+f(x-r_*e_1)\}/2-\mu r_*^2/2
       \le1-\mu r_*^2/2 .
\]
For large $n$ this leaves room for $2\rho t^2$. Elsewhere only the floor and $-1$
apply.

We may omit from the construction the cubes on which
$\inf_C f<-1+4\rho t^2$. Their total volume is $O(t^d)$.
Indeed, if $x_*$ minimizes $f$, strong convexity gives
$f(x)\ge f(x_*)+\mu|x-x_*|^2/2$. Thus all these cubes lie within
$O(t)$ of $x_*$. On the remaining chosen cubes clipping at $-1$
has no effect. Outside them the residual is deterministic. On each chosen cube
the constructed maximum agrees with $g_C$
at all points at distance at least $H_0\sqrt\rho\,t$ from its
boundary. On the remaining strip, both functions are convex and,
after subtracting the same tangent and dividing by $t^2$, uniformly
bounded. By Lemma~\ref{lem:stripwidth} the total normalized expected loss
on the strips is at most
\[
 C\sum_{C\ {\rm chosen}}n^{-\vartheta}t^2(m')^\vartheta
      (H_0\sqrt\rho)^\vartheta\le C'\rho^{\vartheta/2}.
\]
To see why this comparison is valid for data-dependent choices,
let $S_C(g_C)$ be the marked sum of $g_C-f$ on the whole cube
in the original units. Denote the global function by $g$ and let
$E_C$ be the supremum of the absolute marked sum of $g-g_C$
on the strip over all choices. For each realization,
\[
 \sup_{(g_C)}\sum_{C\ {\rm chosen}}\sum_{X_i\in C}\xi_i(g-f)(X_i)
 \ge \sum_{C\ {\rm chosen}}\sup_{g_C}S_C(g_C)
                 -\sum_{C\ {\rm chosen}}E_C .
\]
Indeed the strip bounds hold simultaneously, and the supremum of
$\sum_C S_C(g_C)$ over the product of the local classes is the
sum of the suprema. The preceding estimate bounds
$n^{-\vartheta}\sum_C\E E_C$ even if the suprema are not attained.
The squared penalty is bounded by $C\rho^2 t^4=o(b)$ for fixed $m_0$.
For the linear objective we may couple back to $n$ observations
on the entire deterministic class of functions so constructed. Its
envelope for the residual is $3\rho t^2$, so the difference of expected
suprema divided by $n$ is at most $C\rho t^2 n^{-1/2}=o(b)$. We obtain
\[
 b^{-1}\E V\ge \sum_{C\ {\rm chosen}} |C| \WP_{m'}(H(x_C),\rho)
                  - C\rho^{\vartheta/2}-o_n(1).
\]
Given $\epsilon>0$ and fixed $\rho$, choose $m_0$ large enough
that~\eqref{eq:reverse} gives
$\WP_{m'}(A,\rho)\ge\gamma(\det A)^{1/d}-\epsilon$ simultaneously
for $A\in\mathcal P$ and all $m'\ge m_0$. Our choice of $t$ ensures
$m'\ge m_0$. The omitted cubes near the minimum contribute at most
$Ct^d$ to~\eqref{eq:riemann}. Consequently
\[
 \liminf_{n\to\infty} b^{-1}\E V
 \ge \gamma D_f-C(\eta+\rho^{\vartheta/2})-\epsilon .
\]
Sending $\epsilon,\rho,\eta$ to zero proves~\eqref{eq:leadlow}.
The pointwise comparison above avoids having to select a measurable
family of supporting planes.
\end{proof}

\subsection[Proof of Lemma~\ref*{lem:dualexist}]%
  {Proof of Lemma~\ref{lem:dualexist}}\label{sec:dualproof}

\begin{proof}
We use the canonical space of marked point configurations on
$\R^d$ with its Poisson law $\PP$. The map $(y,\omega)\mapsto
\tau_y\omega$ is jointly measurable and each translation preserves
$\PP$. We first derive an inequality from~\eqref{eq:periodic}.

Suppose $(u,\Xi)$ is jointly
stationary on the whole space, $u$ is continuous and bounded by
a deterministic constant, and $q_A+u$ is convex almost surely
for a deterministic $A\succeq0$. Then
\begin{equation}\label{eq:dualinput}
 \E\int_{[0,1]^d} u\,\dd\Xi\le F(A),\qquad
 F(A)=\gamma(\det A)^{1/d}.
\end{equation}
Indeed $\E[u\,\Xi]$ is a constant times Lebesgue measure.
When $A=I$, choose fixed dyadic $m$ with $|u|\le m^2$.
Periodize on a single cube of side $N$ using the construction of Appendix~\ref{app:averages}. The slope estimate holds by the same support
argument. Thus the left side is bounded by
$W_{m,N}+Cm^3/N$ for every large $N$, which suffices.
For $A\succ0$ let $a=(\det A)^{1/d}$ and
$J_A=A^{1/2}/\sqrt a$. In the coordinates $y=J_Ax$ the
transformed process has the same law because $\det J_A=1$.
The residual $u(J_A^{-1}y)/a$ has background Hessian $I$ and
its expected marked sum per unit volume is divided by $a$.
For singular $A$ use $A+\delta I$ and let $\delta\downarrow0$.

Fix $B\succ0$. We first construct a positive functional on random matrices. The
main issue in representing it by a random measure is that a positive
functional on $L^\infty$ need only be finitely additive. We will
take its countably additive part after testing against spatial
functions, and check that this preserves the distributional identity.

Consider bounded measurable $v$ on the configuration space for which
$x\mapsto v(\tau_x\omega)$ is $C^2$ with uniformly bounded
derivatives up to order two on an invariant event of probability one.
Write $D^2v$ for its Hessian at $x=0$. Define
\[
 X(v)=\E\int_{[0,1]^d}v(\tau_x\omega)\,\dd\Xi_\omega(x).
\]
In particular $\E D^2v=0$ by stationarity and differentiation under
the expectation. If twice differentiable versions of $v$ along
translations agree $\mathbb P$-almost surely at zero, they agree
along all translations for almost every configuration by Fubini
and continuity. Thus $X(v)$ is well defined on these equivalence
classes, even though $\Xi$ is atomic.

Suppose $A$ is a deterministic symmetric matrix and $A+D^2v\succeq0$
almost surely. Then $A\succeq0$ by taking expectations. By Fubini
and continuity, $q_A(x)+v(\tau_x\omega)$ is convex on $\mathbb R^d$
almost surely. Taking $u(x)=v(\tau_x\omega)$ in~\eqref{eq:dualinput} therefore
gives $X(v)\le F(A)\le DF(B):A$.

It follows that
\[
 \Lambda_0(A+D^2v)=DF(B):A-X(v)
\]
defines a positive linear functional on this subspace of the
essentially bounded symmetric matrix fields. In fact, if
$A+D^2v=0$, applying positivity to both signs gives zero on the
right. To extend it, use the sublinear functional
\[
 p(H)=\inf\{\Lambda_0(G):G\in\operatorname{dom}(\Lambda_0),\
                                       G\succeq H\ \text{a.s.}\}.
\]
Every $H$ lies between two deterministic multiples of $I$, so
$p(H)$ is finite. The definition gives positive homogeneity
and subadditivity by adding majorants. Positivity of $\Lambda_0$
gives $p=\Lambda_0$ on the original subspace.
The Hahn--Banach theorem gives a linear extension $\Lambda\le p$.
As $p(-H)\le0$ for $H\succeq0$, the extension is positive and hence
bounded by $\Lambda(I)\|\cdot\|_{\mathrm{op},\infty}$.

For $\psi\in C_c(\mathbb R^d)$ define a finitely additive symmetric
matrix-valued set function $\mu_\psi$ on the configuration space
by
\begin{equation}\label{eq:dualba}
 M:\mu_\psi(E)=\Lambda\left(
       M\int\psi(x)\ind_E(\tau_{-x}\omega)\,\dd x\right)
\end{equation}
for all deterministic symmetric matrices $M$. This has bounded
variation entrywise, by decomposing $\psi$ into its positive and
negative parts and $M$ into the difference of two positive
semidefinite matrices. It vanishes on $\mathbb P$-null sets by
Fubini. For $\psi\ge0$ it is positive semidefinite, and its total
mass is $DF(B)\int\psi$. A change of variable gives
\begin{equation}\label{eq:dualcovariance}
 \mu_{\psi(\cdot-y)}(E)=\mu_\psi(\tau_y E).
\end{equation}
For $\psi\in C_c^2(\mathbb R^d)$ and any measurable $E$, take
$v(\omega)=\int\psi(x)\ind_E(\tau_{-x}\omega)\,\dd x$.
In $v(\tau_z\omega)$ we can move the shift onto $\psi$, replacing
$\psi(x)$ by $\psi(x+z)$. This verifies the differentiability
requirements on $v$. Consequently
\begin{align}
 \sum_{i,j=1}^d(\mu_{\partial_{ij}\psi})_{ij}(E)
 &=\Lambda(D^2v)=-X(v)
 =-\E\left[\ind_E(\omega)\int\psi\,\dd\Xi_\omega\right].
 \label{eq:dualbaidentity}
\end{align}
For the last equality, put $Q=[0,1]^d$. In the inner Lebesgue
integral defining $v(\tau_z\omega)$ set $y=z-x$, where $z$ is
the location in the integral against $\Xi$. By Fubini and
stationarity under $\tau_y$,
\begin{align*}
 X(v)
 &=\int \E\left[\ind_E(\tau_y\omega)\int_Q
                        \psi(z-y)\,\dd\Xi_\omega(z)\right]\dd y\\
 &=\int \E\left[\ind_E(\omega)
             \int\psi(x)\ind_Q(x+y)\,\dd\Xi_\omega(x)\right]\dd y .
\end{align*}
Integrating $\ind_Q(x+y)$ over $y$ gives one.
The changes of order are justified by $\E|\Xi|(Q)<\infty$
and compact support of $\psi$.

We recall the countably additive projection for the finitely
additive scalar set functions used here. For $\nu\ge0$ take the
largest density $g_\nu\ge0$ such that $g_\nu\,\dd\mathbb P\le\nu$.
Indeed, the admissible densities are closed under maximum by
partitioning a set according to which density is larger. A sequence
approaching the supremum of their integrals can therefore be made
increasing. Its limit attains the supremum by monotone convergence
and dominates each admissible density by maximality of its integral.
This operation is additive. To see the nontrivial inequality, for
$0\le h\,\dd\mathbb P\le\nu+\lambda$ set
\[
 \alpha(E)=\inf_{G\subseteq E}
            \left\{\nu(G)+\int_{E\setminus G}h\,\dd\mathbb P\right\},
 \qquad \beta=h\,\dd\mathbb P-\alpha ,
\]
where $G$ is measurable. Splitting $G$ over disjoint sets proves
finite additivity of $\alpha$. The choices $G=\varnothing,E$ and
the bound on $h\,\dd\mathbb P$ give $0\le\alpha\le\nu$ and
$0\le\beta\le\lambda$. Both are dominated by $h\,\dd\mathbb P$,
hence countably additive. Their densities are bounded by $g_\nu$
and $g_\lambda$, respectively. Thus $h\le g_\nu+g_\lambda$.
Taking $h=g_{\nu+\lambda}$ proves additivity since the reverse
inequality follows by addition of admissible densities.

By linearity this defines the countably additive projection on
differences of positive set functions. It fixes countably additive
measures absolutely continuous with respect to $\mathbb P$ and
commutes with measure-preserving shifts by the defining maximality.
Apply the projection entrywise to $\mu_\psi$ and let $T^0(\psi)$
be its matrix of densities. The construction is linear in $\psi$
as an $L^1(\mathbb P)$ identity. Applying positivity to each
rational vector gives
\[
 T^0(\psi)\succeq0\ \text{a.s.},\qquad
 \E T^0(\psi)\preceq DF(B)\int\psi,\qquad \psi\ge0.
\]
Equation~\eqref{eq:dualbaidentity} survives the projection since
its right side is already countably additive.

Take a countable rational linear space of smooth compact
tests uniformly dense on each compact set with support in a slightly
larger compact set. Include nonnegative smooth cutoffs which equal one
on each integer ball. Also include a countable set dense in $C_c^2$
for uniform convergence of derivatives through order two with common
compact support on each approximating sequence, and all its second
partial derivatives. Choose versions on which linearity, positivity
for nonnegative tests and the projected identities on this countable
collection hold simultaneously. On tests supported in an integer
ball, positivity bounds $T^0(\psi)$ in operator norm by the uniform
norm of $\psi$ times the trace for the corresponding cutoff, using
rational upper approximations to $\|\psi\|_\infty$. Thus the
functional extends continuously on compact supports. Positivity
persists by adding arbitrarily small multiples of cutoffs to the
approximating tests. The Riesz representation theorem gives a
measurable positive semidefinite Radon measure $T^0_\omega$.
Approximation now gives~\eqref{eq:dualtest} for all tests
simultaneously and the mean domination on all nonnegative tests.
For each fixed continuous compactly supported $\psi$, the integral
against this measure is a version of $T^0(\psi)$. Indeed the
same cutoff bound in $L^1(\mathbb P)$ shows that both arise
as the limit of integrals against the same countable family.

For each fixed $y$,~\eqref{eq:dualcovariance} gives
$T^0_{\tau_y\omega}=\tau_y T^0_\omega$ almost surely by testing on
the countable collection. To obtain a common event for all $y$,
consider $y\mapsto\tau_{-y}T^0_{\tau_y\omega}$. This equals $T^0_\omega$
for Lebesgue-almost every $y$, for almost every $\omega$, by Fubini.
Take its essential value when it is essentially constant and zero
otherwise. The resulting measure is measurable, as can be seen by
testing essential constancy on expanding balls for countably many
bounded transforms of the test integrals. Translating $\omega$ by
$z$ translates this entire family by $\tau_z$ and shifts its
argument from $y$ to $y+z$. The new version is therefore equivariant
and agrees with $T^0$ almost surely. The event of validity of
\eqref{eq:dualtest} is invariant for this version.

Its mean is translation invariant, hence equals $\bar M\,\dd x$ for
a constant matrix $0\preceq \bar M\preceq DF(B)$. Adding the
deterministic measure $(DF(B)-\bar M)\,\dd x$ preserves positivity,
equivariance and~\eqref{eq:dualtest}. This proves~\eqref{eq:dualexist}.
\end{proof}

\subsection[Proof of Lemma~\ref*{lem:translation}]%
  {Proof of Lemma~\ref{lem:translation}}\label{sec:translationproof}

\begin{proof}
For a fixed dyadic $m$ consider the deterministic class
\begin{equation}\label{eq:goodm}
 \mathcal G_m=\{v\in\mathcal P_m:P_s(v)\le 2(a_s+1/s)
                                 \text{ for }1\le s\le m\}.
\end{equation}
The probability that $v_{m,N}$ belongs to $\mathcal G_m$ tends
to one as $N\to\infty$. Indeed each threshold strictly exceeds
$p_{s,m}$ in~\eqref{eq:at}, and there are finitely many scales.
For $v\in\mathcal G_m$ we have $P_s(v)\le4D_s^2$ through $m$.

Apply Lemmas~\ref{lem:energy-cover} and~\ref{lem:energy-chain} to
$\mathcal G_{2k}$ with $M=2k$ and $S=k$. The slope bound follows
from the support inequality preceding~\eqref{eq:periodic}.
Choose a deterministic representative $v_0$ in each nonempty
part $\B$. By~\eqref{eq:allparts}, with probability tending to one,
\[
 \max_{v\in\mathcal P_{2k}}\ZL(v)
 \le \max_{\B}\E\sup_{v\in\B}\ZL(v-v_0)+Ck^{2-d/2}D_k.
\]
For fixed $k$ the contribution of the exceptional event to the
expectation is $o_N(1)$, by Cauchy--Schwarz and the bounded
second moment of $N^{-d}\sum_i|\xi_i|$. Thus the expectation on
one deterministic part, chosen to maximize the right side, is at
least $W_{2k}-Ck^{2-d/2}D_k-o_N(1)$.

Use this part for every translation. Given $z\in\Dom$, let $v^{(z)}$
be the first member of a fixed countable uniformly dense subset
whose marked sum on the data translated by $z$ is within $N^{-1}$
of the supremum in this part. The selection is measurable jointly
in $z$ and the data. Put
\[
 w(y)=\fint_\Dom\{v^{(z)}(y+z)-v_0(y+z)\}\,\dd z .
\]
The second average is constant, so $D^2w\succeq-I$.
By~\eqref{eq:entropy-diameter} and Jensen's inequality,
\[
 \supn w\le k^2/8,\qquad
 \fint_\Dom w^2\le\fint_\Dom\|v^{(z)}-v_0\|_{2,\Dom}^2\,\dd z
 \le C k^4 D_k^2 .
\]
Since $D^2S_s w$ is the average of the translates of
$D^2S_s v^{(z)}$, Jensen's inequality also gives
$P_s(w)\le\fint_\Dom P_s(v^{(z)})\,\dd z\le 2(a_s+1/s)$.
Translating the original data by $z'$ replaces $w(y)$ by $w(y-z')$
by a change of integration variable. This gives joint stationarity.
Writing $\ZL^{(z)}$ for the sum evaluated on the translated data,
\begin{align*}
 \E\ZL(w)
 &=\fint_\Dom \E\ZL^{(z)}(v^{(z)}-v_0)\,\dd z\\
 &\ge\E\sup_{v\in\B}\ZL(v-v_0)-N^{-1}.
\end{align*}
It follows that $w\in\mathcal P_k$ satisfies the two pathwise
bounds in~\eqref{eq:periodicfit} and
\begin{equation}\label{eq:averagecost}
 \E\ZL(w)\ge W_{2k}-Ck^{2-d/2}D_k-o_N(1).
\end{equation}
Since $\E\ZL(w)\le W_{k,N}$, letting $N\to\infty$ gives
$W_{2k}-W_k\le Ck^{2-d/2}D_k$. Now $W_m$ increases to $\gamma$,
so
\begin{equation}\label{eq:halvenew}
 0\le\gamma-W_k
 \le C\sum_{j\ge0}(2^j k)^{2-d/2}D_{2^j k}
 \le C'k^{2-d/2}D_k
\end{equation}
by monotonicity of $D_s$ and $d>4$. Combining~\eqref{eq:averagecost}
with~\eqref{eq:halvenew} at $2k$ proves~\eqref{eq:periodicfit} with
$w_k=w$. For the finitely many $k$ below the threshold of
Lemma~\ref{lem:energy-cover} take $w_k=0$ and increase the constant,
since $D_k\ge k^{-1/2}$ and $\gamma<\infty$.
\end{proof}

\subsection[Proof of Lemma~\ref*{lem:periodic}]%
  {Proof of Lemma~\ref{lem:periodic}}\label{sec:periodicproof}

\begin{proof}
We apply Lemma~\ref{lem:cube-upper} on the torus and on the
cube. Take $K\ge\max(1,A_M)$ in~\eqref{eq:truncD}. Since $a_t$
is nonincreasing, for $t>M$ we have $a_t\le a_M\le K/M$.
Thus~\eqref{eq:envelope} holds on all scales, including those
beyond $M$ in~\eqref{eq:halvenew}.

Let $\kappa\le2^{-11}$ be a dyadic fraction and $N_0=1/\kappa$.
For each $\zeta>0$ we can first take $\kappa$ small and then
$K_0\ge1$ large so that
\begin{equation}\label{eq:small-comparison}
 \bd\le\zeta K\qquad(K\ge K_0).
\end{equation}
Indeed, dividing~\eqref{eq:scale-error} by $K$ gives
$C_{N_0}/K+\kappa^{-1}/\sqrt K+2\kappa^a$.
Put $K=\max(K_0,A_M)$. All constants multiplying $\bd$ below are
independent of $K_0,\kappa$ and $M$.

First take a dyadic $u\le M$ with $S=\kappa u$ sufficiently
large. For each fixed dyadic $m\ge u$, the class $\mathcal G_m$
in~\eqref{eq:goodm} satisfies $P_s(v)\le4K/s$ through $S$.
By Lemma~\ref{lem:cube-upper} with $R=m$, and since
$\PP(v_{m,N}\in\mathcal G_m)\to1$, with probability tending
to one,
\[
 cP_u(v_{m,N})\le\gamma-\ZL(v_{m,N})+C\bd/u+o_N(1).
\]
For fixed $m$, $\ZL(v_{m,N})\to W_m$ in probability. Its
expectation converges by~\eqref{eq:periodic} and its variance
is bounded by $C m^4/N^d$. Indeed, use the independent slots in
the proof of Lemma~\ref{lem:class-concentration}. Replacing one
slot changes the unnormalized maximum by at most $m^2$ times
the sum of the absolute marks inserted and removed. Summing the
expected squared changes gives at most $C m^4 N^d$. The
Efron--Stein inequality, normalization by $N^{2d}$ and passage to
the Poisson law give the assertion. By monotonicity of $W_m$
and~\eqref{eq:halvenew},
\[
 \gamma-W_m\le\gamma-W_u\le C u^{2-d/2}D_u
                        \le C\sqrt K/u\le C\bd/u .
\]
Consequently $\PP\{P_u(v_{m,N})>C'\bd/u+\epsilon\}\to0$ for
each $\epsilon>0$, with $C'$ independent of $m$. Taking the
infimum in~\eqref{eq:at} and then the supremum over $m\ge u$
gives
\begin{equation}\label{eq:periodic-upper}
 u\sup_{m\ge u}p_{u,m}\le C'\bd .
\end{equation}
When $\kappa u$ is below the fixed threshold, the left side is
at most $C/\kappa$ by the trace bound following~\eqref{eq:at},
so~\eqref{eq:periodic-upper} holds on these scales as well.
Taking $C'\zeta\le\delta$ in~\eqref{eq:small-comparison} now
gives~\eqref{eq:uppercomparisons} since $K\le K_0+A_M$.
Here we used the original matrix interval consisting of $I$ alone
in Appendix~\ref{sec:stationary}, so $K_0$ and $\kappa$ can be
chosen in terms of $d,\delta$ only.

On the cube recall $L=h^{-1}$ and $e=\omega_f(h)$. Take $R_*$
to be the largest dyadic integer not exceeding $L$. Under
$M\le L$ and $Me^2\le1$ we have
\begin{equation}\label{scales}
 M\le R_*\le L<2R_*,\qquad h+e^2\le2/M,\qquad
 \sup_{|y-z|\le bL}|B(y)-B(z)|\le C_b e
\end{equation}
for each fixed $b>0$. Apply~\eqref{eq:small-comparison} with the
matrix interval on the cube, allowing dependence on the fixed
bounds in Theorem~\ref{thm:quant}. We may assume $\E\UL\ge\bar F$.
If $\kappa M$ is below the threshold, $M(\E\UL-\bar F)\le C/\kappa$
by~\eqref{eq:scaled-transfer}. Otherwise we bound $P_u$ for a
maximizer of $\UL$ by induction up to $M$.

For all $v\in\cVL$ we have $P_u(v)\le C$ by the trace bound
preceding~\eqref{eq:cap}, using $D^2S_u v\succeq-M_0 I$, the
slope bound and the divergence theorem. If $S_{\min}$ is the
threshold on $S$, require also $K_0\ge C S_{\min}/\kappa$. Thus
$P_u(v)\le K/u$ whenever $\kappa u<S_{\min}$. For every dyadic
$u\le M$ with $S=\kappa u\ge S_{\min}$,
apply Lemma~\ref{lem:cube-upper} to the deterministic classes
\[
 \{v\in\cVL:P_s(v)\le K/s\ (1\le s\le S),\
                         \|v\|_{2,\Dom}\le bL^2\},
\]
where $b=2^i\sqrt h$, $i=0,1,\ldots$, stopping as soon as
$b\ge2A_{\rm v}+1$. By a union bound,~\eqref{eq:cube-raw} holds
simultaneously on these classes except with probability at most
\[
 C(1+\log L)^2\exp(-c|\Dom|R_*^{-5d/4})\le CL^{-4}.
\]
We now choose the norm bound on this event. Partition the cube
into cells of side comparable to $L^{1/5}$. Except with probability
$CL^{2d}\exp(-cL)$ each count is at least half its mean, since
$d\ge5$. For every $v\in\cVL$ the oscillation in each cell
is at most $CL^{6/5}$. Average the inequality
$|v(y)|^2\le2|v(X_i)|^2+CL^{12/5}$ over observations in the
cell and integrate in $y$ to obtain
\[
 \|v\|_{2,\Dom}^2\le4P_*v^2+CL^{12/5}.
\]
For the smallest admissible $b$ covering $v$ we thus have
\[
 Ceb\le C'e(\sqrt h+L^{-2}\|v\|_{2,\Dom})
       \le C''(h+e^2)+\lambda P_*v^2/8 .
\]
Here we used $\lambda=L^{-4}$ and $L^{-4}L^{12/5}\le h$.

The variance of $\UL$ is at most $CL^4/|\Dom|$ by the slot
argument above. Indeed, inserting a point of mark $t$ changes the
unnormalized maximum by at most $CL^2(|t|+1)$ by the height
bound on $\cVL$. Hence $\UL\ge\E\UL-h$ except with probability
$CL^{6-2d}\le CL^{-4}$. Intersecting the three events gives
probability at least $1-CL^{-4}$.

Take any maximizer $\widehat v$ on this event. Such a maximizer
exists by compactness of $\cVL$ in the uniform norm. Suppose
$\kappa u\ge S_{\min}$ and $P_s(\widehat v)\le K/s$ for all
$s\le S=\kappa u$. Taking the smallest admissible $b$
covering $\widehat v$, we obtain from~\eqref{eq:cube-raw}
and~\eqref{scales}
\begin{align*}
 \bar F-h\le\E\UL-h\le\UL
 &\le\bar F-cP_u(\widehat v)-\lambda P_*\widehat v^2/8
              +C\bd/u .
\end{align*}
Since $uh\le1$, this gives $uP_u(\widehat v)\le C'\bd$.
Provided $C'\zeta\le1$, \eqref{eq:small-comparison} gives
$uP_u(\widehat v)\le K$, proving the induction. Taking $u=M$ also
gives $M(\E\UL-\bar F)\le C''\bd$, since the event has positive
probability for all sufficiently large $L$. For bounded $L$ the
same estimate follows from~\eqref{eq:scaled-transfer}.

By~\eqref{eq:small-comparison}, $M(\E\UL-\bar F)$ is therefore
at most $C\zeta(K_0+A_M)$. Both restrictions $C'\zeta\le1$
and $C\zeta\le\delta$ can be imposed before choosing $\kappa$,
$K_0$ and the classes above. This proves the assertion on the cube.
\end{proof}

\subsection[Proof of Lemma~\ref*{lem:sharptransfer}]%
  {Proof of Lemma~\ref{lem:sharptransfer}}\label{sec:comparisonproof}

\begin{proof}
For each $\epsilon>0$ we can choose a dyadic $\kappa\le2^{-11}$ and
$N_0=1/\kappa$ so that, for every $K\ge\max(1,A_M)$,
\begin{equation}\label{eq:lower-error}
 \bd\le C_\epsilon+\epsilon K .
\end{equation}
Indeed, take $2\kappa^a\le\epsilon/2$ and use
$\kappa^{-1}\sqrt K\le\epsilon K/2+1/(2\epsilon\kappa^2)$
in~\eqref{eq:scale-error}.

First use $K=\max(1,A_M)$ in~\eqref{eq:truncD} and the
stationary matrix interval in Appendix~\ref{sec:stationary}.
For a dyadic $u\le M$ with $S=\kappa u$ sufficiently large,
take $T=T_I$, $B_0=I$ and $\lambda=0$ in
Lemma~\ref{lem:dual-lower}. Equation~\eqref{eq:local-equation}
with both sums absent is~\eqref{eq:dualtest}. By
Lemma~\ref{lem:cube-station} with $A=A'=I$ and $v_0=0$,
\eqref{station} gives~\eqref{eq:local-product} with the same
$X_x$ for every fit in~\eqref{eq:cube-Y} and
$\E X_x\le C\bd/u$. Since $C_x=0$ and
$\E[I:S_uT_I(x)]=I:DF(I)=F(I)$, stationarity
and~\eqref{eq:bothdual} yield
\[
 uD_u^*\le C\bd\le C_\epsilon+C'\epsilon A_M .
\]
For $\kappa u$ below the threshold use $D_u^*\le C$ from the
mean measure. Thus choosing $\epsilon$ small enough proves the
bound~\eqref{eq:lowercomparisons}.

On the cube use $M\le L$, $Me^2\le1$ and~\eqref{scales}. By
Lemma~\ref{lem:periodic} applied with $\epsilon$ in place of
$\delta$, and by~\eqref{eq:scaled-transfer},
\begin{equation}\label{eq:finite-upper}
 M(\E\VL-\bar F)\le C_\epsilon+\epsilon A_M .
\end{equation}
We can assume that $\kappa M$ is above the fixed threshold for
Lemma~\ref{lem:cube-lower}, since otherwise $\VL\ge0$ and
$\bar F\le C$ give $M(\bar F-\E\VL)\le C_\epsilon$.

Consider the positive matrix measure $T$ associated with $\VL$
in Lemma~\ref{lem:finite-dual}. Write $Q_u$ for the mean of
$\Psi(S_uT-DF(B))$ over the cube and the sample, extending
$T$ by zero outside the cube. Let $\Lambda$ collect the costs
of the quadratic penalty, the lower constraint and the mass of
$T$ on the omitted region, as in~\eqref{eq:HW}. Put
\[
 H=1+\max_{s\le M}sQ_s+M\{\Lambda+|\E\VL-\bar F|\}.
\]
The mass estimate in Lemma~\ref{lem:finite-dual} gives $Q_s\le C$,
and~\eqref{eq:finitevalue} and~\eqref{eq:scaled-transfer} give
$H<\infty$. We can therefore take $K=\max(H,A_M)$
in~\eqref{eq:truncD}. At every dyadic $u\le M$ with
$S=\kappa u$ sufficiently large, combining~\eqref{eq:cube-close}
of Lemma~\ref{lem:cube-lower} with~\eqref{eq:lower-error} gives
\[
 c u(Q_u+\Lambda)
 \le u(\E\VL-\bar F)+C\bd
 \le u(\E\VL-\bar F)+C_\epsilon+C'\epsilon(H+A_M).
\]
By~\eqref{eq:finite-upper} and $u/M\le1$ this bounds $uQ_u$ by
$C_\epsilon+C''\epsilon(H+A_M)$ uniformly in $u$. The same
bound holds at the initial scales since $Q_u\le C$. At $u=M$
we also obtain this bound on $M\Lambda$, and dropping the
nonnegative left side bounds $M(\bar F-\E\VL)$ from above.
Together with~\eqref{eq:finite-upper} this controls the absolute
value in $H$. Consequently
\[
 H\le C_\epsilon+C_1\epsilon(H+A_M),
\]
where $C_1$ is independent of $\epsilon$. Choose
$C_1\epsilon\le1/2$ and $2C_1\epsilon\le\delta$. Then
$M(\bar F-\E\VL)\le H\le 2C_\epsilon+\delta A_M$.
This proves the assertion on the cube.
\end{proof}


\subsection[Proof of Lemma~\ref*{lem:box}]%
  {Proof of Lemma~\ref{lem:box}}\label{sec:boxproof}

\begin{proof}
We use the notation of Section~\ref{sec:face}. By
Lemma~\ref{lem:centers} in Appendix~\ref{app:face}, there are
centers $y_0$ at which the restriction of $f$ to the face admits
a quadratic lower bound with coefficient $\lambda=\Delta/(4R^2)$.
Take $a=\lambda/4$, $K\ge2$ such that $aK^2\ge4$, and
$0<\varepsilon_0<1$ such that $M_0(d-1)\varepsilon_0^2/2\le1/16$.
Apply Lemma~\ref{lem:centers} with separation $5K\Lambda h_0$ and retain
$\asymp(\Lambda h_0)^{1-d}$ centers. The boxes are disjoint, and for fixed
$\Lambda,\kappa$ they are contained in $[0,4h_0]\times \gU$ for large $n$.

Fix one box. The bounds~\eqref{eq:face-expansion} and~\eqref{eq:slack} in
Appendix~\ref{app:face} give, on $D$,
\[
 2a|y|^2-C\le \tilde f(u,y)\le \frac{M_0}2(u^2+|y|^2),
 \qquad f(x_0+h_0z)\le1-c .
\]
Work on the design event of Lemma~\ref{lem:anchor}, which also
supplies the count bound. On $A$, by~\eqref{eq:v},
\[
 v\le \tilde f+C\le M_0/8+\Lambda^2/16+C<\Lambda^2/4\le Q=p
\]
for $\Lambda$ sufficiently large. On $D$, $p\le Q$ and the lower bound
on $\tilde f$ give $p-\tilde f\le \Lambda^2+C$. Finally, for $z=(u,y)\in D$ and
$w=(w_1,w')\in A$,
\begin{align*}
 T_w(z)-v(z)
 &\leq Q(z)-\Lambda^2(u-w_1)^2-a|y-w'|^2-\tilde f(z)+C\\
 &\leq \Lambda^2\{(1-u)^2-(u-w_1)^2\}-a|y|^2+C'.
\end{align*}
On the top $u=1$ the right side is at most $-\Lambda^2/4+C'$.
On a side $\|y\|_\infty=K\Lambda$ it is at most $-3\Lambda^2+C'$.
Both are less than $-1$ for large $\Lambda$.
The set $\{T_w+1>v\}$ is convex and contains $w$.
A segment from $w$ to a point of the rescaled domain outside $D$
must cross the top or a side, since $u\ge0$ on the domain.
Thus $T_w+1\le v$ there for every $w$. Taking the supremum over $w$
proves~\eqref{eq:geometry}.
\end{proof}

\subsection[Proof of Lemma~\ref*{lem:cost}]%
  {Proof of Lemma~\ref{lem:cost}}\label{sec:costproof}

\begin{proof}
Fix any design satisfying Lemma~\ref{lem:anchor}. Use the
rectangles $I$ and strip $D_*$ of Appendix~\ref{app:face}. All
bounds below are simultaneous over the candidates in~\eqref{eq:scaled}.
By~\eqref{eq:v} and~\eqref{eq:geometry}, take $B_\Lambda=\Lambda^2+C$ large enough
that $(p-v)_+\le B_\Lambda$ on $D$ for every eligible $v$. Let
$T(s)=\min\{s_+,B_\Lambda\}$. On $I$ let $\mathcal W_I$ consist of all
convex functions satisfying the bound in \eqref{eq:cell} in place of
$v-\ell_I$. Define
\[
 \psi_I(w)=T(p-\ell_I-w),\qquad
 Y_I=\sup_{w\in\mathcal W_I}\{-S_I(\psi_I(w))\}.
\]
For every eligible $v$, $w=v-\ell_I$ is admissible and the clipping
does not change $(p-v)_+$. Therefore
\begin{equation}\label{eq:majorant}
 -S_D((p-v)_+)\le
 Y_0:=\sum_I Y_I+B_\Lambda\sum_{z_i\in D_*}|\xi_i| .
\end{equation}

Each $\mathcal W_I$ is compact in the uniform norm, so we may take
the suprema over countable dense subsets. Given the design,
$S_I(\psi_I(0))$ is a centered Gaussian variable
common to all $w$. Consequently
\[
 \E_\xi Y_I
 =\E_\xi\sup_{w\in\mathcal W_I}
    \{-S_I(\psi_I(w)-\psi_I(0))\}.
\]
The map $w\mapsto\psi_I(w)-\psi_I(0)$ takes zero to zero and is
$1$-Lipschitz in supremum norm. The image class has envelope
$H=C\rho^{-1/2}$ and log covering number at mesh $\eta H$ bounded
by $C\eta^{-d/2}$ for $0<\eta\le1$. Indeed, apply the entropy bound in Appendix~\ref{sec:boxes} to
$\mathcal W_I/H$ on $[-1,1]^d$
and map a rescaled net through the contraction. The bound is independent of
$B_\Lambda$, the slope of $\ell_I$, and the size of $p$.

Applying Lemma~\ref{lem:width} after dividing by $H$ and using
$N_I\le Cm\rho$ gives, for $N_I\ge1$,
\[
 \E_\xi Y_I\le C\rho^{-1/2}N_I^\vartheta
          \le C m^\vartheta\rho^{\vartheta-1/2}.
\]
For $N_I=0$ the sum vanishes. There are at most $C\Lambda^{d-1}$ rectangles at each
level. Since $\vartheta>1/2$, we have
\[
 \sum_I \E_\xi Y_I
 \le C\Lambda^{d-1}m^\vartheta\sum_{j=0}^{k-1}2^{-j(\vartheta-1/2)}
 \le C'\Lambda^{d-1}m^\vartheta .
\]
Using $\E|\xi_i|\le1$ and~\eqref{eq:counts} on the strip gives
\begin{equation}\label{eq:mean}
 \E_\xi Y_0\le C \Lambda^{d-1}m^\vartheta
           + C (1+\Lambda^2)\Lambda^{d-1}m^\iota .
\end{equation}
The ratio of the second term to $\Lambda^{d-1}m^\vartheta$ is at most
$C(1+\Lambda^2)m^{-2/d}$, which tends to zero for fixed $\Lambda$.

Clipping ensures that $Y_I$ is $B_\Lambda\sqrt{N_I}$-Lipschitz in the
corresponding Gaussian coordinates. As the sets in \eqref{eq:majorant}
are disjoint, Cauchy--Schwarz gives
$\Lip_\xi(Y_0)\le B_\Lambda\sqrt{N_D}\le C \Lambda^2\sqrt{\Lambda^{d-1}m}$.
Gaussian concentration at deviation $\Lambda^{d-1}m^\vartheta$ gives failure
probability at most
\[
 \exp\left\{-\frac{c(\Lambda^{d-1}m^\vartheta)^2}{\Lambda^4 \Lambda^{d-1}m}\right\}
 =\exp(-c \Lambda^{d-5}m^\iota).
\]
For fixed $\Lambda$ take $m$ large enough that $(1+\Lambda^2)m^{-2/d}\le1$.
Combining~\eqref{eq:majorant} and~\eqref{eq:mean} with the last
tail bound gives~\eqref{eq:cost} conditionally. Adding the
probability of failure in Lemma~\ref{lem:anchor} proves the
unconditional assertion.
\end{proof}

\subsection[Proof of Lemma~\ref*{lem:gain}]%
  {Proof of Lemma~\ref{lem:gain}}\label{sec:gainproof}

\begin{proof}
Set $r=(\Lambda/m)^{2/d}$, so $r\le1$ for large $m$. For $w\in A$ let
\[
 E_w=\{Q_w\le r\},\qquad E_w^-=\{Q_w\le r/2\},\qquad
 b_w=(r-Q_w)_+ .
\]
By the formula for $Q_w$ in Section~\ref{sec:face} the semiaxes of $E_w$ are $\sqrt r/\Lambda$ and
$\sqrt{r/a}$ in each of the other directions. If $\omega_d$ is
the volume of the unit Euclidean ball, then
\begin{equation}\label{eq:volume}
 |E_w|=\frac{\omega_d r^{d/2}}{\Lambda a^{(d-1)/2}}
       =\frac{\omega_d}{a^{(d-1)/2}m},\qquad
 |E_w^-|=2^{-d/2}|E_w|.
\end{equation}

For fixed $\Lambda$ take $m$ large so that each semiaxis is at most one
twelfth of the corresponding side length of $A$. A grid with spacings
three times the respective semiaxes and margins of two semiaxes gives
a set $\mathcal Z$ of at least $c \Lambda^{d-1}m$ centers with disjoint
ellipsoids in the interior of $A$. Indeed, $|A|=(2\varepsilon_0 \Lambda)^{d-1}/4$
and the product of the semiaxes is $1/(a^{(d-1)/2}m)$.

For any subset $S\subseteq\mathcal Z$ define
\[
 p_S=\max\{p,\max_{w\in S}(T_w+r)\},\qquad p_\varnothing=p .
\]
We have the exact identity on the entire rescaled domain
\[ p_S=p+\sum_{w\in S}b_w .\]
On $A$ it holds by disjointness and $p=Q$. If $z\notin A$ and $w\in S$,
let $w_*=w+\theta(z-w)$ with $\theta=\sqrt{r/Q_w(z)}\in(0,1)$.
Then $w_*\in E_w\subset A$, and
\[
 T_{w_*}(z)-T_w(z)=Q_w(z)-Q_{w_*}(z)
  =\{1-(1-\theta)^2\}Q_w(z)=(2/\theta-1)r\ge r.
\]
Thus even the raised tangent lies below $p$ outside $A$.

Condition only on $N_D=N$ with $m|D|/2\le N\le 2m|D|$.
The complementary count event has probability at most
$C\exp(-c \Lambda^{d-1}m)$. Inside $D$ the $N$ observations are independent
uniform points with independent standard Gaussian marks. Select $w$
when exactly one observation falls in $E_w$, that observation belongs
to $E_w^-$, and its mark is at least one. The conditional probability is
\[
 N\frac{|E_w^-|}{|D|}
 \left(1-\frac{|E_w|}{|D|}\right)^{N-1}\PP\{\xi_1\ge1\}\ge c>0
\]
by \eqref{eq:volume}. In fact, for $p_E=|E_w|/|D|$ we have
$c\le Np_E\le C$, $p_E\le1/2$ for large $m$, and
$(1-p_E)^{N-1}\ge\exp(-2Np_E)$. All these bounds are independent
of $\Lambda$. Thus the expected number selected is at least
$c \Lambda^{d-1}m$. Replacing one marked observation changes this number by
at most two because the ellipsoids are disjoint. Put $\mu_N=\E[|S|\mid N_D=N]$.
By the bounded differences inequality,
\[
 \PP\{|S|<\mu_N/2\mid N_D=N\}
 \le \exp\{-\mu_N^2/(8N)\}\le\exp(-c' \Lambda^{d-1}m).
\]
On the complementary event $|S|\ge c''\Lambda^{d-1}m$ and each selected
center contributes at least $r/2$.
Now $mr=\Lambda^{2/d}m^\vartheta$, proving \eqref{eq:gain}. This argument
does not condition on the finer design counts used in Lemma~\ref{lem:cost}.
Adding the failure probability of the count bound completes the proof.
\end{proof}

\begin{remark}\label{rem:lip}
The same lower bound \eqref{eq:strip} holds if one fits over
$\{g\in\F:\Lip(g)\le G\}$ and the truth satisfies the assumptions
of Theorem~\ref{thm:local} and $\Lip(f)\le G-\eta$ for some $\eta>0$.
Indeed each added plane in \eqref{eq:modified}, raised or unraised,
has physical slope
\[
 \nabla f(x_0)+h_0\big(2\Lambda^2(w_1-1),2aw'\big).
\]
Its norm is at most $G-\eta+Ch_0(\Lambda^2+\Lambda)\le G$ for sufficiently large
$n$ depending also on $\eta$, since $\Lambda$ is fixed first. Taking suprema and maxima preserves
this Lipschitz bound, so the same competitor is feasible.
\end{remark}


\subsection[Proof of Lemma~\ref*{lem:layers}]%
  {Proof of Lemma~\ref{lem:layers}}\label{sec:layersproof}

\begin{proof}
Recall $s_j=2^{-j}$ and the positive numbers $b_j$ defined
in~\eqref{eq:layer-weights}. Since
$2^{-1/2}b_j\le b_{j+1}\le 2^{1/2}b_j$, we have
\begin{equation}\label{eq:layer-series}
 \sum_{i=1}^j\frac{b_i}{s_i}\le C\frac{b_j}{s_j},\qquad
 \sum_{i\ge j}s_i^2 b_i\le C s_j^2 b_j .
\end{equation}
Indeed, starting at $j$ and summing backwards in the first
sum and forwards in the second gives ratios at most $2^{-1/2}$
and $2^{-3/2}$, respectively. These bounds and
\eqref{eq:layer-budget} are uniform in $N$ and $\omega$.

Choose $\varphi\in C_c^\infty((0,1)^d)$ whose Hessian is
nonscalar at some point, for example $x_1^2$ times a smooth
cutoff equal to one near the center. Extend $\varphi$ by zero.
Tile $A_0$ by cubes $Q=z_Q+s_j[0,1]^d$ with disjoint interiors.
For a subset $\mathcal A_j$ of these cubes and a single sign
$\sigma_j\in\{-1,1\}$ for the level, put
\[
 B_j(x)=s_j^2 b_j\sum_{Q\in\mathcal A_j}
 \varphi\left(\frac{x-z_Q}{s_j}\right),\qquad
 H_j=\sigma_j D^2 B_j,\qquad
 g_j=q+a\sum_{i=1}^j\sigma_i B_i .
\]
Here $a>0$ will be fixed below. We use the Frobenius norm for
matrices. By disjointness within each level,
$\|D^\ell B_j\|_\infty\le C b_j s_j^{2-\ell}$ for
$0\le\ell\le3$. Each $H_j$ integrates to zero on every cube
at level $j$, since the bump is compactly supported in its interior.
For $i<j$ subtract the value of $H_i$ at the center of each such
cube. This gives
\[
 \left|\int_\Omega H_i:H_j\,\dd x\right|
 \le C s_j\|D H_i\|_\infty\int_\Omega |H_j|\,\dd x
 \le C 2^{i-j} b_i b_j .
\]
Expanding the square, using $2b_i b_j\le b_i^2+b_j^2$ and
summing the geometric series, we obtain
\begin{equation}\label{eq:layer-orthogonality}
 \int_\Omega\left|\sum_{i\in I}H_i\right|^2\,\dd x
 \le C\sum_{i\in I}b_i^2
\end{equation}
for every finite set $I$, for any choices of cubes and signs.

To obtain a uniform bound, group the levels into consecutive sets
\[
 I_m=\{i\ge1:2^{-m-1}<\omega(s_i)\le2^{-m}\},\qquad m\ge0 .
\]
Every level belongs to one such set since $\rho(s_i)\ge s_i$,
and each set is finite by continuity at zero. At a level
$j\in I_m$, the earlier choices determine
$T_j=\sum_{i\in I_m,\,i<j}H_i$. Include $Q$ in $\mathcal A_j$
if and only if
\[
 \sup_{x\in Q}|T_j(x)|\le D\,2^{-m}.
\]
To see how much volume is retained, apply
\eqref{eq:layer-orthogonality} and~\eqref{eq:layer-budget} at
the first index of $I_m$ to get $\int_\Omega |T_j|^2\,\dd x
\le C2^{-2m}$. On each cube $Q$ at this level,
\[
 \sup_{x,y\in Q}|T_j(x)-T_j(y)|
 \le C s_j\sum_{i<j}\frac{b_i}{s_i}\le C b_j\le C'2^{-m}
\]
by~\eqref{eq:layer-series} and~\eqref{eq:layer-budget}.
Thus $|T_j|>(D-C')2^{-m}$ throughout each excluded cube.
The total excluded volume is at most $C/(D-C')^2$. Fixing
$D>C'$ sufficiently large depending only on $d$ gives
\begin{equation}\label{eq:layer-volume}
 s_j^d\#\mathcal A_j\ge |A_0|/2
\end{equation}
at every level.

On included cubes $|T_j+H_j|\le (D+C)2^{-m}$, and the sum is
unchanged on excluded cubes. Induction from the start of $I_m$
therefore gives this bound for every partial sum in $I_m$
starting at its first index. Differences of two such sums
are bounded by $2(D+C)2^{-m}$. If $j\in I_m$, summing this
bound over all groups from $m$ onwards gives
\begin{equation}\label{eq:layer-supremum}
 \sup_{k\ge j}\left\|\sum_{i=j}^k H_i\right\|_\infty
 \le C2^{-m}\le C'\omega(s_j).
\end{equation}
The construction of $\mathcal A_j$ uses only signs at earlier
levels, and both~\eqref{eq:layer-volume} and~\eqref{eq:layer-supremum}
hold for any sequence of signs.

The bounds on $B_i$ and $D B_i$, together
with~\eqref{eq:layer-supremum}, imply uniform convergence of
$g_j$ and its derivatives through order two. The limit $f$ is
$C^2$ and equals $q$ off $A_0$. For $s_{j+1}<t\le s_j$,
\eqref{eq:layer-series} controls the oscillation of the Hessian
through level $j$, and~\eqref{eq:layer-supremum} controls the
remaining levels. Thus
\[
 \omega_f(t)\le Ca\left(t\sum_{i\le j}\frac{b_i}{s_i}
                 +\omega(s_{j+1})\right)
 \le C'a\omega(s_j)\le C'\sqrt2 a\omega(t),
\]
where the last inequality follows from
$\rho(t)\ge(t/s_j)\rho(s_j)$. For $1/2<t\le1$, use
\eqref{eq:layer-supremum} at $j=1$ and $\omega(t)\ge1/\sqrt2$.
For all $g_j$ and $f$ the uniform distance to $q$ is at most
$Ca$, and that of their Hessians to $2a_0I$ is at most $Ca$.
Since $0\le q\le1/8$, for $a\le1$ sufficiently small depending
only on $d,K$ all functions are in $\F_{a_0,3a_0}$ and
$\omega_f\le K\omega$. Moreover,
\[
 \max_{0\le k\le j}\Lip(D^2g_k)
 \le Ca\sum_{i\le j}b_i/s_i,\qquad
 \|f-g_{j-1}\|_\infty\le Ca\sum_{i\ge j}s_i^2 b_i .
\]
This proves~\eqref{eq:layer-deriv} by~\eqref{eq:layer-series}.

We now choose the signs. At the start of level $j$, $B_j$ is
determined. Write $J=D^2 B_j$ and $c_0=2a_0$. Differentiating
$F(B)=\gamma(\det B)^{1/d}$ twice at $c_0 I$ gives
\[
 -D^2F(c_0 I)[J,J]=\frac{\gamma}{c_0 d}
      \left(|J|^2-\frac{(\tr J)^2}{d}\right).
\]
The expression in parentheses is the squared distance from $J$
to the scalar matrices. By~\eqref{eq:layer-volume},
\begin{align*}
 &\int_\Omega\left(|J|^2-\frac{(\tr J)^2}{d}\right)\dd x\\
 =& s_j^d\#\mathcal A_j\, b_j^2
    \int_{(0,1)^d}\left(|D^2\varphi|^2-
                  \frac{(\Delta\varphi)^2}{d}\right)\dd x
 \ge c b_j^2 .
\end{align*}
Indeed, the last integrand is positive on a nonempty open set.
For $|u|\le1$, $D^2g_{j-1}+uaJ$ is within $Ca$ of $c_0 I$
uniformly in $j$, and $\int_\Omega |J|^2\,\dd x\le C b_j^2$.
By continuity of $D^2F$ we can fix $a>0$ sufficiently small,
depending only on $d,K$, so that
\[
 -\int_\Omega D^2F(D^2g_{j-1}+uaJ)[J,J]\,\dd x
 \ge 2c_1 b_j^2,\qquad |u|\le1 .
\]
Choose $\sigma_j$ to make
$\sigma_j\int_\Omega DF(D^2g_{j-1}):J\,\dd x\le0$,
taking $+1$ in case of equality. Taylor's formula along the
segment from $D^2g_{j-1}$ to $D^2g_j$ now gives
$\gamma D_{g_j}\le\gamma D_{g_{j-1}}-c_1a^2b_j^2$.
This proves~\eqref{eq:layer-drop} with a constant independent
of $N$ and $\omega$.
\end{proof}

\subsection[Proof of Lemma~\ref*{lem:interior-transfer}]%
  {Proof of Lemma~\ref{lem:interior-transfer}}\label{sec:interiortransferproof}

\begin{proof}
The restrictions of functions in $\F$ to $A_0$ are uniformly
Lipschitz. Indeed, at each point of $A_0$ any supporting slope
has norm at most eight by evaluating its plane at distance
$1/4$ in the slope direction. The restrictions are separable
in the uniform norm. Multiplication by $w$ preserves separability,
so the supremum is measurable.

Let $\varepsilon_i$ be independent uniform signs independent of
the design. Symmetrization gives
\[
 \E\sup_{v\in\F}|(P_n-P)[(v-f)w]|
 \le \frac2n\E\sup_{v\in\F}\left|
 \sum_{i:X_i\in A_0}\varepsilon_i w(X_i)(v-f)(X_i)\right|.
\]
Condition on the design and put $m=\#\{i:X_i\in A_0\}$.
The sum vanishes if $m=0$ or $\|w\|_\infty=0$.
Otherwise introduce independent signs with conditional means
$w(X_i)/\|w\|_\infty$, independent of the $\varepsilon_i$.
By Jensen's inequality we can replace these means by the signs
inside the expected supremum for an upper bound. Their products
with $\varepsilon_i$ are again independent uniform signs.
A second application of Jensen's inequality, conditioning on
the signs of independent standard Gaussians $G_i$, gives
\[
 \E_\varepsilon\sup_{v\in\F}\left|
 \sum_{i:X_i\in A_0}\varepsilon_i w(X_i)(v-f)(X_i)\right|
 \le \frac{\|w\|_\infty}{\E|G_1|}
 \E_G\sup_{v\in\F}\left|
 \sum_{i:X_i\in A_0}G_i(v-f)(X_i)\right|.
\]
Map $A_0$ to the unit cube by $x\mapsto 2x-(1/2,\ldots,1/2)$.
In these coordinates $v/4$ is convex, bounded by one and
Lipschitz with constant at most one, and $-f/4$ is a fixed
offset of absolute value at most one. Lemma~\ref{lem:width}
bounds the expected Gaussian supremum by $C_d m^{1-2/d}$.
Since $m\le n$ and $n^{-2/d}=h^4$, the result follows.
\end{proof}

\section{Preliminary Technical Lemmas}\label{app:local}

\subsection{A Measurable Least Squares Fit}\label{sec:measurable}

The vector of fitted values at the observations is almost surely
unique. We show that a least squares fit can be chosen to be jointly
measurable in the data and the evaluation point.

\begin{proof}
The design lies in the open cube almost surely. For an integer $k\ge2$
restrict attention to the closed set of designs satisfying
$\min_i\dist(X_i,\partial\Omega)\ge1/k$. On this set
a vector $z\in[-1,1]^n$ is feasible if and only if there are slopes
$p_i$ with $|p_i|\le 2k$ such that
\[
 z_i+p_i^\top(X_j-X_i)\le z_j,\qquad
 z_i+p_i^\top(v-X_i)\le1
\]
for all $i,j$ and all cube vertices $v$. Necessity follows by taking
supporting planes and evaluating them in their slope directions at
distance $1/k$. For sufficiency take the maximum of these planes
and $-1$. In fact the value of each plane at any
point of the cube is a convex combination of its values at the
vertices. The maximum is bounded by one and equals $z_i$ at $X_i$.
The feasible vectors form a compact convex set, so minimizing
the squared loss gives a unique vector $z$. It is measurable in the
data. In fact, the minimum over any closed restriction on $z$, with
value $+\infty$ for the empty set, is lower semicontinuous by
compactness of the variables $(z,p_1,\ldots,p_n)$ and closedness of
the constraints. Equality with the unrestricted minimum tests
membership of the unique minimizer in the restriction. We may use
the first integer $k$ with the required distances.

Adjoin the cube vertices to the design and assign them height one.
Writing $(x_i',z_i')$ for this augmented list, define the fitted
value at $x$ by
\[
 \min\left\{\sum_i\lambda_i z_i'\ \middle|\
       \lambda_i\ge0,\quad \sum_i\lambda_i=1,\quad
       \sum_i\lambda_i x_i'=x\right\}.
\]
The minimum is a Borel function of the augmented list and $x$ by the
same compactness argument. Its values are in $[-1,1]$, and taking
convex combinations of feasible weights proves convexity in $x$.
At $x=X_i$, putting all mass at $X_i$ gives an upper bound $z_i$.
Conversely, Jensen's inequality for the feasible maximum of planes
constructed above gives a lower bound $z_i$ for every choice of weights. This gives a jointly
measurable fit on a full probability event. We can assign the zero
function on the exceptional set.
\end{proof}

\subsection{Gaussian Sums and Local Bounds for Convex Functions}
\label{sec:boxes}

We use two estimates in both the lower and upper bounds.
On the unit cube, the supremum norm entropy of convex functions
with absolute value and Lipschitz constant at most $A$ is at most
$C_d(A/\eps)^{d/2}$ for $0<\eps\le A$ by
\citet[Theorem~3.2]{gs}.
Here entropy denotes the logarithm of the covering number. We may
take net points in the class by doubling the mesh. Recall that
$\vartheta=1-2/d>1/2$.

\begin{lemma}\label{lem:width}
On any $N\ge1$ fixed points of a unit cube, the expected supremum
of the absolute unnormalized Gaussian sum over convex functions bounded
by one with Lipschitz constant at most one is at most $C N^\vartheta$.
The same estimate holds for any class containing zero, with envelope
one and entropy $\le C\eps^{-d/2}$. The probability of exceeding
$C' N^\vartheta$ is at most $2\exp(-c N^{2\vartheta-1})$ for a sufficiently
large $C'$. A class with a common fixed offset of size at most one
satisfies the same bounds up to constants.
\end{lemma}

\begin{proof}
Let $\mathcal H$ be the class, scaled to have envelope one.
We may add zero and increase the entropy constant. For
$r_j=2^{-j}$ let $\pi_j$ map each $g$ to a point of an $r_j$-net
in $\mathcal H$ within distance $r_j$, and take $\pi_0g=0$.
Choose $J=\lceil (2/d)\log_2 N\rceil$. Writing
$S(g)=\sum_i\xi_i g(x_i)$, we have
\[
 \sup_g |S(g)|\le
 \sum_{j=1}^J\max_g|S(\pi_jg-\pi_{j-1}g)|
             +r_J\sum_{i=1}^N|\xi_i|.
\]
At level $j$ there are at most $\exp(Cr_j^{-d/2})$ pairs.
The standard deviations are bounded by $3r_j\sqrt N$.
Using $\E\max_{k\le m}|G_k|\le\sigma\sqrt{2\log(2m)}$
for centered Gaussian variables of variances at most $\sigma^2$
gives
\begin{align*}
 \E\sup_g |S(g)|
 &\leq C\sqrt N\sum_{j=1}^J r_j^{1-d/4}+CNr_J\\
 &\leq C'\{\sqrt N r_J^{1-d/4}+Nr_J\}\leq C''N^\vartheta .
\end{align*}
We used $d>4$ and $r_J\asymp N^{-2/d}$. A common deterministic
offset of size at most one adds at most $\sqrt N$ in expectation.
For the supremum as a function of the Gaussian vector, the
Lipschitz constant is bounded by $\sup_g(\sum_i g(x_i)^2)^{1/2}
\le2\sqrt N$ including this offset. The Gaussian concentration
inequality at deviation $N^\vartheta$ yields the stated tail bound.
For separability it suffices to take the union of the finite nets.
\end{proof}

We also use an estimate which converts a small integrated squared
error into a pointwise bound for a convex function. It applies on a
rectangle of arbitrary aspect ratio. Write $kI$ for the concentric
dilation of $I$ by $k$ and $\|a\|_{\infty,I}=\sup_{x\in I}|a(x)|$.

\begin{lemma}\label{lem:local}
Let $I$ be an axis-aligned rectangle of diameter at most $C_d r$
whose concentric double $2I$ lies in the domain. Suppose $f$ has
an $M_0$-Lipschitz gradient on $2I$ and let $\ell_I$ be its affine
tangent at the center of $I$. Map $I$ onto $[-1,1]^d$ by a diagonal
affine change of variables. In these coordinates take the cubes
of supremum radius $1/32$ about zero and each of the vertices of
$[-7/4,7/4]^d$. Suppose a finite positive measure $\nu$ on $2I$
satisfies $\nu(S)\ge c|I|$ for each such cube $S$, with masses and
volumes taken in the original coordinates. Then for every convex
$g=f+e$ on $2I$,
\begin{equation}\label{eq:local}
 \|g-\ell_I\|_{\infty,(3/2)I}
 +\Lip_I(g-\ell_I)
 \le C\left[r^2+
 \left(\frac{\int_{2I} e^2\,\dd\nu}{|I|}\right)^{1/2}\right].
\end{equation}
The Lipschitz constant is in the normalized coordinates. For a
cube of side $r$, every subgradient of $g-\ell_I$ on $I$ in the
original coordinates is bounded in norm by the right side
of~\eqref{eq:local} times $2/r$. The constant $C$ depends only on
$d,C_d,M_0$ and $c$.
\end{lemma}

\begin{proof}
In each of the specified cubes $S$ we can choose
$x_S$ in $S$ with
\[
 |e(x_S)|^2\le\frac{2}{\nu(S)}\int_S e^2\,\dd\nu
 \le \frac{2}{c|I|}\int_{2I}e^2\,\dd\nu .
\]
Also $f-\ell_I$ is bounded by $C r^2$ on $2I$. Thus
$H_0=\max_S|(g-\ell_I)(x_S)|$ is bounded by the right side
of~\eqref{eq:local}. Convexity bounds $g-\ell_I$ above by $H_0$
on $[-27/16,27/16]^d$. The chosen corner points have support function
at least $(7/4-1/32)\|w\|_1$ in every direction $w$, so their convex
hull contains that cube. Let $x_c$ be the chosen central point. For $x\in[-3/2,3/2]^d$,
$\|2x_c-x\|_\infty\le 3/2+1/16<27/16$. With $a=g-\ell_I$,
\[
 a(x)\ge 2a(x_c)-a(2x_c-x)\ge-3H_0 .
\]
For any unit vector $u$ and $x\in[-1,1]^d$, the points $x\pm u/2$
are in $[-3/2,3/2]^d$, so every subgradient of $a$ at $x$ has
norm at most $8H_0$. This proves the Lipschitz bound. On a cube
of side $r$ the change back to the original coordinates multiplies
the subgradient bound by $2/r$.
\end{proof}

Lebesgue measure satisfies the mass condition in Lemma~\ref{lem:local}
with a constant depending only on $d$. For point masses of size $1/m$
it suffices to have at least $cm|I|$ points in each small cube.
In particular, for $\nu=P_n$ we take $m=n$.

\subsection{A Partition Near the Faces}

For the rest of this appendix let $f\in\F_{\mu,M_0}$. Recall $h=n^{-1/(2d)}$ and $b=h^4$.
Take a regular grid of cubes $B$ of side $r$, with $1/r$ an integer.
Write $B^+=3B\cap\Omega$, and set
\[
 m=nr^d,\qquad
 D_B(e)^2=\frac{P_n(e^2\ind_{B^+})}{r^{d+4}}.
\]
An interior cube admits \eqref{eq:local} directly. A cube touching
a face has to be subdivided to keep each doubled rectangle in
$\Omega$. We will use $r\asymp h$ to bound the noise and a smaller
grid size to compare the empirical and population losses. Fix $4/d<\beta'<\beta<1$. In each coordinate touching a face,
subdivide the interval into distances $[2^{-j-1}r,2^{-j}r]$ from the
face, $j\ge0$. Keep every other coordinate intact. For a resulting
rectangle $I$ let $\theta=|I|/r^d$. Keep rectangles with
$\theta\ge m^{-\beta}$. Their doubles lie in $B^+$ and have bounded
overlap over all $B$. In a face coordinate the doubled intervals have
endpoints $2^{-j}r/4$ and $5\cdot 2^{-j}r/4$, which gives this overlap.
In the other coordinates the claim follows from the regular grid.
For any $\iota>0$, $\sum_{I\subseteq B}\theta^\iota\le C_{d,\iota}$,
including the discarded rectangles. Thus the discarded set $E_r$
satisfies
\begin{equation}\label{eq:discard}
 |E_r|\le C r m^{-\beta'}.
\end{equation}
Indeed, sum $\theta\le m^{-\beta'}\theta^{1-\beta'/\beta}$ on
discarded cells and use that only $O(r^{1-d})$ grid cubes touch a face.

\begin{lemma}\label{lem:grid}
For $r\asymp h$, $|E_r|=o(h^5)$ and, outside an event of probability
$O(n^{-4})$, the count conditions of Lemma~\ref{lem:local} hold on
all retained rectangles. For $n$ sufficiently large the constant $C$ below can be chosen
independently of the fixed ratio bounds for $r/h$. On the same event
every $B$ and every finite convex $g=f+e$ on $\Omega$ satisfy
\begin{equation}\label{eq:noise}
 |Z_{B\setminus E_r}(e)|\le C b r^d(1+D_B(e)),\qquad
 P_n B\le C r^d.
\end{equation}

For any measurable data-dependent $g=f+e\in\F$,
\begin{equation}\label{eq:popall}
 \E Pe^2\le C\E P_ne^2+C n^{-4/(d+3)}.
\end{equation}
\end{lemma}

\begin{proof}
Write $N_I$ for the design count in $I$.
For the noise grid $m\asymp\sqrt n$, so \eqref{eq:discard} and
$\beta'>4/d$ give $|E_r|=o(h^5)$. Each retained rectangle has expected count $m\theta\ge m^{1-\beta}$,
a positive power of $n$ up to a constant. The small cubes in Lemma~\ref{lem:local} have means at least
$c_d m\theta$. Each retained rectangle has volume at least
$r^dm^{-\beta}$, so a union bound over the rectangles, their small
cubes and the grid gives a failure probability at most
\[
 C r^{-d}m^\beta\exp(-c m^{1-\beta})=O(n^{-4})
\]
for the count conditions of Lemma~\ref{lem:local}, $N_I\le Cm\theta$ and
$P_n B\le C r^d$.
For an interior $B$ the rectangle is $B$ itself. Except on an event
of the stated size we may also require $N_I\ge c m\theta$.

On each $I$ the normalized convex function $g-\ell_I$ has bound
$C r^2(1+D_B(e)/\sqrt\theta)$ by \eqref{eq:local}, since
$P_n(e^2\ind_{2I})/|I|\le r^4 D_B(e)^2/\theta$. Divide by this bound
and use the unit class in Lemma~\ref{lem:width}, conditionally on the design.
The fixed $f-\ell_I$ is bounded by $Cr^2$, so its sum satisfies
the same estimate. By the tail bound in Lemma~\ref{lem:width}, the
conditional failure probability over all retained rectangles is at most
\[
 C r^{-d}m^\beta\exp\{-c m^{(1-\beta)(2\vartheta-1)}\}=O(n^{-4}).
\]
Thus simultaneously on the retained rectangles,
\[
 |Z_I(e)|\le C\frac{r^2}{n}
 (1+D_B(e)/\sqrt\theta)(m\theta)^\vartheta
 \le C b r^d(1+D_B(e))\theta^{\vartheta-1/2}.
\]
Here $r^2 m^\vartheta/n=b r^d$ exactly. The event concerns the entire unit class, so the normalizing factor may
depend on $e$. Summability gives \eqref{eq:noise}.

For \eqref{eq:popall}, take $r=1/\lceil n^{1/(d+3)}\rceil$, so
$m=nr^d\asymp r^{-3}$. Use all dyadic rectangles. For each
rectangle of relative volume $\theta$, the probability that one of
the local count conditions fails is at most $C e^{-c m\theta}$
by the binomial lower tail. If $E_I$ denotes this failure event, then pointwise
\[
 \int_I e^2\,\dd P
 \le Cr^4|I|+CP_n(e^2\ind_{2I})+4|I|\ind_{E_I}.
\]
In fact, on $E_I^c$ this follows by squaring~\eqref{eq:local}
and using $\sup_{2I}|f-\ell_I|\le Cr^2$. On $E_I$ use $|e|\le2$.
This argument needs no independence between $e$ and the counts. Summing by bounded overlap and taking expectations gives
\[
 \E Pe^2\le C\E P_ne^2+C r^4+
 C\sum_{B}\sum_{I\subseteq B}|I|e^{-c m\theta}.
\]
The interior contribution is at most $C e^{-cm}$. For a cube
touching exactly one face, put $\theta_j=2^{-j-1}$. For $\theta_j<1/m$ the sum of $\theta_j$ is at most $2/m$.
On the remaining indices, $e^{-cm\theta_j}\le C/(m\theta_j)^2$,
so
\[
 \sum_{\theta_j\ge1/m}\theta_j e^{-cm\theta_j}
 \le \frac{C}{m^2}\sum_{\theta_j\ge1/m}2^{j+1}\le\frac{C'}m.
\]
These cubes together
contribute at most $C r/m$. Cubes touching at least two faces have total volume
$O_d(r^2)$. On each, $e^{-c m\theta}\le C(m\theta)^{-2/3}$ and
$\sum\theta^{1/3}\le C$, so their total cost is $O_d(r^2m^{-2/3})$.
Since $m\asymp r^{-3}$, all these costs are $O_d(r^4)$.
\end{proof}

\subsection{A Weighted Gaussian Sum}

\begin{lemma}\label{lem:weighted}
For a deterministic bounded measurable weight $a$ and a regular partition into
cubes $B$ of side $r\asymp h$,
\begin{equation}\label{eq:weighted}
 \E\sup_{v\in\V}|Z(av)|\le C b\sum_B |B|\sup_B|a|.
\end{equation}
Here $C$ may also depend on the bounds for $r/h$.
\end{lemma}
\begin{proof}
On each cube subtract the tangent of $f$ at the center from $f+v$
and $f$, rescale lengths by $r$ and divide values by $h^2$.
In these coordinates the two convex functions have absolute
value at most $C(r^2+A_{\rm v}h^2)/h^2$ and Lipschitz constant at most
$Cr(r+A_{\rm v}h)/h^2$. Both bounds are constant for the indicated ratios.
Multiplication by a fixed weight bounded by one preserves the
entropy bound. Apply Lemma~\ref{lem:width} conditionally and use
$\E N_B^\vartheta\le(nr^d)^\vartheta$. The sum of the expected bounds
over the grid is at most
\[
 \frac{Ch^2}{n}\sum_B(\sup_B|a|)(nr^d)^\vartheta
 \le C b\sum_B |B|\sup_B|a|,
\]
because $r\asymp h$ and $d\vartheta=d-2$.
\end{proof}

\section[Technical Lemmas for Appendices~\ref*{sec:boxproof} and~\ref*{sec:costproof}]%
  {Technical Lemmas for Appendices~\ref{sec:boxproof} and~\ref{sec:costproof}}\label{app:face}

We work under the local assumptions preceding~\eqref{eq:facegap}, including that inequality, and
use the notation of Section~\ref{sec:face}. Unless subscripted,
constants depend only on $d,M_0,\Delta,R,\tau$.

\subsection{Choice of the Centers}

Under strong convexity we can center the boxes at regularly spaced
points on the face. Under \eqref{eq:facegap} we need to find enough
points at which the restriction admits a quadratic lower bound.

\begin{lemma}\label{lem:centers}
There exist $\lambda,r_0>0$ depending only on $M_0,\Delta,R$ such that,
for every sufficiently small $s>0$, one can find at least $c s^{1-d}$
points $y_0$ in $\gU$, mutually separated by $s$ in supremum norm and
at distance at least $r_0$ from $\partial \gU$, satisfying
\begin{equation}\label{eq:support}
 \varphi(y)\ge\varphi(y_0)+\ip{\nabla\varphi(y_0)}{y-y_0}
                  +\lambda |y-y_0|^2,\qquad y\in \gU .
\end{equation}
\end{lemma}
\begin{proof}
Take $\lambda=\Delta/(4R^2)$. For each $p\in\R^{d-1}$ with
$|p|\le\Delta/(4R)$, minimize on $\gU$ the function
\[
 \varphi(y)-\varphi(y_*)-\ip{\nabla\varphi(y_*)+p}{y-y_*}
                  -\lambda |y-y_*|^2 .
\]
It vanishes at $y_*$ and is at least $\Delta/2$ on the sphere.
Its gradient norm is at most $M_0 R+\Delta/(4R)+2\lambda R$, so each
minimizer $y_0$ is a uniformly positive distance $r_0$ from the sphere.
Stationarity gives
\[
 p=\nabla\varphi(y_0)-\nabla\varphi(y_*)-2\lambda(y_0-y_*).
\]
Substituting this identity into the minimizing inequality gives
\begin{align*}
 \varphi(y)-\varphi(y_0)
 &\geq\ip{\nabla\varphi(y_*)+p}{y-y_0}
             +\lambda(|y-y_*|^2-|y_0-y_*|^2)\\
 &=\ip{\nabla\varphi(y_0)}{y-y_0}+\lambda|y-y_0|^2 .
\end{align*}
The expression for $p$ is $(M_0+2\lambda)$-Lipschitz as a
function of $y_0$. A grid inside the slope ball with Euclidean spacing
$\sqrt{d-1}(M_0+2\lambda)s$ therefore supplies the claimed centers, with
any one minimizer chosen per slope.
\end{proof}

Fix $a=\lambda/4$ and $K\ge2$ with $aK^2\ge4$.
Fix a sufficiently large $\Lambda\ge1$ and any $\kappa>0$. The threshold
on $n$ may depend on both. Unless otherwise indicated, $c,C$ are
independent of $\Lambda,\kappa,n$ and the center of the box. Write
\[
 h_0=\kappa n^{-1/(2d)},\qquad m=nh_0^d=\kappa^d\sqrt n,\qquad
 \vartheta=1-2/d,\qquad \iota=2\vartheta-1=1-4/d>0.
\]
Take a center from Lemma~\ref{lem:centers} and the boxes $B,D$
in Lemma~\ref{lem:box}. For fixed $\Lambda,\kappa$ and large $n$,
$4h_0\le\tau$ and $2K\Lambda h_0\sqrt{d-1}\le r_0/2$. Thus
$B_{h_0}\subseteq[0,\tau]\times \gU$. As in Section~\ref{sec:face},
$\tilde f$ and $v$ are obtained by subtracting the tangent of $f$ at
$x_0$ from $f$ and $g$, respectively, and rescaling.
Both functions are convex on the entire rescaled domain. On $B$,
$\Lip(\nabla \tilde f)\le M_0$ since
$\nabla \tilde f(z)=h_0^{-1}(\nabla f(x_0+h_0z)-\nabla f(x_0))$.

On $D$ we have
\begin{equation}\label{eq:face-expansion}
 2a|y|^2-C\ \le\ \tilde f(u,y)\ \le\ \tfrac{M_0}2(u^2+|y|^2).
\end{equation}
The upper bound follows from $\tilde f(0)=0$, $\nabla \tilde f(0)=0$ and smoothness.
By \eqref{eq:support}, $\tilde f(0,y)\ge\lambda|y|^2$.
Also $|\partial_u \tilde f(0,y)|\le M_0|y|$. Convexity along the normal gives
\[
 \tilde f(u,y)\ge \tilde f(0,y)+u\,\partial_u \tilde f(0,y)
 \ge\lambda|y|^2-M_0|y|\ge\tfrac\lambda2|y|^2-\frac{M_0^2}{2\lambda}.
\]
This is the only lower curvature estimate on the truth used below.

We will increase the fit near $(0,y_0)$, so we also need a bound
away from one. Set $r_1=r_0/2$ with $r_0$ from Lemma~\ref{lem:centers}.
Evaluate \eqref{eq:support} at $y=y_0\pm r_1 e_1$ and average. Since $\varphi\le1$,
$\varphi(y_0)\le1-\lambda r_1^2$. For all $z\in D$ and large $n$,
$y_0+2h_0y\in \gU$ and $h_0u\le1/2$. Convexity first along the face and
then along the normal gives
\begin{align*}
 \varphi(y_0+h_0y)
 &\leq\{\varphi(y_0)+\varphi(y_0+2h_0y)\}/2\leq1-\lambda r_1^2/2,\\
 f(x_0+h_0z)&\leq(1-h_0u)\varphi(y_0+h_0y)+h_0u .
\end{align*}
In particular,
\begin{equation}\label{eq:slack}
 f(x_0+h_0z)\le 1-\lambda r_1^2/4 \qquad(z\in D).
\end{equation}
This bound will ensure that the modified fit still takes values in $[-1,1]$.

\subsection{Uniform Bounds on the Candidate Fits}

We need the following estimates for the rectangles used in the
proof of Lemma~\ref{lem:cost}. Divide each tangential side of $D$
into equal intervals of length in $[1/2,1]$. In the normal direction
take $[\rho/2,\rho]$ for $\rho=2^{-j}$, $0\le j<k$, where
$k=\lceil(4/d)\log_2 m\rceil$. Denote the remaining strip by
$D_*=D\cap\{0\le u\le2^{-k}\}$. We can ignore interfaces of the
rectangles in all integrals and sample sums. In each rectangle $I$,
write $\ell_I$ for the tangent of $\tilde f$ at its center and measure
Lipschitz constants after mapping $I$ diagonally onto $[-1,1]^d$.

\begin{lemma}\label{lem:anchor}
Except on a design event of probability at most
$C\Lambda^{d-1}\log(2m)\exp(-cm^\iota)$, we have
\begin{equation}\label{eq:counts}
 N_I\le C m\rho,\qquad
 c \Lambda^{d-1}m\le N_D\le C \Lambda^{d-1}m,\qquad
 N_{D_*}\le C \Lambda^{d-1}m^\iota .
\end{equation}
On the same event, every candidate satisfying~\eqref{eq:scaled}
obeys, simultaneously on all retained rectangles,
\begin{equation}\label{eq:cell}
 \|v-\ell_I\|_{\infty,I}+\Lip_I(v-\ell_I)\le C\rho^{-1/2}.
\end{equation}
Moreover,
\begin{equation}\label{eq:v}
 v\ge \tilde f-C\quad\text{on }D,\qquad
 v\le \tilde f+C\quad\text{on }D\cap\{u\ge1/4\}.
\end{equation}
\end{lemma}
\begin{proof}
At each level there are at most $C \Lambda^{d-1}$ rectangles $I$ with
$|I|\asymp\rho$ and $2I\subset B$. The small cubes in the count
condition of Lemma~\ref{lem:local} each have volume at least $c\rho$
in $z$ coordinates. Since $m\rho\ge m^\iota$ on these levels
and $m2^{-k}\asymp m^\iota$, binomial tail bounds give
\[
 \PP\{\text{a count bound fails}\}
 \le C(1+\Lambda^{d-1}k)\exp(-cm^\iota).
\]
Here we include the lower bound $cm\rho$ in each small cube as
well as~\eqref{eq:counts}. For each $v$ use the measure in
\eqref{eq:scaled} giving the smaller error. Its integral on $2I$
is at most one. Applying Lemma~\ref{lem:local} with this measure, a
diameter bound independent of $\Lambda$ and $r=1$, we obtain
$C(1+|I|^{-1/2})\le C'\rho^{-1/2}$ in~\eqref{eq:cell}.
The tangent subtraction removes the dependence on the size of
$\nabla \tilde f$ at the center of $I$.

The first two levels now give $|v-\tilde f|\le C$ on $1/4\le u\le1$ in $D$.
For $0\le u<1/4$, convexity implies
\[
 v(u,y)\ge 2(1-u)v(1/2,y)-(1-2u)v(1,y).
\]
The right side differs from $2(1-u)\tilde f(1/2,y)-(1-2u)\tilde f(1,y)$ by at
most $3C$. The latter combination reproduces the value at $u$ of
any affine function of the normal coordinate. Taylor expansion
about $1/2$ bounds its difference from $\tilde f(u,y)$ by
$M_0\{(1-2u)/4+(1/2-u)^2\}/2$.
This gives $v(u,y)\ge \tilde f(u,y)-C$ uniformly down to the face.
\end{proof}

\section[Technical Lemmas for Appendix~\ref*{sec:leadproof}]%
  {Technical Lemmas for Appendix~\ref{sec:leadproof}}\label{app:averages}

We use the normalization $\vartheta=1-2/d$ of Section~\ref{sec:width}.
To allow separate choices of convex functions on small cubes,
we first take a Poisson number of observations.

\subsection{Poissonization and a Bound on Small Sets}

Let $\mathcal S_m(v)$ denote the sum of $\xi_i v(X_i)$ over a Poisson
number of observations of mean $m$ on the unit cube, with the same
design and errors as before. Counts and marked point configurations in disjoint cubes are
then independent, and the expected number in a cube $C$ is $m|C|$.
For a continuous convex function $p$, define
\begin{equation}\label{eq:widthdef}
 \WP_m(p,r)=m^{-\vartheta}\E
 \sup_{\substack{g\ \mathrm{continuous,\ convex}\\\supn{g-p}\le r}}
 \mathcal S_m(g-p),\qquad \vartheta=1-\frac2d .
\end{equation}
The functions $g$ here are subject only to the displayed conditions.
At $m=n$, the corresponding normalization in $\gW_n(p,r)$ is
$n^{-\vartheta}\sum_i\xi_i v(X_i)=b^{-1}Z(v)$. Let $g$ range over a deterministic class
of measurable functions with a common constant envelope, separable
in the uniform norm. Coupling the two sums by a common infinite
sequence gives
\begin{equation}\label{eq:coupling}
 n^{-\vartheta}\E\left|\sup_g\mathcal S_n(g)
            -\sup_g\sum_{i=1}^n\xi_i g(X_i)\right|
 \le Cn^{-\vartheta}\E|N-n|\le Cn^{1/2-\vartheta}=o(1),
\end{equation}
where $N\sim\operatorname{Pois}(n)$ is independent of the sequence.
Indeed, the absolute difference is bounded by the envelope times
the sum of $|\xi_i|$ over the $|N-n|$ unmatched indices. This
argument works for classes varying with $n$ and for restrictions
of the sums to deterministic measurable subsets.
All unpenalized suprema used below can be evaluated on countable
dense subsets for the uniform norm.

We refer to the uniform neighborhood in \eqref{eq:widthdef} as
the tube of radius $r$ about $p$.

We need to control the part of the Gaussian sum lost when joining
the fits on neighboring cubes. Let $\mathcal I$ be the product
partition with intervals $[2^{-j-1},2^{-j}]$, $j\ge1$, and their
reflections about $1/2$. Ignore the null interfaces.

\begin{lemma}\label{lem:stripwidth}
For any measurable $E\subset\Omega$ and any $B>0$,
\begin{equation}\label{eq:stripwidth}
 \E\sup_{g\ {\rm continuous,\ convex},\ \supn{g}\le B}
 |\mathcal S_m(g\ind_E)|
 \le C_d B m^\vartheta D_*(E),\qquad
 D_*(E)=\sum_{C\in\mathcal I}|C\cap E|^\vartheta .
\end{equation}
This remains true for a fixed sample of size $m$.
Moreover, $D_*(E)\to0$ as $|E|\to0$, and if $E$ lies within distance
$w$ of the boundary, then $D_*(E)\le C_dw^\vartheta$.
\end{lemma}
\begin{proof}
The concentric double of each $C\in\mathcal I$ lies in the cube.
After a diagonal rescaling onto the unit cube, secant slopes bound
the Lipschitz constant on $C$ by $C_d B$. Given the locations,
apply Lemma~\ref{lem:width} to the $N_C$ points in $C\cap E$.
For both sampling schemes $\E N_C=m|C\cap E|$. Thus
\begin{align*}
 \E\sup_g|\mathcal S_m(g\ind_E)|
 &\leq \sum_{C\in\mathcal I}\E\sup_g|\mathcal S_m(g\ind_{C\cap E})|\\
 &\leq C_d B\sum_{C\in\mathcal I}\E N_C^\vartheta
 \leq C_d Bm^\vartheta\sum_{C\in\mathcal I}|C\cap E|^\vartheta .
\end{align*}
The summable majorant has sum
$D_*(\Omega)=(2\sum_{j\ge1}2^{-(j+1)\vartheta})^d$.
Dominated convergence proves the claim for vanishing volumes.
If $E$ is near the boundary, a contributing cell has an interval of
length $2^{-j-1}\le w$ in at least one coordinate. Summing the
geometric series in this coordinate gives
\[
 D_*(E)\le 2d\sum_{2^{-j-1}\le w}2^{-(j+1)\vartheta}
       \left(2\sum_{k\ge1}2^{-(k+1)\vartheta}\right)^{d-1}
 \le C_d w^\vartheta .
\]
Subtracting a second bounded convex function in~\eqref{eq:stripwidth}
costs at most another copy of the bound.
\end{proof}

\subsection{The Periodic Limit}

For each fixed $m$ the limit $W_m$ in~\eqref{eq:periodic} exists,
and $W_m\uparrow\gamma\in(0,\infty)$ as $m\to\infty$. All limits
in the side length and height index are along dyadic integers.

\begin{proof}
To see the uniform upper bound, tile the torus with cubes of side
$m$ when $N\ge m$. Subtract the tangent of $q_I$ at the center of
each cube from $q_I+v$ and rescale space by $m$ and heights by
$m^2$. The result is bounded, convex and Lipschitz with fixed
constants. Lemma~\ref{lem:width}, conditioning on the local
count and using Jensen's inequality, bounds the expected absolute
supremum of the marked sum on a cube by $Cm^2(m^d)^{1-2/d}=Cm^d$.
The same estimate applies to $v$ itself by subtracting the
rescaled quadratic, which belongs to the same bounded class.
For positivity place a fixed nonzero smooth bump supported inside
each open unit cube, with sign chosen according to its marked sum.
With sufficiently small fixed amplitude their sum belongs to
$\mathcal P_1$ and its expected marked sum per unit volume is
strictly positive.

To see convergence at fixed $m$, tile a large torus by cubes of
dyadic side $N_0\gg m$. Solve the periodic problem separately
on each cube. Retain supporting planes of $q_I+v$ at points
of distance at least $C m$ from the faces of that cube.
Repeat the planes over translates of the large torus after
adding the affine change of $q_I$, and take the supremum of all
the planes together with $q_I-m^2$. Indeed a plane touching
at $x$ is at most
\[
 q_I(y)+m^2+C'm|x-y|-|x-y|^2/2
\]
at $y$. Thus outside the cube of contact it lies below $q_I-m^2$
for large $C$. The resulting residual is admissible and unchanged
on every inset. On the discarded strips its change is at most
$2m^2$, so the cost in expected normalized marked sum is at most
$C m^3/N_0$. This argument gives
$\liminf_N W_{m,N}\ge W_{m,N_0}-C m^3/N_0$. Take a subsequence
of $N_0$ approaching the upper limit to prove convergence.
Since $\mathcal P_m\subseteq\mathcal P_{2m}$, the limits $W_m$
increase to $\gamma$, and the bounds above give $0<W_1\le\gamma<\infty$.
\end{proof}

\subsection{Gaussian Averages for Quadratic Functions}\label{app:det}

We now relate~\eqref{eq:widthdef} to the constant in
\eqref{eq:periodic}. Write $\WP_m(A,r)=\WP_m(q_A,r)$.

\begin{lemma}\label{lem:det}
For every compact set $\mathcal P$ of positive definite matrices,
\begin{equation}\label{eq:det}
 \lim_{r\downarrow0}\limsup_{m\to\infty}
 \sup_{A\in\mathcal P}\{\WP_m(A,r)-F(A)\}\le0 .
\end{equation}
For every fixed $r>0$,
\begin{equation}\label{eq:reverse}
 \liminf_{m\to\infty}\inf_{A\in\mathcal P}
       \{\WP_m(A,r)-F(A)\}\ge0 .
\end{equation}
\end{lemma}
\begin{proof}
Set $a=(\det A)^{1/d}$, $J_A=A^{1/2}/\sqrt a$ and $l=m^{1/d}$.
The map $y=lJ_A x$ takes the observations on $\Omega$ to a Poisson
sample of intensity one on $\mathcal C=lJ_A\Omega$ of volume $m$.
The residual $u(y)=l^2(g(x)-q_A(x))/a$ satisfies
$|u|\le b_0:=rl^2/a$ and $q_I+u$ is convex on $\mathcal C$.
Conversely every continuous such residual gives an admissible $g$.
Since $m^{-\vartheta}l^{-2}=1/m$, we obtain
\[
 \WP_m(A,r)=\frac{a}{m}\E\sup_u\int_{\mathcal C}u\,\dd\Xi .
\]

For the lower bound fix a dyadic integer $k$. If $m$ is sufficiently
large in terms of $r,k$ and $\mathcal P$, then $b_0\ge k^2$ for
all $A\in\mathcal P$. Embed $\mathcal C$ in a torus of sufficiently
large dyadic side $N$, filling the complement with independent
observations. Translate the sample by an independent uniform shift,
choose a measurable maximizer in $\mathcal P_k$ and undo the shift
on the residual. The joint law of this residual and the original
process is invariant under translations of the torus. Hence the
expected signed measure obtained by multiplying $\Xi$ by the residual
is $W_{k,N}$ times volume. Restriction to $\mathcal C$ gives
$\WP_m(A,r)\ge aW_{k,N}$. First take $N\to\infty$ and then let
$k\to\infty$ after taking the lower limit in $m$.

For the upper bound fix $m$ and small $r>0$. Tile $\R^d$ by
translates of $\mathcal C$ along $lJ_A\Z^d$, keeping the tiles
contained in $[0,N]^d$. Their volume fraction tends to one as
$N\to\infty$, since each has diameter at most $C l$. On each
tile choose an admissible residual independently of the choices on
the other tiles. At a point $x$ at distance at least $C_0\sqrt{b_0}$
from the edges, any supporting slope $p$ of $q_I+u$ satisfies
$|p-x|\le5\sqrt{b_0}/2$ by considering increments of length
$\sqrt{b_0}$. Its plane at $y$ is at most
\[
 q_I(y)+b_0+\tfrac52\sqrt{b_0}|y-x|-|y-x|^2/2 .
\]
For $C_0$ large this is below $q_I(y)-b_0$ outside the tile.
Repeat all retained planes over the translates by $N\Z^d$,
adding the affine increment of $q_I$ under each translation.
Take their supremum together with $q_I-b_0$ and subtract $q_I$.
The result is periodic, equals the chosen residual on every
inset and is bounded in absolute value by $b_0$. It belongs to
$\mathcal P_k$ for any dyadic $k$ with $k^2\ge b_0$.

The discarded strip in the coordinates of the unit cube has
width at most $C\sqrt r$ uniformly over $\mathcal P$. On each
tile, add $q_I$ to the two residuals, subtract its tangent at
a common corner, pull back to $\Omega$ and divide by $l^2$.
The resulting functions are convex and uniformly bounded.
By Lemma~\ref{lem:stripwidth} the expected supremum of the
absolute change in the signed integral on this strip is at most
\[
 C l^2 m^{\vartheta} r^{\vartheta/2}=C m r^{\vartheta/2}.
\]
This estimate holds simultaneously over the product of the local
classes. The supremum of the sum before joining equals the sum of
the local suprema, and on the uncovered region the residual is
the deterministic constant $-b_0$. If there are $j_N$ complete
tiles, we obtain
\[
 W_{k,N}\ge\frac{j_N m}{N^d}
    \big\{a^{-1}\WP_m(A,r)-C r^{\vartheta/2}\big\}.
\]
Fixing $k$ as above and letting $N\to\infty$ gives
$\WP_m(A,r)\le a\gamma+C' r^{\vartheta/2}$. This proves
\eqref{eq:det}.
\end{proof}

\section[Technical Lemmas for Appendices~\ref*{sec:periodicproof} and~\ref*{sec:comparisonproof}]%
 {Technical Lemmas for Appendices~\ref{sec:periodicproof} and~\ref{sec:comparisonproof}}\label{sec:stationary}

Let $(D_s)$ satisfy~\eqref{eq:envelope}. The constants below are
independent of this sequence. The matrices $A$ used in the local comparisons
belong to fixed compact intervals $\{A:c_1I\preceq A\preceq c_2I\}$
with $0<c_1\le c_2<\infty$. For comparisons on the cube, take the
original interval to have endpoints $\min(\mu,1)I$ and $\max(M_0,1)I$.
In the enlarged interval we halve the lower endpoint and double the
upper one. For stationary comparisons alone we may take both original
endpoints equal to $I$ and use $[I/2,2I]$ as the enlarged interval.
We use the measures $T_A$ obtained
from $T_I$ in~\eqref{eq:linear-change}. In particular,
Lemma~\ref{lem:kernel-change} applied to $T_I-DF(I)\,\dd y$
with~\eqref{eq:envelope} gives
\begin{equation}\label{eq:dual-energy}
 \E\Psi(S_s T_A(y)-DF(A))\le C D_s^2,\qquad s\ge1.
\end{equation}

\subsection{Stationary Fits on a Bounded Box}

We will test a matrix measure against a fit defined on the same
observations. The translation average in Lemma~\ref{lem:translation}
gives such a fit for the quadratic $q_I$. We first transfer it to
$q_A$ while keeping the intensity of the process fixed.

\begin{lemma}\label{lem:halving}
For each sufficiently large dyadic $S$ and each constant $A$ in
the enlarged interval we can couple a function $v$ on a prescribed bounded box with the
Poisson sample on the box so that $A+D^2v\succeq0$, $|v|\le S^2$,
$\E v(y)$ is constant and
\begin{align}
 \E[v\,\Xi]&\ge (F(A)-C S^{-1/2}D_S)\,\dd y,\qquad
 \E v(y)^2\le C S^4 D_S^2,\nonumber\\
 \E\Psi(D^2S_s v(y))&\le C D_s^2\qquad(1\le s\le S).
 \label{eq:tests}
\end{align}
The first inequality is between measures. The joint law on the box
is the restriction of a stationary law. We include the $S$-neighborhood
of the box when defining the convolutions.
\end{lemma}

\begin{proof}
Take $k$ to be a sufficiently small fixed dyadic multiple of $S$.
Let $w=w_k$ be the fit in Lemma~\ref{lem:translation} and put
\[
 J_A=A^{1/2}/(\det A)^{1/(2d)},\qquad
 v(y)=(\det A)^{1/d}w(J_A y).
\]
Then
$(\det A)^{1/d}J_A^\top J_A=A$ and $\det J_A=1$. In particular
$q_A+v=(\det A)^{1/d}(q_I+w)\circ J_A$ is convex and
$|v|\le(\det A)^{1/d}k^2\le S^2$ by the choice of $k$.
Embed the transformed box and its required neighborhoods in a
sufficiently large torus, using the transformed data there and
independent Poisson data elsewhere. By stationarity,
$\E[w\,\Xi]$ on the torus is Lebesgue measure times $\E\ZL(w)$,
and the expectation of $w^2$ at a point equals the expected
spatial average. Choose $N$ so that the error in~\eqref{eq:periodicfit}
is at most $S^{-1/2}D_S$. The first line follows from
\eqref{eq:periodicfit}, $D_k^2\le(S/k)D_S^2$
and $2-d/2\le-1/2$. For $s\le k$, stationarity gives
$\E\Psi(D^2S_sw(y))=\E P_s(w)\le4D_s^2$. Apply Lemma~\ref{lem:kernel-change}
to the distributional Hessian of $w$ to obtain the same bound
up to a constant for $v$. For $k<s\le S$, the bound
$\|D^2K_s\|_1\le Cs^{-2}$ and Jensen's inequality give
\[
 \E|D^2 S_s v(y)|^2\le Cs^{-4}S^4 D_S^2\le C'D_s^2.
\]
This proves~\eqref{eq:tests}. The translation rule on the torus
makes the fit and the data jointly stationary on the prescribed box.
\end{proof}

\subsection{A Local Product Estimate}\label{sec:common}

For smooth $r$ and a smooth weight $w$ of compact support,
integrating the mixed derivative term in~\eqref{eq:dualtest} by
parts gives
\begin{equation}\label{eq:ibp}
 \int wr\,\dd\Xi=-\int wD^2r:\dd T_A+\int rD^2w:\dd T_A
                 +2\langle\diver T_A,r\nabla w\rangle .
\end{equation}
Here the divergence is taken row by row. Only one derivative falls
on $w$ in the last term. The equation $\diver\diver T_A=-\Xi$
determines the action of $\diver T_A$ on gradients for every $A$.
To separate this part, let $\Delta^{-1}$ denote convolution with
the fundamental solution of $\Delta$ vanishing at infinity and put
\begin{equation}\label{eq:field}
 p=-\Delta^{-1}K_1,\qquad \gnoise=\nabla p,\qquad
 \pot=p*\Xi,\qquad G=\gnoise*\Xi .
\end{equation}
Then $\diver G=-S_1\Xi$.
Smoothing at scale one makes the random fields $\pot$ and $G$
well defined even at the observations.

Indeed $|D^j p(y)|\le C_j(1+|y|)^{2-d-j}$ by differentiating
the fundamental solution away from the support of $K_1$ and the
kernel $K_1$ near its support. Since $d>4$, $p$ and all its
derivatives are bounded and square integrable. For each such
kernel $q$, truncate the convolution to bounded sets and take the
limit in $L^2$, using the isometry
$\E|(q*\Xi)(y)|^2=\|q\|_2^2$. The Poisson exponential formula gives
\[
 \E\exp\{z(q*\Xi)(y)\}
 =\exp\left\{\int_{\R^d}\big(\exp(z^2q(u)^2/2)-1\big)\,\dd u\right\},
 \qquad z\in\R .
\]
The integral is finite since the integrand is bounded by $C_z q^2$.
Applying the formula at $2z$ gives uniform integrability for the
truncated exponentials. Testing against smooth functions of compact
support and using the isometry identifies the convolutions with
the distributional derivatives of $\pot$. Thus local Sobolev
embedding on enlarged unit cubes gives smooth versions with
$G=\nabla\pot$ and
\begin{equation}\label{eq:Pmom}
 \sup_{C:\,\text{unit cube}}\E\left[\sup_C|\pot|^l+\sup_C|G|^l\right]
 <\infty\qquad(1\le l<\infty).
\end{equation}
The fields are jointly stationary with the observations and $T_A$.

To make the same change of variables as for the stationary fits,
take a constant $A$ in the enlarged interval. With $J_A$ from~\eqref{eq:linear-change}, write
\[
 C_A=J_A^{-1}J_A^{-\top}=(\det A)^{1/d}A^{-1},\qquad
 K_j^A(z)=K_j(J_Az),\qquad S_j^A=K_j^A* .
\]
On the cube extend $\Xi$ to $\R^d$ by an independent marked
Poisson process off $\Dom$. With $p$ as in~\eqref{eq:field}, put
\begin{equation}\label{eq:field-A}
 N_A=[C_A p(J_A\,\cdot)]*\Xi,\qquad
 G_A=\diver N_A=g_A*\Xi,\qquad
 D_A(T)=\diver T-G_A .
\end{equation}
Here $g_A$ is the row divergence of the matrix kernel defining
$N_A$. Then $AG_A$ is a gradient and
$\diver G_A=-S_1^A\Xi$, since $J_A C_AJ_A^\top=I$.
In particular $G_I=G$. We will subtract $G_{A'}$ for a single
matrix $A'$ when comparing the marked sums for several choices
of $A$.

For the rest of this appendix let $1\le u\le M$ be dyadic,
$K\ge\max(1,A_M)$ and take $(D_s)$ as in~\eqref{eq:truncD}.
Use the parameters
\begin{equation}\label{eq:parameters}
 \theta=1/(200d),\qquad \eta=\theta/10,\qquad
 \rho=\theta/1000,\qquad a=\rho/4,\qquad m_s(u)=\min(s,u/s).
\end{equation}
For a center $x$ put $Q_x=x+[-4u,4u]^d$, $U_x=x+[-3u,3u]^d$.
The local quantities for a function $v$ and a signed matrix
measure $\mathcal T$ on $Q_x$ are
\[
 \Ploc_s(v)=\frac1{|Q_x|}\int_{U_x}\Psi(D^2 S_s v),\qquad
 \Vloc_s(\mathcal T)=\frac1{|Q_x|}\int_{U_x}\Psi(S_s\mathcal T).
\]
Write $\Ploc_s(v,v_0)=\Ploc_s(v)+\Ploc_s(v_0)$. For dyadic
$1\le S\le\kappa u$ with $\kappa\le2^{-10}$, put
\begin{equation}\label{eq:alpha-finite}
 \begin{aligned}
 \alpha_s&=(s/u)m_s(u)^{-a},\\
 \mathcal J(r;v,v_0)&=\alpha_S\fint_{Q_x}\frac{r^2}{S^4}
              +\sum_{s\le S}\alpha_s\Ploc_s(v,v_0),\qquad
         \mathcal J(v)=\mathcal J(v;v,0),
 \end{aligned}
\end{equation}
where $r=v-v_0$. We have $\alpha_s\ge(s/u)^2$,
$\alpha_{4s}\le16\alpha_s$ for $4s\le u$, and
$\sum_{s\le u}\alpha_s/s\le C_a/u$.

This last sum is bounded by two geometric series, one on each
side of $\sqrt u$. At the lowest scales we will bound the measure
terms by the mass alone. For $N_0\ge2$ set
\begin{equation}\label{eq:scale-error}
 \bd=C_{N_0}+\kappa^{-1}\sqrt K+(N_0^{-a}+\kappa^a)K .
\end{equation}
Here $C_{N_0}\ge1+N_0$ may be increased by a constant depending
on $N_0$, the dimension and the fixed bounds on the matrices and
test functions. It is independent of $\kappa,K,u,M$. The constants
multiplying $\kappa^{-1}\sqrt K$ and $(N_0^{-a}+\kappa^a)K$
in the estimates below are independent of $N_0$ and $\kappa$.

Fix $M_1$ larger than the upper eigenvalue bound in the
enlarged interval, taking $M_1=3$ for stationary comparisons alone. The following estimate is proved in
Appendix~\ref{sec:productproofs}.

\begin{lemma}\label{lem:cube-station}
Let $w$ be a smooth weight supported on $B(x,u)$ with
$|D^i w|\le C_i u^{-d-i}$ through order six. Fix deterministic
$A,A'$ in the enlarged matrix interval
and $v_0\in C(Q_x)$ with $D^2v_0\succeq-M_1 I$.
Write $r=v-v_0$ and $r_\tau=S_\tau r$.
Simultaneously for $v\in C(Q_x)$ with $D^2v\succeq-M_1 I$,
$|r|\le S^2$, and $0<\tau\le1/8$, we have
\begin{equation}\label{station}
 \begin{aligned}
 &\left|\int r_\tau D^2w:(\dd T_A-DF(A)\,\dd y)\right|
      +2|\langle\diver T_A-G_{A'},r_\tau\nabla w\rangle|\\
 \leq&\ C\mathcal J(r;v,v_0)+X,\\
 &\E X\le \frac{C_{N_0}+C(N_0^{-a}+\kappa^a)K}u
   +C|A-A'|u^{-1+0.01}+C\alpha_S\Ploc_S(v_0).
 \end{aligned}
\end{equation}
For any vector field $c$ supported on $B(x,u)$ with
$|D^ic|\le C_i u^{-d-1-i}$ through order five, let $G'$ denote
either $G_A$ or $(G_A-G_{A'})/|A-A'|$ when $A\ne A'$. Then
\begin{equation}\label{eq:G-vector}
 \begin{aligned}
 \left|\int r_\tau c\cdot G'\right|&\le C\mathcal J(r;v,v_0)+X',\\
 \E X'&\le C\{u^{-1+0.01}+\alpha_S\Ploc_S(v_0)\}.
 \end{aligned}
\end{equation}
The errors $X,X'$ are nonnegative and common to all the indicated
$v,\tau$ for fixed deterministic tests and $v_0$. The constants
denoted by $C$ are independent of $\kappa,N_0,K,u,M$.
\end{lemma}

\subsection{An Upper Bound for the Marked Sum}\label{sec:cubeupper}

On the torus take $g=q_I$ on the lift, $B=I$ and $\bar F=\gamma$.
On the cube take $g,B$ and the scales in~\eqref{scales}. We
estimate the marked sum for a class on which the smoothed
Hessian is controlled up to $S$. The estimate gives a gain
at the larger scale $u$.

\begin{lemma}\label{lem:cube-upper}
Let $u\le M$ be dyadic, $S=\kappa u$ sufficiently large,
$\kappa\le2^{-11}$ a dyadic fraction and $N_0\ge2$. Consider a
deterministic class of functions satisfying
\[
 P_s(v)\le4K/s\qquad(1\le s\le S).
\]
On a torus of dyadic side $N\ge m^2$ take $v\in\mathcal P_m$
with $m\ge u$ dyadic and put $R=m$. On the cube take $v\in\cVL$
with $\|v\|_{2,\Dom}\le bL^2$ for a fixed $b\ge0$ and put $R=R_*$.
With probability at least $1-C\exp(-c|\Dom|R^{-5d/4})$, every
member of the class satisfies
\begin{equation}\label{eq:cube-raw}
 \ZL(v)\le\bar F-cP_u(v)+C\bd/u+Ceb .
\end{equation}
On the torus replace $Ceb$ by $o_N(1)$ at fixed $m,u,S$.
The constants $c,C$ are independent of $K,\kappa,N_0$ and $b$.
\end{lemma}
\begin{proof}
Use $D_s^2=K/(s\wedge M)$ throughout. Apply
Lemmas~\ref{lem:energy-cover} and~\ref{lem:energy-chain} with
their domain parameter equal to $R$ and $q=S$. On $\mathcal P_m$
we have $\supn v\le m^2$ and $\Lip(v)\le5m/2$. On $\cVL$ the
height and slope bounds are $O(L^2)$ and $O(L)$, respectively.
Thus the constant in~\eqref{eq:entropy-assumption} is fixed.
For each nonempty part $\B$ take a deterministic $v_0\in\B$
such that $P_u(v_0)\ge\sup_{v\in\B}P_u(v)-1/u$. For $r=v-v_0$,
\begin{equation}\label{eq:cube-diameter}
 \|r\|_\infty\le S^2/8,\qquad
 \|r\|_{2,\Dom}^2\le CS^4\min(1,K/S).
\end{equation}
By~\eqref{eq:allparts}, simultaneously for all parts,
\begin{equation}\label{eq:cube-parts}
 \sup_{v\in\B}\ZL(v)
 \le \E\sup_{v\in\B}\ZL(v-v_0)+C\sqrt K/S
\end{equation}
on the event in the lemma, since
$S^{2-d/2}E_S\le\sqrt K/S$ for $d\ge5$.

For the expectation in~\eqref{eq:cube-parts} take one measurable
near maximizer $v$ from a countable dense subset of $\B$. Keep
$r=v-v_0$ fixed as the center $x$ varies over $\Dom_{5u}$.
Let $w_x(y)=K_u(x-y)$ and set
\[
 B_x=S_uB(x),\qquad C_x=B_x+D^2S_uv_0(x)\succeq0 .
\]
Choose $A_x$ from $B_x,C_x$ by
Lemma~\ref{lem:matrix-choices}\textup{(i)}. In particular
$|A_x-B_x|^2\le C\Psi(D^2S_uv_0(x))$.
On the cube use a single extension of the marked process to the
whole space for every center. On the torus lift the sample to
the cube of side $N$ centered at $x$, which contains $Q_x$,
and extend by an independent marked process outside this cube.
Use the same independent process for all these extensions.
Write $A'_x=I$ on the torus and $A'_x=A_x$ on the cube.

Apply~\eqref{eq:ibp} to $w_x$ and $r_\tau=S_\tau r$ with
$T_{A_x}$. The identity holds simultaneously for all smooth
tests at each fixed center. Since $D^2(g+v)\succeq0$,
\[
 -\int w_xD^2r_\tau:\dd T_{A_x}
 \le\int w_xS_\tau(B+D^2v_0):\dd T_{A_x}.
\]
The integrand on the right is deterministic. Its expected integral
tends to $DF(A_x):C_x$ as $\tau\downarrow0$ by~\eqref{eq:dualexist}
and smoothness of $w_x$. In the term with $D^2w_x$ subtract the
mean measure $DF(A_x)\,\dd y$. By Lemma~\ref{lem:cube-station}
with $A=A_x$ and $A'=A'_x$, letting $\tau\downarrow0$ gives
\begin{align}
 \E\int w_x r\,\dd\Xi
 &\le DF(A_x):\{C_x+\E D^2 S_u r(x)\}
    +2\E\int r\nabla w_x\cdot G_{A'_x}+\mathcal R_x .
 \label{eq:cube-test}
\end{align}
Here we can take
\[
 \mathcal R_x=C\left\{\E\mathcal J(r;v,v_0)+\bd/u
      +\alpha_S\Ploc_S(v_0)+|A_x-A'_x|u^{-1+0.01}\right\}.
\]
The error estimate in~\eqref{station} holds simultaneously over
the functions of the part at each fixed center. The height bound
and the first moment of $G_{A'_x}$ justify passage to the limit. Measurability in $x$ follows
from~\eqref{eq:linear-change} and~\eqref{eq:field-A}.

We integrate~\eqref{eq:cube-test} in $x$ over $\Dom_{5u}$ and
divide by $|\Dom|$. For
$s\le S$, integrating $\Ploc_s(v)$ costs at most $CP_s(v)$
by Fubini, since $x+[-3u,3u]^d\subset\Dom_{5s}$ and a point
belongs to these boxes for a set of centers of volume at most
$(6u)^d$. The normalized integral of $\fint_{Q_x}r^2$ is bounded
by $\|r\|_{2,\Dom}^2$ in the same way.
Thus~\eqref{eq:cube-diameter}, \eqref{eq:cap}
and~\eqref{eq:alpha-finite} bound the normalized integral of
$\E\mathcal J(r;v,v_0)+\alpha_S\Ploc_S(v_0)$ by
\begin{align}
 &C\alpha_S\min(1,K/S)+C\sum_{s\le S}\alpha_s\min(1,K/s)
 \nonumber\\
 &\qquad\le C\{N_0+(N_0^{-a}+\kappa^a)K\}/u\le C'\bd/u .
 \label{eq:cube-J}
\end{align}
Indeed for $s\le\sqrt u$ sum $s^{1-a}/u$ through $N_0$ and
$Ks^{-a}/u$ thereafter. For $s>\sqrt u$ sum $(K/u)(s/u)^a$.
On the torus the last term of $\mathcal R_x$ costs at most
\[
 Cu^{-1+0.01}\sqrt{P_u(v_0)}
 \le\varepsilon P_u(v_0)+C_\varepsilon/u
\]
after integration, for any $\varepsilon>0$.

By~\eqref{eq:orient} and Lemma~\ref{lem:fullhessian} with
background $B_x$ and potential $S_uv_0$, replacing
$DF(A_x):C_x$ by $DF(B_x):C_x$ leaves a gain of at least
$cP_u(v_0)-C/L$ after integration. The gradient bound needed
on the cube is $\|\nabla S_uv_0\|_\infty\le A_{\rm v}L$.
On the torus the same argument omits $C/L$. Replacing
$DF(A_x)$ by $DF(B_x)$ in the term involving $r$ costs at most
\[
 C\sqrt{P_u(v_0)}\,u^{-2}\|r\|_{2,\Dom}
 \le \varepsilon P_u(v_0)+C_\varepsilon\kappa^3 K/u
\]
by Young's convolution inequality and~\eqref{eq:cube-diameter}.
Here $\kappa^3K\le\bd$. We take $\varepsilon$ small compared with
the gain. Since $v_0+r=v$ and $DF(B_x):B_x=F(B_x)$, the two
matrix terms now sum to $F(B_x)+DF(B_x):\E D^2S_uv(x)$.

On the torus truncate $g_I$ in~\eqref{eq:field-A} at distance
$N/8$. On the support of $w_x$ this produces the same periodic
field $G_N$ for every center. By the isometry the absolute
error in the expectation of the field term is at most
\[
 CS^2u^{-1}\|g_I\ind_{\{|z|>N/8\}}\|_2
 \le C'S^2u^{-1}N^{1-d/2}=o_N(1).
\]
Since the same $r$ is used at every center,
\begin{align*}
 &\int_\Dom\int_\Dom r(y)\nabla_y w_x(y)\cdot G_N(y)\,\dd y\,\dd x\\
 =&\ \int_\Dom r(y)G_N(y)\cdot
       \left\{\int_\Dom\nabla_y w_x(y)\,\dd x\right\}\,\dd y=0 .
\end{align*}
The remaining terms $F(I)+DF(I):D^2S_uv$ have normalized
integral $\gamma$ by periodicity.

On the cube, to integrate the field term in~\eqref{eq:cube-test}, let
$(\eta_l)$ be a smooth partition of unity of bounded overlap on
a lattice of mesh $c_d u$, supported on balls of radius $u/2$
about $y_l$, with $|D^i\eta_l|\le C_i u^{-i}$. Retain the balls
meeting the supports of $w_x$ for $x\in\Dom_{5u}$. For each
relevant pair $x,l$,
\[
 |A_x-B(y_l)|\le C\{e+\sqrt{\Psi(D^2S_uv_0(x))}\}.
\]
Subtract $\sum_l\eta_l G_{B(y_l)}$ from $G_{A_x}$.
For the difference use~\eqref{eq:G-vector} with
$c=\eta_l\nabla w_x$ and the normalized difference of the fields.
We may let $\tau\downarrow0$ in~\eqref{eq:G-vector} by uniform
convergence on the supports and local integrability of the fields.
There are only a bounded number of terms at each $x$. The
$\mathcal J$ and $\alpha_S\Ploc_S(v_0)$ terms are bounded as
in~\eqref{eq:cube-J}, using boundedness of the matrix interval.
The remaining integrated error is bounded by
\[
 Cu^{-1+0.01}(e+\sqrt{P_u(v_0)})
 \le \varepsilon P_u(v_0)+C_\varepsilon/u ,
\]
since $e\le M^{-1/2}$ and $u\le M$.

For the subtracted field integrate first in $x$. The coefficient
of $rG_{B(y_l)}$ is $\eta_l\nabla S_u\ind_{\Dom_{5u}}$, supported
at distances between $4u$ and $6u$ from the boundary. Apply
\eqref{eq:G-vector} at radius $u/2$ about $y_l$ with this
coefficient divided by $(u/2)^d$, then restore the factor
$(u/2)^d/|\Dom|$. Indeed $\dist(y_l,\partial\Dom)\ge 7u/2$,
$S\le (u/2)/1024$ and the larger boxes have bounded overlap.
The weights $\alpha_s$ change by at most a fixed factor.
Consequently the local energies again satisfy~\eqref{eq:cube-J}.
The error $Cu^{-1+0.01}$ is multiplied by at most $Cu/L^2$
by the volume of the strip, giving $O(1/u)$.

It remains to integrate the matrix terms on the cube.
The Taylor expansion $F(B_x)=S_u[F(B)](x)+O(e^2)$ gives at most
$\bar F+Ce^2$ upon integration. For the linear term extend $B$
by projection and write $A_*(x)=S_{R_*}[DF(B)](x)$. By~\eqref{scales}
and the zero integrals of the derivative kernels,
\[
 \|A_*-DF(B_x)\|_\infty\le Ce,\qquad
 \|D^i A_*\|_\infty\le CeR_*^{-i},\quad i=1,2.
\]
Since $P_u(v)\le P_u(v_0)+1/u$ and $P_u(v)\le C$ by~\eqref{eq:cap},
replacing $DF(B_x)$ by $A_*$ costs at most
\[
 Ce(\sqrt{P_u(v)}+P_u(v))
 \le\varepsilon P_u(v_0)+C_\varepsilon/u .
\]
Here we used $|H|\le C(\sqrt{\Psi(H)}+\Psi(H))$ for each
matrix $H$ and Cauchy--Schwarz. Integrate twice by parts
on $\Dom_{5u}$. The surface area divided
by $|\Dom|$ is $O(L^{-2})$. Using the slope and height bounds
on the faces and the norm constraint in the integral, we obtain
\begin{align*}
 &\frac1{|\Dom|}\left|\int_{\Dom_{5u}} A_*:D^2S_uv\,\dd x\right|\\
 \leq&\ C L^{-2}(L+eR_*^{-1}L^2)
            +CeR_*^{-2}bL^2
 \le C'(h+eb).
\end{align*}

The weight omitted after integrating over $\Dom_{5u}$ is
$1-\int_{\Dom_{5u}}w_x(y)\,\dd x$. It vanishes on the torus.
On the cube it lies in $[0,1]$ and is supported within $6u$ of the
boundary. To estimate its contribution, partition the cube into
cells $Q$ of side comparable to $L$. For any deterministic
$0\le\omega\le1$,
\begin{equation}\label{eq:boundaryweight}
 \E\sup_{v\in\cVL}\left|\int_Q\omega v\,\dd\Xi\right|
 \le C\sup_Q\omega\,L^2(L^d)^{1-2/d}=C\sup_Q\omega\,L^d .
\end{equation}
Indeed, subtract the tangent plane of $g$ at the cell center
from $g+v$.
After rescaling lengths by the cell side and heights by $L^2$,
these convex functions have bounded heights and slopes, and the
rescaled residuals have a common bounded offset. Apply
Lemma~\ref{lem:width} on each level set of $\omega$ conditional on
the design points. If $N_Q$ is the count in $Q$, integration in
the level and $\E N_Q^{1-2/d}\le |Q|^{1-2/d}$ give
\eqref{eq:boundaryweight}. The same argument applies to differences
by the triangle inequality. There are $O(L^{d-1})$ cells
intersecting the strip. After division by $|\Dom|=L^{2d}$ their
cost is $O(1/L)$.

Let the optimization tolerance decrease to zero. Since
$h+e^2\le2/u$ on the cube, we have proved
\[
 \E\sup_{v\in\B}\ZL(v-v_0)
 \le\bar F-cP_u(v_0)+C\bd/u+Ceb
\]
with $o_N(1)$ in place of $Ceb$ on the torus. Now use
\eqref{eq:cube-parts}, $\sqrt K/S\le\bd/u$ and
$P_u(v_0)\ge P_u(v)-1/u$ to obtain~\eqref{eq:cube-raw}.
\end{proof}

\subsection{Local Fits for the Lower Comparison}\label{sec:finiteY}

To estimate a smoothed matrix measure at $x$ we will test it
against fits to several quadratics. We use the same field in
all the tests so the error in the product estimate is common
to the entire list of matrices.

Take $u,S,\kappa,N_0$ as in Lemma~\ref{lem:cube-upper}. Fix
$x\in\R^d$, $w(y)=K_u(x-y)$, $0\le\lambda\le u^{-4}$ and a
deterministic $B_0$ in the original ellipticity interval.
For a deterministic $A$ in the enlarged interval of
Lemma~\ref{lem:matrix-choices}, let
\begin{equation}\label{eq:cube-Y}
 \begin{aligned}
 Y_A=\sup_v\bigg\{&\int wv\,\dd\Xi
      -2\int v\nabla w\cdot G_{B_0}-DF(A):\int vD^2w\\
      &-C_2\mathcal J(v)-2\lambda\sum_i w(X_i)v(X_i)^2\bigg\}.
 \end{aligned}
\end{equation}
Here $v\in C(Q_x)$, $A+D^2v\succeq0$, $|v|\le S^2$, and
$C_2$ is sufficiently large independently of $\kappa$. The
deterministic penalty is defined in~\eqref{eq:alpha-finite}.
The empirical penalty will control a product with the fitted
values in the finite sample problem.

\begin{lemma}\label{lem:cube-Y}
For each such $A$,
\begin{equation}\label{mom}
 \E Y_A\ge F(A)-C\bd/u,\qquad
 \var(Y_A)\le C u^{-2}\{\bd+|A-B_0|u^{0.01}\}.
\end{equation}
The constant is independent of $\kappa,N_0,K$ and $\lambda$.
\end{lemma}
\begin{proof}
For the expectation use Lemma~\ref{lem:halving} with
$D_s^2=K/(s\wedge M)$. Its fit has expected marked integral at
least $F(A)-C\sqrt K/S$. Since $A+D^2S_sv\succeq0$ and
$\E D^2S_sv=0$, we have
$\E\Psi(D^2S_sv)\le\E\tr(A+D^2S_sv)+|A|\le C$. Combining this
with $|v|\le S^2$ and~\eqref{eq:tests} gives
\[
 \E\mathcal J(v)\le C\left\{\alpha_S\min(1,K/S)
               +\sum_{s\le S}\alpha_s\min(1,K/s)\right\}
 \le C'\bd/u
\]
by~\eqref{eq:cube-J}.
The integral against $D^2w$ vanishes in expectation. Truncate
$g_{B_0}$ in~\eqref{eq:field-A} at distance $R$ and make the
coupling on a box containing $Q_x$, its smoothing neighborhoods
and $B(x,u+R)$. Joint stationarity makes the mean of the product
of $v$ with this truncated field constant on the support of
$\nabla w$, so its integral against $\nabla w$ also vanishes in
expectation. The discarded part costs at most
$CS^2u^{-1}\|g_{B_0}\ind_{\{|z|>R\}}\|_2$, which vanishes as
$R\to\infty$ at fixed $u,S$. The other bounds on the fit are
uniform in the box used for this coupling.

To bound the empirical penalty, take the grid in
Lemma~\ref{lem:gridbounds}\ref{it:grid-local} on $Q_x$ with
$l\asymp S^{1/d}$, $l\le S^{1/d}$ and counts $N_C$. On cells meeting the support of $w$,
\[
 \sum_{X_i\in C} v(X_i)^2
 \le 2|C|\sup_C v^2+S^4(N_C-2|C|)_+ .
\]
Since $B(x,u)\subset x+[-2u,2u]^d$, the lemma gives
\begin{equation}\label{eq:cellvar}
 \sum_{C:\,C\cap B(x,u)\ne\varnothing}|C|\sup_C v^2
 \le C'\left(\int_{Q_x} v^2+u^d S^3\right).
\end{equation}
The Poisson exponential formula yields $\E(N_C-2|C|)_+\le Ce^{-cS}$, and there are at
most $Cu^d/S$ cells. By $\supn w\le Cu^{-d}$ and~\eqref{eq:tests},
\begin{align*}
 \lambda\E\sum_i w(X_i)v(X_i)^2
 &\le C\lambda(S^4D_S^2+S^3)\\
 &\le C'\kappa^3 K/u\le C'\bd/u .
\end{align*}
This proves the mean bound since $\sqrt K/S\le\bd/u$.

For the variance take increasing finite deterministic subclasses
containing zero with uniformly dense union and write $Y_l,v_l$
for the maxima and measurable maximizers. As the criterion is
continuous in $v$, $Y_l\uparrow Y_A$. The convergence is in $L^2$
since $Y_l\ge0$, and after discarding both penalties we have
\[
 Y_l\le S^2\left\{\sum_i w(X_i)|\xi_i|
      +2\int|\nabla w|\,|G_{B_0}|+C\int|D^2w|\right\}.
\]
The right side has finite second moment by~\eqref{eq:Pmom}
and the Poisson exponential formula.

Apply~\eqref{eq:ibp} to $S_\tau v_l$ using the
stationary measure $T_A$. The term with both derivatives on
$S_\tau v_l$ is bounded above by $A:S_uT_A(x)$. Subtract the
mean measure in the term with $D^2w$, and subtract $G_{B_0}$
from the divergence. By~\eqref{station} with $A'=B_0$ and $v_0=0$,
letting $\tau\downarrow0$ gives
\[
 Y_l+\tfrac12 C_2\mathcal J(v_l)\le A:S_uT_A(x)+X,\qquad
 \E X\le C\{\bd/u+|A-B_0|u^{-1+0.01}\}.
\]
Here we took $C_2$ at least twice the coefficient in~\eqref{station}
and discarded the nonpositive empirical penalty. Since
$A:DF(A)=F(A)$, taking expectations and using the mean bound
proves
\begin{equation}\label{eq:cube-moment}
 \limsup_l\E\fint_{Q_x} v_l^2
 \le C S^4\alpha_S^{-1}
       \{\bd/u+|A-B_0|u^{-1+0.01}\}.
\end{equation}

In~\eqref{eq:cube-Y} both the field and the empirical penalty
are present. Extend $wv$ by zero. For each fixed function in
the finite class, Fubini in $L^2$ and the isometry of the
marked integral give
\begin{align*}
 \int wv\,\dd\Xi-2\int v\nabla w\cdot G_{B_0}
  &=\int a_v\,\dd\Xi,\qquad a_v(z)=w(z)v(z)+H_v(z),\\
 H_v(z)&=-2\int v(y)\nabla w(y)\cdot g_{B_0}(y-z)\,\dd y .
\end{align*}
The identities hold simultaneously for the finite class.
The integrals can be realized as almost sure and $L^2$ limits
of sums on increasing balls by martingale convergence.

For insertion of $(z,t)$ let $Y_l^+,v_l^+$ denote the new maximum and maximizer. Evaluating
each objective at the other maximizer gives
\[
 t a_{v_l}(z)-2\lambda w(z)v_l(z)^2
 \le Y_l^+-Y_l\le t a_{v_l^+}(z).
\]
With $\Phi$ the standard normal law, the Poisson variance
inequality and the Poisson summation identity yield
\begin{align}
 \var(Y_l)
 &\le \E\int_{\R^d}\int_\R |Y_l^+-Y_l|^2\,\dd\Phi(t)\,\dd z
 \nonumber\\
 &\le 2\E\int |a_{v_l}(z)|^2\,\dd z
     +\E\sum_i\xi_i^2|a_{v_l}(X_i)|^2
     +8\lambda^2\E\int w^2v_l^4 .
 \label{eq:addremove}
\end{align}
In the second inequality we used the lower bound for a negative
increment, bounding its square by
$2t^2|a_{v_l}(z)|^2+8\lambda^2w(z)^2v_l(z)^4$. For a positive
increment we used the square of the upper bound. In the latter
integral the inserted point
becomes an observed point. This identity follows by conditioning
on the number of points in a bounded window, using
$k\PP(N=k)=\E N\,\PP(N=k-1)$ for the Poisson count $N$, and
then increasing the window.

For the first inequality, condition on the observations outside
a bounded window $W$ and approximate its Poisson sample by the
independent slots in the proof of Lemma~\ref{lem:class-concentration}. In the
Efron--Stein bound with $m$ slots, replacements with just one of
the two slots occupied contribute
\[
 |W|(1-|W|/m)\,\E|Y_l^+-Y_l|^2 ,
\]
where the expectation uses the other $m-1$ slots, an independent
uniform $z$ in $W$ and an independent mark. The factor $1/2$ in
the variance bound accounts for the two possible orders. The
total from pairs of occupied slots is $O_W(m^{-1})$ since the
change is bounded by the sum of the two absolute marks times
$\max_v\sup_W|a_v|$ plus $4\lambda\|w\|_\infty S^4$. Conditional on the count, the locations and
marks have their Poisson conditional law. The counts converge in
law and the absolute mark sum has uniformly bounded fourth moments
on $W$, so both the conditional variance and the contribution from
the single occupied slot converge. Integrate over the exterior
and let $W$ increase to $\R^d$. The exterior tail is trivial by
independence on disjoint annuli. Hence the expected conditional
variance tends to $\var(Y_l)$, which proves the first inequality
of~\eqref{eq:addremove}.

The last integral in~\eqref{eq:addremove}, multiplied by
$8\lambda^2$, is at most $Cu^{-2d}\int_{Q_x}v_l^2$ since
$\lambda S^2\le1$.
For $wv_l$, the integral in~\eqref{eq:addremove} is at most
$Cu^{-2d}\int_{Q_x} v_l^2$. To bound the observed sum, use the
cells in~\eqref{eq:cellvar}. If $M_C=\sum_{X_i\in C}\xi_i^2$,
the exponential formula gives
$\E\exp(M_C/4)=\exp((\sqrt2-1)|C|)$. For fixed large $K_1$,
$\E(M_C-K_1|C|)_+\le Ce^{-c|C|}$. Bound the part with $K_1|C|$
by~\eqref{eq:cellvar} and use $v_l^2\le S^4$ on the excess.
After multiplication by $Cu^{-2d}$ the latter contributes at
most $Cu^{-2d}(u^d/S)S^4 e^{-cS}\le Cu^{-d}S^3$.

For $H_v$ put $p_1(z)=(1+|z|)^{1-d}$. The integral of $p_1(z-y)$
over $B(x,u)$ is $O(u)$ for $|z-x|\le3u$. Since
$|g_{B_0}|\le Cp_1$, Cauchy--Schwarz gives
\begin{equation}\label{eq:Htail}
 |H_v(z)|^2\le
 \begin{cases}
 C u^{-2d-1}\displaystyle\int_{B(x,u)}p_1(z-y)v(y)^2\,\dd y,
      &|z-x|\le3u,\\[4pt]
 C u^{-d-2}|z-x|^{2-2d}\displaystyle\int_{B(x,u)}v^2,
      &|z-x|>3u .
 \end{cases}
\end{equation}
Since $\int_{|z-x|>3u}|z-x|^{2-2d}\,\dd z\le C u^{2-d}$, the
two regions give $\int H_v^2\le Cu^{-2d}\int_{Q_x}v^2$.
For the observed sum partition $\R^d$ into cells of side
$u^{1/d}$. Uniformly in $y\in B(x,u)$,
\begin{align*}
 u\sum_{C:\,C\cap B(x,3u)\ne\varnothing}\sup_{z\in C}p_1(z-y)
 &\le C'u,\\
 u\sum_C\sup_{\substack{z\in C\\|z-x|>3u}}|z-x|^{2-2d}
 &\le C'u^{2-d},
\end{align*}
with an empty supremum taken as zero. The first bound uses
$p_1\le1$ on the bounded number of cells within two cell diameters
of $y$ and integrates the decreasing kernel outside. The second
follows by radial integration from distance $2u$ for large $u$.
Thus the contribution of $K_1u$ in the bound for $M_C$ is at most
$Cu^{-2d}\int_{Q_x} v_l^2$. For the excess use $v_l^2\le S^4$ before
taking expectations. The same sums with $K_1u$ replaced by
$Ce^{-cu}$ give at most $Cu^{-d-1}S^4e^{-cu}\le Cu^{-d} S^3$.

Combining the two bounds for $wv_l$ and $H_{v_l}$ with
\eqref{eq:addremove} gives
\[
 \var(Y_l)\le C u^{-d}\left(S^3+\E\fint_{Q_x}v_l^2\right).
\]
Now pass to the limit and use~\eqref{eq:cube-moment}.
Since $\alpha_S\ge(S/u)^2$, $d\ge5$ and $S\le u$, we have
$u^{-d}S^3\le u^{-2}$ and
$u^{-d}S^4\alpha_S^{-1}\le u^{4-d}\le u^{-1}$.
This proves~\eqref{mom}.
\end{proof}

\subsection{A Lower Bound for the Smoothed Measure}\label{sec:lower-cube}

\begin{lemma}\label{lem:dual-lower}
Use the setting of Lemma~\ref{lem:cube-Y}. Let $T$ be a random
positive semidefinite matrix measure on $Q_x$ and put $U_0=S_uT(x)$.
Suppose that almost surely for all smooth $\phi$ supported
in the interior of $Q_x$,
\begin{equation}\label{eq:local-equation}
 -\int D^2\phi:\dd T=\int\phi\,\dd\Xi
              -\lambda\sum_i u_i\phi(X_i)+\sum_i\rho_i\phi(X_i),
 \qquad \rho_i\ge0 .
\end{equation}
Allow both sums to be absent. Suppose also that a common
nonnegative integrable $X_x$ satisfies
\begin{equation}\label{eq:local-product}
 \begin{aligned}
 &\left|\int v_\tau D^2w:(\dd T-DF(B_0)\,\dd y)\right|
       +2|\langle\diver T-G_{B_0},v_\tau\nabla w\rangle|\\
 &\qquad\le C_1\mathcal J(v)+X_x
 \end{aligned}
\end{equation}
for all competitors in~\eqref{eq:cube-Y} over the enlarged
interval and all $v_\tau=S_\tau v$, $0<\tau\le1/8$, with
$C_1$ fixed. Put
\begin{equation}\label{eq:local-cost}
 C_x=\tfrac{\lambda}{8}\sum_i w(X_i)u_i^2
                      +u^2\sum_i w(X_i)\rho_i ,
\end{equation}
taking $C_x=0$ when the sums are absent. Then
\begin{equation}\label{eq:bothdual}
 \E[B_0:U_0+C_x]\ge F(B_0)+c\E\Psi(U_0-DF(B_0))
                                  -C\bd/u-\E X_x .
\end{equation}
The constants $c,C$ are independent of $\kappa,N_0,K$ and
$\lambda$.
\end{lemma}
\begin{proof}
Test~\eqref{eq:local-equation} at $w S_\tau v$ with $v$ as
in~\eqref{eq:cube-Y}. Integrating the
mixed term by parts as in~\eqref{eq:ibp}, and using
$A+D^2 S_\tau v\succeq0$, gives
\begin{align*}
 \int w S_\tau v\,\dd\Xi
 &\le A:U_0+\int S_\tau vD^2w:\dd T
           +2\langle\diver T,S_\tau v\nabla w\rangle\\
 &\quad+\sum_i w(X_i)(\lambda u_i-\rho_i)S_\tau v(X_i).
\end{align*}
Use~\eqref{eq:local-product} for all the competitors at once.
Let $\tau$ decrease to zero.
Using $\lambda u_i v(X_i)\le\lambda u_i^2/8+2\lambda v(X_i)^2$
and $|v|\le u^2$, the sum costs at most the empirical penalty
plus $C_x$.
The term involving $G_{B_0}$ cancels the corresponding term in
\eqref{eq:cube-Y}. The remaining change in the deterministic
coefficient costs at most
\[
 C |A-B_0| u^{-2}\left(\fint_{Q_x} v^2\right)^{1/2}
 \le \tfrac12 C_2\mathcal J(v)+C_3|A-B_0|^2
\]
by $\alpha_S\ge(S/u)^4$ and the first term of $\mathcal J(v)$
in~\eqref{eq:alpha-finite}. Choosing $C_2$ also at least $2C_1$
gives
\begin{equation}\label{eq:cube-list}
 Y_A\le A:U_0+C_x+X_x+C_3|A-B_0|^2 .
\end{equation}
Both $C_2,C_3$ are independent of $\kappa$, and $X_x$ is common
to all $A$ in the enlarged interval.

Use Lemma~\ref{lem:matrix-choices}\textup{(ii)} with $B=B_0$,
$C_*=C_3+1$ and $r_0=u^{-1/2}$. Write $r_A=|A-B_0|$ and
$Z_A=Y_A-\E Y_A$. On its finite list,
\begin{align*}
 \E\max_{A\in\A}(|Z_A|-r_A^2)
 &\le \E|Z_{B_0}|+
       \sum_{r_A>0}\frac{\var(Y_A)}{r_A^2}\\
 &\le C\sqrt{\bd}/u+C\bd u^{-2}O(u)
                +Cu^{-2+0.01}O(\sqrt u)\le C'\bd/u .
\end{align*}
Here $|z|-r^2\le z^2/r^2$ for $r>0$, and the sums of $r_A^{-2}$
and $r_A^{-1}$ are geometric up to a bounded number of terms
at each distance. Subtract $(A-B_0):U_0$ in~\eqref{eq:cube-list}
and use the lower mean bound in Lemma~\ref{lem:cube-Y}. Thus
\begin{align*}
 B_0:U_0+C_x+X_x
 &\ge\max_{A\in\A}
 \{F(A)-(A-B_0):U_0-(C_3+1)r_A^2\}\\
 &\quad-\max_{A\in\A}(|Z_A|-r_A^2)-C\bd/u .
\end{align*}
Taking expectations and applying~\eqref{eq:dualorient} with
$r_0^2=1/u$ proves~\eqref{eq:bothdual}.
\end{proof}

\section[Technical Lemmas for Appendices~\ref*{sec:translationproof}, \ref*{sec:stationary}, \ref*{app:flow} and~\ref*{app:finite-flow}]%
 {Technical Lemmas for Appendices~\ref{sec:translationproof}, \ref{sec:stationary}, \ref{app:flow} and~\ref{app:finite-flow}}\label{app:localtools}

In this appendix we give the local estimates used for both the
periodic problem and the cube. The matrix norm $|\cdot|$ is the
Frobenius norm. The operators $S_t$ and the function $\Psi$ are
as in Section~\ref{sec:dualexist}. All Hessian inequalities for
nonsmooth functions are in the sense of distributions.

\subsection{Control of the Full Hessian}
\label{sec:fullhessian}

For a symmetric matrix $H$ write $|H|$ for its Frobenius norm,
$\Psi(H)=|H|^2/(1+|H|)$ and
\[
 \sigma_2(H)=\frac12\{(\tr H)^2-|H|^2\},\qquad
 \dev_B A=A-\frac{\tr(B^{-1}A)}d B .
\]
We use that $\sigma_2$ is nonnegative on positive semidefinite
matrices and its integral on a Hessian reduces to a boundary term.

\begin{lemma}\label{lem:fullhessian}
Let $L$ be sufficiently large, $0<R\le L$ and
$Q=[5R,L^2-5R]^d$. Let $v$ be smooth on a neighborhood of $Q$,
with $\|\nabla v\|_\infty\le K L$. Suppose
$B$ is a measurable symmetric matrix field with
$\mu I\preceq B(x)\preceq M_0 I$ on $Q$ for $\mu>0$ and set
$A(x)=B(x)+D^2v(x)\succeq0$. Then
\begin{equation}\label{eq:fullhessian}
 \int_Q\Psi(D^2v)\,\dd x
 \le C\int_Q\frac{|\dev_{B(x)}A(x)|^2}{\tr A(x)}\,\dd x
        +C\frac{|Q|}L ,
\end{equation}
where the quotient is zero at $A=0$ and $C$ depends only on
$d,\mu,M_0,K$. In particular this holds for $B(x)=D^2f(x/L^2)$ whenever
$f$ has the stated Hessian bounds. On a flat torus with periodic
$v$ the last term can be dropped, and no gradient bound is needed.
\end{lemma}

\begin{proof}
We show first that for fixed matrices satisfying the same bounds,
\begin{equation}\label{eq:sigmapoint}
 \sigma_2(A-B)\ge
       c\Psi(A-B)-C\frac{|\dev_B A|^2}{\tr A}.
\end{equation}
Write $\lambda=\tr(B^{-1}A)/d$, $E=\dev_B A$ and $s=\tr A$.
Then $s/(dM_0)\le\lambda\le s/(d\mu)$, $|E|\le C s$, and
$\sigma_2(B)\ge \binom{d}{2}\mu^2$. Expanding the quadratic form and using
Young's inequality for the mixed term gives
\begin{align*}
 \sigma_2(A-B)
 &= (\lambda-1)^2\sigma_2(B)
   +(\lambda-1)\{(\tr B)(\tr E)-B:E\}+\sigma_2(E)\\
 &\geq c_1(\lambda-1)^2-C_1|E|^2 .
\end{align*}
For $0<s\le S$ with $S=\max(2dM_0,1)$, use
$\Psi(A-B)\le |A-B|^2\le C((\lambda-1)^2+|E|^2)$ and
$|E|^2\le S|E|^2/s$. The case $s=0$ follows directly.
For $s>S$, $\lambda-1\ge s/(2dM_0)$. If $|E|\le c_2s$ for a
sufficiently small fixed $c_2$, the preceding lower bound is at
least $c_3s^2$, whereas $\Psi(A-B)\le Cs$. In the remaining case
$|E|^2/s\ge c_2^2s$. Since $\sigma_2(A)\ge0$, expanding
$\sigma_2(A-B)$ in $A$ and $B$ gives a lower bound $-Cs$.
These bounds prove~\eqref{eq:sigmapoint} in all cases.

The first divergence of $\nabla v\otimes\nabla v-|\nabla v|^2I$
is $(\Delta v)\nabla v-D^2v\nabla v$. Taking its divergence
cancels the two terms involving third derivatives and gives
\begin{equation}\label{eq:sigmaidentity}
 2\sigma_2(D^2v)=
 \operatorname{div}\operatorname{div}
 \big(\nabla v\otimes\nabla v-|\nabla v|^2I\big).
\end{equation}
In particular the integral vanishes on the torus. Integrating
\eqref{eq:sigmapoint} there proves the periodic assertion.

For the cube let $Q'$ be its concentric subcube obtained by removing
a strip of width $L$ along each face. Take $0\le\chi\le1$ smooth,
compactly supported in the interior of $Q$ and equal to one on $Q'$,
with $|D^2\chi|\le C/L^2$. A product of rescaled one-dimensional
cutoffs has these properties. The side length of $Q$ is comparable
to $L^2$, so $|Q\setminus Q'|\le C|Q|/L$. By~\eqref{eq:sigmaidentity}
and two integrations by parts,
\[
 \left|\int_Q \chi\,\sigma_2(D^2v)\,\dd x\right|
 \le C\|\nabla v\|_\infty^2\int_Q |D^2\chi|\,\dd x
 \le C'\frac{|Q|}L .
\]
Together with~\eqref{eq:sigmapoint} this bounds the integral of
$\Psi(D^2v)$ on $Q'$. On $Q\setminus Q'$ use
$\Psi(D^2v)\le |A|+|B|\le\tr A+C\le\Delta v+C'$.
The divergence theorem on $Q$ and $Q'$ gives
\[
 \int_{Q\setminus Q'}\Psi(D^2v)\,\dd x
 \le C'|Q\setminus Q'|+K L
    \big(\mathcal H^{d-1}(\partial Q)+\mathcal H^{d-1}(\partial Q')\big)
 \le C''\frac{|Q|}L .
\]
Adding the bounds proves~\eqref{eq:fullhessian}.
\end{proof}

\subsection{Covering under Bounds on the Smoothed Hessian}
\label{sec:energy-cover}

Fix a sufficiently large dyadic $M$. We consider either
$\Dom=[0,L^2]^d$ with $M\le L<2M$ or a torus of dyadic side
$N\ge M^2$. Fix a dyadic $1\le S\le M$. We use a sequence
$D_t$ satisfying the last three conditions in~\eqref{eq:envelope}.
Set $E_t=\min(1,D_{t\wedge S})$ for $t\ge1$ and $E_t=1$ for
$t<1$. Thus $E_t$ is nonincreasing and $E_s^2\le(t/s)E_t^2$
for $s\le t$.

\begin{lemma}\label{lem:energy-cover}
Let $\mathcal G$ be a deterministic class of continuous functions
on $\Dom$ such that, for a fixed $C_1$,
\begin{equation}\label{eq:entropy-assumption}
 \supn v\le C_1 M^2,\quad \Lip(v)\le C_1 M,\quad
 D^2v\succeq-C_1 I,\quad
 P_s(v)\le C_1D_s^2\quad(1\le s\le S).
\end{equation}
Let $T$ be the smallest dyadic integer at least $M^{5/4}$.
For every dyadic $S\le q\le T$ the class has a partition into at
most $\exp(C|\Dom|q^{-d})$ sets such that, in each set,
\begin{equation}\label{eq:entropy-diameter}
 \supn{v-v'}\le q^2/8,\qquad
 \|v-v'\|_{2,\Dom}^2\le Cq^4 E_q^2 .
\end{equation}
The constant depends only on $d,C_1$ and the kernel.
\end{lemma}

\begin{proof}
By Jensen's inequality and $S_{2t}=\psi_t*S_t$ we have
$P_{2t}(v)\le P_t(v)$, since translating $\Dom_{10t}$ by a
vector of length at most $t$ leaves it in $\Dom_{5t}$.
For this proof use the same definition of $P_t$ for $t<1$.
At every $0<t\le T$,
\[
 |D^2S_t v|\le\Delta S_t v+C.
\]
Indeed $D^2S_t v+C_1 I\succeq0$. The integral of the Laplacian
vanishes on the torus. On the cube the divergence theorem gives
$\big|\int_{\Dom_{5t}}\Delta S_t v\big|\le C M(L^2)^{d-1}$. Since
$\Psi(H)\le|H|$, these bounds and~\eqref{eq:entropy-assumption}
give
\begin{equation}\label{eq:cap}
 P_t(v)\le C E_t^2,\qquad 0<t\le T .
\end{equation}

Choose $1\le\rho<2$ so that the side length of $\Dom$ divided
by $\rho$ is a power of two. Use nested grids $\mathcal Q_t$
of cubes of side $\rho t$ for dyadic $S\le t\le T$.
Write $\Pi_Q$ for the $L^2(Q)$ projection onto affine functions.
We first prove that
\begin{equation}\label{eq:aff-error}
 \frac{1}{|\Dom|}\sum_{Q\in\mathcal Q_t}
      \int_Q\Psi\left(\frac{v-\Pi_Q v}{t^2}\right)
       \le C E_t^2 .
\end{equation}
For scalars we use the same function $\Psi(z)=|z|^2/(1+|z|)$.

Let $I_t$ be the union of grid cells contained in $\Dom_{6t}$.
For a dyadic $s\le t$, write $u=S_{s/2}v$. Evenness of $\psi_{s/2}$
gives
\[
 S_s v(y)-u(y)=
 \int\psi_{s/2}(z)\int_0^1(1-a)z^\top D^2u(y-az)z\,\dd a\,\dd z .
\]
Every translate in this integral lies in $\Dom_{5s/2}$ for
$y\in I_t$. By convexity of $\Psi$ and~\eqref{eq:cap},
\[
 \frac1{|\Dom|}\int_{I_t}\Psi\left(\frac{S_s v-S_{s/2}v}{s^2}\right)
 \le C P_{s/2}(v)\le C'E_s^2 .
\]
Telescope from $t$ down to zero. Apply Jensen's inequality with
weights proportional to $(s/t)^2$, whose sum is bounded, and use
$\Psi(cz)\le\max(c,c^2)\Psi(z)$ for $c\ge0$. As $S_s v\to v$
uniformly on $I_t$, this gives
\begin{align*}
 \frac1{|\Dom|}\int_{I_t}\Psi\left(\frac{v-S_t v}{t^2}\right)
 &\le C\sum_{s\le t}(s/t)^2E_s^2\\
 &\le C E_t^2\sum_{s\le t}s/t\le C'E_t^2.
\end{align*}

On $Q\subset I_t$ put $u=S_t v$ and
$\ell_Q(x)=\fint_Q\{u(y)+\nabla u(y)\cdot(x-y)\}\,\dd y$.
Taylor's formula along the segment from $y$ to $x$ gives
\begin{align*}
 \fint_Q\Psi\left(\frac{u-\ell_Q}{t^2}\right)
 &\le C\int_0^1\fint_Q\fint_Q
         \Psi(D^2u((1-a)y+ax))\,\dd y\,\dd x\,\dd a\\
 &\le C'\fint_Q\Psi(D^2u).
\end{align*}
For the last inequality change variables in $y$ for $a\le1/2$
and in $x$ otherwise. The inverse Jacobian is at most $2^d$.
Also $\supn{\Pi_Q h}\le C\fint_Q |h|$ by rescaling to the unit
cube. Applying this to $h=v-\ell_Q$ and using Jensen's inequality,
\[
 \fint_Q\Psi\left(\frac{v-\Pi_Qv}{t^2}\right)
 \le C\fint_Q\Psi\left(\frac{v-\ell_Q}{t^2}\right).
\]
Summation and~\eqref{eq:cap} prove the bound on $I_t$.

The remaining cells on the cube occupy at most a fraction $Ct/L^2$
of the volume. Subtract the value of $v$ at the center of each such
cell before projection. The Lipschitz bound gives
$\supn{v-\Pi_Q v}\le CMt$, so their total contribution to
\eqref{eq:aff-error} is at most $C(t/L^2)(M/t)\le C/M$.
Since $E_t^2\ge1/S\ge1/M$ for $t\ge S$, this proves~\eqref{eq:aff-error}.

We now construct the partition. Fix $q$. On each $Q\in\mathcal Q_t$,
$q\le t<T$, write the affine function
$\Pi_Q v-\Pi_{\widehat Q}v$ in the basis consisting of one and
the centered coordinates divided by $\rho t$. Here $\widehat Q$
is the parent of $Q$. At level $T$ use $\Pi_Q v$ itself.
The number of coefficients at level $t$ is
$J_t=(d+1)|\Dom|/(\rho t)^d$. Their sum of absolute values is
at most $CJ_t t^2 E_t$. Indeed, by $|z|\le C(\sqrt{\Psi(z)}+\Psi(z))$
and~\eqref{eq:aff-error},
\[
 \frac1{|\Dom|}\sum_{Q\in\mathcal Q_t}\int_Q |v-\Pi_Q v|
 \le Ct^2(E_t+E_t^2)\le C't^2E_t .
\]
Each coefficient on a child is bounded by
$C\fint_Q|v-\Pi_{\widehat Q}v|$, since the affine difference
equals $\Pi_Q(v-\Pi_{\widehat Q}v)$. Apply the preceding estimate
to the parents and use $E_{2t}\le E_t$. At the top,
$T^2E_T\ge M^{5/2}M^{-1/2}=M^2$, so the height bound suffices.

Divide the coefficients by $q^2 E_q(q/t)$ and round towards zero.
The resulting integer vector at level $t$ has $\ell_1$ norm at most
$CJ_t(t/q)^3$, since $E_t\le E_q$. If $m_t$ is the integer part
of this bound, there are at most $2^{J_t}\binom{m_t+J_t}{J_t}$
possibilities. Thus the logarithm of the number of lists over
all levels is bounded by
\[
 C\sum_{q\le t\le T}J_t(1+\log(t/q))\le C'|\Dom|q^{-d}.
\]
For two functions giving the same list, telescope the projections
from a cell $Q\in\mathcal Q_q$ through its ancestors. The
rescaled affine bases are uniformly bounded on $Q$, giving
\[
 \supn{\Pi_Q v-\Pi_Q v'}\le C\sum_{q\le t\le T}q^2 E_q(q/t)
 \le C' q^2 E_q .
\]
Using~\eqref{eq:aff-error} at $q$ for both functions now yields
$\fint_\Dom\Psi((v-v')/q^2)\le C E_q^2$.

Finally intersect these sets with a uniform cover of radius
$q^2/16$, assigning a function to the first covering ball
containing it. For $q\le M$ use the cells of $\mathcal Q_M$.
On each cell subtract its center from the coordinates, rescale
lengths by $\rho M$ and heights by $M^2$, and add a common
quadratic to obtain convex functions with bounded heights and
slopes. The entropy bound in Appendix~\ref{sec:boxes} gives a
log covering number of at most
\[
 C|\Dom|M^{-d}(M^2/q^2)^{d/2}=C|\Dom|q^{-d}.
\]
For $M<q\le C_2 M$ use the cover at $M$ and increase the
constant by a fixed factor. For $q>C_2 M$, one ball suffices
by the height bound if $C_2$ is sufficiently large. We now have
$|v-v'|\le q^2/8$, so $\Psi((v-v')/q^2)\ge c|v-v'|^2/q^4$.
This proves~\eqref{eq:entropy-diameter}.
\end{proof}

The next lemma bounds the marked sum in each part by the expected
supremum of the differences from a deterministic member. We use
the partitions above at all scales for the members and the
concentration bound in Lemma~\ref{lem:class-concentration} within each
part.

\begin{lemma}\label{lem:energy-chain}
In the setting of Lemma~\ref{lem:energy-cover}, take the partition
at $q=S$ and choose any deterministic $v_0\in\B$ for each nonempty
part $\B$. With probability at least
$1-C\exp(-c|\Dom|M^{-5d/4})$, simultaneously for all parts,
\begin{equation}\label{eq:allparts}
 \sup_{v\in\B}\ZL(v)
 \le \E\sup_{v\in\B}\ZL(v-v_0)+C S^{2-d/2} E_S .
\end{equation}
\end{lemma}
\begin{proof}
For deterministic $u$ the Poisson exponential formula gives
\[
 \log\E\exp\{z|\Dom|\ZL(u)\}
 =\int_\Dom(\exp(z^2u^2/2)-1)
 \le Cz^2|\Dom|\|u\|_{2,\Dom}^2
 \qquad (|z|\supn u\le1).
\]
Thus for $y>0$ a two-sided Chernoff bound gives
\[
 \PP\left\{|\ZL(u)|>C\left(\|u\|_{2,\Dom}\sqrt{y/|\Dom|}
                  +\supn u\,y/|\Dom|\right)\right\}\le 2e^{-y}.
\]
Take representatives of all parts at each level $q$ from $S$ to
$T$, using the given choices at $S$. Connect each representative
to the representative of its part at $2q$ and those at $T$ to zero.
Below the top level both functions belong to the same part at $2q$.
Thus a difference at $q$ has uniform norm at most $Cq^2$ and
normalized $L^2$ norm at most $Cq^2 E_q$. At the top use
$T^2E_T\ge M^2$. The number of differences at $q$ is at most
$\exp(C|\Dom|q^{-d})$. Take $y=C_3|\Dom|q^{-d}$ with $C_3$
larger than this entropy constant. Except on an event of
probability at most $2\exp(-c|\Dom|q^{-d})$, all the marked sums
of these differences have absolute value at most
\[
 C(E_q q^{2-d/2}+q^{2-d})\le C'E_q q^{2-d/2}
\]
since $E_q\ge q^{-1/2}$. The sum over $q$ is at most
$C E_S S^{2-d/2}$ as $d>4$ and $E_q\le E_S$.
The sum of the failure probabilities is bounded by
$C\exp(-c|\Dom|M^{-5d/4})$ since $|\Dom|T^{-d}\gtrsim M^{3d/4}$.
This controls every $\ZL(v_0)$ at level $S$.

For each part at this level apply Lemma~\ref{lem:class-concentration}
to $r=v-v_0$ using~\eqref{eq:entropy-diameter} at $q=S$.
Taking $a_1$ in~\eqref{eq:classconc}
larger than the constant in the log cardinality of the partition
bounds the failure probability after the union bound by
$\exp(-c|\Dom|S^{-d})$. Adding the bound on the representatives
proves~\eqref{eq:allparts}.
\end{proof}

\subsection{A Product Estimate for a Positive Matrix Measure}
\begin{lemma}\label{lem:pair}
Let $1\le S\le R/1024$ be dyadic and let
$Q_x=x+[-4R,4R]^d$. Suppose $w$ is supported on the ball
$B(x,R)$ and $|D^j w|\le C_j R^{-d-j}$ for $0\le j\le4$.
Suppose $D^2v,D^2v_0\succeq-M_1 I$ on $Q_x$ in distributions, and
$|v-v_0|\le S^2$. Put $r=v-v_0$ and $r_\tau=S_\tau r$
for $0<\tau\le1/8$. Let $T$ be a positive semidefinite matrix
measure and $T_*$ a constant matrix of bounded norm. Write
\[
 P_s^{\rm loc}=\fint_{Q_x}\{\Psi(D^2S_s v)+\Psi(D^2S_s v_0)\},\qquad
 D_s'=\fint_{Q_x}\Psi(S_s T-T_*) .
\]
These two integrals and the one in~\eqref{eq:pair-bad} may be restricted to $x+[-3R,3R]^d$, keeping the
normalization $|Q_x|^{-1}$, if the functions or measures are
defined only on $Q_x$. There exists a nonnegative quantity
$B_{S,x}(v_0,T)$, zero when $v_0=0$, such that
\begin{align}
 &\left|\int
   \{2\nabla w\otimes\nabla r_\tau+r_\tau D^2w\}
                       :(T-T_*\,\rd y)\right|\nonumber\\
 \leq&\; \frac{C}{R}
   +C\frac SR\left\{B_{S,x}(v_0,T)
                 +\fint_{Q_x}\frac{r^2}{S^4}\right\}
   +C\sum_{1\le s\le S}\frac{s}{R}(P_s^{\rm loc}+D_s').
 \label{eq:pair}
\end{align}
The sum is over dyadic $s$. For deterministic $v_0$ and a random
$T$ with $\E T\preceq C I\,\rd y$,
\begin{equation}\label{eq:pair-bad}
 \E B_{S,x}(v_0,T)\le C'\fint_{Q_x}\Psi(D^2S_S v_0).
\end{equation}
The constants may depend on $d,M_1$, the kernel, the derivative
bounds for $w$ and the bound on $|T_*|$. They are independent
of $\tau,S,R,x$. The estimate
also holds on a torus by applying it to periodic lifts.
More generally, the same bound holds with the matrix in braces
in~\eqref{eq:pair} replaced by
\begin{equation}\label{eq:pair-fields}
 \sum_{l=1}^d A_l\,\partial_l r_\tau+r_\tau B ,
\end{equation}
where $A_1,\ldots,A_d,B$ are matrix fields supported on $B(x,R)$
and satisfying
\[
 |D^j A_l|\le C_jR^{-d-1-j},\qquad |D^jB|\le C_jR^{-d-2-j},
 \qquad j=0,1,2 .
\]
In particular, taking $A_l=2a\otimes e_l$ permits separate
coefficients $a$ and $B$ in place of $\nabla w$ and $D^2w$.
\end{lemma}

\begin{proof}
We prove the estimate for~\eqref{eq:pair-fields}.
Let $H^v=M_1 I\,\rd y+D^2v$ and $H^{v_0}=M_1 I\,\rd y+D^2v_0$.
Use nested axis-parallel dyadic grids. All cubes are half-open,
and when estimating masses we may use their closures. The notation $kC$ denotes
concentric dilation of a cube $C$. We consider only cells within
distance $2R$ in the maximum norm from $x$. All enlarged cells
used for bounds on the support of the test lie inside
$x+[-3R,3R]^d$ since $S\le R/1024$.

We first relate the mass on a cell to the smoothed quantities
on a slightly larger cell. For a positive semidefinite measure $A$ and a bounded constant
matrix $A_*$, the inequality
$\Psi(U-A_*)\ge c\tr U-C'$ for $U\succeq0$ gives
\begin{equation}\label{eq:pair-mass}
 \tr A(kC)\le C_k s^d+
              C'\int_{(k+6)C}\Psi(S_s A-A_*)\,\rd y
\end{equation}
on a cube $C$ of side $s$. Indeed, the integral of $\tr S_s A$
over $(k+6)C$ dominates $\tr A(kC)$ by the support of the kernel.
When $\tr A(kC)>K_k s^d$ for a sufficiently large fixed $K_k$,
the integral on the right controls both $s^d$ and $\tr A(kC)$.
We use this with $(A,A_*)$ equal to $(H^v,M_1 I)$, $(H^{v_0},M_1 I)$
or $(T,T_*)$.

For a convex $g$ on $20C$, there is an affine function $\ell$ with
\begin{equation}\label{eq:pair-slope}
 \sup_{5C}|g-\ell|+s\Lip_{4C}(g-\ell)
 \le C' s^{2-d}\tr(D^2g)(20C).
\end{equation}
For smooth $g$ choose $\ell$ to make the averages of $g-\ell$ and
its gradient vanish on $10C$. Two applications of the $L^1$
Poincar\'e inequality bound the mean absolute value of $g-\ell$
there by the right side, since $|D^2g|\le\tr D^2g$. Jensen's
inequality on balls of radius $s/2$ gives the upper bound on
$8C$. For $y\in5C$ average the inequality
$2(g-\ell)(z)-(g-\ell)(2z-y)\le(g-\ell)(y)$ over the ball
of radius $s/4$ about the center of $C$. This gives the lower
bound on $5C$. Secants now bound all slopes on $4C$.
Interior mollification proves the same estimate for convex $g$,
using the margin from $10C$ to $20C$ and passing to a convergent
subsequence of the affine functions.

For cubes of side $S$ write
\[
 m_C=S^{-d}\tr H^{v_0}(20C),\qquad
 B_{S,x}(v_0,T)=R^{-d}
 \sum_{\substack{C\cap B(x,R)\ne\varnothing\\m_C>K}}
                (1+m_C)\tr T(C)
\]
with $K$ a sufficiently large fixed constant. This vanishes for
$v_0=0$ and satisfies~\eqref{eq:pair-bad} by~\eqref{eq:pair-mass},
the bound on $\E T$ and bounded overlap. Apply~\eqref{eq:pair-slope}
to $g=M_1|\cdot|^2/2+v_0$ on $C$. After subtracting the same affine
function from $M_1|\cdot|^2/2+v$, its values on $5C$ are bounded by
$C'S^2(1+m_C)$ since $|r|\le S^2$. Bounding both sets of slopes on
$4C$ gives
\begin{equation}\label{eq:pair-first}
 \sup_C|\nabla r_\tau|+\sup_C|\nabla S_S r_\tau|
 \le C' S(1+m_C).
\end{equation}
This bound depends only on $v_0$, even when $v$ is selected using $T$.

The estimate at scale $S$ controls the error where the
approximation must stop at the first scale. At each dyadic scale $1\le s\le S$, call a grid cell $C$ of side
$s$ bad if $\tr(T+H^v+H^{v_0})(100C)>K's^d$. Take $K'$ large enough
for~\eqref{eq:pair-mass} to apply to at least one of the three
measures above its corresponding threshold. By bounded overlap,
\begin{equation}\label{eq:pair-count}
 \sum_{C\ \mathrm{bad}} s^d\le C' R^d(P_s^{\rm loc}+D_s').
\end{equation}
Choose a smooth $0\le a_s\le1$ which vanishes on a neighborhood
of every bad cube, equals one outside their concentric triples,
and satisfies $|D^j a_s|\le C_j s^{-j}$ for $j=1,2$. For example,
multiply fixed rescaled cutoffs vanishing on $(3/2)C$ and equal
to one off $3C$. Put $\chi_s=\prod_{s\le t\le S} a_t$ and
$\chi_{2S}=1$. Geometric summation gives the same derivative
bounds for $\chi_s$. Every cell meeting the support of $\chi_s$
is good at scale $s$.

For $u=r_\tau$ or $u=\nabla r_\tau$, write $u_s=S_s u$.
The following identity stops the approximations where the local
mass first becomes large.
\begin{align*}
 u&=u_S+\sum_{2\le s\le S}\chi_s(u_{s/2}-u_s)\\
     &+\sum_{1\le s\le S}(\chi_{2s}-\chi_s)(u-u_s)
        +\chi_1(u-u_1).
\end{align*}
We first estimate the second line. For a value remainder $z$
and the corresponding gradient remainder $p$, we use
\[
 \left|\sum_{l=1}^d A_l p_l+zB\right|
 \le C R^{-d-1}(|p|+R^{-1}|z|).
\]
For $s<S$, each $s$-cell
meeting the support of $\chi_{2s}-\chi_s$ meets a good $2s$-cell
and the triple of a bad $s$-cell. The good cell bounds the $T$
mass on the smaller cell by $C s^d$. Applying~\eqref{eq:pair-slope}
on the good cell to both convex functions bounds the gradient
remainder by $Cs$ and the value remainder by $Cs^2$. Indeed, after
subtracting the two affine functions, the gradient variation is
bounded by $Cs$, and the averaging operator reproduces affine
functions by evenness. The neighborhoods used for both convolutions
lie in the concentric quadruple of the good cell. Each bad cell meets at most a dimension-dependent number of these
smaller cells after tripling its side. Their contribution in
\eqref{eq:pair} is bounded by $C(s/R)(P_s^{\rm loc}+D_s')$ by
\eqref{eq:pair-count}. The last term $\chi_1(u-u_1)$ is supported
on good unit cubes and contributes at most $C/R$.

For $s=S$ use~\eqref{eq:pair-first} and $|r|\le S^2$. On cells
where $m_C\le K$, the total $T$ mass over the cells meeting
the triples of bad cells is at most $C R^d(P_S^{\rm loc}+D_S')$ by
\eqref{eq:pair-count} and~\eqref{eq:pair-mass}. Where $m_C>K$,
use the definition of $B_{S,x}(v_0,T)$ for the part integrated
against $T$ and~\eqref{eq:pair-mass} for the Lebesgue part.
This gives an additional $C(S/R)B_{S,x}(v_0,T)$.

It remains to estimate the first line of the decomposition.
For $2\le s\le S$ define
\[
 G_s=\chi_s\left\{\sum_{l=1}^d A_l\,\partial_l(S_{s/2}-S_s)r_\tau+
                  ((S_{s/2}-S_s)r_\tau) B\right\}.
\]
On each grid cube $C$ of side $s$ there are coefficients $b_C$
satisfying
\begin{align}
 \sup_C |D^jG_s|&\le C_j R^{-d}(s/R)s^{-j}b_C,
                   \qquad j=0,1,2,\nonumber\\
 R^{-d}\sum_C s^d b_C^2&\le C'P_{s/4}^{\rm loc}.
 \label{eq:pair-coeff}
\end{align}
For $s=2$, replace $P_{s/4}^{\rm loc}$ on the right by one.
To see this, use $S_s=\psi_{s/2}*S_{s/2}$, where this notation
means composition with convolution by $\psi_{s/2}$. Taylor's
formula and evenness control the value and first derivative of
the difference by $Cs^2$ and $Cs$ times a local supremum of
$|D^2S_{s/2}r_\tau|$. The second derivative is controlled by
the same supremum and the third by a supremum of
$|D^3 S_{s/2}r_\tau|$. Since
$S_{s/2}=\psi_{s/4}*S_{s/4}$, the product rule gives the first
bound with
\[
 b_C=C' s^{-d}\int_{8C}|D^2S_{s/4}v-D^2 S_{s/4}v_0|\,\rd y
\]
on cells meeting the support of $G_s$ or its derivatives, and
zero elsewhere. The additional convolution of radius $\tau$
is contained in this enlargement. Every cell with nonzero $b_C$
is good, so the integral of $1+|D^2S_{s/4}v|+|D^2S_{s/4}v_0|$
on $8C$ is at most $C's^d$. Cauchy--Schwarz with this weight,
$\Psi(A)=|A|^2/(1+|A|)$ and bounded overlap give the second
bound in~\eqref{eq:pair-coeff}. For $s=2$ the bound $b_C\le C'$
suffices.

Let $G_S^0=\sum_{l=1}^d A_l\,\partial_l S_S r_\tau+
             (S_Sr_\tau)B$.
For this term the first estimate in~\eqref{eq:pair-coeff} holds
with $s=S$ and
$b_C=C'(S^{-d}\int_{8C}r^2/S^4)^{1/2}\le C'$, by direct
differentiation of the smoothing kernel. Set
$L_S=\fint_{Q_x}r^2/S^4$. In both cases, for the corresponding
coefficients we have
\begin{equation}\label{eq:pair-weight}
 R^{-d}\sum_C b_C^2\{s^d+\tr T(8C)\}\le C' J_s ,
\end{equation}
where $J_s=P_{s/4}^{\rm loc}$ for $G_s$ with $s\ge4$ and $J_2=1$ for
$G_2$. For $G_S^0$ use $J_S^0=L_S+D_S'$ in place of $J_s$,
even when $G_S$ also occurs at this scale.
For the $G_s$ this follows from goodness, and for $G_S^0$ use
$\tr T(8C)\le C S^d+C\int_{14C}\Psi(S_S T-T_*)$ by
\eqref{eq:pair-mass}, together with $b_C\le C'$.

For either field $G$ at scale $s$, use $J$ for the
corresponding right-hand quantity $J_s$ or $J_S^0$. Telescope the measure
$D=T-T_*\,\rd y$ by evenness of the kernels.
\begin{align*}
 \int G:D
 &=\int G:(S_s T-T_*)\,\rd y
 +\sum_{1\le t<s}\int(G-\psi_t*G):(S_t T-T_*)\,\rd y\\
 &+\int(G-S_1 G):D .
\end{align*}
For the difference at $t<s$, Taylor's formula and
\eqref{eq:pair-coeff} give a factor $(t/s)^2$ in the bound for
$|G-\psi_t*G|$, allowing a sum over neighboring $b_C$ since the
kernel is supported on a ball of radius $t$. With $t=s$ the same
bound holds for $|G|$. Thus by Cauchy--Schwarz with weight
$1+|S_tT-T_*|$ and~\eqref{eq:pair-weight}, each of the terms
integrated against Lebesgue measure is bounded by
\[
 C(s/R)(t/s)^2\sqrt{J D_t'}.
\]
Indeed, for each contributing coefficient the integral of the
weight on its neighboring cells is at most
$C'(s^d+\tr T(8C))$ by the support of $K_t$. The last term has
the same bound with $t=1$ and $D_t'$ replaced by $1+D_1'$.
For that term apply Cauchy--Schwarz with respect to
$\tr T+\rd y$ and use~\eqref{eq:pair-mass} at scale one for its
total mass in the region, bounded by $C R^d(1+D_1')$.
Finally use $2\sqrt{ab}\le a+b$ and
\[
 \sum_{1\le t\le s}(t/s)^2\le C,\qquad
 \sum_{s\ge t}(s/R)(t/s)^2\le Ct/R .
\]
Indeed the terms with $J_s$ for $s\ge4$ contribute at most
$C\sum_{t\le S}(t/R)P_t^{\rm loc}$ after setting $t=s/4$. The $s=2$
term costs $C/R$. The separate term with $J_S^0$ contributes
at most $C(S/R)(L_S+D_S')$. The unsmoothed remainders add
$C(1+D_1')/R$. Together with the bounds on the stopped cells
these estimates prove
\eqref{eq:pair} for the fields in~\eqref{eq:pair-fields}, uniformly
in the initial mollification radius.
\end{proof}

\section[Technical Lemmas for Appendix~\ref*{sec:comparisonproof}]%
 {Technical Lemmas for Appendix~\ref{sec:comparisonproof}}\label{sec:finite}

We return to the cube $\Dom=[0,L^2]^d$ in the coordinates of
Section~\ref{sec:dualexist}. We use the scales $R_*$ and $M$
in~\eqref{scales}. All scale sums are dyadic.

\subsection{A Measure Associated with the Finite Regression Fit}

Append the vertices of $\Dom$ to the Poisson sample, fixing
their fitted values at $L^4$. Write $y_i$ for the optimal fitted
values in $\VL$ at the data points $X_i$, and put
$u_i=y_i-g(X_i)$ and $r_i=\xi_i-\lambda u_i$.

\begin{lemma}\label{lem:finite-dual}
There exist a positive semidefinite matrix measure $T$ on
$\Dom$ and nonnegative multipliers $\rho_i$ at the data points
and $\sigma_j$ at the vertices, all measurable in the sample,
such that almost surely, for every $\phi\in C^2(\Dom)$,
\begin{equation}\label{eq:finiteT}
 -\int D^2\phi:\dd T
 =\sum_{\rm data}(r_i+\rho_i)\phi(X_i)
                     -\sum_{\rm vertices}\sigma_j\phi(X_j).
\end{equation}
For the same measure and multipliers,
\begin{align}
 |\Dom| \VL
 &=\sum_i r_i u_i+\frac{\lambda}{2}\sum_i u_i^2\nonumber\\
 &=\int B:\dd T+\sum_j \sigma_j(L^4-g(X_j))
       +\sum_i\rho_i(L^4+g(X_i))+\frac{\lambda}{2}\sum_i u_i^2 .
 \label{eq:finitevalue}
\end{align}
In particular, $\E\tr T(\Dom)\le C |\Dom|$.
\end{lemma}

\begin{proof}
Condition on the Poisson sample, whose points are almost surely
distinct and interior. A vector of fitted values is feasible if
and only if $y_i\ge -L^4$ and
\[
 y_i\le\sum_{j\ne i} a_j y_j,\quad
 a_j\ge0,\quad \sum_{j\ne i}a_j=1,\quad
 \sum_{j\ne i}a_j X_j=X_i
\]
for every data point and every such choice of weights, including
weights on the vertices. Necessity follows by convexity
and the range constraint. For sufficiency, take the infimum of
the averages of the prescribed values over all representations
of a point by convex combinations. This gives a convex function
between the two bounds and agrees with the fitted values, since
a positive weight on $i$ itself can be moved to the left of its
inequality. Only extreme weights need be used, giving finitely
many constraints.

The feasible polytope is compact since each data point is a convex
combination of vertices. The objective multiplied by $|\Dom|$ is
strictly concave in the fitted values, with gradient $r$ at the
unique optimum. The normal cone of the polytope gives
nonnegative multipliers $\beta_{ia}$ and $\rho_i$ for the two types
of active constraints, with zero multipliers on inactive ones,
such that
\[
 r=\sum_{i,a}\beta_{ia}(e_i-a_{\rm data})-\rho .
\]
Here $a_{\rm data}$ denotes the weights on the data points,
with $a_i=0$.
Write $\sigma_j=\sum_{i,a}\beta_{ia}a_j$ for the vertices.
These choices can be made measurably. Enumerate the extreme
weights by their affinely independent supports, then enumerate
linearly independent subsets of active normals and use the
first with a nonnegative representation of $r$. Such a subset
exists by elimination of dependent columns. The fitted vector is
the projection of $(g(X_i)+\xi_i/\lambda)_i$ onto the polytope.
It is measurable by projecting onto the affine hulls of faces
and choosing the closest feasible projection. For the empty
sample take all multipliers to be zero.

For $z_{ij}=X_j-X_i$ define the positive matrix measure
\[
 T=\sum_{i,a}\beta_{ia}\sum_{j\ne i}a_j
       \int_0^1 (1-t)z_{ij}z_{ij}^{\top}
                      \delta_{X_i+t z_{ij}}\,\dd t .
\]
Taylor's formula and $\sum_j a_j z_{ij}=0$ give
\[
 -\int D^2\phi:\dd T
 =\sum_{i,a}\beta_{ia}\left\{\phi(X_i)-\sum_{j\ne i}a_j\phi(X_j)\right\}.
\]
Substituting the representation of $r$ gives~\eqref{eq:finiteT}.
Complementarity gives
$\sum_i r_i y_i=L^4(\sum_j\sigma_j+\sum_i\rho_i)$.
Applying~\eqref{eq:finiteT} at $g$ gives
\[
 \sum_i r_i g(X_i)=-\int B:\dd T-\sum_i\rho_i g(X_i)
                                    +\sum_j\sigma_j g(X_j).
\]
Subtracting this identity from the one for $\sum_i r_i y_i$
and adding $\lambda\sum_i u_i^2/2$ proves~\eqref{eq:finitevalue}.
All four terms on the right are nonnegative. Thus
$\E\tr T(\Dom)\le C |\Dom|$ by~\eqref{eq:scaled-transfer} and
$B\succeq\mu I$.
\end{proof}

We use the measure and multipliers of Lemma~\ref{lem:finite-dual}
throughout this appendix. On an interior box~\eqref{eq:finiteT}
gives~\eqref{eq:local-equation} since no vertex lies in the box.

\subsection{Fluctuations of the Smoothed Measures}\label{sec:HW}

In the lower comparison the smoothing radius will run up to $M$.
The optimal value controls the total mass of $T$, but we also
need to control its variation on each of these scales. Extend
$T$ by zero off $\Dom$ and put
\[
 Q_s=\fint_\Dom\E\Psi(S_sT-DF(B)),\qquad
 \Dom[b]=\Dom_b\cap\{y:|y-x_*|>b\},
\]
where $x_*$ minimizes $g$ on $\Dom$. We exclude a neighborhood of
$x_*$ because the lower constraint on the fitted values can be
active. Strong convexity and the first order inequality at $x_*$
give $L^4+g(y)\ge\mu |y-x_*|^2/2$ even if $x_*$ is on the boundary.

Choose a fixed $C_0$ large enough to contain the neighborhoods used
in the local tests below. To retain the cost of omitting the strip
and the positive terms in~\eqref{eq:finitevalue}, put
\begin{align}
 \Lambda&=\frac1{|\Dom|}\E\left[
 \lambda\sum_i u_i^2+\sum_i\rho_i(L^4+g(X_i))+
 \tr T(\Dom\setminus\Dom[C_0L])\right],\nonumber\\
 H&=1+\max_{s\le M}s Q_s+
       M\left(\Lambda+|\E\VL-\bar F|\right).
 \label{eq:HW}
\end{align}
Here $H$ denotes a scalar throughout this appendix. Since
$\Psi(z)\le |z|$, the mass estimate gives $Q_s\le C$.
Thus $H$ is finite by~\eqref{eq:scaled-transfer} and
\eqref{eq:finitevalue}. The aim is to bound it independently of $L$.

We will use two consequences of~\eqref{eq:HW}. In the interior
we allow the test function to depend on the sample, since we
will use $T$ to choose how to move the observations.

\begin{lemma}\label{lem:finite-fluctuations}
For each fixed $b>0$,
\begin{equation}\label{eq:strip-mass}
 |\Dom|^{-1}\E\tr T(\Dom\setminus\Dom[bL])\le C_b H/M .
\end{equation}
Fix $C\ge1$. For each dyadic $1\le s\le M$, let $\phi_y$ range
over $C^2$ functions supported on $B(y,Cs)$, of integral zero
and with derivatives of orders $i=0,1,2$ bounded by $C s^{-d-i}$.
Then
\begin{equation}\label{eq:mean-zero}
 \frac1{|\Dom|}\int_{\Dom_{(C+2)s}}
       \E\sup_{\phi_y}\Psi\left(\int\phi_y\,\dd T\right)\dd y\le C' H/s .
\end{equation}
The same bound holds for $\int\phi_y:\dd T$ with matrix tests
satisfying the conditions entrywise. The constant $C'$ may
depend on $C$. For the stationary measure $T_I$ and every fixed
$y\in\R^d$, the corresponding bound is
\begin{equation}\label{eq:stationary-zero}
 \E\sup_{\phi_y}\Psi\left(\int\phi_y\,\dd T_I\right)
 \le C' K/s\qquad(K\ge\max(1,A_M)).
\end{equation}
\end{lemma}

\begin{proof}
For $L<2$, \eqref{eq:strip-mass} follows from $M\le L$ and the
total mass bound. Suppose $L\ge2$.
For $y\in\Dom\setminus\Dom[bL]$, at least $2^{-d}$ of the mass of
$K_M(\cdot-y)$ lies in $\Dom\setminus\Dom[(b+1)L]$. Indeed, the
orthant pointing toward the center of the cube contains this
fraction of the mass, and $M\le L\le L^2/2$ for $L\ge2$. Integrating
$\tr S_MT\le C+C\Psi(S_MT-DF(B))$ on the enlarged strip and
using its volume fraction $O_b(1/L)$ gives~\eqref{eq:strip-mass}
since $Q_M\le H/M$.

For~\eqref{eq:mean-zero}, we may take the supremum over a
countable family of profiles $z\mapsto s^d\phi_y(y+sz)$ dense
in the uniform norm. Indeed, the measures have locally finite mass almost surely
and each translated integral is jointly measurable in $y$ and
the sample. Use
\[
 T=(T-S_1T)+\sum_{1\le t<s}(I-\psi_t*)S_tT+S_sT .
\]
Move the differences to the test. By symmetry and Taylor's
formula, $|\phi_y-S_1\phi_y|\le C's^{-d-2}$. The remaining
kernels $\phi_y-\psi_t*\phi_y$ for $t<s$ and $\phi_y$ for $t=s$
have zero integral and are bounded by $C's^{-d}(t/s)^2$.
All these kernels are supported in $U_y=B(y,(C+1)s)$.
Subtract $DF(B(y))$ from $S_tT$ and use
$|DF(B(z))-DF(B(y))|\le C'e$ on $U_y$ by~\eqref{scales}.
Use $\Psi(z)\le|z|$ for the first term. For the others apply
Jensen's inequality on $U_y$ and over the scales with weights
proportional to $(t/s)^2$. Since $\sum_{t\le s}(t/s)^2\le4/3$
and $\Psi(az)\le a^2\Psi(z)$ for $a\ge1$, we obtain
\begin{align*}
 &\sup_{\phi_y}\Psi\left(\int\phi_y\,\dd T\right)\\
 \leq&\ C's^{-d-2}\tr T(U_y)
       +C'\sum_{t\le s}(t/s)^2\left\{
             \fint_{U_y}\Psi(S_tT-DF(B))+e^2\right\}.
\end{align*}
The same estimates apply entrywise to matrix tests. Taking
expectations and integrating in $y$, we bound the left side
of~\eqref{eq:mean-zero} by
\[
 C's^{-2}+C'\sum_{t\le s}(t/s)^2(Q_t+e^2)\le C''H/s
\]
by Lemma~\ref{lem:finite-dual}, $Q_t\le H/t$ and $e^2\le 1/M$.
For $T_I$ use the same decomposition with $B=I$ and $e=0$.
Now $\E\tr T_I(U_y)=\tr DF(I)|U_y|$ and for every $z$,
$\E\Psi(S_tT_I(z)-DF(I))=D_t^*\le K/t$ by stationarity
and~\eqref{eq:AM}. Thus at each $y$ the resulting bound is
\[
 C's^{-2}+C'\sum_{t\le s}(t/s)^2 K/t\le C'' K/s .
\]
This proves~\eqref{eq:stationary-zero}, also for matrix tests.
\end{proof}

For a divergence-free vector field $b$ supported in the unit ball
with $\|b\|_{C^4}\le1$, put
\[
 Z_j(y;b)=j^{-d}\int B(y)Db((z-y)/j):\dd T(z).
\]
In the stationary problem use $B=I$ and $T=T_I$. With $m_j$ and
$\eta$ as in~\eqref{eq:parameters}, write
\begin{equation}\label{eq:Wdef}
 W=\max_{j\le M}j m_j(M)^\eta
 \begin{cases}
  \sup_b\E\Psi(Z_j(0;b)) & \text{in the stationary problem},\\
  \displaystyle\fint_\Dom\sup_b\E\Psi(Z_j(y;b))\,\dd y
                              & \text{on the cube}.
 \end{cases}
\end{equation}
We use a countable $C^1$-dense family for the supremum, since
the local mass has finite mean and $\Psi$ is Lipschitz. The
supremum is outside the expectation. The mass bound implies
finiteness of $W$. The extra factor $m_j(M)^\eta$ improves on
\eqref{eq:mean-zero} away from both endpoints and will allow
summation over the scales, since $\sum_{j\le u}m_j(u)^{-b}\le C_b$
for each $b>0$ by splitting at $\sqrt u$. We first prove the
product estimate in terms of $K$ and $W$, taking $K\ge\max(1,A_M)$
and requiring $K\ge H$ also on the cube.
Lemma~\ref{lem:finite-flow} then bounds $W$ in terms of $K$.

\subsection{Averaging the Hessian in the Dual Identity}\label{sec:coef}

For $16\le u\le M$ let $w_u=K_u$ or take the following
smooth radial probability density. Convolve $K_{u/16}$ with a
rescaled smooth radial probability density supported on $B(0,7u/8)$
and equal to a positive constant on $B(0,3u/4)$. The convolution
is supported on $B(0,u)$ and constant, at least $c u^{-d}$, on
$B(0,u/2)$.
In both cases $w_u=J*K_r$ with $r=u/16$ and
$\|D^iJ\|_1\le C_i u^{-i}$ for $0\le i\le2$, using four
iterations of $K_{2s}=\psi_s*K_s$ in the first case.
For $G=\Dom[C_1 L]$ with $C_1$ sufficiently large, put
\[
 m(y)=\int_G w_u(x-y)\,\dd x,\qquad
 I_G=\frac1{|\Dom|}\E\int_G B(x):(w_u*T)(x)\,\dd x .
\]
We need to replace $I_G$ by the first term
in~\eqref{eq:finitevalue} while retaining a bound for the omitted mass.

\begin{lemma}\label{lem:coeftest}
For every fixed $\delta>0$, $16\le u\le M$ and sufficiently large $M$,
\begin{equation}\label{coef}
 \frac1{|\Dom|}\E\int B:\dd T-I_G
 \ge\frac{\mu}{2|\Dom|}\E\int(1-m)\,\tr(\dd T)
       -\delta\Lambda-\frac{C_\delta}M-\frac{C\sqrt H}{u}.
\end{equation}
\end{lemma}
\begin{proof}
Extend $B$ by projecting its argument onto the cube.
Take $0\le\chi\le1$ smooth, supported on $\Dom[(C_1-6)L]$
and equal to one on $\Dom[(C_1-4)L]$, with derivatives of orders
one and two bounded by $CL^{-1},CL^{-2}$, respectively.
One can multiply one-dimensional cutoffs along the faces by
a radial cutoff about $x_*$. Then $\chi=1$ within $2u$ of
$\operatorname{supp}m$. We have
\[
 B-w_u*(\ind_G B)\succeq \chi(B-w_u*B)+\mu(1-m)I .
\]
Indeed where $\chi=1$ use $B\succeq\mu I$ on the omitted
centers. Elsewhere $m=0$ and the assertion follows by convexity
of the matrix interval.

Write $c_w u^2=\frac12\int z_1^2 w_u(z)\,\dd z$. To test
\eqref{eq:finiteT} we use
\[
 p=w_u*g-g-c_wu^2w_u*\Delta g .
\]
The operator on the right annihilates the quadratic Taylor
polynomial at each point. Within distance $u$ of that point,
the Taylor remainder and its first two derivatives are bounded
by $Cu^2e,Cue,Ce$. In the last convolution place the derivatives
on $w_u$ after taking the Laplacian of the remainder. Thus
$|D^i p|\le C u^{2-i}e$ for $0\le i\le2$ on the support of
$\chi$. In particular $\chi p$ extends by zero to a $C^2$ test.
We have
\begin{align*}
 \chi(B-w_u*B)
 &=-D^2(\chi p)-c_wu^2\chi\,(\Delta J*S_r B)\\
 &\quad+pD^2\chi+\nabla\chi\otimes\nabla p+\nabla p\otimes\nabla\chi .
\end{align*}
The last three terms cost at most $Ce\int(1-m)\,\tr(\dd T)$
since the derivatives of $\chi$ vanish wherever $m>0$.
In~\eqref{eq:finiteT} at $\chi p$ the marked sum has mean zero
and the vertex terms vanish. For the remaining terms use
\[
 \lambda |u_i\chi p(X_i)|\le\delta\lambda u_i^2+
 C_\delta\lambda u^4 e^2,\qquad
 |\chi p(X_i)|\le\delta(L^4+g(X_i)).
\]
The latter follows from $L^4+g\ge cL^2$ on the support and
$e\le M^{-1/2}$. Since $\lambda u^4 e^2\le1/M$, the normalized
expected cost is at most $\delta\Lambda+C_\delta/M$.

For the term involving $\Delta J$, move $S_r$ to $\chi T$ by
symmetry. Since $\int\Delta J=0$,
$\|u^2\Delta J*B\|_\infty\le Ce$. Replacing $S_r(\chi T)$ by
$\chi S_r T$ costs at most $Ce\int(1-m)\,\tr(\dd T)$, as
$\chi$ is constant within distance $r$ of any point with $m>0$.
Next replace $S_r T$ by $DF(B)$. The normalized expected cost is
bounded by
\[
 Ce(\sqrt{Q_r}+Q_r)\le C'e\sqrt{Q_r}
     \le C''\sqrt{H/(Mu)}\le C''\sqrt H/u ,
\]
using $|z|\le C(\sqrt{\Psi(z)}+\Psi(z))$ and $Q_r\le C$.
Finally Taylor's formula at $B(y)$ gives
\[
 \left|DF(B(y)):(u^2\Delta J*B)(y)
                  -(u^2\Delta J*F(B))(y)\right|\le Ce^2 .
\]
The constant term vanishes by the zero integral and the second
derivative of $F$ is bounded on the matrix interval. Moving both
derivatives to $\chi$, we obtain the bound
\[
 Ce^2+\frac{Cu^2}{|\Dom|}
       \left|\int\Delta\chi\,(J*F(B))\right|
 \le Ce^2+Cu^2 L^{-3}\le C'/M ,
\]
since the transition region has volume $O(|\Dom|/L)$.
Take $M$ large enough to absorb the two errors proportional to
$e\int(1-m)\,\tr(\dd T)$ into half of the positive trace term.
\end{proof}

At $u=M$, dropping the trace term and using~\eqref{eq:finitevalue}
and~\eqref{eq:HW} gives
\begin{equation}\label{pay}
 I_G-\frac1{|\Dom|}\int_G F(B(x))\,\dd x\le CH/M .
\end{equation}
Here $|\Dom\setminus G|/|\Dom|=O(1/L)$. We will use~\eqref{pay}
with $C_1<C_0/2$ and the kernel constant on the inner ball to
estimate $W$. In the final comparison we take $C_1>C_0+10$,
so that $m$ vanishes on $\Dom\setminus\Dom[C_0L]$ and the trace
in~\eqref{coef} controls the strip term in $\Lambda$.

\subsection{A Product Estimate on the Cube}\label{sec:cube-product}

Fix $K\ge\max(A_M,H)$ and dyadic $1\le u\le M$. To test the finite measure we
freeze the Hessian at $x\in\Dom[C_1L]$ with $C_1$ sufficiently
large. The required product estimate holds after integration
in $x$. Its proof is in Appendix~\ref{sec:productproofs}.

\begin{lemma}\label{lem:cube-product-final}
Let $1\le S\le\kappa u$ be dyadic, $\kappa\le2^{-10}$, and let
$w$ be supported on $B(x,u)$ with
$|D^iw|\le C_i u^{-d-i}$ through order six. Put $A=B(x)$,
$T'=T-DF(A)\,\dd y$. There exists a nonnegative $X_x$ such that
simultaneously for all $v\in C(Q_x)$ with $D^2v\succeq-M_1 I$,
$|v|\le S^2$ and all $v_\tau=S_\tau v$, $0<\tau\le1/8$,
\begin{equation}\label{eq:finite-final}
 \left|\int v_\tau D^2w:\dd T'\right|
       +2|\langle D_A(T),v_\tau\nabla w\rangle|
 \le C\mathcal J(v)+X_x .
\end{equation}
For any $N_0\ge2$,
\begin{equation}\label{eq:finite-final-x}
 \frac1{|\Dom|}\int_{\Dom[C_1 L]}\E X_x\,\dd x
 \le \frac{C_{N_0}+C(N_0^{-a}+\kappa^a)K}{u}.
\end{equation}
The constants denoted by $C$ are independent of $N_0,\kappa,K$.
\end{lemma}

\subsection{A Lower Bound for the Finite Maximum}\label{sec:lower-finite}

\begin{lemma}\label{lem:cube-lower}
For $K\ge\max(A_M,H)$, $N_0\ge2$ and a dyadic fraction
$\kappa\le2^{-11}$, let $u\le M$ be dyadic with $S=\kappa u$
sufficiently large. Then
\begin{equation}\label{eq:cube-close}
 \E\VL\ge\bar F+c(Q_u+\Lambda)-C\bd/u .
\end{equation}
The constants $c,C$ and the threshold on $S$ are independent
of $N_0,\kappa,K$.
\end{lemma}
\begin{proof}
Take $G=\Dom[C_1L]$ with $C_1>C_0+10$ sufficiently large.
For $x\in G$ take $w=K_u(x-\cdot)$, $B_0=B(x)$,
$U_0=S_uT(x)$ and $\lambda=L^{-4}\le u^{-4}$.
The box $Q_x$ lies in the interior, so~\eqref{eq:finiteT} gives
\eqref{eq:local-equation}. All competitors in~\eqref{eq:cube-Y}
have $D^2v\succeq-M_1I$ since $A\preceq M_1I$ throughout the
enlarged interval. Hence~\eqref{eq:finite-final} gives
\eqref{eq:local-product} with a common $X_x$, integrable for
almost every $x$ by~\eqref{eq:finite-final-x}. With $C_x$ as
in~\eqref{eq:local-cost}, Lemma~\ref{lem:dual-lower} gives
\[
 \E[B_0:U_0+C_x]\ge F(B_0)+c\E\Psi(U_0-DF(B_0))
                                  -C\bd/u-\E X_x .
\]

Integrate over $G$ with normalization $|\Dom|^{-1}$.
The left side is $I_G$ plus the average of $\E C_x$.
Use Lemma~\ref{lem:coeftest} to bound $I_G$ from above, and then
\eqref{eq:finitevalue} to express the integral of $B$ against
$T$ in terms of $\E\VL$. Since $m\le1$, the quadratic term in
$C_x$ uses at most a quarter of the quadratic term of
\eqref{eq:finitevalue}. Where $m>0$ we have
$L^4+g\ge\mu(C_1-1)^2 L^2/2$, so the range term uses at most
a quarter of the lower multiplier term for $C_1$ sufficiently
large. To recover the omitted part of $Q_u$, use
\[
 \E\int_{\Dom\setminus G}\Psi(S_uT-DF(B))
 \le C|\Dom\setminus G|+C\E\int(1-m)\,\tr(\dd T).
\]
This follows from positivity and Fubini since the integral of
$w$ over the omitted centers is at most $1-m$. Reduce the
coefficient of $Q_u$ so that at least half the positive trace
term in~\eqref{coef} remains. It controls the strip in $\Lambda$,
as $m=0$ there. Taking $\delta$ sufficiently small absorbs
$\delta\Lambda$ into the remaining positive terms. The omitted
volume fraction is $O(1/L)$. Thus
\[
 \E\VL\ge\bar F+c'(Q_u+\Lambda)
       -\frac{C(\bd+\sqrt H)}u
       -\frac1{|\Dom|}\int_G\E X_x\,\dd x .
\]
Apply~\eqref{eq:finite-final-x} and use $\sqrt H\le\sqrt K\le\bd$
to obtain~\eqref{eq:cube-close}.
\end{proof}

\section[Technical Lemmas for Appendices~\ref*{sec:common} and~\ref*{sec:cube-product}]%
 {Technical Lemmas for Appendices~\ref{sec:common} and~\ref{sec:cube-product}}\label{app:flow}

In the product rule for $wr$, the term with one derivative on $w$
involves $\diver T$. The equation for $\diver\diver T$ determines
the action of $\diver T$ on gradients. To estimate the other part
we use the tests in~\eqref{eq:Wdef}. We first bound both terms
in the product estimate in terms of $K$ and $W$. We then use
volume-preserving changes of the observations to bound $W$.

For $T_A$ we take $K\ge\max(1,A_M)$, including when we use
$T_A$ to bound the marked sum on the cube. Only for the measure
in~\eqref{eq:finiteT} do we also require $K\ge H$. We use $W$
from~\eqref{eq:Wdef} for the corresponding measure. In the stationary problem this quantity is
computed at $I$, even when we test $T_A$ for another constant
matrix $A$. All constant matrices below belong to the fixed
enlarged interval of Appendix~\ref{sec:common}.

\subsection{Local Moments of the Noise Field}\label{sec:cube-noise}

We use the fields in~\eqref{eq:field-A}. On the cube we extend
$\Xi$ to $\R^d$ by an independent marked Poisson process off
$\Dom$. The stationary comparison will also require the difference
of the fields at two matrices constructed from the same process.

\begin{lemma}\label{lem:cube-noise}
Fix deterministic matrices $A,A',\widetilde A$ in the enlarged
interval. Let $(N',G')$ be either $(N_A,G_A)$ or, for $A\ne A'$,
\[
 (N',G')=\frac{(N_A-N_{A'},G_A-G_{A'})}{|A-A'|}.
\]
For $y\in\R^d$ and $j\ge1$,
\begin{equation}\label{eq:cube-noise-energy}
 \E|j S_j^{\widetilde A}G'(y)|^2\le Cj^{4-d}.
\end{equation}
There is a constant $C_{\rm n}$ such that for every deterministic cube
$C$ of side $s\ge1$ and every $p'>0$,
\begin{equation}\label{eq:cell-potential}
 \E\left(\fint_C|N'|^2-C_{\rm n}\right)_+\le C_{p'}s^{-p'} .
\end{equation}
The constants are uniform in the matrices.
\end{lemma}
\begin{proof}
The kernels of $N_A,G_A$ are bounded by
$C(1+|z|)^{2-d}$ and $C(1+|z|)^{1-d}$, respectively. The same
bounds apply after differentiation in $A$, since differentiating
the argument adds one spatial derivative and one factor of $z$.
Integrating along the segment between the matrices gives the same
bounds for the kernels of the normalized differences. For each
spatial derivative the decay gains one power of $(1+|z|)^{-1}$.
Thus the proof of~\eqref{eq:Pmom} applies uniformly to $N',G'$.
We use jointly measurable versions obtained by restricting the
process to balls of dyadic radii. On each fixed ball the Poisson
isometry bounds the expected squared $H^l$ norm of the tail
at radius $r$ by $C_l r^{4-d}$ for each integer $l\ge0$. This
is summable on the dyadic radii.

Write $g'$ for the kernel of $G'$. Averaging its bound within
distance $O(j)$ of the origin and using the pointwise bound
elsewhere gives $|K_j^{\widetilde A}*g'(z)|\le C(j+|z|)^{1-d}$.
Hence
\[
 \E|j S_j^{\widetilde A}G'(y)|^2
 \le Cj^2\int_{\R^d}(j+|z|)^{2-2d}\,\dd z\le C'j^{4-d}.
\]

For~\eqref{eq:cell-potential} split the kernel of $N'$ at radius
$\sqrt s$.
For the far part the squared $L^2$ norm is $O(s^{-(d-4)/2})$
and the squared uniform norm is $O(s^{2-d})$.
The $2l$th moment of each component of the resulting field
is at most $C_l s^{-(d-4)l/2}$. Indeed in the Poisson moment
expansion every block of size $b\ge2$ contributes at most the
squared $L^2$ norm times the uniform norm to the power $b-2$,
up to a mark moment. This is at most $C_b s^{-b(d-4)/4}$,
and singleton blocks vanish. Jensen's inequality thus bounds the
$l$th moment of the average square by $C_l s^{-(d-4)l/2}$.

For the near part split $C$ into equal cubes of
side comparable to $\sqrt s$ and color them with a bounded
number of colors so that their $\sqrt s$-neighborhoods are
disjoint within each color. The average squares on these cubes
have all fixed moments bounded uniformly by the same moment
expansion. The $2l$th moment of the centered average on $C$
is at most $C_l s^{-dl/2}$, since each index in the expansion
within a color must occur at least twice. The mean is bounded.
The average of $|N'|^2$ is at most twice the sum of the near and
far average squares. Take $C_{\rm n}$ larger than four times the uniform
bound on the near mean plus four. For each average square $Z$,
use $(Z-1)_+\le Z^l$ for the far part and
$(Z-\E Z-1)_+\le |Z-\E Z|^{2l}$ for the near part. Taking $l$
sufficiently large proves~\eqref{eq:cell-potential}.
\end{proof}

\subsection{The Divergence of the Matrix Measure}\label{sec:cube-div}

Take dyadic $1\le u\le M$ and the boxes $Q_x,U_x$ in
Appendix~\ref{sec:common}. In the stationary problem fix
$x\in\R^d$ and a deterministic $A$, and take $T=T_A$. On the
cube take $x\in\Dom[C_1L]$, $A=B(x)$ and the measure $T$ of
\eqref{eq:finiteT}. We take $C_1$ sufficiently large and fixed,
with $C_1<C_0/2$ when estimating $W$. For a random variable
$X_x$ and a random function $Y(x,y)$ write
\[
 \mathcal E_u X_x=
 \begin{cases}
 \E X_x & \text{in the stationary problem},\\
 |\Dom|^{-1}\int_{\Dom[C_1L]}\E X_x\,\dd x & \text{on the cube},
 \end{cases}
 \quad
 \mathcal I_u(Y)=\mathcal E_u\left[\frac1{|Q_x|}
           \int_{U_x} Y(x,y)\,\dd y\right].
\]
Choose a fixed dyadic $c_0\ge 4$ so that the transforms by
$J_A^{-1}$ of the ball of radius $4$ are contained in $B(0,c_0)$.

\begin{lemma}\label{lem:cube-div}
For dyadic $u\le M$ and $1\le j\le u/c_0$,
\begin{equation}\label{helm}
 \mathcal I_u\big(\Psi(j S_j^A D_A(T)(y))\big)
       \le \frac{C(K+W)}{j}m_j(u)^{-\eta}.
\end{equation}
In the stationary problem the same bound holds for the expectation
at each $y$.
\end{lemma}
\begin{proof}
We first treat $T_I$ with $A=I$ and the measure on the cube
with $A=B(x)$. In the former case put $B(y)=I$.
At a dyadic scale $j\le t<u/c_0$, let $k=K_t^A-K_{2t}^A$ and
$\phi=(\diver C_A\nabla)^{-1}k$, taking the potential that
vanishes at infinity. In coordinates $J_Az$ the equation is radial
with zero total source. On each centered sphere enclosing the
support, the flux is zero, so the radial derivative vanishes
there. Since the potential vanishes at infinity,
$\phi$ is supported in $B(0,c_0t)$. For each coordinate $i$ put
\[
 p_i=(C_A e_i)\cdot\nabla\phi,\qquad
 b_i=C_A e_i k-C_A\nabla p_i .
\]
Then $\diver b_i=0$ and
$A b_i=(\det A)^{1/d}(e_i k-\nabla p_i)$. Since $AG_A$ annihilates
divergence-free tests, evenness of $k$ and integration by parts give
\begin{align*}
 t(k*D_A(T))_i(y)
 &=-\frac{t}{(\det A)^{1/d}}\int A Db_i(z-y):\dd T(z)\\
 &\quad-t\langle\diver D_A(T),p_i(\cdot-y)\rangle .
\end{align*}
In the first term replace $A$ by $B(y)$. The field $b_i$ is
$t^{-d}$ times a rescaled smooth field with uniformly bounded
$C^4$ norm. The new integral including the factor $t$ is therefore
controlled by the tests at radius $c_0t$ in the definition of $W$.
For each fixed $x,y$ the field is deterministic.
For $T_I$ we use stationarity at $y$. On the cube we may take the
supremum of the expectations at $y$ before integrating in $x$,
as $|Q_x|^{-1}\int\ind_{\{y\in U_x\}}\,\dd x\le1$.
Since $m_{c_0t}(M)\ge c_0^{-1}m_t(u)$, the averaged $\Psi$ cost
is at most $C Wm_t(u)^{-\eta}/t$. Only on the cube do we
incur an error in replacing $A$ by $B(y)$. This error has a
mean-zero test kernel of size at most $Ce t^{-d}$ by~\eqref{scales}, with the
corresponding derivative bounds in $z$. For $e>0$, divide the
kernel by $e$ and apply~\eqref{eq:mean-zero}. Since
$\Psi(ez)\le e\Psi(z)$ for $0\le e\le1$, the cost is at most
$CeK/t$, where $e\le M^{-1/2}\le m_t(u)^{-\eta}$.

On the support of the translated potential we have
\[
 \diver D_A(T)=-(I-S_1^A)\Xi-\nu,\qquad
 \nu=\begin{cases}
 0 & \text{in the stationary problem},\\
 \sum_i(\rho_i-\lambda u_i)\delta_{X_i}&\text{on the cube},
 \end{cases}
\]
by~\eqref{eq:dualtest}, \eqref{eq:finiteT} and~\eqref{eq:field-A}.
Scaling gives $|D^l p_i|\le C_l t^{1-d-l}$. By the Poisson isometry and
the symmetry of $K_1^A$, the noise contribution has second moment
\[
 t^2\|(I-S_1^A)p_i\|_2^2\le C t^2\|D^2p_i\|_2^2\le C't^{-d}.
\]
This is at most $C't^{-1}m_t(u)^{-\eta}$. For the remaining
terms on the cube, for any nonnegative random weights $a_l$,
\[
 \mathcal I_u\left(t^{-d}\sum_{X_l\in B(y,c_0t)}a_l\right)
 \le \frac{C}{|\Dom|}\E\sum_l a_l .
\]
Indeed integration in $x$ gives weight at most one after division
by $|Q_x|$, and each ball has volume at most $Ct^d$. On these
balls $L^4+g\ge cL^2$. Since
$t|p_i(z-y)|\le Ct^{2-d}\ind_{\{|z-y|\le c_0t\}}$, we may take
$a_l=\rho_l(L^4+g(X_l))$ to bound the first moment of the lower
constraint term by $C(t/L)^2H/M$ using~\eqref{eq:HW}.

For the penalty let $P=t^{-d}\sum_{X_i\in B(y,c_0t)}\lambda u_i^2$
and let $N$ be the count in this ball divided by $t^d$. The
absolute value of the contribution is bounded by
$Ct^2\sqrt\lambda\sqrt{PN}=C(t/L)^2\sqrt{PN}$ by Cauchy--Schwarz,
and $\mathcal I_u(P)\le CH/M$ by the same integration. On $N\le C'$
use $\Psi(z)\le |z|^2$. On $N>C'$ use $\Psi(z)\le |z|$ and
\[
 \mathcal I_u(\sqrt{PN}\ind_{\{N>C'\}})
 \le \mathcal I_u(P)^{1/2}
      \mathcal I_u(N\ind_{\{N>C'\}})^{1/2}.
\]
By the Poisson tail, for $C'$ sufficiently large the total cost is
at most
\[
 C(t/L)^4 H/M+C\exp(-ct^d)\sqrt{H/M}.
\]
Together the multiplier terms cost at most $CHm_t(u)^{-\eta}/t$
since $m_t(u)\le\min(t,M/t)$ and $H\ge1$.

At $t=u/c_0$, apply Lemma~\ref{lem:finite-fluctuations} to
$t\nabla K_t^A$ and Lemma~\ref{lem:cube-noise} with
$\widetilde A=A$ to the noise term. Since $t^{4-d}\le 1/t$,
the terminal bound for $\Psi(t S_t^A D_A(T))$ is $CK/t$,
and $m_t(u)\le c_0$. Here the supremum over mean-zero tests
allows $A=B(x)$ to vary with $x$ before we integrate in $y$.
Write
\[
 j S_j^A D_A(T)=
 \sum_{j\le t<u/c_0}\frac jt\,t(S_t^A-S_{2t}^A)D_A(T)
 +\frac{j}{u/c_0}\,\frac{u}{c_0} S_{u/c_0}^A D_A(T).
\]
Apply convexity with weights $j/(2t)$, assigning the
remaining weight to zero, and use $\Psi(2z)\le4\Psi(z)$. Since
$m_t(u)\ge(j/t)m_j(u)$, the resulting bound in~\eqref{helm}
has only the additional factor $C\sum_{t\ge j}(j/t)^{2-\eta}$.

For a general stationary $T_A$, let $\Xi'$ be the image of
the marked process under $z\mapsto J_A z$ with the marks unchanged.
It has the original law. In~\eqref{eq:linear-change}, differentiating in
the divergence cancels the factor $J_A^{-\top}$. The same formula
holds for $N_A$ since $C_A=J_A^{-1}J_A^{-\top}$. Consequently
\[
 (S_j^A D_A(T_A))(y;\Xi)
   =J_A^{-1}(S_j D_I(T_I))(J_A y;\Xi').
\]
The bound at $I$ therefore gives the result at $A$ with a
constant uniform in $A$.
\end{proof}

\subsection{A Multiscale Product Estimate}\label{sec:product}

On a cell of side $s$, smoothing a function with slopes of order
$s$ at scale $t\le s$ gives an error $e$ of order $st$. Its
gradient can still be of order $s$. To use the bound on $e$,
we test the dual identity with a cutoff times $e^2$. This gives
the integral of $\nabla e^\top\dd T\,\nabla e$ together with
a term involving $eD^2e$. We allow a signed measure $\nu$ in the
identity to account for the penalty and the lower constraint
in~\eqref{eq:finiteT}.

\begin{lemma}\label{lem:cell-energy}
Fix a cube $C$ of side $s\ge1$, $1\le t\le s$ and $C_1>0$. Let $\Xi$ be
the marked Poisson process on $2C$. Suppose that a positive
semidefinite matrix measure $T$ and a finite signed measure $\nu$
on $2C$ satisfy, almost surely,
\[
 -\int D^2\phi:\dd T=\int\phi\,\dd(\Xi+\nu)
 \qquad\text{for every }\phi\in C_c^2(\operatorname{int}((3/2)C)).
\]
Fix a smooth cutoff $0\le\zeta_C\le1$ equal to one on $C$,
supported in the interior of $(3/2)C$, with
$|D^j\zeta_C|\le A_j s^{-j}$ for $j=1,2$.
There exists a nonnegative random variable $Z_C$ depending only
on $\Xi$ and the deterministic parameters such that almost surely
the following bounds hold simultaneously for all $m\ge1$ and all smooth convex
functions $g_1,\ldots,g_4$ on $(3/2)C$ satisfying, for
$e=g_1-g_2-g_3+g_4$,
\begin{equation}\label{eq:convexloc}
 |g_i|+s|\nabla g_i|\le C_1ms^2,\qquad
 |e|\le C_1mst,\qquad |\nabla e|\le C_1ms .
\end{equation}
We have
\begin{align}
 \left|\int\zeta_C g_i\,\dd\Xi\right|&\le ms^d Z_C,\qquad
 \left|\int\zeta_C e^2\,\dd\Xi\right|\le m^2st\,s^d Z_C,\nonumber\\
 \E(Z_C-C_2)_+&\le C'e^{-cs}
 \label{eq:noise-square}
\end{align}
and
\begin{equation}\label{eq:square-final}
 \int_C\nabla e^\top\dd T\,\nabla e
 \le C'm^2st\{\tr T(2C)+s^d Z_C+s^2|\nu|(2C)\}.
\end{equation}
Here $|\nu|$ denotes total variation. The constants depend only
on $d,C_1,A_1,A_2$.
\end{lemma}
\begin{proof}
Rescale $(3/2)C$ to a unit cube. The functions $g_i/(ms^2)$ are
convex with uniformly bounded heights and Lipschitz constants.
For $z=e/(ms^2)$ we have
\[
 \frac{e^2}{m^2st\,s^2}=\frac{s}{t}z^2,\qquad
 |z|\le C't/s .
\]
Thus we may take a signed sum of four members of the normalized
convex class, clip the result to $[-C't/s,C't/s]$ and then apply
$z\mapsto(s/t)z^2$. The absolute derivative on this interval
is at most $2C'$. It follows from Appendix~\ref{sec:boxes} that
the union of the two normalized classes multiplied by $\zeta_C$
has uniform entropy at most $C''\delta^{-d/2}$ at mesh $\delta$.
Denote this deterministic class on $(3/2)C$ by $\mathcal H_C$ and set
\[
 Z_C=s^{2-d}\sup_{h\in\mathcal H_C}\left|\int h\,\dd\Xi\right|.
\]
Uniform separability gives measurability, and rescaling gives
the first two bounds in~\eqref{eq:noise-square}.
The same supremum works for all $m$ since the normalized class
is independent of $m$. Conditional on the locations of the $n_C$ points in
$(3/2)C$, Lemma~\ref{lem:width} bounds the conditional mean of
$Z_C$ by $C's^{2-d}n_C^{1-2/d}$. Its Lipschitz constant in the
marks is at most $C's^{2-d}\sqrt{n_C}$. On $n_C\le C''s^d$, the
mean is bounded and the squared Lipschitz constant is at most
$C's^{4-d}$. Integrating the Gaussian tail above a sufficiently
large $C_2$ costs at most $C'\exp(-cs^{d-4})\le C'e^{-cs}$.
The complementary event contributes at most $C'e^{-cs^d}$ by
the Poisson tail and the bound by $C's^{2-d}$ times the sum of
the absolute marks. This proves~\eqref{eq:noise-square}.

Write $\zeta=\zeta_C$. The identity holds for all tests on the
same event, so we may use $\zeta g_i$ even for functions chosen
from the data. We have $D^2g_i:\dd T\ge0$ and, by
\eqref{eq:convexloc} and~\eqref{eq:noise-square},
\begin{align*}
 &\int\zeta D^2g_i:\dd T\\
 =&-\int\zeta g_i\,\dd(\Xi+\nu)
   -\int(2\nabla\zeta\otimes\nabla g_i+g_i D^2\zeta):\dd T\\
 \leq& C'm\{\tr T(2C)+s^d Z_C+s^2|\nu|(2C)\}.
\end{align*}
We obtain the gradient term by testing with $\zeta e^2$. Since
\begin{align*}
 D^2(\zeta e^2)
 &=2\zeta\nabla e\otimes\nabla e+2\zeta eD^2e\\
 &\quad+2e(\nabla\zeta\otimes\nabla e+\nabla e\otimes\nabla\zeta)
       +e^2D^2\zeta,
\end{align*}
symmetry of $T$ gives
\begin{align*}
 2\int\zeta\nabla e^\top\dd T\,\nabla e
 &=-\int\zeta e^2\,\dd(\Xi+\nu)-2\int\zeta eD^2e:\dd T\\
 &\quad-4\int e(\nabla\zeta\otimes\nabla e):\dd T
        -\int e^2D^2\zeta:\dd T.
\end{align*}
By~\eqref{eq:noise-square} and $|e|^2\le C'm^2s^2t^2\le C'm^2st\,s^2$,
the first term is bounded in absolute value by
$C'm^2st\{s^d Z_C+s^2|\nu|(2C)\}$. For the second,
$D^2g_i:\dd T$ is nonnegative, so
\begin{align*}
 \left|\int\zeta eD^2e:\dd T\right|
 &\le \sup_{(3/2)C}|e|\sum_{i=1}^4\int\zeta D^2g_i:\dd T\\
 &\le C'm^2st\{\tr T(2C)+s^dZ_C+s^2|\nu|(2C)\}.
\end{align*}
The two terms with derivatives on $\zeta$ have integrands bounded
in norm by $C'(mst)s^{-1}(ms)$ and $C'(mst)^2s^{-2}$,
respectively. Both are at most $C'm^2st$ since $t\le s$.
Now $\zeta=1$ on $C$ and $T$ is positive semidefinite, giving
\eqref{eq:square-final}.
\end{proof}

We use the local integrals in~\eqref{eq:alpha-finite} and
the choices of $T,A,x$ in Appendix~\ref{sec:cube-div}.
We retain $W$ in the estimate since we will apply the lemma
in the proof of~\eqref{Wgoal}.

\begin{lemma}\label{lem:finite-product}
Let $1\le u\le M$ and $1\le S\le\kappa u$ be dyadic,
$\kappa\le2^{-10}$, and let $w$ be supported on $B(x,u)$ with
$|D^iw|\le C_i u^{-d-i}$ through order six. Fix a deterministic
$v_0\in C(Q_x)$ with $D^2v_0\succeq-M_1 I$, taking $v_0=0$ on
the cube. Write $T'=T-DF(A)\,\dd y$, $r=v-v_0$ and $r_\tau=S_\tau r$.
There exists a nonnegative $X_x$ such that simultaneously for all
$v\in C(Q_x)$ with $D^2v\succeq-M_1 I$, $|r|\le S^2$ and
all $0<\tau\le1/8$,
\begin{equation}\label{product}
 \left|\int r_\tau D^2w:\dd T'\right|
       +2|\langle D_A(T),r_\tau\nabla w\rangle|
 \le C\mathcal J(r;v,v_0)+X_x .
\end{equation}
For any $N_0\ge2$,
\begin{equation}\label{x}
 \mathcal E_u X_x
 \le \frac{C_{N_0}+C(N_0^{-a}+\kappa^a)(K+W)}{u}
        +C\alpha_S\Ploc_S(v_0).
\end{equation}
The constants denoted by $C$ are independent of $N_0,\kappa,K,W$.
\end{lemma}

\begin{proof}
The two derivatives on $w$ in the first term give the weight
$(s/u)^2$ at scale $s$. In the second term we have only one
derivative on $w$. To use Lemma~\ref{lem:cube-div} we need to pair
$D_A(T)$ with smooth functions at each scale. We first separate the
regions where the local Hessian mass is too large for this
approximation. Put
\[
 V_s=\Vloc_s(T'),\quad
 W'_j=\frac1{|Q_x|}\int_{U_x}\Psi(jS_j^A D_A(T)),\quad
 H_x=1+\frac{\tr T(U_x)+\int_{U_x}|N_A|}{|Q_x|}.
\]
For dyadic $s\le S$ we have
\begin{align}
 \mathcal E_u W'_j&\le C(K+W)j^{-1}m_j(u)^{-\eta}
               \quad(1\le j\le u/c_0),\nonumber\\
 \mathcal E_u H_x&\le C,\qquad
 \mathcal E_u V_s\le CK/s .
 \label{eq:finite-cell-means}
\end{align}
The first bound is~\eqref{helm}. For $H_x$ use the mass bound
and~\eqref{eq:Pmom}. For $V_s$ in the stationary problem use
\eqref{eq:dual-energy} with $D_s^2=K/s$ for $s\le M$. On the cube
$|DF(A)-DF(B(y))|\le Ce$ on $U_x$, so
$\mathcal E_u V_s\le C(Q_s+e^2)\le CH/s$.
We also have $\mathcal E_u V_s+\mathcal E_u W'_j\le C$
by $\Psi(z)\le |z|$, the $L^1$ kernel bounds for $K_s$
and $j\nabla K_j^A$, and~\eqref{eq:cube-noise-energy}
for the contribution of $G_A$.

Write $Q=Q_x$, $U=U_x$.
Use the nested grids and cutoffs from the proof of
Lemma~\ref{lem:pair}. Thus $H^v=M_1 I\,\dd y+D^2v$ and a cell $C$
of side $s$ is bad if
$\tr(T+H^v+H^{v_0})(100C)>K's^d$. We take $K'$ sufficiently
large in~\eqref{eq:pair-mass}, independently of $K$ and $W$.
The function $\chi_s$ is the product, over scales from $s$ to $S$,
of smooth factors vanishing near the bad cells and equal to one
outside their concentric triples. With $\chi_{2S}=1$ we have
$0\le\chi_s\le\chi_{2s}$ and $|D^j\chi_s|\le C_j s^{-j}$
through order five by bounded overlap and geometric summation.
As in the proof of Lemma~\ref{lem:pair},
at the dyadic scales from $1$ to $S$ we have
\begin{align}
 r_\tau&=S_S r_\tau+\sum_{2\le s\le S}\chi_s(S_{s/2}-S_s)r_\tau\nonumber\\
  &\quad+\sum_{1\le s\le S}(\chi_{2s}-\chi_s)(r_\tau-S_s r_\tau)
            +\chi_1(r_\tau-S_1 r_\tau).
 \label{eq:parts-prod}
\end{align}
Write $\mathcal C_s$ for all cells of side $s$ meeting $B(x,u)$
and $\mathcal B_s$ for those in $\mathcal C_s$ meeting the support
of $\chi_{2s}-\chi_s$. The cells in $\mathcal B_s$ meet the triples
of bad cells. Hence~\eqref{eq:pair-count} bounds their total volume.
Applying~\eqref{eq:pair-mass} also to $T$ on the enlarged cells gives,
for $1\le l\le10$,
\begin{equation}\label{eq:stopmass}
 |Q|^{-1}\sum_{C\in\mathcal B_s}\{s^d+\tr T(lC)\}
 \le C'\{\Ploc_s(v,v_0)+V_s\}.
\end{equation}
All the neighborhoods used for the smoothed integrals lie in $U$
and the functions are evaluated in $Q$, since $S\le u/1024$.

For $s<S$, each cell $C\in\mathcal B_s$ meets a good cell of side
$2s$. Apply~\eqref{eq:pair-slope} there to each of $v,v_0$ after
adding $M_1|\cdot|^2/2$. After subtracting suitable affine functions
from $v,v_0$, their heights and Lipschitz constants on $4C$ are
bounded by $C's^2$ and $C's$, respectively. For $s=S$, we can
apply~\eqref{eq:pair-slope} to $v_0$ after adding the quadratic,
then use $|r|\le S^2$ and the interior slope bound for $v$ as
in~\eqref{eq:pair-first}. The bounds become $C'(1+m_C)s^2$
and $C'(1+m_C)s$, where
\[
 m_C=\begin{cases}
 0 & (s<S),\\
 S^{-d}\tr H^{v_0}(20C) & (s=S).
 \end{cases}
\]
These coefficients are deterministic on all cells. For a
sufficiently large fixed $C_*$,~\eqref{eq:pair-mass} applied to
$H^{v_0}$ and bounded overlap give
\begin{equation}\label{eq:exceptional-top}
 |Q|^{-1}\sum_{\substack{C\in\mathcal C_S\\m_C>C_*}}
          (1+m_C)S^d\le C'\Ploc_S(v_0).
\end{equation}
Take $C_*>20^d d M_1$, so this sum is empty on the cube.
On the support of $\chi_1$ the unit cells are good. Since $I-S_1$
annihilates affine functions, $\chi_1(r_\tau-S_1 r_\tau)$ and its
first derivatives are bounded by a constant. Its contribution to
\eqref{product} is at most $CH_x/u$ by
$D_A(T)=\diver(T-N_A\,\dd y)$.

Consider a term $q$ on the first line of~\eqref{eq:parts-prod},
using $s=S$ for $S_S r_\tau$. There are coefficients $0\le b_C\le C'$
for $C\in\mathcal C_s$ satisfying
\begin{equation}\label{eq:localbc}
 \begin{gathered}
 \sup_C |D^j q|\le C_j s^{2-j}b_C\qquad(0\le j\le5),\\
 M_s=|Q|^{-1}\sum_C s^d b_C^2
 \le C'\begin{cases}
 \fint_Q r^2/S^4 & (q=S_S r_\tau),\\
 \Ploc_{s/4}(v,v_0)& (q=\chi_s(S_{s/2}-S_s)r_\tau,\ s\ge4),\\
 1 &(q=\chi_2(S_1-S_2)r_\tau).
 \end{cases}
 \end{gathered}
\end{equation}
For the first term take $b_C=(s^{-d}\int_{8C}r^2/s^4)^{1/2}$.
For a difference at $s\ge4$ take $b_C=0$ on cells disjoint from
the support of $\chi_s$ and otherwise take
$b_C=s^{-d}\int_{8C}|D^2 S_{s/4}r|$.
Indeed, writing $f=S_{s/2}r_\tau=\psi_{s/4}*S_\tau S_{s/4}r$,
we have $(S_{s/2}-S_s)r_\tau=f-\psi_{s/2}*f$. Differentiating
$\psi_{s/4}$ after the second derivative bounds
$\sup_{3C}|D^j f|$ by $C_j s^{2-j}b_C$ for $2\le j\le5$.
All the convolutions of $D^2 S_{s/4}r$ here use only $8C$.
The difference annihilates affine functions, so Taylor's formula
bounds $|f-\psi_{s/2}*f|$ by $C's^2b_C$ and its gradient by
$C'sb_C$ on $C$. Multiplying by $\chi_s$ preserves these bounds
through order five.
The cells with nonzero $b_C$ are good, so the integral of
$1+|D^2S_{s/4}v|+|D^2S_{s/4}v_0|$ on $8C$ is at most $C's^d$.
Cauchy--Schwarz with this weight gives the bound on $M_s$ as
in~\eqref{eq:pair-coeff}. At $s=2$ apply~\eqref{eq:pair-slope}
on a good cell and differentiate the kernels after subtracting
the affine functions, giving the bounds for a constant $b_C$.

We estimate $\langle D_A(T),q\nabla w\rangle$ allowing the more
general derivative bounds $\sup_C|D^j q|\le C_j s^2t^{-j}b_C$
for $1\le t\le s$ dyadic. This allows us to smooth at a smaller
scale on the stopped cells. In a telescoping sum involving
$j S_j^A D_A(T)$ we must divide by $j$. With only a second-order
Taylor bound at $j<t$ the sum of the resulting errors would
involve $\sum_{j<t}m_j(u)^{-\eta}$, whose term at $j=1$ is one
for every $t>1$. To cancel the second-order term as well, put
\[
 \mathcal K_j^A=\psi_j(J_A\,\cdot)*,\quad
 A_j=\frac{4S_j^A-S_{2j}^A}3,\quad
 L_j=\frac{4I-5\mathcal K_j^A+\mathcal K_j^A\mathcal K_{2j}^A}3.
\]
Then $A_j-A_{2j}=L_j S_j^A$ since $K_{2j}=\psi_j*K_j$ and
$\det J_A=1$.
Here $I$ denotes the identity operator. The signed kernel of $L_j$
has mass zero. Its second moments vanish since $-5+(1+4)=0$,
and its odd moments vanish by symmetry. The kernel of $I-A_1$
also annihilates polynomials of degree at most three, by the
scaling of $K_s$. For $g=q\nabla w$ write
$t'=t/c_0$ and suppose first that $t'\ge1$. By symmetry,
\begin{align*}
 \langle D_A(T),g\rangle
 &=\int S_{t'}^A D_A(T)\cdot\frac{4g-\mathcal K_{t'}^A g}{3}
   +\sum_{1\le j<t'}\int S_j^A D_A(T)\cdot L_jg\\
 &\quad-\int D((I-A_1)g):(\dd T-N_A\,\dd y).
\end{align*}
Let $\widetilde b_C$ be the maximum of $b_{C'}$ over cells
$C'\in\mathcal C_s$ at distance at most $4s$ from $C$, with zero
for an empty set. Summing $s^d\widetilde b_C^2$ over all cells
costs at most a fixed multiple of $|Q|M_s$. For $y\in C$,
subtract the Taylor polynomial of degree three in
\[
 g(y-z)=\sum_{l=0}^3\frac{(-1)^l}{l!}D^l g(y)[z^{\otimes l}]
 +\frac16\int_0^1(1-a)^3D^4g(y-az)[z^{\otimes4}]\,\dd a.
\]
The kernel of $L_j$ is supported in $B(0,c_0j)$ with bounded
total variation. The product rule therefore gives
\[
 |L_jg(y)|\le C'j^4\sup_{B(y,c_0j)}|D^4g|
 \le C'u^{-d-1}s^2(j/t)^4\widetilde b_C .
\]
The last bound applies at $j=t'$ to $(4g-\mathcal K_{t'}^A g)/3$
directly since $c_0$ is fixed. For the unsmoothed term apply the
same argument to $Dg$, obtaining
$|D((I-A_1)g)|\le C'u^{-d-1}s^2t^{-5}$. All the resulting tests
are supported in $U$.

For $m=m_s(u)$ the inequality
$b|z|\le C(m^{-2\rho}b^2+m^{2\rho}\Psi(z))$ holds for bounded
$b\ge0$, by considering $|z|\le1$ and $|z|>1$ separately.
Apply this with $b=\widetilde b_C$ and $z=jS_j^A D_A(T)$.
Since $(j/t)^4/j=t^{-1}(j/t)^3$, summation gives
\begin{equation}\label{eq:finite-telescope}
 |\langle D_A(T),q\nabla w\rangle|
 \le \frac{Cs^2}{ut}
 \left\{\sum_{j\le t/c_0}(j/t)^3
    (m^{-2\rho}M_s+m^{2\rho}W'_j)+t^{-4}H_x\right\}.
\end{equation}
When $t<c_0$ direct differentiation bounds the left side by
$Cs^2H_x/(ut)$, so the last term alone suffices after increasing
the constant.

Let $t_s$ be the largest dyadic number at most $sm^{-\rho}$.
For $t=s$ or $t=t_s$ the coefficient of $M_s$ in
\eqref{eq:finite-telescope} is at most $C(s/u)m^{-\rho}$.
Since $m_j(u)\ge(j/s)m$ for $j\le s$, we obtain
\begin{align*}
 &\frac{s^2m^{2\rho}}{ut}
        \sum_{j\le t/c_0}(j/t)^3\mathcal E_u W'_j\\
 \leq&\ \frac{C(K+W)}{u}m^{2\rho-\eta}(s/t)^{2+\eta}
 \le \frac{C(K+W)}{u}m^{4\rho-(1-\rho)\eta}.
\end{align*}
Here we used $\sum_{j\le t}(j/t)^{2-\eta}\le C$.
The last exponent is less than $-a$, and
$\sum_s s^2 t_s^{-5}\le C$ since $t_s\ge s^{1-\rho}/2$.

For a piece on the first line of~\eqref{eq:parts-prod}, apply the
same decomposition to $qD^2w$ with $t=s$, using $S_j$ in place of
$S_j^A$ and summing up to $j=s$. Only four derivatives are needed
and there is no factor $1/j$. Using
$b|z|\le C'(b^2+\Psi(z))$ at $z=S_jT'$ gives
\[
 \left|\int qD^2w:\dd T'\right|\le C'(s/u)^2
 \left\{M_s+\sum_{j\le s}(j/s)^4 V_j+s^{-4}H_x\right\}.
\]
Here $\sum_{s\ge j}(s/u)^2(j/s)^4\le C(j/u)^2$.

It remains to treat $q=(\chi_{2s}-\chi_s)(r_\tau-S_s r_\tau)$.
For $s<S$ the affine approximation on the good parent gives
$|q|\le C's^2$. For $s=S$ this follows from $|r|\le S^2$.
Thus~\eqref{eq:stopmass} bounds the pairing with $T'$
by $C'(s/u)^2\{\Ploc_s(v,v_0)+V_s\}$.
For the divergence pairing a bound on the gradient of order $s$
would give only the weight $s/u$. Instead, take $t=t_s$ and write
\[
 q=(\chi_{2s}-\chi_s)(S_t r_\tau-S_s r_\tau)+(\chi_{2s}-\chi_s)e_0,
 \qquad e_0=r_\tau-S_t r_\tau.
\]
The first term satisfies the derivative bounds used
in~\eqref{eq:finite-telescope} with $b_C=\ind_{\{C\in\mathcal B_s\}}$,
up to constants, by subtracting affine functions for $s<S$ and
using $|r|\le S^2$ for $s=S$. By~\eqref{eq:stopmass},
$M_s\le C\{\Ploc_s(v,v_0)+V_s\}$. To bound the second term,
we use the small size of $e_0$ to estimate the integral of
$\nabla e_0^\top \dd T\,\nabla e_0$.

Fix $C\in\mathcal B_s$ and write $m'=1+m_C$. On $(3/2)C$ we have
$e_0=g_1-g_2-g_3+g_4$, where the $g_i$ are smooth convex functions.
Indeed, take $S_\tau v,S_\tau v_0,S_t S_\tau v,S_t S_\tau v_0$,
subtracting from the first and third the same affine function
for $v$, and from the other two the one for $v_0$. Add to each
the quadratic $M_1|y-y_C|^2/2$ with $y_C$ the center of $C$.
These changes cancel in $e_0$. The smoothing neighborhoods are
contained in $4C$ since $3s/4+t+\tau<2s$. The local height
and slope bounds thus give
$|g_i|+s|\nabla g_i|\le C'm's^2$. Since $I-S_t$ annihilates
affine functions, averaging the increments of $g_1-g_2$ over
distances at most $t$ gives $|e_0|\le C'm'st$. Hence
\eqref{eq:convexloc} holds with $m'$ in place of $m$.
We will also use
\begin{equation}\label{eq:L1BV}
 \int_C|\nabla e_0|\le C'm't s^d .
\end{equation}
For $g_1,g_2$ only the convolution of radius $\tau$ occurs, so
the slope bound holds throughout $(7/2)C$. Take a smooth cutoff
$0\le\zeta_0\le1$ equal to one on $3C$, supported in $(7/2)C$
and with $|\nabla\zeta_0|\le C'/s$. By positivity,
\[
 \int_{3C}|D^2r_\tau|
 \le\int\zeta_0\Delta(g_1+g_2)
 =-\int\nabla\zeta_0\cdot\nabla(g_1+g_2)
 \le C'm's^d .
\]
Hence
\[
 \int_C|\nabla e_0|
 \le\int K_t(z)|z|\int_0^1\int_C|D^2r_\tau(y-az)|\,\dd y\,\dd a\,\dd z
 \le C'm't s^d .
\]
Together with the uniform gradient bound this gives
$\int_C|\nabla e_0|^2\le C'(m')^2st\,s^d$.

Apply Lemma~\ref{lem:cell-energy} with $\nu=0$ for $T_A$ by
\eqref{eq:dualtest}. On the cube each $2C$ lies in the interior
of $\Dom$, so the vertex terms in~\eqref{eq:finiteT} vanish
for the local tests. Since $r_i=\xi_i-\lambda u_i$, take
$\nu=\sum_{X_i\in 2C}(\rho_i-\lambda u_i)\delta_{X_i}$.
We choose $Z_C$ for every $C\in\mathcal C_s$ before restricting
to $\mathcal B_s$, since the latter set depends on the observations.
Put $L_C=s^d Z_C$ in the stationary problem. On the cube,
writing $n_{2C}$ for the number of observations in $2C$, we have
\[
 s^d Z_C+s^2|\nu|(2C)
 \le s^dZ_C+n_{2C}+\lambda^2 s^4\sum_{X_i\in2C}u_i^2
       +s^2\sum_{X_i\in2C}\rho_i=:L_C
\]
by $s^2\lambda|u_i|\le1+s^4\lambda^2u_i^2$. In either case,~\eqref{eq:square-final} gives
\[
 \int_C\nabla e_0^\top\dd T\,\nabla e_0
 \le C'(m')^2st\{\tr T(2C)+L_C\}.
\]

Let $b=(\chi_{2s}-\chi_s)\nabla w$, so that
$|b|+s|Db|\le C u^{-d-1}$. Differentiate $be_0$ before
partitioning the integral into cells. Cauchy--Schwarz for the
positive measure $T$ and $\int_C|\nabla e_0|^2\le C'(m')^2st\,s^d$
give
\begin{align*}
 &\left|\int_C D(be_0):(\dd T-N_A\,\dd y)\right|\\
 \leq&\ C'm'u^{-d-1}\sqrt{st}
 \left\{\tr T(2C)+L_C+s^d\left(\fint_C|N_A|^2\right)^{1/2}\right\}.
\end{align*}
Indeed, the term with $b\otimes\nabla e_0$ against $T$ is at most
\[
 \sup_C|b|\{\tr T(C)\}^{1/2}
      \left(\int_C\nabla e_0^\top\dd T\,\nabla e_0\right)^{1/2}.
\]
For the corresponding term against $N_A$ use the two Lebesgue
$L^2$ norms. The terms with $Db$ satisfy the same bound since
$|e_0|/s\le C'm't$ and $t\le\sqrt{st}$.

On the top scale sum this last bound first over all
$C\in\mathcal C_S$ with $m_C>C_*$. Such cells occur only in the
stationary problem, and their selection is deterministic. Since
$\E T_A=DF(A)\,\dd y$ and $Z_C$ and the average square of $N_A$
have uniformly bounded means, the expected sum is at most
\[
 C(S/u)m_S(u)^{-\rho/2}\Ploc_S(v_0)
 \le C\alpha_S\Ploc_S(v_0)
\]
by~\eqref{eq:exceptional-top}. On all remaining cells $m'$ is
bounded by a fixed constant.

Use fixed upper thresholds for $Z_C$ and the average
square in~\eqref{eq:cell-potential}, and also for $n_{2C}/s^d$ on
the cube. Summing their excesses over
all cells meeting $B(x,u)$ makes the error independent of $v$.
By~\eqref{eq:noise-square}, the Poisson tail
and~\eqref{eq:cell-potential}, its averaged cost is
$O(u^{-1}\sum_s s(\mathrm{e}^{-cs}+s^{-4}))$. On the cube the two multiplier sums
in $L_C$ may also be taken over all these cells. On $2C$ we have
$L^4+g\ge cL^2$, and $\lambda s^4=(s/L)^4\le(s/L)^2$. Hence
\[
 \lambda^2s^4 u_i^2+s^2\rho_i
 \le C(s/L)^2\{\lambda u_i^2+\rho_i(L^4+g(X_i))\}
 \qquad(X_i\in2C).
\]
The cubes $2C$ have bounded overlap at each scale, and the set of
centers $x$ for which a given observation occurs has volume at most
$Cu^d$. Thus by~\eqref{eq:HW} the total averaged cost is at most
\[
 C\sum_{s\le S}\frac{s}{u}(s/L)^2\Lambda
 \le C'\kappa^3 (u/L)^2\frac{H}{M}
 \le C'\kappa^3 H/u .
\]
For the terms below
the thresholds and the trace term use~\eqref{eq:stopmass}.
Their sum at scale $s$ is at most
$C(s/u)m^{-\rho/2}(\Ploc_s(v,v_0)+V_s)$ since $t\le sm^{-\rho}$.

Collecting the estimates, the height term and all the local
Hessian terms are bounded by $C\mathcal J(r;v,v_0)$ using
$\alpha_{4s}\le16\alpha_s$. The remaining terms involve only
$H_x,V_s,W'_j$, the exceptional top cells, the multiplier sums
and the excesses over all cells. Their sum gives a common $X_x$.
The grids may be translated with $x$, with the same rescaled
cutoffs and countable dense classes in the definition of $Z_C$,
so these bounds are measurable in the sample and the center on
the cube. For $s\le N_0$ use
the unconditional bounds following~\eqref{eq:finite-cell-means}
to obtain $C_{N_0}/u$ after averaging. Above $N_0$, after
summing the coefficients of each $V_s$ from the measure terms,
the total cost involving $V_s$ is at most
\[
 C\big\{(s/u)^2+(s/u)m_s(u)^{-\rho}
                 +(s/u)m_s(u)^{-\rho/2}\big\}\mathcal E_u V_s
 \le \frac{C K}{u}m_s(u)^{-a}
\]
by~\eqref{eq:finite-cell-means}. Here $s/u\le 1/m_s(u)$ and
$a=\rho/4$. The terms from $W'_j$ at each $s>N_0$ satisfy the
same bound with $K+W$ in place of $K$ by the summation following
\eqref{eq:finite-telescope}. Splitting at $\sqrt u$ gives
\[
 \sum_{N_0<s\le\kappa u}m_s(u)^{-a}
 \le C_a(N_0^{-a}+\kappa^a).
\]
This proves~\eqref{x}.
\end{proof}

\subsection{Testing the Measure by Volume-Preserving Flows}\label{sec:cubeflow}

We now use Lemma~\ref{lem:finite-product} to bound the
divergence-free tests in~\eqref{eq:Wdef}.

\begin{lemma}\label{lem:finite-flow}
For $K\ge\max(1,A_M)$ in the stationary problem, and with
$K\ge H$ also on the cube, we have
\begin{equation}\label{Wgoal}
 W\le C K.
\end{equation}
\end{lemma}

At a radius $j$ much smaller than $M$, moving the observations
in balls of radius $j$ gives an estimate for a derivative test
at scale $j$. By taking the weight in this calculation at scale
$M$, we incur a cost of order $(K+W)/M$ from its derivatives.
On balls with large trace mass, Cauchy--Schwarz pairs this error
with a bound of order $K/j$ for the normalized mass. Since
$m_j(M)\le M/j$, the two contributions to the bound for $W$ are
at most
\[
 Cj m_j(M)^\eta\left\{\frac{K+W}{M}
        +\sqrt{\frac{K+W}{M}\frac Kj}\right\}
 \le C'(j/M)^{1/2-\eta}(K+W).
\]
Thus we can absorb the term containing $W$ for $j/M$ small.
We give the proof of Lemma~\ref{lem:finite-flow} in
Appendix~\ref{sec:cubegain}.

\subsection[Proofs of Lemmas~\ref*{lem:cube-station} and~\ref*{lem:cube-product-final}]%
 {Proofs of Lemmas~\ref{lem:cube-station} and~\ref{lem:cube-product-final}}\label{sec:productproofs}

\begin{proof}[Proof of Lemma~\ref{lem:cube-station}]
For $A'=A$, apply Lemma~\ref{lem:finite-product} to $T_A$ at
the fixed center $x$. In~\eqref{x} we have $\mathcal E_u X_x=\E X_x$,
and $K+W\le CK$ by~\eqref{Wgoal}. This proves~\eqref{station}
in this case.

For~\eqref{eq:G-vector} let $N'$ be the potential corresponding
to $G'=\diver N'$. Keep only the two Hessian measures of $v,v_0$
in the definition of bad cells. Thus~\eqref{eq:stopmass} holds
with both $T$ and $V_s$ set to zero. In~\eqref{eq:parts-prod}
the unit-scale remainder now costs at most
$C u^{-1}|Q_x|^{-1}\int_{U_x}|N'|$ by integration by parts.
For the smooth pieces use~\eqref{eq:finite-telescope} with $c$
in place of $\nabla w$, $G'$ in place of $D_A(T)$ and $m=s$.
Take $t=s$ or the largest dyadic integer at most $s^{1-\rho}$.
The bound for $M_s$ is unchanged, and its coefficient is at most
$C(s/u)s^{-\rho}\le C\alpha_s$. For the unsmoothed term use
$1+|Q_x|^{-1}\int_{U_x}|N'|$ in place of $H_x$, with bounded mean.
By~\eqref{eq:cube-noise-energy}, $\E\Psi(j S_j^A G')\le C/j$.
The remaining expected error at scale $s$ is therefore at most
\[
 \frac{Cs^2s^{2\rho}}{ut}\sum_{j\le t/c_0}(j/t)^3j^{-1}
 \le \frac{Cs^{4\rho}}{u}.
\]
Summing over $s\le S$ gives $C u^{-1+0.01}$ since $0<4\rho<0.01$.

For the remainder $e_0$ on a stopped cell $C$ the bound
\eqref{eq:L1BV} and the uniform gradient bound give
$\int_C|\nabla e_0|^2\le C'(1+m_C)^2st\,s^d$. Thus
\[
 \int_C(|\nabla e_0|+|e_0|/s)\,|N'|
 \le C'(1+m_C)\sqrt{st}\,s^d\left(\fint_C |N'|^2\right)^{1/2}.
\]
This controls the pairing after multiplication by $Cu^{-d-1}$.
The exceptional top cells cost at most $C\alpha_S\Ploc_S(v_0)$
in expectation by~\eqref{eq:exceptional-top}. On the remaining
cells the part below a fixed threshold for the average square
costs at most $C(s/u)s^{-\rho/2}\Ploc_s(v,v_0)$ at scale $s$
by~\eqref{eq:stopmass}. Summing the excesses over all cells
costs in expectation at most $C u^{-1}\sum_s s\,s^{-4}$ by
\eqref{eq:cell-potential}. This proves~\eqref{eq:G-vector} with
an error common to all $v,\tau$.

When $A\ne A'$, apply~\eqref{eq:G-vector} to $c=\nabla w$ and
$G'=(G_A-G_{A'})/|A-A'|$. Multiplying by $2|A-A'|$ and adding
the bound at $A'=A$ gives~\eqref{station}, since $|A-A'|$ is
uniformly bounded.
\end{proof}

\begin{proof}[Proof of Lemma~\ref{lem:cube-product-final}]
Use $v_0=0$ and $A=B(x)$ in Lemma~\ref{lem:finite-product}.
Then $\Ploc_S(v_0)=0$, and~\eqref{x} with~\eqref{Wgoal} gives
the asserted bound after integration in $x$.
\end{proof}

\section[Technical Lemmas for Appendix~\ref*{sec:cubeflow}]%
 {Technical Lemmas for Appendix~\ref{sec:cubeflow}}\label{app:finite-flow}

We prove Lemma~\ref{lem:finite-flow} for the stationary measure
$T=T_I$, with $B=I$, and for the finite measure $T$
in~\eqref{eq:finiteT}. In either case write $W$ for the corresponding
quantity in~\eqref{eq:Wdef}. Take $K\ge\max(1,A_M)$, with
$K\ge H$ in the finite problem, where $H$ and $\Lambda$ are as
in~\eqref{eq:HW}. To test $T$ at radius $j$,
we move the observations along divergence-free fields in disjoint
balls of radius $j$. The first variation determines the sign and
size of each displacement. Since these choices depend on the data,
we must control their effect on the expected maximum of the marked
sum. We do this locally, with the weight at scale $M$.

\subsection{Volume-Preserving Maps and Their First Variations}\label{sec:cubemaps}

Recall that $m_j(M)=\min(j,M/j)$, $\theta=1/(200d)$ and
$\eta=\theta/10$.
Fix a sufficiently large dyadic $j\le c_*M$. Write $m=m_j(M)$ and
let $k$ be the largest dyadic integer at most $jm^\theta$. Then
\[
 j\le k\le M(j/M)^{1-\theta}.
\]
Take $c_*$ small enough that $k\le M/4096$ and $8\sqrt d\,j\le M/8$.
For $j\le c_*M$ the constants in the estimates below are
independent of $c_*$.

In the stationary problem fix $x=0$. In the finite problem take
$G=\Dom[C_1L]$ with $C_1<C_0/2$ sufficiently large and fix $x\in G$.
Put $A=B(x)$ and fix $M_1$ such that $A\preceq M_1 I$ in both
problems. Use the weight $w(y)=w_M(x-y)$
defined in Appendix~\ref{sec:coef}, constant and at least $c M^{-d}$ on
$B(x,M/2)$. In a grid of cubes of side $16j$ keep those with centers
$y_i\in B(x,M/4)$. They lie in $B(x,3M/8)$. For an offset uniform
over one period, write $\E_o$ for its expectation. With the convention
$\mathcal A_i a_i=(j/M)^d\sum_i a_i$,
\begin{equation}\label{eq:flow-grid}
 \E_o\mathcal A_i f(y_i)
 =\frac{1}{16^d M^d}\int_{B(x,M/4)}f(y)\,\dd y .
\end{equation}
Indeed the translates of a period tile space. The number of retained
cubes is comparable to $(M/j)^d$ for every offset. In the finite problem, integrating
in $x\in G$ therefore gives a constant positive weight to every
$y\in\Dom[C_0L]$.

At each center take a deterministic divergence-free field $b_i=b_{y_i}$
from the class defining $W$, chosen measurably in $y_i$. In the
stationary problem use the same field $b$ at all centers. Put
\[
 B_i=B(y_i,j),\qquad
 Z_i=j^{-d}\int ADb_i((z-y_i)/j):\dd T(z),\qquad
 M_i=j^{-d}\tr T(B_i).
\]
We use $\mathcal E$ for expectation over the data and the offset,
followed by integration over $x\in G$ divided by $|\Dom|$ in the finite problem only.
In the first variation of the quadratic form $D\Phi^\top A D\Phi$
integrated against $T$, a displacement of size $\delta_i j$ gives
a term proportional to $\delta_i Z_i$, with error of order
$\delta_i^2 M_i$ after normalization. To choose the displacement,
round $|Z_i|/(1+M_i)$ down to a power of two $r_i$, setting $r_i=0$
if the ratio is less than $j^{-1}$. There are $O(\log j)$ possible
values since $|Z_i|\le CM_i$.

We will need to count the sites with large displacements, allowing
for the mass of $T$ on the corresponding balls.

\begin{lemma}\label{lem:finite-sites}
For a sufficiently large constant $C_2$,
\begin{equation}\label{eq:flow-cubetail}
 \mathcal E\mathcal A_i
 \big\{\Psi(Z_i)+(1+M_i)\ind_{\{M_i>C_2\}}\big\}\le CK/j .
\end{equation}
For every $0<z\le1$,
\[
 \mathcal E\mathcal A_i(1+M_i)\ind_{\{r_i>z\}}\le \frac{CK}{jz^2}.
\]
\end{lemma}
\begin{proof}
The rescaled test defining $Z_i$ has integral zero since $b_i$ is
compactly supported. Its derivatives of orders $a=0,1,2$ are bounded
by $Cj^{-d-a}$ uniformly in $x$ and $y_i$. In~\eqref{eq:flow-grid}
we can therefore take the supremum over the tests of
Lemma~\ref{lem:finite-fluctuations} at each center. In the stationary
problem~\eqref{eq:stationary-zero} applies at each fixed center. In the
finite problem the centers lie in the interior region of~\eqref{eq:mean-zero}
since $M\le L$ and $C_1$ is sufficiently large. Integrating in $x$
gives each center weight at most $C/|\Dom|$. Thus~\eqref{eq:mean-zero}
and~\eqref{eq:stationary-zero} bound the first term in~\eqref{eq:flow-cubetail}.
For the second term, integrate
$\tr S_jT$ over $B(y_i,2j)$ to dominate $\tr T(B_i)$. Since
$\tr S_jT\le C+C\Psi(S_jT-DF(B))$, on $M_i>C_2$ this gives
\[
 1+M_i\le Cj^{-d}\int_{B(y_i,2j)}\Psi(S_jT-DF(B)).
\]
Now use~\eqref{eq:flow-grid} and Fubini's theorem. In the stationary
problem the expected integrand equals $D_j^*\le a_j\le K/j$.
In the finite problem use $Q_j\le H/j\le K/j$.
Finally, $r_i>z$ implies $\Psi(Z_i)\ge\Psi(z)\ge z^2/2$. On
$M_i\le C_2$ use this inequality to bound the indicator, and on
$M_i>C_2$ use the second term of~\eqref{eq:flow-cubetail}.
\end{proof}

We make three comparisons, activating respectively the sites in
the three ranges
\begin{equation}\label{eq:flow-groups}
 0<r_i\le j^{-0.45},\qquad
 j^{-0.45}<r_i\le j^{-15\theta},\qquad r_i>j^{-15\theta}.
\end{equation}
In the first range the displacement is at most $Cj^{0.55}$,
small compared with the cell size $j^{0.625}$ used below.
In the other two ranges we use Lemma~\ref{lem:finite-sites} to bound
the expected fraction of active sites.
The cutoff $j^{-15\theta}$ controls the term with two derivatives
on the map in the first two ranges. For larger displacements
we will penalize large slopes of the test function.

At active sites put $\delta_i=c r_i$, $\sigma_i=-\sgn(Z_i)$,
with $c>0$ small and fixed, and set $\delta_i=\sigma_i=0$ elsewhere.
Let $\varphi_{i,h}$ be the time-$h$ flow of $b_i$. Define $\Phi$
on $B_i$ by
\[
 \Phi(y)=y_i+j\varphi_{i,\sigma_i\delta_i}((y-y_i)/j)
\]
and take the identity off the balls.

\begin{lemma}\label{lem:cube-variation}
The map $\Phi$ preserves volume and maps each $B_i$ onto itself.
Both $\Phi$ and $\Phi^{-1}$ are uniformly Lipschitz. On $B_i$,
\begin{equation}\label{eq:transverse-flow}
 \begin{aligned}
 |\Phi(y)-y|&\le Cj\delta_i,\qquad
 |D^a\Phi|\le C\delta_i j^{1-a}\quad(2\le a\le4),\\
 D\Phi(y)&=I+\sigma_i\delta_i Db_i((y-y_i)/j)+O(\delta_i^2).
 \end{aligned}
\end{equation}
For $1\le r\le d$ we have
\begin{equation}\label{eq:transverse-flow2}
 \begin{aligned}
 (D^2\Phi_r)\circ\Phi^{-1}
    &=\sigma_i\delta_i j^{-1}(D^2(b_i)_r)((\,\cdot-y_i)/j)+E_{ir},\\
 |E_{ir}|+j|DE_{ir}|&\le C\delta_i^2/j.
 \end{aligned}
\end{equation}
Moreover, on each active ball,
\begin{align}
 j^{-d}\int_{B_i}(A-D\Phi^\top A D\Phi):\dd T
 &\ge 2\delta_i|Z_i|-C\delta_i^2 M_i\notag\\
 &\ge c'\frac{Z_i^2}{1+M_i} .\label{eq:flow-cubevariation}
\end{align}
\end{lemma}
\begin{proof}
Write $\varphi_h=\varphi_{i,h}$. The flow fixes the complement
of the unit ball and has inverse $\varphi_{-h}$. Since
$\diver b_i=0$, the Jacobian equation gives $\det D\varphi_h=1$.
Differentiating $\partial_h\varphi_h=b_i\circ\varphi_h$ in space
gives a linear equation for $D\varphi_h$ with bounded coefficient
$Db_i\circ\varphi_h$. Through order four, each successive derivative
satisfies an equation with the same coefficient and a forcing term
bounded in terms of the preceding derivatives. Gronwall's inequality
and integration in time thus give
$\|\varphi_h-\mathrm{id}\|_{C^4}\le C|h|$ for $|h|\le1$. Also
\[
 \varphi_h-\mathrm{id}-h b_i
   =\int_0^h(b_i\circ\varphi_t-b_i)\,\dd t
\]
has $C^3$ norm $O(h^2)$ by the $C^4$ bound on $b_i$. Composing
$hD^2 b_i$ with the inverse flow changes it by $O(h^2)$ in $C^1$.
Rescaling proves~\eqref{eq:transverse-flow}
and~\eqref{eq:transverse-flow2}.

In the expansion of $D\Phi^\top A D\Phi$ the two linear terms
have equal integrals by symmetry of $T$. Their normalized sum
is $2\sigma_i\delta_i Z_i$. Positivity bounds the remaining error
by $C\delta_i^2 M_i$. This gives the first inequality
in~\eqref{eq:flow-cubevariation}. For the second, use
$c|Z_i|/(2+2M_i)\le\delta_i\le c|Z_i|/(1+M_i)$ and take $c$
sufficiently small.
\end{proof}

At the discarded sites with $r_i=0$ the last fraction
in~\eqref{eq:flow-cubevariation} is at most $j^{-2}(1+M_i)$.

\subsection{A Local Maximum and the Choice of the Maps}\label{sec:cubeselect}

We need a lower bound on the expected local maximum after moving
the points. For fixed maps the sample law is unchanged. To control
the cost of selecting the maps we will impose bounds on spatial
averages of the fit. Lemma~\ref{lem:halving} gives these bounds in
expectation on a box. We therefore optimize over several independent
copies, imposing the bounds on their average.

At fixed $x$ and offset take $N$ independent copies of the process
and $T$, including the optimum and multipliers in the finite
problem. Here $N$ counts copies and the side of the torus in
Lemma~\ref{lem:halving} can be chosen independently. Write $\mathcal A_l$ for the arithmetic
mean over the copies $1\le l\le N$. In each copy use continuous
$v_l$ on $Q_x=x+[-4M,4M]^d$ satisfying
\[
 A+D^2v_l\succeq0,\qquad |v_l|\le k^2,\qquad \Lip(v_l)\le Ck .
\]
Restrict the tuple by
\begin{equation}\label{eq:flow-joint}
 \mathcal A_l\fint_{Q_x}v_l^2\le C_* k^3,\qquad
 \mathcal A_l\Ploc_s(v_l)\le C_*K/s\qquad (1\le s\le k).
\end{equation}
Here $s$ is dyadic and $\Ploc_s$ uses $x+[-3M,3M]^d$ and
normalization $|Q_x|^{-1}$.
We keep the second moment bound $C_* k^3$ independent of $K$ since it
enters the cost of choosing the maps as well as that of the penalty.
We often suppress the index $l$ inside averages.

Cut off the kernel of $G_A$ in~\eqref{eq:field-A} smoothly at distance
$M/16$, leaving it unchanged through distance $M/32$, and call the resulting
field $G_A^0$. For an array $\ell$ of choices of signs, amplitudes
and integer labels in the retained cubes across the copies,
let $\Phi_\ell\Xi$ denote the processes with positions transformed
according to $\ell$ and marks unchanged. Put
\begin{equation}\label{eq:flow-cubeobj}
 Y_\ell(\Xi)=\max_{(v_l)}
 \left\{\mathcal A_l\left[
 \int wv\,\dd\Xi-2\int v\nabla w\cdot G_A^0
              -\int vD^2w:DF(A)\right]-\mathcal P_\ell((v_l))\right\}.
\end{equation}
Lebesgue measure is understood in the last two integrals. Write
$\mu_\ell=\E Y_\ell(\Xi)$ for fixed $x$, offset and array $\ell$.
In the first two ranges take $n_i=0$ and $\mathcal P_\ell=0$.
In the third range allow a positive integer label $n_i$ at each
active site and put $n_i=0$ elsewhere. For $t=j^{1-90\theta}$ take
\begin{equation}\label{eq:flow-cubepenalty}
 U_i(v)=\frac tj+\frac{\|v\|_{L^2(B(y_i,3j))}}{j t^{1+d/2}},\qquad
 \mathcal P_\ell((v_l))=C_3\mathcal A_l\mathcal A_i n_i U_i(v_l),
\end{equation}
with unnormalized volume in the norm. We fix $C_3$ in
Appendix~\ref{sec:cube-flow-upper}. Each penalty is continuous,
nonnegative and minimized at the zero tuple.

The class is compact and contains zero. In box coordinates it has a
measurable graph in a fixed compact Lipschitz ball. Indeed convexity
of $v_l+q_A$ can be checked on a countable dense subset and the
smoothed integrals are continuous for the uniform norm. The
objective is measurable and continuous in the tuple, so we may take
measurable maximizers. All array choices are countable. When
the input is $\Phi_\ell\Xi$ the field is recomputed from this
input. Its truncated version is unchanged on $\operatorname{supp}\nabla w$,
since the retained cubes have distance at least $M/8$ from this set.

For each range in~\eqref{eq:flow-groups} write $J$ for the array
selected in the $N$ copies. An inactive site records only a zero.
An active site records $\sigma_i,\delta_i$ and, in the third range,
$n_i=1+\lceil M_i\rceil$. The label affects only the penalty.

We first give two concentration bounds for the local maximum.
The first applies when we move the positions within cells and
the second when we change the counts as well. We allow general
coefficients since the same mark also enters the field in
\eqref{eq:flow-cubeobj}. In the next lemma $A$ and $B$ denote
scalar bounds.

\begin{lemma}\label{lem:cell-concentration}
For any $k>0$ and any finite collection of bounded cells consider
\[
 X=\sup_v\left\{\sum_i\xi_i a_v(y_i)-\mathcal Q(v)\right\},
\]
where $y_i$ are the sampled positions, $a_v$ is continuous on the
closure of each cell,
$\supn{a_v}\le Ck^2$, and $\mathcal Q$ is bounded. We may condition
on fixed observations, including their contributions in
$\mathcal Q$. The nonempty class of pairs $(a_v,\mathcal Q(v))$
is fixed under this conditioning. Take $L_0>0$ and use one of the
following sampling schemes.
\begin{enumerate}[label=(\roman*),leftmargin=*]
\item In each cell $C$ take at most $n_C$ fixed marks in
$[-L_0,L_0]$, with independent positions uniform in their
respective cells. Put
\[
 A=L_0^2\sup_v\sum_C n_C\osc_C(a_v)^2 .
\]
\item Take independent marked Poisson samples in the cells with
mean counts $\lambda_C$ and positions uniform within each cell.
Clip the Gaussian marks to $[-L_0,L_0]$ and keep the first $n_C$
observations in each cell in independent random order, or all
observations if there are fewer. Put
\[
 A=4L_0^2\sup_v\sum_C(n_C+\lambda_C)\sup_C|a_v|^2 .
\]
\end{enumerate}
In either case, with expectations taken conditionally,
\begin{equation}\label{eq:inc-mgf}
 \log\E\exp\{z(X-\E X)\}\le C'z^2 A,\qquad
 |z|\le 1/B,\qquad B=C'L_0k^2 .
\end{equation}
If $X_1,X_2$ both have this conditional law, then
\begin{equation}\label{eq:flow-difference}
 \log\E e^{z(X_1-X_2)}\le C'z^2 A,\qquad |z|\le 1/(2B).
\end{equation}
The two samples may share points.
\end{lemma}

\begin{proof}
To prove~\eqref{eq:inc-mgf}, first take a finite class. In case~(ii)
use $n\ge\max_C\lambda_C$ independent slots per cell, each occupied with probability
$\lambda_C/n$ and, when occupied, carrying an independent uniform
position and clipped mark. Keep the first $n_C$ occupied slots.
Replace one independent coordinate (a position in case~(i), a slot
in case~(ii)) by a copy and denote the new supremum by $X^{(i)}$.
Writing $\E'$ for expectation over the copies, we have
\[
 |X-X^{(i)}|\le B,\qquad
 V_+=\sum_i\E'(X-X^{(i)})_+^2\le A .
\]
Indeed use the current maximizer $v$ for every replacement.
In case~(i) the decrease due to moving a point in $C$ is at most
$L_0\osc_C(a_v)$. In case~(ii) only a retained slot or an empty slot
becoming occupied can change the sum. There is at most one deletion
and one addition. At most $n_C$ slots are retained and the expected
number of empty slots occupied in their respective copies is at most
$\lambda_C$. Thus the contribution of the cell to $V_+$ is at most
$4L_0^2(n_C+\lambda_C)\sup_C|a_v|^2$. Interchanging the samples
also bounds the increase by $2L_0\sup_v\sup_C|a_v|$.

For $Y>0$ write $\operatorname{Ent}(Y)=\E[Y\log Y]-\E Y\log\E Y$.
With all but one coordinate fixed, Jensen's inequality bounds
the entropy by the covariance of $Y$ and $\log Y$ in that
coordinate. Tensorization of entropy and the independent copy
formula for covariance therefore give
\begin{align*}
 \operatorname{Ent}(e^{zX})
 &\leq \frac12\sum_i\E\{(e^{zX}-e^{zX^{(i)}})z(X-X^{(i)})\}\\
 &\leq e^{|z|B}z^2\E[e^{zX}V_+].
\end{align*}
For the second inequality use exchangeability to restrict to
$X\ge X^{(i)}$ and remove $1/2$. Even for $z<0$, the exponential
at any intermediate value is at most $e^{zX+|z|B}$.
Let $\phi(z)=\log\E e^{zX}$. For $0<|z|\le1/B$,
\[
 \left(\frac{\phi(z)}{z}\right)'
 =\frac{\operatorname{Ent}(e^{zX})}{z^2\E e^{zX}}\le e A,\qquad
 \lim_{z\to0}\frac{\phi(z)}{z}=\E X .
\]
For $z>0$ integrate from $0$ to $z$. For $z<0$ integrate from $z$
to $0$ to obtain $\E X-\phi(z)/z\le-eAz$. Multiplying by $-z$
gives $\phi(z)-z\E X\le eAz^2$ in this case as well.
In case~(ii) let $n\to\infty$. The counts before truncation converge
in law to the independent Poisson counts. Given the retained counts,
the marks and positions have the required independent laws.
The retained counts and marks are bounded, so the exponential moments
converge. For an arbitrary class take a countable dense subset of the
pairs $(a_v,\mathcal Q(v))$ in the product of the uniform norm on
the cells and the usual norm on $\R$. Such a subset exists by
separability and gives the same supremum. Apply bounded convergence
to the maxima over its first $n$ members.

Since $X_1,X_2$ have the same conditional mean, conditional
Cauchy--Schwarz applied to the centered variables at $2z$ and $-2z$
gives~\eqref{eq:flow-difference}. If $A$ and $B$ have deterministic
upper bounds, we may use these bounds and average over the conditioning
in~\eqref{eq:flow-difference}.
\end{proof}

For a fixed array $\ell$, volume preservation gives
$\E Y_\ell(\Phi_\ell\Xi)=\mu_\ell$. Write $\mu_J$ for the value of
the function $\ell\mapsto\mu_\ell$ at the selected array. The next
lemma bounds the loss from choosing the array after seeing the data.

\begin{lemma}\label{lem:finite-choice}
For fixed $C_3>0$, in each of the three ranges
in~\eqref{eq:flow-groups} and for every $N\ge1$,
\begin{equation}\label{eq:flow-cubeselect}
 \mathcal E[Y_J(\Phi_J\Xi)-\mu_J]\ge -CKj^{-1.01}.
\end{equation}
The bound is uniform over the measurable choices of deterministic
fields $b_y$ in~\eqref{eq:Wdef}.
\end{lemma}
\begin{proof}
We use the two conditional comparisons in
Lemma~\ref{lem:cell-concentration}. A tuple here is a function on the
disjoint union of $N$ boxes. Multiply the objective by $V=NM^d$.
Then the weight in each box is $M^d w$ and the total number of
sites is comparable to $V/j^d$.

In the first range condition on the observations outside the retained
cubes. Since the truncated field on $\operatorname{supp}\nabla w$
uses only these observations, the only random term left is the
marked sum with a constant multiple of $v$ in each copy. Partition
the cubes into cells of side $b\asymp j^{0.625}$ with $16j/b$ integral.
For every admissible tuple,
\begin{equation}\label{eq:flow-cubecells}
 \begin{aligned}
 \sum_{l,C} b^d\osc_C(v_l)^2&\le C'V(b^2 k^{3/2}+b^4),\\
 \sum_{l,C} b^d\sup_C|v_l|^2&\le C'V k^3 .
 \end{aligned}
\end{equation}
To see this, use the map
$y\mapsto y+c\nabla v_l(y)$ on $x+[-2M,2M]^d$ for smooth $v_l$
and $c$ small. The image is in $Q_x$ by the slope bound. Since
$D^2v_l\succeq-M_1 I$, the map is injective with Jacobian at
least $2^{-d}$ and
\[
 v_l(y+c\nabla v_l(y))-v_l(y)\ge(c/2)|\nabla v_l(y)|^2 .
\]
Integrate and use interior mollification to bound the integral of
$|\nabla v_l|^2$ on this smaller box by $C\int_{Q_x}|v_l|$.
The sum over copies is at most $C V k^{3/2}$
by~\eqref{eq:flow-joint}. All enlarged cells $5C$ are in this
box. At $z\in C$ take $p$ such that $p+M_1 z$ is a subgradient
of $v_l+M_1|\cdot|^2/2$. For $p\ne0$ and almost every $y$ in the
ball of radius $b/4$ about $z+bp/|p|$, monotonicity gives
\[
 3b|p|/4\le p\cdot(y-z)
 \le \nabla v_l(y)\cdot(y-z)+M_1|y-z|^2 .
\]
This ball lies in $5C$. Averaging yields
$|p|\le C'b+C'b^{-d/2}\|\nabla v_l\|_{L^2(5C)}$. Thus
\[
 \osc_C(v_l)^2\le C'b^4+C'b^{2-d}\int_{5C}|\nabla v_l|^2 .
\]
Summing with bounded overlap proves the first bound
of~\eqref{eq:flow-cubecells}. For the second use
$\sup_C |v_l|^2\le2\fint_C v_l^2+2\osc_C(v_l)^2$ and
$b^2 k^{3/2}+b^4\le C' k^3$.

For each fixed array we compare the original and transformed
samples by inserting two intermediate samples. Give each point
an independent uniform priority and an independent uniform vector
in the unit cube, using
the same pair for all arrays. For the first intermediate sample
place each point uniformly in its original cell using this vector.
For the second use its cell after transformation. Keep the marks
and priorities in both samples. Compare first the original sample
with the first intermediate sample and the transformed sample
with the second. In each comparison condition on the cell counts,
priorities and marks in priority order of the sample being
compared. Its positions and those of
its intermediate sample then have the same conditional law.
Clipping the marks at $\log j$ and keeping the first $\lceil4b^d\rceil$
points per cell in independent priority order,
\eqref{eq:flow-difference} applies to the two comparisons with
their respective intermediate samples. By~\eqref{eq:flow-cubecells}
its parameters are
\[
 A_1=C V\log^2 j\,(b^2 k^{3/2}+b^4),\qquad B_1=C k^2\log j .
\]
For the difference of the two intermediate samples, points that
stayed in their cells have the same randomized position in both.
Condition on these common points. The incoming and
outgoing volumes in each cell agree by volume preservation.
Each is at most $p b^d$ with $p=C j^{-0.075}$ by the displacement
bound $Cj^{0.55}$, since only points within this distance of the
cell boundary can leave the cell. The two marginal
laws of the remaining randomized points agree, each being Poisson
with independent samples across cells. Indeed the independent
Poisson restrictions to pairs of distinct cells are grouped by
origin in one sample and by destination in the other. Clip all
marks, retain the common points and keep the first
$\lceil4p b^d\rceil$ remaining points per cell in priority order.
Thus~\eqref{eq:flow-difference} applies with $A_2=C V\log^2 j\,p k^3$
and $B_1$.

Each cube has at most $C\log j$ choices. Removing the truncations
costs at most $CVj^{-10}$ in expected absolute error uniformly
after selection. In fact the supremum of the deleted absolute
mark mass is at most the sum of the costs of all choices in each
cube. The cost per unit volume for a fixed map, including the
height factor, is at most $C k^2(\mathrm{e}^{-(\log j)^2/2}+\mathrm{e}^{-c p b^d})$
by the Gaussian and Poisson tail bounds. With
$p_0=C V j^{-d}\log\log(\mathrm{e}^{\mathrm{e}}j)$ bounding the logarithm of twice
the number of arrays, the exponential moment of the
largest absolute difference in each comparison is bounded by
$\exp\{p_0+Cz^2(A_1+A_2)\}$ for $0<z\le1/(2B_1)$ by summing
\eqref{eq:flow-difference} over both signs and all arrays.
Jensen's inequality and minimization over $z$ show that the
expected maximum absolute difference
for each truncated comparison divided by $V$ is at most
\[
 \frac C V\{\sqrt{(A_1+A_2)p_0}+B_1p_0\}
 \le C' j^{-1.02}.
\]
Indeed $(A_1+A_2)/V\le C j^{2.928}\log^2 j$ since $k\le j^{1+\theta}$
and $\theta\le0.001$. Summing the three comparisons and averaging
over the outside observations gives
\[
 \E\max_\ell |Y_\ell(\Phi_\ell\Xi)-Y_\ell(\Xi)|\le Cj^{-1.02}.
\]
All $Y_\ell(\Xi)$ in this range coincide since the penalty vanishes.
This proves~\eqref{eq:flow-cubeselect} in the first range.

In the other two ranges we use the entropy of $J$ and include
all observations entering~\eqref{eq:flow-cubeobj}. If $g_A^0$
is the truncated vector kernel, the coefficient of a mark at $z$
in the scaled objective is
\[
 a_v(z)=M^d w(z)v(z)
       -2M^d\int v(y)\nabla w(y)\cdot g_A^0(y-z)\,\dd y .
\]
It is zero outside $B(x,2M)$ and bounded by $C k^2$.
In a partition into unit cells aligned with the retained cubes,
\begin{equation}\label{eq:flow-cubecoeff}
 \sum_{l,C}\sup_C|a_{v_l}|^2\le C'V k^3 .
\end{equation}
For the first term, the value of $|v|^2$ at a point in a cell is
bounded by $C'\int_{C+B(0,2)}(1+v^2)$ for cells meeting the
support of $w$. Indeed for $z$ in the cell, average
$2g(h)-g(2h)\le g(0)\le(g(h)+g(-h))/2$ over $B(0,1)$ with
$g(h)=v(z+h)+M_1|h|^2/2$ convex and apply Cauchy--Schwarz.
For the second term, the supremum on
each cell is bounded at every point of the cell by the convolution
of $|v|\ind_{Q_x}$ with
$C M^{-1}(1+|z|)^{1-d}\ind_{\{|z|\le CM\}}$, after increasing the
constant to account for the cell diameter. The latter kernel has
bounded $L^1$ norm. Young's inequality and~\eqref{eq:flow-joint}
give~\eqref{eq:flow-cubecoeff}.

For each fixed array keep the first $\lceil C\log^2 j\rceil$ points
of the transformed sample in each unit cell in independent priority
order and clip the marks at $\log j$.
Use the truncated sample for both the marked sum and the field
in~\eqref{eq:flow-cubeobj}. The transformed sample for this fixed
array is Poisson with mean count one per unit cell, and the penalty
is deterministic. Apply Lemma~\ref{lem:cell-concentration} with
coefficients $a_v$ and mark bound $\log j$. By~\eqref{eq:flow-cubecoeff},
the bound~\eqref{eq:inc-mgf} holds with parameters
\[
 A_3=C V k^3\log^4 j,\qquad B_1=C k^2\log j .
\]
For each fixed map the clipping and excess counts cost at most
$Ck^2(\mathrm{e}^{-(\log j)^2/2}+\mathrm{e}^{-c\log^2 j})$ per unit
cell in expectation. The cells are aligned with the retained cubes
and integer labels leave the maps unchanged. Summing over the
$O(\log j)$ possible maps in each cube thus bounds the truncation
error for both the selected maximum and the selected mean by
$CVj^{-10}$ in expectation in the scaled units.

For fixed geometry let $E_0$ be the discrete entropy of $J$.
Center each truncated maximum at its own mean with the array held
fixed. Conditional Jensen's inequality on each event $\{J=\ell\}$
gives
\begin{equation}\label{eq:flow-cubeentropy}
 |\E[Y_J(\Phi_J\Xi)-\mu_J]|
 \le \frac C V\{\sqrt{A_3 E_0}+B_1 E_0\}+C j^{-10}.
\end{equation}
Indeed the centered truncated maximum for a fixed array, in the
scaled units, has conditional mean bounded in absolute value by
$Cz A_3+z^{-1}\log(1/\PP(J=\ell))$ on this event, for
$0<z\le1/B_1$. To see this, for either sign the conditional
exponential moment is at most the unconditional one divided by
$\PP(J=\ell)$. This uses the unconditional law for a fixed array,
even when $J$ depends on observations outside the cells. Averaging
over $\ell$ gives $CzA_3+E_0/z$. Minimizing over $z$ and adding
the truncation errors gives~\eqref{eq:flow-cubeentropy}.

Let $q$ be the expected active fraction and $q_m$ the expected sum
of labels divided by the number of sites, with $q_m=0$ in the second
range. Encoding activity, then the sign and amplitude, then the label
of an active site gives
\[
 E_0\le CVj^{-d}
 \{q\log(\mathrm{e}/q)+q\log\log(\mathrm{e}^{\mathrm{e}}j)+q\log(1+q_m/q)\}.
\]
Indeed, by subadditivity and concavity we can bound the entropy
per site by that of a uniformly chosen site. Given activity, the
sign and amplitude have $O(\log j)$ choices, and comparison with
a geometric law of mean $q_m/q$ bounds the entropy of the label
by $1+\log(1+q_m/q)$. The cost is zero for $q=0$.
Denote integration over geometry as in $\mathcal E$ by an overbar.
The number of sites per copy is comparable to $(M/j)^d$ for every
offset. In the third range $n_i\le(2+M_i)\ind_{\{r_i>j^{-15\theta}\}}$.
Applying Lemma~\ref{lem:finite-sites} at $z=j^{-0.45}$ and
$z=j^{-15\theta}$, respectively, gives
\[
 \overline q\le CKj^{-0.1}\quad\text{in the second range},\qquad
 \overline q+\overline{q_m}\le CKj^{-1+30\theta}
                   \quad\text{in the third}.
\]
Use $q\log(\mathrm{e}/q)\le Cq^{0.9}$ and
$q\log(1+q_m/q)\le q_m$ in the bound for $E_0$.
By Jensen's inequality and $j\ge1$,
\[
 \frac{\overline{E_0}}V
 \le Cj^{-d}\log\log(\mathrm{e}^{\mathrm{e}}j)
       \big\{(\overline q)^{0.9}+\overline{q_m}\big\}
 \le CKj^{-d-0.09}\log\log(\mathrm{e}^{\mathrm{e}}j).
\]
Consequently the square root term in~\eqref{eq:flow-cubeentropy}
after integration is at most
$C\sqrt K j^{-1+1.5\theta-0.045}\log^3(j+1)$ and the linear term
is at most $CKj^{2+2\theta-d-0.09}\log^2(j+1)$.
This proves~\eqref{eq:flow-cubeselect} since $K\ge1$.
\end{proof}

It remains to bound the means for fixed arrays. Independent
stationary fits give a competitor whenever their averages
satisfy~\eqref{eq:flow-joint}.

\begin{lemma}\label{lem:finite-selection}
Take the constants in the slope bound and~\eqref{eq:flow-joint}
sufficiently large and fix $C_3>0$. In each of the three ranges
in~\eqref{eq:flow-groups} and for every $N\ge1$,
\[
 \mathcal E Y_J(\Phi_J\Xi)
 \ge \mathcal E F(A)
      -\frac{CK^{5/6}}k-CKj^{-1-10\theta}-\frac{C_{M,j}}{\sqrt N}.
\]
The constants are uniform over the measurable choices of
deterministic fields $b_y$ in~\eqref{eq:Wdef} and may depend on $C_3$.
\end{lemma}
\begin{proof}
We first bound $\mu_\ell$ for a fixed array. Take
$D_s^2=K/(s\wedge M)$ in Lemma~\ref{lem:halving}.
Indeed $a_s\le K/s$ through scale $M$ and $a_s\le a_M$ beyond
$M$, so~\eqref{eq:envelope} holds. At scale $k$ the second moment
bound in~\eqref{eq:tests} would give $CKk^3$. To satisfy the
first constraint in~\eqref{eq:flow-joint} we use a smaller scale
for the competitor, keeping the original class in the maximum.

Suppose first that $kK^{-1/3}$ is at least a fixed dyadic
threshold for Lemma~\ref{lem:halving}. Let $k'$ be the largest
dyadic integer at most $kK^{-1/3}$.
Use independent copies of that lemma at scale $k'$, enlarging
$Q_x$ by $2k+M$ so that the coupling contains the data used by
the truncated field and all neighborhoods used for smoothing.
Write $v^*$ for the stationary competitor. Then $|v^*|\le(k')^2$
and semiconvexity gives the slope bound on $Q_x$ by taking secants
of length $k'$. By~\eqref{eq:tests},
\[
 \E v^*(y)^2\le CK(k')^3\le Ck^3,\qquad
 \E\int wv^*\,\dd\Xi\ge F(A)-C\sqrt K/k'
                         \ge F(A)-C'K^{5/6}/k .
\]
For $s\le k'$ we have $\E\Ploc_s(v^*)\le CK/s$ directly.
For $k'<s\le k$ use $\|D^2 K_s\|_1\le Cs^{-2}$ and
$\Psi(z)\le |z|^2$ to obtain
\[
 \E\Psi(D^2 S_s v^*(y))\le
 \|D^2 K_s\|_1\int |D^2 K_s(y-z)|\,\E v^*(z)^2\,\dd z
 \le CK(k')^3/s^4\le CK/s .
\]
Thus the second bound in~\eqref{eq:flow-joint} holds in expectation
at every required scale. If $kK^{-1/3}$ is below the fixed threshold,
use $v^*=0$. The bounds with right sides independent of $k'$ still
hold since $F(A)$ is bounded and $K^{5/6}/k\ge c\sqrt K$.

Both $\E v^*(y)$ and $\E[v^*(y)G_A^0(y)]$ are constant on the
support of $w$ by joint stationarity. Their integrals against
$D^2w$ and $\nabla w$ vanish. Choose $C_*$ greater than twice
the constants in the bounds for the expectations of the two
averages in~\eqref{eq:flow-joint}. At fixed $M,j$, Chebyshev's
inequality applied to the
bounded integrals in~\eqref{eq:flow-joint} and a union bound over
the dyadic scales give failure probability $O_{M,j}(1/N)$ uniformly
in the geometry. On failure use zero in all copies. This can only
decrease the penalty. The unpenalized
average is bounded in $L^2$ uniformly in $N$ by the height bound
and the moments of the marks, counts and truncated field. Hence
the loss in expectation on failure is at most $C_{M,j}/\sqrt N$
by Cauchy--Schwarz. For each deterministic site,
\[
 \E U_i(v^*)\le C\left(j^{-90\theta}
       +j^{d/2-1}t^{-1-d/2}k^{3/2}\right)\le C' j^{-90\theta}.
\]
Indeed the second exponent is at most
$-1/2+91.5\theta+45d\theta\le-90\theta$ by $\theta=1/(200d)$
and $d\ge5$. With the labels held fixed in the expectation
of~\eqref{eq:flow-cubepenalty} we obtain
\begin{equation}\label{eq:flow-cubebase}
 \mu_\ell\ge F(A)-CK^{5/6}/k-C_{M,j}/\sqrt N-\pi_\ell,\qquad
 \pi_\ell=C''j^{-90\theta}\mathcal A_l\mathcal A_i n_i .
\end{equation}
The bound holds uniformly in $\ell$ and no longer involves the
coupling.

We now average~\eqref{eq:flow-cubebase} at $\ell=J$.
In the first two ranges $\pi_J=0$. In the third, the label
$n_i$ is at most $(2+M_i)\ind_{\{r_i>j^{-15\theta}\}}$.
By Lemma~\ref{lem:finite-sites},
\[
 \mathcal E\pi_J\le C j^{-90\theta}\mathcal E\mathcal A_l\mathcal A_i n_i
                  \le CKj^{-1-60\theta}.
\]
Since $A=B(x)$ and $10\theta\le0.01$, adding the bound of
Lemma~\ref{lem:finite-choice} to the resulting lower bound for
$\mathcal E\mu_J$ proves the lemma.
\end{proof}

\subsection{An Upper Bound for the Local Maximum}\label{sec:cube-flow-upper}

To bound the gain in~\eqref{eq:flow-cubevariation}, we compare
Lemma~\ref{lem:finite-selection} with an upper bound for the same
maximum obtained by testing $T$ with the transformed fit. Write
\[
 I_G=\mathcal E\int w A:\dd T .
\]
In the finite problem this is $I_G$ of Appendix~\ref{sec:coef}
at $u=M$. In the stationary problem $I_G=I:DF(I)=F(I)$ by~\eqref{eq:dualexist}
and homogeneity.

\begin{lemma}\label{lem:finite-flow-upper}
Fix the constants in the slope bound and~\eqref{eq:flow-joint} as
in Lemma~\ref{lem:finite-selection}. For $C_3$ sufficiently large,
in each of the three ranges in~\eqref{eq:flow-groups} and for every
$N\ge1$,
\[
 \mathcal E Y_J(\Phi_J\Xi)
 \le I_G-c\mathcal E\mathcal A_l\mathcal A_i
              \ind_{\{\delta_i>0\}}\frac{Z_i^2}{1+M_i}
       +C\frac{K+W}{M}+CKj^{-1-10\theta}.
\]
The constants are uniform over the measurable choices of
deterministic fields $b_y$ in~\eqref{eq:Wdef}.
\end{lemma}
\begin{proof}
For a maximizing tuple in $Y_J(\Phi_J\Xi)$ write $v_\tau=S_\tau v$
in each copy, $0<\tau\le1/8$. Put $\Phi=\Phi_J$ and
$\phi=w(v_\tau\circ\Phi)$. This is a compactly supported $C^2$
test, and in the finite problem it vanishes at all vertices.
Since $w\circ\Phi=w$, by~\eqref{eq:dualtest} or~\eqref{eq:finiteT},
\[
 \int wv_\tau\,\dd(\Phi\Xi)
 =-\int D^2\phi:\dd T
   +\sum_{\rm data}(\lambda u_p-\rho_p)\phi(X_p),
\]
where the sum is omitted in the stationary problem. In the terms
with derivatives on $w$ the map is the identity.
Integrating by parts gives
\begin{align*}
 &-\int(2\nabla w\otimes\nabla v_\tau+v_\tau D^2w):\dd T\\
 =&\int v_\tau D^2w:\dd T+2\langle\diver T,v_\tau\nabla w\rangle.
\end{align*}
After subtraction of the two correction terms
in~\eqref{eq:flow-cubeobj} with $v_\tau$ in place of $v$, this is
bounded above by the left side of~\eqref{product} up to
$2\int v_\tau\nabla w\cdot(G_A-G_A^0)$.
The truncated field here is that of the original sample because
the moved balls are separated from the support of $\nabla w$.
The expected absolute error averaged over the copies is at most
\[
 C k^{3/2} M^{-1} M^{1-d/2}\le C/M .
\]
Indeed the average squared height on the support, normalized by
$M^d$, is at most $C k^3$ by~\eqref{eq:flow-joint} and Jensen's
inequality. For the field use the Poisson isometry on the kernel
tail in~\eqref{eq:field-A} and apply Cauchy--Schwarz. Apply
Lemma~\ref{lem:finite-product} with $u=M$, $S=k$, $v_0=0$,
$\kappa=2^{-10}$ and $N_0=2$. Indeed $k\le M/4096$
and $A+D^2v_l\succeq0$. By~\eqref{eq:alpha-finite}
and~\eqref{eq:flow-joint},
\[
 \mathcal A_l\mathcal J(v_l)
 \le C\left(\frac{\alpha_k}{k}
               +K\sum_{s\le k}\frac{\alpha_s}{s}\right)\le C'K/M
\]
where we sum the dyadic powers on either side of $\sqrt M$.
The error in~\eqref{x} is common to all choices of the fit and
costs $C(K+W)/M$ after integration.

We next bound the sum in the finite problem. On the support of $w$ we have
$L^4+g\ge cL^2$ and $|v_\tau|\le k^2\le L^2$. Thus the integrated
cost of the lower range multipliers is at most $C\Lambda$,
using $\int_G w_M(x-y)\,\dd x\le1$. For the penalty at observation
$X_p$ use
\[
 \lambda|u_p v_\tau(\Phi(X_p))|
 \le \lambda u_p^2/8+2\lambda v_\tau(\Phi(X_p))^2 .
\]
The first term again costs at most $C\Lambda$.
For the second, partition the region meeting the weight into cells
of side comparable to $k^{1/5}$. The oscillation of $v_\tau\circ\Phi$
in any such cell is at most $C k^{6/5}$ by the slope bound and
the uniform Lipschitz bound on $\Phi$. For counts up to twice their
means, bound the square at each observation by twice the cell average
of the square plus $C k^{12/5}$. The cells lie in $B(x,2M)$, so
volume preservation and~\eqref{eq:flow-joint} give a copy average
of order $k^3+k^{12/5}$ after weighting. The expected excess count
per cell is at most $C \mathrm{e}^{-ck^{d/5}}$ by the Poisson tail on the
original sample. For the excess use the uniform height bound,
regardless of the selected map. The total expected cost is at most
\[
 C\lambda(k^3+k^{12/5}+k^4 \mathrm{e}^{-ck})\le C'/M .
\]

For the term with both derivatives on $v_\tau\circ\Phi$, use
\[
 -D^2(v_\tau\circ\Phi)
 \preceq D\Phi^\top A D\Phi
       -\sum_{r=1}^d(\partial_r v_\tau)\circ\Phi\,D^2\Phi_r .
\]
The integrated expectation of $\int w A:\dd T$ equals $I_G$.
Since $w$ is constant on the moved balls,~\eqref{eq:flow-cubevariation}
subtracts at least
$c\mathcal A_i\ind_{\{\delta_i>0\}} Z_i^2/(1+M_i)$ in each copy.
Write
\[
 B_\tau=\mathcal A_l\sum_{i,r}\int_{B_i}
         w\,(\partial_r v_\tau)\circ\Phi\,D^2\Phi_r:\dd T .
\]
At fixed $M,j,N$, $v_\tau$ converges uniformly to $v$ on the support
of $w$ as $\tau\downarrow0$. The marked sum and both corrections
in the objective converge in $L^1$ by the uniform height bound and
the first moments of the absolute mark mass and the field.
Keeping the penalty of the selected tuple therefore gives
\begin{align*}
 \mathcal E Y_J(\Phi_J\Xi)
 &\le I_G-c\mathcal E\mathcal A_l\mathcal A_i
              \ind_{\{\delta_i>0\}}\frac{Z_i^2}{1+M_i}
       +C\frac{K+W}{M}\\
 &\quad+\limsup_{\tau\downarrow0}
           \mathcal E\big[|B_\tau|-\mathcal P_J((v_l))\big] .
\end{align*}
Here we used $\Lambda\le H/M\le K/M$ in the finite problem.
It remains to bound the last term by
$CKj^{-1-10\theta}$.

In the first two ranges of~\eqref{eq:flow-groups} we have
$\delta_i\le Cj^{-15\theta}$ and zero penalty. Change variables
to $z=\Phi(y)$ on each ball, using the componentwise pushforward
$T'=\Phi_\#T$. Lebesgue measure is unchanged. For the constant part
$DF(A)\,\dd z$, the first-order term in~\eqref{eq:transverse-flow2}
vanishes since
\begin{align*}
 &\sum_{r=1}^d\int\partial_r v_\tau(z)\,
        DF(A):D^2(b_i)_r((z-y_i)/j)\,\dd z\\
 =&-\frac1j\int v_\tau(z)\,DF(A):D^2(\diver b_i)((z-y_i)/j)\,\dd z=0 .
\end{align*}
Integrating the remainder by parts costs at most
$C M^{-d} j^{-2}\sum_i\delta_i^2\int_{B_i}|v_\tau|$ in each copy.
By Cauchy--Schwarz, disjointness and~\eqref{eq:flow-joint}, its
averaged expectation is bounded by
\begin{align*}
 Cj^{-2} k^{3/2}
       (\mathcal E\mathcal A_l\mathcal A_i\delta_i^4)^{1/2}
 &\le Cj^{-2} k^{3/2}j^{-15\theta}\sqrt{K/j}\\
 &\le CK j^{-1-10\theta}.
\end{align*}
Here $\delta_i^2\le C\Psi(Z_i)$ by $|Z_i|\le CM_i$, so that
\eqref{eq:flow-cubetail} applies.

For $T'-DF(A)\,\dd z$ take $R=j$, $S'=j/1024$ and $b=(k/S')^2$.
Apply Lemma~\ref{lem:pair} on $Q_i=y_i+[-4j,4j]^d$ at scale $S'$,
with $v/b$, zero center and the fields in~\eqref{eq:pair-fields}
given on an active ball by
\[
 A_r=\frac{(D^2\Phi_r)\circ\Phi^{-1}}{\delta_i j^d},\qquad B=0 .
\]
Indeed $|v/b|\le(S')^2$ and $D^2(v/b)\succeq-M_1 I$.
The derivative bounds through order two follow
from~\eqref{eq:transverse-flow}. The boxes $Q_i$ are disjoint and
contained in $x+[-3M,3M]^d$. As $b^2(S')^4=k^4$, the averaged
height and Hessian terms satisfy
\[
 \mathcal A_l\mathcal A_i\fint_{Q_i}\frac{v^2}{b^2(S')^4}\le C/k,\qquad
 \mathcal A_l\mathcal A_i\fint_{Q_i}
                 \Psi(D^2 S_s(v/b))\le CK/s\quad(1\le s\le S')
\]
by~\eqref{eq:flow-joint}.

The maps in the measure terms are data dependent. To use
Lemma~\ref{lem:finite-fluctuations}, change variables $z=\Phi(z')$
in the integral on each $Q_i$. The map preserves volume and sends
$Q_i$ onto itself. We have
\begin{align*}
 S_s T'(\Phi(z'))-DF(A)
 &=\int \big\{K_s(\Phi(z')-\Phi(y))-K_s(z'-y)\big\}\,\dd T(y)\\
 &\quad+S_s T(z')-DF(B(z'))+DF(B(z'))-DF(A).
\end{align*}
The kernel in braces has integral zero in $y$ by volume preservation.
It is supported on $B(z',Cs)$ by the uniform Lipschitz bound on
$\Phi^{-1}$, and its derivatives of orders $a=0,1,2$ are bounded by
$Cs^{-d-a}$ since $|D\Phi|\le C$, $|D^2\Phi|\le C/j$ and $s\le j$.
Thus we may bound the first term using the supremum inside the
expectation in~\eqref{eq:mean-zero} and~\eqref{eq:stationary-zero}.
In the stationary problem this
costs $CK/s$ in expected $\Psi$ at each $z'$. The second term
costs $D_s^*\le K/s$ and the last difference vanishes. In the
finite problem the boxes $Q_i$ are in the interior region
of~\eqref{eq:mean-zero} for $C_1$ sufficiently large. For the last
difference use $|DF(B(z'))-DF(A)|\le Ce$ by~\eqref{scales}.
Since $\mathcal A_i\fint_{Q_i}$ on nonnegative functions is bounded
by $CM^{-d}$ times the integral on $Q_x$, normalized integration
in $x$ and Fubini's theorem give the bound
$C(K/s+Q_s+e^2)\le C'K/s$. Hence in either problem
\[
 \mathcal E\mathcal A_l\mathcal A_i\fint_{Q_i}\Psi(S_s T'-DF(A))
 \le CK/s .
\]

Restoring $\delta_i j^d b$ in~\eqref{eq:pair} and using $w\le CM^{-d}$
bounds the centered part of $\mathcal E|B_\tau|$ by
\[
 Cj^{-15\theta}b\left\{\frac1j+\frac1k+
               \sum_{s\le S'}\frac{s}{j}\frac Ks\right\}
 \le C'K j^{-1-10\theta}.
\]
Here $b\le Cj^{2\theta}$ and $\log(\mathrm{e}j)\le C_\theta j^{3\theta}$.

In the last range of~\eqref{eq:flow-groups} the slopes are controlled
by~\eqref{eq:flow-cubepenalty} with $t=j^{1-90\theta}$.
In fact for $y\in B(y_i,2j)$,
$g_y(h)=v(y+h)+M_1|h|^2/2$ is convex on $B(0,t)$. Averaging
$2g_y(h)-g_y(2h)\le g_y(0)\le(g_y(h)+g_y(-h))/2$ on $B(0,t/2)$
bounds $|g_y(0)|$ by $C(\fint_{B(0,t)}g_y^2)^{1/2}$. For a nonzero
subgradient $p$ at zero, average its supporting inequality on the
ball of radius $t/4$ about $tp/(2|p|)$. This gives the same bound
for $t|p|$. Since $t\le j$, mollifying yields
$j^{-1}\sup_{B_i}|\nabla v_\tau|\le C U_i(v)$.
Since $|D^2\Phi|\le C\delta_i/j$ on $B_i$ by~\eqref{eq:transverse-flow}
and $M_i\le n_i$ at active sites,
\[
 |B_\tau|\le C\mathcal A_l\mathcal A_i n_i U_i(v_l)
             \le\mathcal P_J((v_l))
\]
for $C_3$ sufficiently large, independently of $M,j,N$ and the
fields $b_y$. These bounds are uniform in $\tau$, which proves
the lemma.
\end{proof}

\subsection[Proof of Lemma~\ref*{lem:finite-flow}]%
 {Proof of Lemma~\ref{lem:finite-flow}}\label{sec:cubegain}

\begin{proof}
Fix $C_3$ as in Lemma~\ref{lem:finite-flow-upper}. In the stationary
problem $I_G=\mathcal E F(A)$ and in the finite problem
$I_G\le\mathcal E F(A)+CK/M$ by~\eqref{pay}. Comparing
Lemmas~\ref{lem:finite-selection} and~\ref{lem:finite-flow-upper}
therefore gives, in each range of~\eqref{eq:flow-groups},
\begin{equation}\label{eq:flow-cubegain}
 c\mathcal E\mathcal A_l\mathcal A_i
             \ind_{\{\delta_i>0\}}\frac{Z_i^2}{1+M_i}
 \le C\left(\frac{K^{5/6}}k+\frac{K+W}{M}+Kj^{-1-10\theta}\right)
       +\frac{C_{M,j}}{\sqrt N}.
\end{equation}
The choice of sites in each copy uses only that copy, so the
expected averages on the left equal the corresponding expectations
for one copy. At fixed $M,j,K$ let $N\to\infty$ in~\eqref{eq:flow-cubegain}.
Sum over the three ranges, using~\eqref{eq:flow-cubetail} to bound
the discarded contribution by $C j^{-2}(1+K/j)$. Since
$k\asymp j m^\theta$, $K^{5/6}\le K$ and $m\le j$,
\[
 \mathcal E\mathcal A_i\frac{Z_i^2}{1+M_i}
 \le C\left(\frac K{j m^\theta}+\frac{K+W}M\right).
\]
On $M_i\le C_2$ this directly controls $\Psi(Z_i)$ up to a constant.
On $M_i>C_2$ use $\Psi(Z_i)\le |Z_i|$ and Cauchy--Schwarz to get
\[
 \mathcal E\mathcal A_i\ind_{\{M_i>C_2\}}\Psi(Z_i)
 \le \left(\mathcal E\mathcal A_i\frac{Z_i^2}{1+M_i}\right)^{1/2}
      \left(\mathcal E\mathcal A_i(1+M_i)\ind_{\{M_i>C_2\}}\right)^{1/2}.
\]
By~\eqref{eq:flow-cubetail} the second factor is at most
$C\sqrt{K/j}$. Combining the two cases gives
\[
 \mathcal E\mathcal A_i\Psi(Z_i)
 \le C\left\{\frac K{j m^{\theta/2}}
       +\frac{K+W}{j}\left(\frac jM\right)^{1/2}\right\}.
\]
In the stationary problem we have taken the same $b$ at each
center. By stationarity and~\eqref{eq:flow-grid} the left side
is a fixed positive constant times $\E\Psi(Z_j(0;b))$. We can
therefore take the supremum over $b$.

In the finite problem changing $A$ back to $B(y_i)$ adds at most
$CeK/j$ up to a constant factor. For $e>0$, apply~\eqref{eq:mean-zero}
to the difference kernel divided by $Ce$ and use convexity.
For $e=0$ the matrices coincide. By~\eqref{eq:flow-grid} the bound
now holds on $\Dom[C_0L]$ with normalized integration in $y$.
On the complement the first power costs at most $CK/M$ by
\eqref{eq:strip-mass} on the strip enlarged by $j$.
Choose the profile $b_y$ approaching the supremum of expectations
in the definition of $W$ by taking the first qualifying field from
a countable dense family. Since $m\le M/j$, $\eta=\theta/10$
and $e\le M^{-1/2}$, we have proved
\[
 j m^\eta\fint_{\Dom}\sup_b\E\Psi(Z_j(y;b))\,\dd y
 \le CK+C c_*^{1/2-\eta}(K+W) .
\]
In the stationary problem the same bound holds with
$\sup_b\E\Psi(Z_j(0;b))$ in place of the spatial average.
For $j>c_*M$ we have $m\le1/c_*$. Use~\eqref{eq:stationary-zero}
in the stationary problem and~\eqref{eq:mean-zero} with
\eqref{eq:strip-mass} on the cube to bound the corresponding
left side by $C_{c_*}K$. At bounded initial scales the total mass
bound in the finite problem and~\eqref{eq:dualexist} in the
stationary problem suffice.
Choose $c_*$ small enough that the coefficient of $W$ is at most
$1/2$, then take the supremum over $j$ to obtain $W\le CK$.
\end{proof}

\section{Additional Technical Lemmas}\label{sec:technical}

Throughout this appendix the signed process is a marked Poisson
process of intensity one. On each compact metric domain the space of continuous functions
is separable in the uniform norm, as is each of its subsets. Values of their
suprema can be computed by countable approximation. For a maximizer
used below one can equally take the first member of a countable
dense subset within an arbitrarily small deterministic tolerance,
then send the tolerance to zero. The criteria that include
integrals of smoothed derivatives are continuous for the uniform
norm on the indicated interior sets.

\subsection{Changing the Constant Matrix}

We prove the stationary estimates at $B=I$ and transfer them to
a fixed compact interval of
positive definite matrices. Let $J_A=A^{1/2}/(\det A)^{1/(2d)}$,
so $\det J_A=1$ and $A=(\det A)^{1/d}J_A^\top J_A$.
The transformed process $J_A\Xi$ has the original law.
Take
\begin{equation}\label{eq:linear-change}
 T_A(\Xi,E)=J_A^{-1} T_I(J_A\Xi,J_AE)J_A^{-\top}.
\end{equation}
This gives~\eqref{eq:dualexist} at $A$ by change of variables.
The operations on point configurations and Radon measures are
jointly measurable in $A$ and the input. The estimates below are
used at deterministic matrices for each location, so no common
exceptional set over uncountably many matrices is needed.
For a residual $v$ admissible at $I$ the corresponding residual at
$A$ is $(\det A)^{1/d}v(J_A x)$, using the transformed data.
For random fields on a large torus, only restrictions to bounded
sets are used. After a uniform random translation or an equivariant
choice, such restrictions are stationary and the transformed data
have the required law locally.

Smoothing~\eqref{eq:linear-change} at the origin gives
\[
 S_s T_A(0)=J_A^{-1}\left\{\int K_s(J_A^{-1}y)\,
                         T_I(J_A\Xi,\dd y)\right\}J_A^{-\top}.
\]
We therefore need to transfer the bounds for $K_s$ to the
transformed kernel.

\begin{lemma}\label{lem:kernel-change}
Let $S\ge1$ be dyadic and let $(D_s)_{1\le s\le S}$ satisfy the
last three conditions in~\eqref{eq:envelope}. Suppose $D$ is a
stationary signed matrix measure on $\R^d$ with expected total
variation per unit volume at most $C$ and
\[
 \E\Psi(S_s D(0))\le C D_s^2\qquad(1\le s\le S).
\]
For $k_S(y)=K_S(J_A^{-1}y)$ or $K_S(J_A y)$,
\begin{equation}\label{eq:change}
 \E\Psi(k_S*D(0))\le C' D_S^2 .
\end{equation}
The constant $C'$ depends only on $C,d$, the kernel and the
fixed matrix interval. The estimate also holds for the periodic
lift of a stationary measure on a torus.
\end{lemma}

\begin{proof}
Use the telescoping identity
\[
 k_S*D=k_S*S_S D+
  \sum_{1\le s<S}(k_S-k_S*\psi_s)*S_s D+
  (k_S-k_S*K_1)*D.
\]
The middle kernels have $L^1$ norm $O((s/S)^2)$ by evenness.
The last norm is $O(S^{-2})$. More precisely, Taylor expansion
under the convolution against $\psi_s$ gives
\[
 \|k_S-k_S*\psi_s\|_1
 \le \tfrac12\|D^2k_S\|_1\int |z|^2\psi_s(z)\,\dd z
 \le C(s/S)^2.
\]
For the last term use $K_1$ in place of $\psi_s$ and the bound on
the mean total variation. The first and middle terms are convolutions
of smoothed densities. Apply Jensen's inequality with weights
proportional to the absolute kernel masses. These sum to a bounded
number, and $\Psi(cA)\le\max(c,c^2)\Psi(A)$ for $c\ge0$.
Stationarity and $\Psi(A)\le|A|$ give
\begin{align*}
 \E\Psi(k_S*D(0))
 &\le C\left\{D_S^2+\sum_{1\le s<S}(s/S)^2D_s^2+S^{-2}\right\}\\
 &\le C'D_S^2,
\end{align*}
since $D_s^2\le(S/s)D_S^2$ for $s\le S$ and $D_S^2\ge S^{-1}$.
This proves~\eqref{eq:change} also for a periodic lift, which is
stationary on $\R^d$.
\end{proof}

We use Lemma~\ref{lem:kernel-change} for $T_I-DF(I)\,\dd x$ and
for $D^2v$. A stationary
semiconvex field bounded by a deterministic constant has zero
expected distributional Hessian and therefore bounded expected
Hessian variation per unit volume, independently of its height
bound. Indeed, if $D^2v\succeq-M_1I$, the positive measure $M_1 I\,\dd x+D^2v$ has mean $M_1 I\,\dd x$.
The proof also applies with a vanishing additive error for any
fixed finite number of scales as the torus size tends to infinity.

\subsection{Concentration for a Single Class}

The $L^2$ diameter in~\eqref{eq:entropy-diameter} controls a
spatial integral. In bounding the fluctuations of the supremum,
we need the values of a maximizing function at the observations
used to select it. We first bound the integral of its square
with the value on each grid cell replaced by the supremum there.

\begin{lemma}\label{lem:gridbounds}
Let $S\ge1$. Partition the domain in each part into cubes $C$ of
common side $l\le S^{1/d}$.
\begin{enumerate}[label=(\roman*),leftmargin=*]
\item\label{it:grid-global}
Let $\Dom,M$ be as in Lemma~\ref{lem:energy-cover}, $S\le M$ and
$S^{-1/2}\le E_S\le1$. Suppose $v,v_0$ satisfy the first three
bounds in~\eqref{eq:entropy-assumption} and
$r=v-v_0$ satisfies
\[
 \supn r\le S^2,\qquad \|r\|_{2,\Dom}\le C_1 S^2E_S .
\]
Then
\begin{equation}\label{eq:gridvalue}
 \sum_C |C|\sup_C r^2\le C'|\Dom| S^4 E_S^2.
\end{equation}
\item\label{it:grid-local}
Let $Q_x=x+[-4R,4R]^d$ with $R\ge1024S$. If $v$ is continuous
on $Q_x$, $|v|\le S^2$ and $D^2v\succeq-C_1 I$ in the interior,
then
\[
 \sum_{C:\,C\cap(x+[-2R,2R]^d)\ne\varnothing}|C|\sup_C v^2
 \le C'\left(\int_{Q_x}v^2+R^d S^3\right).
\]
\end{enumerate}
In both parts $C'$ depends only on $d$ and $C_1$.
\end{lemma}

\begin{proof}
If $20C$ lies in the interior, subtract an affine function as
in~\eqref{eq:pair-slope} for each of $v,v_0$ after adding the same
quadratic $C_1|\cdot|^2/2$. In part~(ii) take $v_0=0$ and $r=v$.
Equivalence of norms for affine functions and $|r|\le S^2$ give
\[
 \sup_C r^2\le C'\fint_C r^2+
 C'\min\{S^4,l^{4-2d}\mu(20C)^2\}
 \le C'\fint_C r^2+C'S^2 l^{2-d}\mu(20C),
\]
where $\mu$ is the sum of the two positive Hessian trace measures
after addition of the quadratic. Multiplying by $|C|$ and using
bounded overlap of the $20C$ gives a coefficient $C'S^2l^2\le C'S^3$
on the mass of their union.

In part~(i) the total mass in the interior is $O(|\Dom|)$ by
periodicity or by the slope bound and the divergence theorem on
inset cubes. On the torus we use periodic lifts. For boundary
cells on the cube use $S^4$ and the volume fraction $O(l/L^2)$,
bounded by $C/S$. This gives~\eqref{eq:gridvalue} since
$S^3\le S^4 E_S^2$.

In part~(ii) all the enlarged cells lie in $x+[-3R,3R]^d$.
Take a smooth cutoff $\chi$ equal to one there, supported in the
interior of $Q_x$, with $0\le\chi\le1$ and $|\Delta\chi|\le C'R^{-2}$.
Then
\[
 \int\chi\,\dd\mu
 =2dC_1\int\chi+\int v\Delta\chi
 \le C'(R^d+S^2R^{d-2})\le C''R^d .
\]
This proves part~(ii).
\end{proof}

\begin{lemma}\label{lem:class-concentration}
In the setting of Lemma~\ref{lem:gridbounds}\textup{\ref{it:grid-global}},
take a nonempty deterministic class of differences $r=v-v_0$
with a common deterministic $v_0$. With $Y=\sup_r\int_\Dom r\,\dd\Xi$,
for any fixed $a_1>0$,
\begin{equation}\label{eq:classconc}
 \PP\{Y-\E Y>C_{a_1}|\Dom|S^{2-d/2}E_S\}
 \le \exp(-a_1|\Dom|S^{-d}).
\end{equation}
The constant depends only on $a_1,d,C_1$. The same bound holds
if a bounded deterministic term depending on $r$ is added to
each marked sum before taking the supremum.
\end{lemma}

\begin{proof}
First use a finite class. Approximate the Poisson process by $m$ independent
slots, each occupied with probability $|\Dom|/m$, with location
uniform and mark standard Gaussian if occupied. Write $Y^{(i)}$
for replacement of slot $i$ by an independent copy and $\E'$ for
expectation in the copies. Evaluation at
a maximizing $r_*$ gives
\[
 V_+=\sum_i\E'(Y-Y^{(i)})_+^2
 \le 2\sum_i \xi_i^2 r_*^2(X_i)+C|\Dom|S^4E_S^2,
\]
where unoccupied slots contribute zero in the sum. Take the grid
of Lemma~\ref{lem:gridbounds} with $l\asymp S^{1/d}$.
Use~\eqref{eq:gridvalue} for $r_*$ to bound the right side by
$C|\Dom|S^4E_S^2+2S^4 Q$ with
$Q=\sum_C(\sum_{X_i\in C}\xi_i^2-K_1|C|)_+$.
For each subcollection $\mathcal I$ the exponential moment at $1/4$
of its total squared marks is at most
$\exp((\sqrt2-1)\sum_{C\in\mathcal I}|C|)$ by the binomial formula.
Expanding $\prod_C(1+\exp((\sum_{X_i\in C}\xi_i^2-K_1|C|)/4))$
and choosing $K_1$ large gives
$\log\E e^{Q/4}\le \sum_C e^{-c'|C|}\le C|\Dom|/S$.
Convexity of the log moment generating function gives
$\log\E e^{2z^2 V_+}\le C z^2|\Dom| S^4E_S^2$ for $|z|\le c'S^{-2}$.

For $z>0$, tensorization of entropy and removal of a coordinate
by an independent copy give
$\operatorname{Ent}(e^{zY})\le z^2\E[e^{zY}V_+]$.
Indeed the conditional entropy is bounded by the covariance of
$e^{zY}$ and $zY$ in that coordinate. Symmetrize and use
$1-e^{-x}\le x$ for $x\ge0$. The variational inequality for the
tilt by $e^{zY}$ then gives
\[
 z\phi'(z)-\phi(z)\le\log\E e^{2z^2 V_+},\qquad
 \phi(z)=\log\E e^{z(Y-\E Y)} .
\]
To see the factor two, use Jensen's inequality under that tilt on
$e^{2z^2V_+}\E[e^{zY}]e^{-zY}$. Integrating the derivative of
$\phi(z)/z$ gives $\phi(z)\le C z^2|\Dom| S^4 E_S^2$.
Taking $z=c'S^{-2-d/2}/E_S$ is admissible because $E_S\ge S^{-1/2}$.
At this value $\phi(z)\le C|\Dom|S^{-d}$. Markov's inequality
at the stated threshold gives~\eqref{eq:classconc} on increasing
$C_{a_1}$ if needed. The estimates pass to the Poisson
law by convergence of the counts and uniform exponential
integrability of the sum of the absolute marks at each fixed
volume. A deterministic term cancels when evaluating both sums
at $r_*$. Uniform separability of the pairs consisting of $r$ and
its additive term gives the general case.
\end{proof}

Since $d\ge5$, we may also use the threshold
$C_{a_1}|\Dom|S^{-1/2}E_S$ in~\eqref{eq:classconc}.

\subsection{Two Matrix Inequalities}

In the upper comparison we can choose $A$ after fixing the
smoothed Hessian $C$. In the lower comparison we need a
deterministic list of matrices from which to choose $A$ after
observing the smoothed measure $U_0$.

\begin{lemma}\label{lem:matrix-choices}
Let $B$ range over a fixed compact positive definite interval.
The matrices $A$ below lie in a fixed enlargement of this interval.
\begin{enumerate}[label=(\roman*),leftmargin=*]
\item\label{it:matrix-upper}
For $C\succeq0$ take $A=B+\epsilon\dev_B C/\tr C$ if $C\ne0$
and $A=B$ otherwise. For a sufficiently small fixed $\epsilon>0$,
\begin{align}
 DF(A):C&\le DF(B):C-c_0|\dev_B C|^2/\tr C,\label{eq:orient}\\
 |A-B|+|DF(A)-DF(B)|&\le C_0\min(1,|C-B|).\nonumber
\end{align}
The quotient is zero at $C=0$.
\item\label{it:matrix-lower}
Fix $C_*>0$ and let $r_0=R^{-1/2}$ for $R$ sufficiently large.
Take an orthonormal basis $(E_i)$ of the symmetric matrices.
For a sufficiently small fixed $\delta>0$ put
$\delta_j=\min(2^j r_0,\delta)$, starting at $j=0$ and stopping
at the first $j$ with $\delta_j=\delta$.
Let $\A$ consist of $B$ and all $B\pm\delta_j E_i$.
There are at most $d(d+1)$ matrices at each positive distance
from $B$. For every $U_0\succeq0$,
\begin{equation}\label{eq:dualorient}
 \max_{A\in\A}\{F(A)-F(B)-(A-B):U_0-C_*|A-B|^2\}
 \ge c_*\Psi(U_0-DF(B))-C' r_0^2 .
\end{equation}
\end{enumerate}
The positive constants can be chosen uniformly in $B$, with
dependence on $C_*$ allowed in part~(ii).
\end{lemma}

\begin{proof}
For part~(i) assume $C\ne0$ and write $E=\dev_B C$ and $t=\tr C$.
Since $|E|\le C_1 t$, $A$ stays in a fixed positive
definite interval. Also $\tr(B^{-1}E)=0$. Differentiating
$DF(B)=F(B)B^{-1}/d$ gives
\[
 D^2F(B)[E,C]
 =D^2F(B)[E,E]
 =-\frac{F(B)}{d}\,|B^{-1/2}EB^{-1/2}|^2\le -c_1|E|^2 .
\]
Here $C-E$ is proportional to $B$ and $DF$ is homogeneous of
degree zero. Taylor's formula yields
\[
 DF(A):C\le DF(B):C-
     (c_1\epsilon-C_2\epsilon^2)|E|^2/t,
\]
using $|C|\le t$ and bounded third derivatives of $F$ on the
enlarged interval. This proves~\eqref{eq:orient} after fixing
$\epsilon$. For the second inequality, $|E|\le C_3|C-B|$,
and $t$ is bounded below when $C$ is sufficiently close to $B$.
Away from $B$ use boundedness of the matrices and their images under $DF$.

For part~(ii), write $h=|U_0-DF(B)|$ and take a basis vector
for which the absolute coordinate of $U_0-DF(B)$ is largest.
With the better sign, the expression at step $\delta_j$ is
at least $c_d h\delta_j-C_4\delta_j^2$ by Taylor's formula.
Fix $a>0$ below the maximal step with $C_4a\le c_d/2$.
If $a\min(1,h)\ge r_0$, a dyadic step in
$[a\min(1,h)/2,a\min(1,h)]$ gives a lower bound
$c\min(h^2,h)\ge c\Psi(U_0-DF(B))$. Otherwise $A=B$ suffices
when $r_0\le a$, since $h<r_0/a$. Here we take $R$ large enough that $r_0\le a$.
\end{proof}

\end{document}